\pdfoutput=1
\documentclass[11pt,reqno]{amsart}
\usepackage[T1]{fontenc}
\usepackage{lmodern,amsmath,amssymb,amsthm,mathtools,array,xcolor}
\usepackage[protrusion=true,expansion=false]{microtype}
\usepackage[margin=1.1in]{geometry}
\definecolor{navigationred}{RGB}{255,0,0}
\definecolor{citationblue}{RGB}{0,0,255}
\usepackage[colorlinks=true,linkcolor=navigationred,citecolor=citationblue,urlcolor=citationblue,linktoc=page]{hyperref}

\newtheorem{theorem}{Theorem}[section]
\newtheorem{corollary}[theorem]{Corollary}
\newtheorem{prop}[theorem]{Proposition}
\newtheorem{lemma}[theorem]{Lemma}
\theoremstyle{remark}
\newtheorem{remark}[theorem]{Remark}
\numberwithin{equation}{section}

\newcommand{\R}{\mathbb R}
\newcommand{\Sph}{\mathbb S}

\newcommand{\HH}{\mathcal H}
\newcommand{\PP}{\mathcal P}
\newcommand{\dd}{\,d}

\newcommand{\law}{\mathcal D}
\newcommand{\ind}{\mathbf 1}
\newcommand{\cK}{\mathcal K}
\newcommand{\arx}[1]{\href{https://arxiv.org/abs/#1}{arXiv:#1}}

\makeatletter
\def\l@section{\@tocline{1}{2.2pt}{0pt}{3pc}{\bfseries}}
\def\l@subsection{\@tocline{2}{0pt}{22pt}{3pc}{}}
\newcommand{\papercontents}{%
  \begingroup\small
  \advance\baselineskip by -.35pt
  \def\tocsection##1##2##3{%
    \if\relax\detokenize{##2}\relax\else
      \if\relax\detokenize{##1}\relax
        \makebox[22pt][l]{##2}%
      \else
        \makebox[73pt][l]{##1~##2}%
      \fi
    \fi##3}%
  \def\tocsubsection##1##2##3{%
    \makebox[3em][l]{##2}##3\nobreak\hspace{.45em}%
    \leaders\hbox to .6em{\hss\raisebox{.22ex}{\rule{.54pt}{.54pt}}\hss}%
    \hskip 0pt plus 1fill\kern.4em}%
  \tableofcontents
  \endgroup
  \setcounter{tocdepth}{2}}
\def\paragraph{\@startsection{paragraph}{4}\z@{.55\linespacing\@plus.2\linespacing}{-.5em}{\normalfont\bfseries}}
\makeatother

\usepackage{booktabs}

\newcommand{\supp}{\operatorname{supp}}

\newcommand{\lgm}{\log_2}
\newcommand{\cN}{\mathcal N}

\newcommand{\hf}{\tfrac12}

\newtheorem{proposition}[theorem]{Proposition}
\newcommand{\Ga}{\Gamma}
\newcommand{\Gat}{\widetilde\Gamma}

\hypersetup{bookmarksdepth=3,bookmarksopen=true,bookmarksopenlevel=1,
  pdftitle={Regularity of distance measures for positively curved norms above the Falconer threshold},pdfauthor={Qihang Wang},pdfsubject={Falconer distance problem and regularity of distance measures}}
\title[Regularity of distance measures]{Regularity of distance measures\\
for positively curved norms\\
above the Falconer threshold}
\author{Qihang Wang}
\address{School of Mathematical Sciences, Peking University, Beijing 100871, China}
\email{2501110049@stu.pku.edu.cn}
\date{30 December 2026}
\subjclass[2020]{Primary 28A75, 42B20. Secondary 28A78, 52A20.}
\keywords{Falconer distance problem, distance measures, radial projections, oscillatory integrals.}
\begin{document}
\begin{abstract}
Let \(\mu,\nu\) be probabilities on the unit ball of \(\mathbb R^d\),
\(d\ge2\), with finite \(s\)-energies for some \(d/2<s<d\). For a norm
\(\rho\) with smooth, positively curved unit sphere, the distribution of
\(\rho(x-y)\) under \(\mu\otimes\nu\) has a density in
\(B^\varepsilon_{1,\infty}(\mathbb R)\) with Fourier decay
\(O(|\lambda|^{-\varepsilon})\), where \(\varepsilon=\varepsilon(d,s)>0\).
Both bounds are controlled by \(C_{d,s,\mathcal K}[I_s(\mu)I_s(\nu)]^{1/2}\)
uniformly over compact \(C^\infty\) families \(\mathcal K\) of such norms
and allow a complex weight of modulus at most one at each endpoint.
Thus two Borel sets of Hausdorff dimension greater than \(d/2\)
determine \(\rho\)-distances of positive length. In odd dimensions both measures may concentrate near
one \((d+1)/2\)-plane. A nonlinear normal component of \(\nabla\rho\)
can survive every linear shear and cancel tangential curvature.
Rescaling the normal coordinates reduces this case to projections
along a curved cone and a two-scale entropy argument.
\end{abstract}
\maketitle

\section{Introduction}\label{intro}

Falconer's distance problem asks when the distances determined by
a set in \(\R^d\) have positive length. For positively curved norms we
prove the threshold \(d/2\) by estimating the full distance distribution.

Let \(\rho\) be a norm on \(\R^d\) whose unit sphere is \(C^\infty\)
with everywhere positive Gaussian curvature; we call \(\rho\)
\emph{positively curved} and give such norms the \(C^\infty(\Sph^{d-1})\)
topology. For finite complex \(\alpha,\beta\) and positive \(\mu\), set
\[
 D_\rho(x,y)=\rho(x-y),\qquad
 \law_\rho(\alpha,\beta)=(D_\rho)_\#(\alpha\otimes\beta),\qquad
 I_s(\mu)=\iint |x-y|^{-s}\dd\mu(x)\dd\mu(y),
\]
using the Euclidean Riesz energy throughout.

\begin{theorem}[Uniform regularity]\label{rate}
For \(d\ge2\) and \(d/2<s<d\) there exists
\(0<\varepsilon=\varepsilon(d,s)<1\) with the following property.
Let \(\cK\) be a compact family of positively curved norms,
and let \(\mu,\nu\) be probabilities on the Euclidean unit ball
of \(\R^d\) with \(I_s(\mu)+I_s(\nu)\le A\).
For every \(\rho\in\cK\) and all complex Borel functions \(f,g\)
of modulus at most one, \(\law_\rho(f\mu,g\nu)\) has a density
\(H\) satisfying
\begin{equation}\label{holder}
          \|H(\cdot+\tau)-H\|_{L^1(\R)}
                 \le C_{d,s,\cK}A|\tau|^\varepsilon,
              \qquad |\tau|\le1.
\end{equation}
Moreover, for \(|\lambda|\ge1\),
\begin{equation}\label{osc}
 \left|\iint e^{i\lambda\rho(x-y)}
                     f(x)g(y)\dd\mu(x)\dd\nu(y)\right|
         \le C_{d,s,\cK}A|\lambda|^{-\varepsilon}.
\end{equation}
For every measurable \(J\subset\R\) one has
\(\int_J |H|\le C_{d,s,\cK}A |J|^\varepsilon\).
In particular \(H\) belongs to weak \(L^{1/(1-\varepsilon)}\)
and \(\|H\|_q\le C_{d,s,\cK,q}A\) for \(1\le q<1/(1-\varepsilon)\).
Throughout one may replace \(A\) by \(\big[I_s(\mu)I_s(\nu)\big]^{1/2}\).
\end{theorem}

\clearpage
\papercontents
\clearpage

\subsection{Geometric consequences}
Since \(\|H\|_1\le1\), the \(L^1\) translation bound \eqref{holder}
places \(H\) in the Besov space \(B^\varepsilon_{1,\infty}(\R)\)
by its first-difference characterization. The exponent is independent
of \(\cK\). The constant may depend on \(\cK\), but the measures
enter the bound only through \([I_s(\mu)I_s(\nu)]^{1/2}\). Both the endpoint weights \(f,g\) and
the sampling laws \(\mu,\nu\) may vary with the frequency \(\lambda\)
in \eqref{osc}; separation of the weights is necessary, as the joint
weight \(e^{-i\lambda\rho(x-y)}\) cancels the oscillatory phase.
Taking \(f=g=1\) yields the Falconer distance theorem for every
positively curved norm.
\begin{corollary}[Distance sets]\label{sets}
For every \(d\ge2\), every positively curved norm \(\rho\) and
all Borel sets \(E,F\subset\R^d\) with
\(\min(\dim_{\rm H}E,\dim_{\rm H}F)>d/2\),
\[
             \mathcal L^1\{\rho(x-y):x\in E,\ y\in F\}>0 .
\]
\end{corollary}

For \(E=F\) this proves the positively curved norm conjecture
discussed by Guth, Iosevich, Ou and Wang \cite[\S1.1]{giow},
following the \(K\)-distance program of Iosevich and \L aba \cite{il}.
Falconer's rescaled lattice construction \cite{fal} shows that the
threshold \(d/2\) is sharp. Both endpoints vary in
Corollary~\ref{sets}; we do not obtain the corresponding pinned
conclusion.

Corollary~\ref{sets} follows by applying the qualitative absolute
continuity and compactness theorem below to Frostman measures;
neither boundedness nor separation of the supports is required.

\begin{corollary}[Absolute continuity]\label{main}
If \(I_{s_1}(\mu),I_{s_2}(\nu)<\infty\) for two finite positive
Borel measures on \(\R^d\) with \(s_1,s_2\in(d/2,d)\), then
\(\law_\rho(\mu,\nu)\) is absolutely continuous for every
positively curved norm \(\rho\).

For each compact family \(\cK\) of such norms the densities
of \(\law_\rho(f\mu,g\nu)\), \(\rho\in\cK,\ |f|,|g|\le1\),
form a compact set in \(L^1(\R)\). The map to this space is
continuous in the norm parameter and in the weak-\(*\)
topologies on the two \(L^\infty\) unit balls.
\end{corollary}

Because Theorem~\ref{rate} governs the entire product measure
\(\mu\otimes\nu\) rather than a pruned submeasure, pointwise
domination yields a quantitative positive-proportion estimate for
arbitrary subsets of pairs.

\begin{corollary}\label{uniform}
Under the assumptions of Theorem~\ref{rate}, every Borel set
\(\Sigma\) of pairs of product mass at least \(\delta>0\)
determines distances of length at least
\[
               \mathcal L^1(D_\rho(\Sigma))
                 \ge c_{d,s,\cK}(\delta/A)^{1/\varepsilon}.
\]
\end{corollary}

At the level of a single dyadic frequency band \(2^N\)
(Proposition~\ref{bandprop} in Section~\ref{sec:reduction}), the
estimate depends only on Riesz energies truncated at spatial scale
\(2^{-N}\), which remain finite for discrete atomic measures.
Stopping at a prescribed resolution \(r>0\) therefore yields an
\(r\)-interval covering bound for finite point configurations
(Corollary~\ref{finite} in Section~\ref{finite-configurations})
as well as Wasserstein and discretization stability
(Section~\ref{stability}): rounding each point of \(\mu\) and \(\nu\)
by at most \(r=2^{-N}\) into a finite set and band-limiting the
resulting rounded distance law at frequency \(2^N\) recovers the
true density \(H\) in \(L^1(\R)\) within \(O(Ar^\varepsilon)\)
(Proposition~\ref{stab:max}). Finally, because curvature is used
microlocally around each difference direction, completing curved
patches and inducting over affine fibers extends Corollaries~\ref{sets}
and~\ref{main} qualitatively to norms whose smoothness or curvature
degenerates along countable subspace arrangements
(Proposition~\ref{sections:criterion} in Section~\ref{sec:sections}).
In particular, Corollary~\ref{sec:lp} establishes absolute continuity
of distance measures and positive Lebesgue measure of distance sets
above \(d/2\) for every injective linear section
\(\rho_p(x)=\|Lx\|_{\ell^p}\), \(1<p<\infty\), including all
\(\ell^p\) norms on \(\R^d\).

\subsection{The obstacle in odd dimensions}\label{sec:ideas}

Consider first the following example.
In dimension \(d=2h+1\), put the two measures on disjoint balls
in the same \((h+1)\)-plane, using normalized \((h+1)\)-volume.
Their \(s\)-energies are finite for \(d/2<s<h+1\).
Every direction between the balls is on a sphere of dimension
\(h<d/2\). Thickening the balls by an arbitrarily small amount
preserves a uniform energy bound. At any fixed resolution the
directions can thus look as if they were confined to that sphere.
Deleting pairs near such planes can discard the whole measure.

For any positively curved norm the supporting covector in direction
\(u\in\Sph^{d-1}\) is \(\eta(u)=\nabla\rho(u)\). For \(x\ne y\)
the stationary points of
the phase \(\eta(u)\cdot(x-y)\) occur exactly at
\(u=\pm(x-y)/|x-y|\), and the corresponding critical values are
\(\pm\rho(x-y)\). This accounts for the effectiveness of
Euclidean direction estimates for other norms. It also
pinpoints a difficulty which appears on concentrating near a plane.

Write a displacement as \((X,V)\) in the plane and its normal
space. On directions in the plane the covector has the form
\[
                  \Gamma(\theta)=(\xi(\theta),F(\theta)).
\]
For Euclidean distance \(F=0\). For an ellipsoidal norm a fixed
linear change of coordinates has the same effect. In general
\(F\) can vary by order one. At frequency \(2^t\), even an
angular integral confined to the plane then sees the term
\(2^t F(\theta)\cdot V\). Freezing it at one angle can cost an
entire power of the frequency.

In dimension three, set \(\rho_\lambda(0)=0\) and, for
\(w=(x,y,z)\ne0\), let
\[
    \rho_\lambda(w)=|w|+\lambda\,\frac{z x^3}{|w|^3}.
\]
This is an even, positively homogeneous perturbation of the
Euclidean norm. For small \(|\lambda|\) the Hessian of
\(\rho_\lambda^2/2\) stays positive definite on the unit sphere,
so \(\rho_\lambda\) is a positively curved norm. On the horizontal
unit circle the normal component of its gradient is
\[
    F(\theta)=\lambda\cos^3\theta
       =\tfrac{\lambda}{4}(3\cos\theta+\cos3\theta).
\]
A linear shear can cancel the first harmonic but leaves the third.
For normal separation \(2^{-B}\) and frequency \(2^{2B}\), the
quadratic Taylor error in the phase is bounded, whereas this
surviving term has size comparable to \(|\lambda|2^B\) on an arc.
Thus even at the last scale at which we can neglect the quadratic
error, we must still account for the angular variation of the
linear term.

\paragraph{One grid for all directions.}
A linear shear subtracts the affine part of \(F\) in projective
coordinates. On a piece of the polar surface the remaining
normal component has size at most \(2^{-E}\) with its fixed derivatives,
up to subpower factors. The thickness of the physical plate is
\(2^{-B}\), with \(0\le E\le B\). We partition \(X\) at depth
\(p\) and all the normal coordinates \(V\) at depth \(q\).
On the strip
\[
                p-E\le q\le p+B,\qquad q\ge B,
\]
the normal variation of the central phase is at most the
horizontal resolution. One normal coordinate can still be
singled out in a direction estimate, without changing the
spatial grid. The entropy \(M(p,q)\) of these rectangles has
decreasing increments in either depth as the other increases.
This makes it possible to choose a height \(q\) compatibly
as the horizontal resolution improves.

\paragraph{Curvature after compression.}
On a small angular patch a linear shear removes the affine jet of
\(F\); Lemma~\ref{geo:patch} then splits into a flat alternative
\(E=B\), where an elementary volume bound suffices on the final
scales, and a genuinely curved alternative \(0\le E<B\).
When \(E<B\), we pass to the compressed coordinates \((X,2^{-E}V)\),
in which the boundary cells \(q=p-E\) become isotropic cubes. After
discarding a negligible set of directions via polynomial
interpolation, there is a tangential coordinate along which the
rescaled polar cone \(\widetilde\Gamma=(\xi,2^E F)\) has a second
derivative quantitatively transverse to the span of its position and
first derivatives. On three-dimensional slices this transversality is
precisely the nondegeneracy of the spherical direction curve in the
restricted projection theorem of Gan, Guo, Guth, Harris, Maldague and
Wang \cite{ggghmw}. We use that theorem to bound the second partner
in a pair of near coincidences, integrating the remaining angular
variables before transferring back to the prepared direction law.

\paragraph{Why two depths carry different weights.}
Stationary phase and its finite-order inverse connect a positive
count of pairs with nearly equal distances to an angular Fourier
integral. On an interval of scales \([a,t]\), a prefix graph advances
the coarse endpoint \(a\). A positive suffix estimate or a return
at a lower frequency decreases the fine endpoint \(t\).

Near the compressed boundary \(q=p-E\) the two moves carry
asymmetric entropy coefficients. Split a compressed
segment at the last minimum of \(m(i)-(h+1)i\). Write \(l\) and
\(\Delta m\) for the length and entropy increment on each piece.
On the first piece the gain is at least
\(\max(0,\Delta m-(h-1)l)\). On the second the projection and
covering bounds give
\[
 \max(2l,\Delta m-hl)
 \ge \tfrac13(2l)+\tfrac23(\Delta m-hl)
 =\tfrac23(\Delta m-(h-1)l).
\]
Thus the same coefficient \(2/3\) works on both pieces, giving
the projection gain \eqref{line:twothirds} used in the short suffix bound.
Conversely, a prefix graph
crossing the compressed boundary from the left costs at most \(4/3\)
times the corresponding drop of the profile \(L\). These two rates
are balanced simultaneously by the asymmetric two-point potential
\[
        \min_{a\le i<j\le t,\ j-i\ge20K}
              \bigl(\tfrac43 L(i)+\tfrac23 L(j)\bigr),
\]
where the separation \(20K\) keeps the two horizontal depths in
distinct \(K\)-blocks so that advancing either endpoint is paid by
replacing the corresponding slot. Because \(\tfrac43+\tfrac23=2\),
their sum matches the multiplicity two of the entropy in a squared
mass.

\paragraph{Two measures at the first scale.}
The two input laws \(\mu\) and \(\nu\) may concentrate at wholly
different scales. We apply the first graph step at the last depth
\(a_*\) at which \(\min(D_1(a_*),D_2(a_*))\) lies at or below a
small multiple of \(N\). Using the profile still near the threshold
to bound the graph degree keeps this initial cost small, while
beyond \(a_*\) both profiles remain strictly positive. After
diagonalization, Cauchy--Schwarz separates the two sources into
independent one-measure iterations whose initial normalization
factors \(A_i(a_*,Z_i)\) cancel source by source; Section~\ref{pay:entry}
gives this short calculation.

\paragraph{When only one angle is stationary.}
For the Euclidean phase \(\xi(\theta)\cdot D_X\) with \(D_X\ne0\),
the tangential Hessian is definite near each stationary point.
At the compressed boundary \(a=z+E\), however, \(2^{-E}D_V\)
can be as large as \(D_X\) at scale \(2^{-a}\). The term
\(F''(\theta)\cdot D_V\) can then cancel the tangential curvature
in \(\Gamma(\theta)\cdot D\). Using the linear independence of
\((\widetilde\Gamma,\partial_1\widetilde\Gamma,\ldots,
\partial_h\widetilde\Gamma,\partial_{11}\widetilde\Gamma)\), we
split according to the scalar second derivative
\(\partial_{11}\widetilde\Gamma(\theta)\cdot\widetilde D\). Where
it is small, we gain an extra independent linear constraint on
\(\widetilde D\) and advance on the compressed diagonal with no
entropy charge. Where it is large, we apply one-dimensional
stationary phase in the first angle alone. The resulting critical
value can change sign and depends on the \(h-1\) passive angles
\(\vartheta\); we integrate over \(\vartheta\) inside the positive
measure before squaring bin masses, so that coinciding pairs may
arise from distinct passive angles while endpoint weights remain
independent of \(\vartheta\), allowing a clean finite-order
inversion back to the full angular integral.

\subsection{Related work and inputs}\label{sec:related}

\paragraph{Which measure on the distance set?}
The preprint of OpenAI \cite{oai} gives a proof of the Euclidean positive-length conjecture
in all dimensions. See also the exposition \cite{illlr}.
Cheng, Fang, Li, Qu and Xiao \cite{cflqx} obtained an explicit
planar length bound. Burstein, Iosevich and Yavicoli
\cite[Theorem~1.2]{biy} constructed a probability on the
Euclidean distance set with density in a positive-order Besov
space \(B^\delta_{1,\infty}\), using a selected family of pairs.
Using the shell and preparation estimates of \cite{oai},
Chen \cite[Theorem~1.1 and \S4]{chen} obtained absolute
continuity and compactness for the Euclidean distribution of
two compactly supported Frostman measures.
That work also allows a fixed integrable weight on pairs.

Two distinctions matter here. A regular measure
supported on the distance set need not describe how often a
given pair of laws produces distances in a short interval.
For a prescribed product, compactness alone gives no power in
\eqref{holder}. Theorem~\ref{rate} gives such a power for the
whole product, even as the two laws and the norm vary. Only the
geometric mean of the energies enters the bound for the laws.

\paragraph{Distance densities and pinned distances.}
Falconer's original sufficient condition was dimension greater
than \((d+1)/2\) \cite{fal}. For Euclidean distance, the
spherical average method of Mattila \cite{mat87} (see also the
monograph \cite{mat15}) led to the
estimates of Sj\"olin, Bourgain, Wolff and Erdo\u{g}an
\cite{sj93,bou,wol,erd}, and to further improvements using
restriction and decoupling \cite{dgowwz,dz}. At the higher
threshold \((d+1)/2\), Mattila and Sj\"olin \cite{ms99} proved
continuity of distance densities under a finite-energy hypothesis;
see \cite{git21} for general two-point configuration sets with
nonempty interior.
For limitations on the spherical average method see
\cite{du,giow}. For the classical Fourier estimates for convex
bodies and curved surfaces see Herz and Littman \cite{herz,lit}.

Guth, Iosevich, Ou and Wang \cite{giow} used a decomposition
controlled by Orponen's radial projection theorem \cite{orp}.
They proved a pinned result in the plane for dimension greater
than \(5/4\), including positively curved norms.
For the improvement in even dimensions see \cite{diowz},
and for higher-dimensional radial projections see \cite{ren}.
For the same class of norms, Du, Ou, Ren and Zhang \cite[Theorem~7.1]{dorz} obtain a pinned result
for \(d\ge3\) above \(d/2+1/4-1/(8d+4)\).
The assertion that a suitable pin exists is a separate conclusion.
For connections between spherical averages, local smoothing and
pinned estimates see Iosevich and Liu \cite{il19} and Liu
\cite{liu,liu20}. Liu \cite{liu19a} also developed a group-action
approach to the Mattila integral. In the Euclidean plane, Liu
\cite[Theorem~1.1]{reg} allows Borel sets \(E,F\) with
\(\dim_{\rm H}E>1\) and \(\dim_{\rm H}E+\dim_{\rm H}F>2\)
if \(F\) has equal Hausdorff and packing dimensions. The pin lies
in \(F\). Gan, Liu and Wu \cite[Theorem~1.1]{glw} give a planar
criterion involving both dimensions of one compact set.
For compact sets in \(\R^d\) whose dimensions sum to more than
\(d\), Pham \cite[Theorem~1.6]{pham} obtains a pin in \(F\)
when \(F\) is contained in a hyperplane.

\paragraph{Dependence on the norm.}
For earlier work on fixed norms see Iosevich and \L aba \cite{il},
Arutyunyants and Iosevich \cite{ai}, and Iosevich, Mourgoglou
and Taylor \cite{imt}. Erdo\u{g}an \cite[remark after Theorem~2]{erd}
observed that his \(d/2+1/3\) bound for \(d\ge3\) extends to
positively curved norms. For random metrics and for well-distributed
or lattice-like sets see, respectively, Hofmann and Iosevich \cite{hi}
and Iosevich and Rudnev \cite[Theorem~1]{ir}, \cite{ir07}.

One cannot in general replace the exponent on \(|J|\) in
Theorem~\ref{rate} by one. Iosevich and Senger
\cite[Theorem~1.1]{is} exhibit a positively curved norm for which,
for each \(d/2<s<(d+1)/2\), a measure of finite \(s\)-energy
gives unbounded ratios of shell mass to shell width.

\paragraph{Other forms of the distance problem.}
For planar Ahlfors--David regular sets, Orponen \cite{orp17}
obtained packing dimension one for the distance set when the
set has dimension at least one. Shmerkin \cite{sh17} obtained
lower box dimension one for dimensions strictly greater than one.
For sets with Hausdorff and packing dimensions both equal to
\(d/2\), Shmerkin and Wang \cite[Theorem~1.4 and \S8.1]{sw}
obtain Hausdorff dimension one for the distance set, also for
smooth positively curved norms. A preprint of Z.~Wang \cite{zw} proposes a proof of the Euclidean
Hausdorff dimension conclusion for two compact sets each of dimension at least \(d/2\).

For a planar norm whose unit ball is a symmetric \(2k\)-gon,
Konyagin and \L aba \cite[Theorem~1]{klsep} constructed a set
of dimension at least \(k/(k-1)\) with null distance set.
See also \cite[Corollary~3]{kl}. Bishop, Drillick and Ntalampekos
\cite[Theorems~1.1 and~1.2]{bdn} proved that even sets of full
dimension can have null distance sets for any norm ball with
countably many extreme points and for some strictly convex
\(C^1\) balls. See \cite[\S2]{bdn} for the earlier argument
of Falconer \cite{fal04}.

For parameterized projections and regular values see
\cite{ps,eit}. For Riemannian distance see \cite{ilx,jlx}
and the recent preprint \cite{barez}. Already in a vector space, a translation-invariant
distance arising from a Riemannian metric must have ellipsoidal
unit balls, by taking the metric derivative at one point.

\paragraph{Inputs to the proof.}
Multiscale tree regularizations and the variation of their entropy
or \(L^q\) profiles are used by Keleti and Shmerkin \cite{ks} and
Shmerkin \cite{sh19}. Building on Bourgain's discretized projection
theorem \cite{bou10}, multiscale projection arguments at selected
depths were developed in \cite{sh,sw}.
Our argument draws on the direction preparation and recursion
in \cite[\S\S4--11]{oai}, including the two separated depths of
Lemma~10.2 there. The numerical argument below allows different
weights on those depths. For the direction improvement we invoke
\cite[Corollary~4.8]{oai}. Its planar incidence input is the
theorem of Orponen and Shmerkin \cite[Theorem~1.3]{os}, in
the tube formulation of Orponen, Shmerkin and Wang
\cite[Theorem~2.7]{osw}. We choose the contact interval by
the finite-scale argument of \cite[Lemma~6.2]{biy}. The Euclidean
positive-length theorem alone gives no estimate for the
whole weighted distribution. We use the intermediate estimates
specified in Section~\ref{sec:reduction} and
Appendices~\ref{odd-stop}--\ref{app:sheared-input}.

The proof of the projection estimate on the central cone starts
with \cite[Corollary~2]{ggghmw}. We include the uniformity
argument needed when the direction curve varies with the scale.

\paragraph{Organization of the proof.}
Table~\ref{intro:arch} summarizes the modular structure of the
proof. Section~\ref{band-setup} reduces Theorem~\ref{rate} to the
single-band estimate (Proposition~\ref{bandprop}), extracts a
concentrated counterexample sequence, prepares the sheared polar
chart and flat-versus-curved dichotomy (Lemma~\ref{geo:patch}), and
partitions each law into multiscale regular classes.
Section~\ref{gen-ledger} isolates the purely combinatorial engine:
Section~\ref{pay:entry} shows how one mixed initial graph step
combined with two separate one-measure iterations yields a power
gain even when the two entropy profiles differ drastically, and
Proposition~\ref{gen-ledger-budget} bounds the accumulated step
charges via the asymmetric two-point potential.

\begin{table}[htbp]
\centering
\caption{Architecture of the proof and dependencies among the main components.}\label{intro:arch}
\small
\begin{tabular}{@{}>{\raggedright\arraybackslash}p{0.31\textwidth}>{\raggedright\arraybackslash}p{0.15\textwidth}>{\raggedright\arraybackslash}p{0.48\textwidth}@{}}
\toprule
Component & Location & Main mechanism and role\\
\midrule
Band reduction \& polar shear & \S\ref{band-setup}, App.~\ref{odd-stop}--\ref{app:sheared-input} & Prop.~\ref{bandprop}; plate stopping, Remez shear, regular classes\\
Entropy profiles \& potentials & \S\ref{gen-ledger} & Submodular \(A(p,q)\), \((4/3,2/3)\) potential, two-source entry\\
Compressed cone projections & \S\ref{projections} & Uniform 3D curve projection \cite{ggghmw}, \(2/3\) split, \(L^4\) bin bound\\
Preselected test catalogue & \S\ref{direction-tests} & Unconditioned direction tests, nested margins, containment\\
Full \& central prefix graphs & \S\ref{angular-graphs} & Normal oscillatory cancellation, central two-test degrees\\
Scale reductions \& partial phase & \S\ref{reductions} & Positive suffix matrix, Hilbert-valued normal retention\\
Degenerate central Hessian & \S\ref{degenerate} & \(\partial_{11}\widetilde\Gamma\) split, 1D signed critical phase, passive pool\\
Branch counts \& consequences & \S\S\ref{endgame}--\ref{consequences} & Bounded owner count, Theorem~\ref{rate}, \(\ell^p\) sections\\
\bottomrule
\end{tabular}
\end{table}

Sections~\ref{projections}--\ref{degenerate} supply the analytic
reductions required by Section~\ref{gen-ledger}:
Section~\ref{projections} proves the restricted projection and
fourth-moment collision bounds on the compressed central cone;
Section~\ref{direction-tests} preselects all directional cutoffs
under the original unconditioned pair laws; Section~\ref{angular-graphs}
proves the full-normal and central graph prefix estimates;
Section~\ref{reductions} proves the positive suffix and
Hilbert-valued partial stationary phase reductions; and
Section~\ref{degenerate} resolves Hessian cancellation at the
compressed boundary. Section~\ref{endgame} bounds the number of
operations along every branch independently of \(N\), chooses the
scale parameters noncircularly, and closes the proof of
Proposition~\ref{bandprop}. Finally, Section~\ref{consequences}
deduces Theorem~\ref{rate}, Corollaries~\ref{sets}--\ref{uniform},
finite-resolution covering, transport stability, and the extension
to linear sections of \(\ell^p\).

For selective reading, Section~\ref{consequences} assumes only
Proposition~\ref{bandprop} and may be read immediately after
Section~\ref{sec:reduction}; likewise, the combinatorial potential
argument in Section~\ref{gen-ledger} states its analytic step
charges explicitly and may be verified independently of
Sections~\ref{projections}--\ref{degenerate}.

\section{The band estimate and concentrated pairs}\label{band-setup}

The estimate on one frequency band will be used twice. Summation
over all bands gives the density in Theorem~\ref{rate}. Stopping
at a prescribed band gives a statement for finite configurations.
We first reduce a failure of this estimate to two separated
probabilities. We then identify the part of the polar surface
seen by their differences.

\subsection{Separation and the two geometric alternatives}\label{sec:reduction}

Let \(S=d/2\). Fix \(s\in(S,d)\) and
\(0<\chi<\min(s-S,1/2)\).
Our Fourier transform has phase \(ix\cdot\xi\).
Take a smooth even function \(\psi\) which is one on \([-1,1]\)
and zero outside \([-2,2]\). On the distance line write
\[
 \widehat{P_N\lambda}(\xi)
   =\big[\psi(2^{-N}\xi)-\psi(2^{1-N}\xi)\big]\widehat\lambda(\xi).
\]
The convolution kernels have bounded \(L^1\) norm and are rapidly
decreasing at scale \(2^{-N}\). At a resolution \(0<r\le1\) we use the truncated energy and its
geometric mean
\[
 I_{s,r}(\alpha)=\iint\max\{r,|x-x'|\}^{-s}
                       \dd\alpha(x)\dd\alpha(x'),\qquad
 A_r=\big[I_{s,r}(\mu)I_{s,r}(\nu)\big]^{1/2}.
\]
These are finite even for atomic measures. The following estimate
is the main step of the proof.

\begin{prop}[A single frequency band]\label{bandprop}
Under the hypotheses on \(d,s,\cK,\rho,f,g\) of
Theorem~\ref{rate}, there is an exponent \(0<\varepsilon<1\)
depending only on \(d,s\) such that for any probabilities
\(\mu,\nu\) on the unit ball
\begin{equation}\label{red:band}
 \|P_N\law_\rho(f\mu,g\nu)\|_1
    \le C(d,s,\cK) A_{2^{-N}}\,2^{-\varepsilon N}\qquad(N\ge1).
\end{equation}
\end{prop}

Since
\(A_r\le[I_s(\mu)I_s(\nu)]^{1/2}\), summing this estimate will
give the density assertion in Section~\ref{sec:conclusion}.

\subsubsection{The bad sequence}

Use a sequence \(R=2^N\to\infty\). We call a bound \emph{subpower}
if it is at most \(R^{o(1)}\). A subpower lower bound means
\(R^{-o(1)}\). Every assertion about smooth functions applies at
each fixed finite derivative order. The norms may depend on \(N\).
For these norms we allow subpower constants for
\begin{itemize}
\item the ratio of each of \(\rho,|\cdot|\) to the other, all
sphere derivatives of \(\rho\), and the reciprocal lower bound for
\(D^2\rho\) on tangent spaces of the Euclidean unit sphere,

\item the finite chart bounds and enlargements deduced from them in
Section~\ref{sec:geometry}, including their inverses where nonsingular.
\end{itemize}
These constants are bounded on any one compact family.
We seek a contradiction from separated probabilities in a fixed
bounded ball with
\begin{align}
 \mu(B(x,r))+\nu(B(x,r))&\le R^{o(1)}r^{S+\chi}
                         \qquad(0<r\le1),                 \label{odd-frost}\\
 L_N=\|P_N\law_\rho(f\mu,g\nu)\|_1&\ge R^{-o(1)},\qquad
                              |f|,|g|\le1.               \label{odd-bad}
\end{align}
The separation is bounded below by a fixed positive constant,
and all cross directions lie in a Euclidean cap of radius \(1/100\).
Passage to subsequences is allowed.

\begin{lemma}\label{odd-reduce}
If \eqref{red:band} fails, such a sequence exists.
\end{lemma}
\begin{proof}
For arbitrarily large integers \(m\), choose a compact family on
which the bound with exponent \(1/m\) has no finite constant.
The ratio of the band norm to \(A_{R^{-1}}\) is bounded
absolutely, since \(A_{R^{-1}}\ge 2^{-s}\) for \(R=2^N\). Hence there are examples with arbitrarily large
\(N\) and ratio at least \(R^{-1/m}\). Take \(N\) so large that all
the geometric constants through order \(m\) for this family are
at most \(R^{1/m}\). This diagonal choice is also possible for any
finite list of constants uniform on a compact family at each fixed
precision. Thus \(A_{R^{-1}}\le R^{o(1)}\), and the band norm
\(L\) is at least \(R^{-o(1)}\). Each truncated energy is at most
\(R^{o(1)}\), since the other is bounded below by \(2^{-s}\).

We now pass to full energies without assuming any control below
scale \(R^{-1}\). Let \(\varphi_b\) be the dilation to radius \(b\) of a fixed
nonnegative \(C_c^\infty\) probability density in the unit ball, with
\[
 b=\frac{L}{NR(1+\|\rho\|_{L^\infty(\Sph^{d-1})})}.
\]
Convolve \(f\mu,g\nu\) and the two positive laws with this same
kernel. The resulting complex measures are dominated in variation
by the corresponding smoothed probabilities, so the two new weights
again have modulus at most one. The \(L^1\) norm of the derivative
of the band kernel is \(O(R)\). Moving each point by at most \(b\)
changes the distance by at most
\(2b\|\rho\|_{L^\infty(\Sph^{d-1})}\).
Integrating this translation estimate with the original weights
changes the band in \(L^1\) by \(O(L/N)\).

For large \(N\), \(b\le R^{-1}\) and \((Rb)^{-1}=R^{o(1)}\).
Averaging \(|z+u-v|^{-s}\) against
\(\varphi_b(u)\varphi_b(v)\dd u\dd v\) gives at most
\(C_{d,s}\max(b,|z|)^{-s}\). Indeed for \(|z|\le4b\) this follows
by rescaling and local integrability, and otherwise by the triangle
inequality. Consequently
\[
 I_s(\mu*\varphi_b)\le C_{d,s}(Rb)^{-s}I_{s,R^{-1}}(\mu)
                         \le R^{o(1)}
\]
and similarly for the other endpoint. Relabel the smoothed laws
and weights. They lie in a fixed ball. With
\(A'=I_s(\mu)+I_s(\nu)\), restrict both laws to points of their
own \(s\)-potential at most \(M_0=N(1+A')/L\).
The discarded mass is \(o(L)\). A ball of radius \(r\)
meeting the restricted set has mass at most
\(M_0(2r)^s\). Partition the off-diagonal product into dyadic
products of side \(2^{-a}\), taking the first scale at which the
centers are separated by at least \(1000d\,2^{-a}\). Their
separation is at most \(3000d\,2^{-a}\). Pairs with \(a>l\)
have mass \(O_d(M_0 2^{-sl})\), so some \(l=o(N)\) makes this
\(o(L)\). The diagonal has zero mass. Boundedness of the kernels on
measures now gives one of the remaining \(2^{o(N)}\) products a
band norm at least \(R^{-o(1)}\). Both masses are therefore at
least \(R^{-o(1)}\). Normalize and dilate by \(2^a\) after
translation. By homogeneity the multiplier becomes \(P_{N-a}\),
with unchanged \(L^1\) norm under the pushforward. Relabeling
\(N-a\) as \(N\) gives the assertion.
\end{proof}

\subsubsection{What we retain from the directions}

Let \(\pi=\mu\otimes\nu\). For a relation \(G\), the direction
measure at a point \(x\) is the image of
\(\ind_G(x,y)\dd\nu(y)\) under \(y\mapsto(x-y)/|x-y|\), or
under its expression in a specified chart. Interchange the
endpoints for the reverse measure. Reflecting directions will be
understood where needed. We will use \(\mathcal R\), a disjoint
union of \(R^{o(1)}\) Borel products, and a subset
\(G\subset\mathcal R\). Write
\begin{equation}\label{red:relation}
 \Lambda_N(E)=P_N(D_\rho)_\#\big(\ind_E(f\otimes g)\pi\big).
\end{equation}

We allow normalized restrictions to new endpoint laws that still
satisfy \eqref{odd-frost} and \eqref{odd-bad}. Our preparation gives
\begin{equation}\label{odd-relation}
 L_N'=\|\Lambda_N(\mathcal R)\|_1\ge R^{-o(1)},\qquad
                  \pi(\mathcal R\setminus G)=o(L_N').
\end{equation}
The product structure is needed only for \(\mathcal R\).
No such representation of \(G\) will be used.

\begin{prop}[Direction preparation]\label{odd-prep}
Given a sequence as in Lemma~\ref{odd-reduce}, one may pass to
normalized restrictions and a subsequence for which
\eqref{odd-relation} holds in one of the following settings.
\begin{enumerate}
\item In the isotropic setting take \(B=0\). The direction laws
of \(G\) in both orientations give caps of radius
\(R^{-1}\le r\le1\) mass at most \(R^{o(1)}r^S\).
\item Otherwise \(d=2h+1\). Put \(k=h+1\). There is a common
affine \(k\)-plane \(T\) such that both supports are within
\(O(2^{-B})\) of \(T\), where \(B\le N/2\) is an integer and
\(\liminf B/N>0\). We have fixed positive separation in a
coordinate along \(T\). The caps of the projected directions in
\(T\) have mass at most \(R^{o(1)}r^h\) for
\(2^{-B}\le r\le1\). In addition, either \(B=\lfloor N/2\rfloor\),
or after stretching one fixed unit normal by \(2^B\), all the
isotropic \(S\)-cap bounds of part~1 hold in stretched space.
\end{enumerate}

In part~2 we can simultaneously require the rectangular and sheared
estimates in Appendices~\ref{odd-rect} and~\ref{app:sheared-input}
with subpower losses whenever the stretch is available.
\end{prop}

\begin{proof}
For \(d=2h\), project the measures to \(\R^{h+1}\) by a bounded
map preserving separation on the given cap. Average over a fixed
open set of such maps. The expected \(u\)-energies, for
\(h<u<h+\chi\), are \(R^{o(1)}\), by the kernel bound
\(\mathbb E |Pz|^{-u}\lesssim |z|^{-u}\); for \(h=1\) use the
identity. Choose a single map satisfying both energy bounds.
The radial density estimate in Corollary~\ref{rad:density},
applied after smoothing, and the deletion argument in
Lemma~\ref{odd-horizontalendpoint} give the desired cap estimates
with any fixed power loss and a power-small deletion.
The projected direction is Lipschitz in the original one, so the
estimates pull back. Take \(\mathcal R\) to be the full product.

In odd dimensions apply the matching alternative of
Lemma~\ref{odd-matching}. If the good alternative with band norm
at least \(L_N/4\) can be taken for arbitrarily small fixed
complexity and cap losses on subsequences, take it by diagonal
selection. Otherwise fix one precision at which this fails for all
large \(N\). The stopping argument of Appendix~\ref{odd-stop}
now gives a common plane at depths with a positive limiting ratio
to \(N\), and, unless the half-scale is reached, the stretched
alternative with arbitrarily small fixed losses. The maximal depth
ratio used there is fixed before these latter losses are prescribed.
Lemma~\ref{odd-horizontalendpoint} supplies the required caps
on \(T\), since at radii at least \(2^{-B}\) the other normal
coordinates are within those same radii up to constants.

At each fixed precision request the input loss required by the
two rectangular estimates, then intersect their good relations.
This only changes \(G\). For the sheared estimate one may use
subpower geometric bounds, as explained in
Appendix~\ref{app:sheared-input}. The maps needed are specified in
Section~\ref{sec:geometry}; their number is subpower and they
depend on the norm and plane, not on any of the subsequent
regular classes. Finally let the desired losses tend to zero
sufficiently slowly that the combined deletions are \(o(L_N')\).
Indeed, at the \(m\)-th choice with fixed losses at most \(1/m\),
all powers of deletion are fixed positive numbers and \(L_N'\)
has a subpower lower bound along the corresponding subsequence.
This proves the asserted simultaneous form.
\end{proof}

\subsection{The polar surface near a plane}\label{sec:geometry}

We describe the frequency coordinates before giving the recursion.
They must respect both the angular estimates and the spatial
partitions. We use the polar of the unit ball \(K=\{\rho\le1\}\).
Write \(\rho^\circ\) for its dual norm, so that
\(\{\rho^\circ\le1\}=K^\circ\).

\subsubsection{Normal coordinates}

For a nonzero \(D\) the unique supporting covector in \(K^\circ\)
is \(\nabla\rho(D)\). Put \(e=D/|D|\). The matrix
\(D^2\rho(e)\) has kernel \(\R e\) and is positive definite
on \(e^\perp\). Indeed on \(\nabla\rho(e)^\perp\) this follows
from the second fundamental form at \(e/\rho(e)\) and homogeneity,
and projection along \(e\) preserves the form. Euler's identity
\(\nabla\rho(e)\cdot e=\rho(e)\) shows that the projection is
nonsingular between these two complements of the kernel.
Thus \(e\mapsto\nabla\rho(e)\) parametrizes the polar boundary
by its normal, and is a diffeomorphism. To see global injectivity,
a supporting hyperplane of \(K\) has just one point of contact by
strict convexity. Every polar boundary point gives such a
hyperplane. The map \(e\mapsto \nabla\rho(e)/|\nabla\rho(e)|\)
is also a diffeomorphism by radial projection. In normal coordinates
the only critical points of \(D\cdot\nabla\rho(\cdot)\) are
\(\pm e\), with values \(\pm\rho(D)\) and Hessians
\(\mp |D|D^2\rho(e)|_{e^\perp}\).
These facts follow by differentiating the tangential gradient
\(D^2\rho(u)(D-(D\cdot u)u)\).

All these maps and their inverses have subpower derivative bounds
by compactness on each compact family and the choice in
Lemma~\ref{odd-reduce}. More explicitly, inverse derivatives are
obtained by differentiating an identity with inverse first derivative
controlled by the curvature bound. The dual norm has the same
bounds on its sphere, by the radial parametrization. These
arguments apply also to restrictions of \(\rho\) to subspaces:
the Hessian restricted to a tangent space in a subspace is still
positive definite with the same lower bound. In the isotropic
setting we can use any smooth small chart \(\eta(\theta)\) of
the polar surface, with the analogous bounds in its \(d-1\)
parameters.

Consider now the second setting of Proposition~\ref{odd-prep}.
Translate the common plane through the origin. Write points as
\((X,V)\in T\oplus T^\perp\), with dimensions \(h+1,h\).
Take a smooth chart of directions \(e(\theta)\) in \(T\) and set
\[
 \Ga(\theta)=(\xi(\theta),F(\theta))
                  =\nabla\rho(e(\theta),0).
\]
We will often choose \(\theta\) to be projective coordinates of
\(\xi\), so that \(\xi=\ell(\theta)(1,\theta)\) with
\(\ell>0\). The vectors \(\xi,\partial_1\xi,\ldots,\partial_h\xi\)
form a basis of \(T\), as \(\xi\) is the polar parametrization
for \(\rho|_T\). The full angular coordinates are
\begin{equation}\label{geo:normal}
  \eta(\theta,w)=a(\theta,w)\big(\Ga(\theta)+(0,w)\big),\qquad
  a(\theta,w)=\rho^\circ(\Ga(\theta)+(0,w))^{-1}.
\end{equation}

The gradient of \(\rho^\circ\) at \(\Ga(\theta)\) is
\((e(\theta),0)/\rho(e(\theta),0)\). Therefore
\begin{equation}\label{geo:quadratic}
 a(\theta,0)=1,\qquad a_w(\theta,0)=0,\qquad
 -a_{ww}(\theta,0)>0 .
\end{equation}
For the last assertion the second differential of the dual norm
is positive on \(0\oplus T^\perp\), which is transverse to its
kernel. In particular \(a-1=O(R^{o(1)}|w|^2)\), also after
any fixed number of \(\theta\)-derivatives. The \(w\)-linear
derivatives are \(O(R^{o(1)}|w|)\). The charts in
\eqref{geo:normal} are nonsingular on a subpower neighborhood of
\(w=0\), since the first \(h+1\) components determine \(\theta\)
and then the scalar \(a\). On this section the normal is in
\(T\). Thus the original cross directions have
\(|w|\le R^{o(1)}2^{-B}\).

\subsubsection{Direction estimates in the dual chart}

The estimate we use on \(G\), simultaneously in both orientations,
is
\begin{equation}\label{geo:cap}
 \lambda_x\{|\theta-\theta_0|\le2^{-l},\
                       |w-w_0|\le2^{-u}\}
  \le R^{o(1)}2^{-hl-(u-B)_+/2+(h-1)(l-\max(u,B))_+},
\end{equation}
for \(0\le l,u\le N/2,\ |l-u|\le B\).
We include the \(h\)-cap bound in \(\theta\) for \(l\le B\).
In the isotropic setting replace this by
\(R^{o(1)}2^{-Sl}\) in all \(d-1\) coordinates.

To prove this, the \(h\)-cap estimate follows by comparison with
the directions in \(T\), since \(|w|\le R^{o(1)}2^{-B}\).
It suffices in the half-scale case. Otherwise write \((u',w')\)
for the physical projective coordinates in
Appendix~\ref{app:sheared-input}, with \(w'\) along the successful
normal of Proposition~\ref{odd-prep}. Use the same splitting in
the \(w\)-coordinates, denoting by \(w_\perp\) the other
\(h-1\) coordinates. We verify the horizontal invertibility
needed in Lemma~\ref{sh:dual-box}.

In the inverse map from \((\theta,w)\) to the physical slopes, the
normal slopes vanish identically at \(w=0\). Their derivative in
all the \(w\)-variables there is a positive definite matrix up to
an overall nonzero factor. In fact the physical direction is
proportional to \(\nabla\rho^\circ(\eta)\). Differentiating its
normal components and dividing by the separated first component
gives exactly the normal block of \(D^2\rho^\circ(\Gamma)\)
divided by that component, by \eqref{geo:quadratic}. In particular
the map from \((\theta,w)\) to \((\theta,w_\perp,w')\) has
nonsingular differential. Hence the horizontal map from \(u'\)
to \((\theta,w_\perp)\) at \(w'=0\) is locally invertible.
Composing with this inverse puts the horizontal coordinates in
the form \eqref{sh:map}. Taylor's formula in \(w'\) gives its
stated smooth bounds. If necessary, extend the coefficients
\(b,e\) of \eqref{sh:map} from an enlarged patch by a smooth
cutoff, leaving the identity as the zeroth-order term.

One may use \(R^{o(1)}\) such patches with all inverse widths and
fixed derivative bounds subpower. Since \(B/N\) is bounded below,
the perturbation of the identity remains small in \(C^1\).
Apply Lemma~\ref{sh:dual-box} on the same relation for all these
patches, as arranged in Proposition~\ref{odd-prep}. This proves
\eqref{geo:cap}. The term with coefficient \(h-1\) is needed:
when the prescribed normal accuracy is coarser than the angular
accuracy, the \(h-1\) unselected normal coordinates must first be
covered at the latter accuracy. All the cap bounds allow subpower
enlargements by covering. They are unchanged up to these factors
by the shear below, since the parameters themselves are unchanged.

\subsubsection{Flat and curved pieces of the central cone}

Even a smooth strictly convex norm can have a planar central cone.
One cannot put a positive lower bound on its curvature in a
normal direction by using the curvature of the full polar surface.
We next give a scale-dependent alternative. Let \(L:T\to T^\perp\)
be linear. The change \(X\mapsto X+L^{\mathsf T}V\) replaces \(F\)
by \(F-L\xi\), preserving the pairing. It fixes points in \(T\).
All assertions about the norm in the new coordinates refer to
the corresponding pullback. In particular the value of the norm
and the frequency parameters are unchanged.

\begin{lemma}\label{geo:patch}
In \eqref{odd-relation} one can insert a smooth factor of the
angular variable of the pair, supported on a single chart, keeping
a band norm at least \(R^{-o(1)}\). The factor and chart have
subpower bounds with subpower margins. On an enlargement one may
perform the preceding shear with subpower coefficients so that
for an integer \(0\le E\le B\) the new graph satisfies
\begin{equation}\label{geo:size}
                      \|F\|_{C^m}\le R^{o(1)}2^{-E}
                \qquad\text{for every fixed }m.
\end{equation}

If \(E<B\), after a fixed linear change of the tangential
parameters the frame
\begin{equation}\label{geo:curvature}
 \Gat,\ \partial_1\Gat,\ldots,\partial_h\Gat,\
 \partial_{11}\Gat,\qquad \Gat=(\xi,2^E F),
\end{equation}
has least singular value at least \(R^{-o(1)}\).
For the chosen factor \(\chi_0\), \(0\le\chi_0\le1\), the
\(\chi_0\)-weighted mass of \(\mathcal R\setminus G\) is still
little-oh of the selected band norm.
\end{lemma}

\begin{proof}
In projective coordinates write
\(\Gamma=\ell(\theta)(1,\theta,H(\theta))\).
The shears subtract arbitrary affine functions from \(H\).
We give the construction first with a small fixed \(\tau>0\)
satisfying \(10\tau N<B\), on a chart from the preceding
subsection. Put \(r=R^{-\tau}\), \(\delta=2^{-B}\) and take
\(M=\lceil 2/\tau\rceil+10\). Cover the chart by cubes \(Q\)
of side \(r\). Let \(P\) be the Taylor polynomial of \(H\)
of degree \(M\) at the center of \(Q\). On a fixed enlargement
\[
             \|D^i(H-P)\|\le C_M r^{M+1-i}
                      \qquad (0\le i\le M).
\]
Here \(C_M\) may include the chart bounds. Let \(A_Q\) be the
largest supremum on \(Q\) of the scalar entries of the Hessian of
\(P\). By equivalence of polynomial norms, on the enlargement
\(\|D^iP\|\le C_M A_Q r^{2-i}\) for \(2\le i\le M\).

If \(A_Q\le\delta\), take \(E=B\) and subtract the affine jet
of \(H\) at the center. The remainder on a fixed enlargement,
including every derivative of order \(i\le M/2\), is
\(O(C'_M\delta r^{-i})\). Here and below the constants with a
subscript \(M\) are subpower for fixed \(\tau\).
This includes cubes on which all derivatives happen to vanish.

If \(A_Q>\delta\), select one component of \(P\) and a unit
direction \(v\) from the coordinate directions and their normalized
pairwise sums \(v_{ij}=(e_i+e_j)/\sqrt2\) such that the polynomial
\(H_0=\partial_{vv}P_\alpha\) has supremum norm at least \(A_Q/2\)
on \(Q\), using
\(\partial_{ij}P_\alpha=\partial_{v_{ij}v_{ij}}P_\alpha
-\tfrac12(\partial_{ii}P_\alpha+\partial_{jj}P_\alpha)\).
Delete directions of \(Q\) with \(|H_0|\le 2rA_Q\).
Their \(C\delta\)-neighborhood, for any fixed \(C\), is contained
in the sublevel set \(|H_0|\le 3r A_Q\) on the enlargement,
by the derivative bound \(C_M A_Q/r\).
This set has volume at most
\begin{equation}\label{geo:remez}
                      C'_M r^h r^{1/(M-2)} .
\end{equation}
For completeness, take a maximum point in \(Q\) and integrate
along rays from it, scaling lengths by \(r^{-1}\). If the
sublevel set on a ray has length \(b>0\), it contains \(M-1\)
points separated by at least \(b/(2M)\). Interpolation at those
points bounds the value at the maximum by \(C_M b^{-(M-2)}rA_Q\).
Thus \(b\lesssim_M r^{1/(M-2)}\), which proves
\eqref{geo:remez} by polar integration. For \(h=1\) use the two rays.

Cover by \(\delta\)-grid cubes. Use \eqref{geo:remez} for their
union and the \(h\)-cap bound on each. After summing over
\(R^{o(1)}r^{-h}\) cubes, the mass removed from \(G\) is at most
\(R^{o(1)}r^{1/(M-2)}\). In particular, for each fixed \(\tau\)
this is \(o(L_N')\). We have used the original direction law
before making any change of scale in \(V\).

Take now small cubes of side \(r^3\) meeting the remaining part
of \(Q\). On a fixed enlargement of each of them we have
\(\left|\partial_{vv} H_\alpha\right|\ge r A_Q\), since
\(C_M r^2=o(r)\) and the Taylor error is \(o(r\delta)\).
Take \(E=\max(0,\lfloor\log_2(1/A_Q)\rfloor)\) and subtract the
affine jet at a point of that small cube. Then \(0\le E\le B\),
\(2^EA_Q\ge1/2\) and \(2^EA_Q\le R^{o(1)}\).
The derivatives of \(2^E F\) of order \(i\le M/2\) are at most
\(C'_M R^{o(1)}r^{-i}\). For the normalized graph
\((1,\theta,2^E(H-\text{affine jet}))\) the first \(h+1\)
rows of the value and first derivatives are invertible with subpower
inverse, and the second derivative in direction \(v\) has zeros in
those rows. Adding the selected row gives a minor of determinant
at least \(r/2\) in absolute value. Multiplication by \(\ell\)
preserves this bound up to subpower factors by elementary column
operations.

Let \(\tau\downarrow0\) sufficiently slowly. At each fixed
precision all the constants just used are subpower and the
deletion exponent is positive. We can therefore arrange that
the deletion is still \(o(L_N')\), that the number of patches is
subpower, and that every fixed derivative order is eventually
among the controlled orders with subpower bounds after normalizing
\(F\). This proves \eqref{geo:size} and \eqref{geo:curvature},
taking \(v\) as the first angular coordinate. The same estimates
hold if we subdivide further by subpower factors.

To select a patch, use nonnegative smooth functions \(\chi_i\)
supported in the enlarged patches, summing to at most one and
to one on the retained directions. For example, take bumps equal
to one on the covering cubes and normalize their sum by a smooth
regularization of the reciprocal which equals the reciprocal
above one. All fixed derivatives are subpower. Let \(l_i\) be
the band norm with \(\chi_i\) inserted and let \(e_i\) be
the \(\chi_i\)-weighted mass of \(\mathcal R\setminus G\).
The triangle inequality and the uniform \(L^1\) bound for the
kernel give
\[
              \sum_i l_i\ge (1-o(1))L_N',\qquad
              \sum_i e_i=o(L_N').
\]
Discard indices with \(e_i>\epsilon_N l_i\), where
\(\epsilon_N\downarrow0\) more slowly than \(\sum_i e_i/L_N'\).
The discarded \(l_i\) sum to \(o(L_N')\). One remaining index
has \(l_i\ge R^{-o(1)}\), as required. This step is needed
because the deletion preceding chart selection is relative to
the initial norm.
\end{proof}

\subsection{Regular pieces and their entropy}\label{odd-profiles}
A cell of depth \((p,q)\) is a product of half-open dyadic cubes of side \(2^{-p}\) in the first \(h+1\) coordinates and side \(2^{-q}\) in all \(h\) remaining coordinates. This refers to the actual coordinates after the chosen shear, with a common grid origin throughout. In the isotropic case set \(p=q\) and use ordinary \(d\)-cubes. We use integer depths in \([0,N]\). Write \(\lambda_C\) for a probability conditioned on an occupied cell \(C\).

\begin{lemma}[Simultaneous regularity]\label{odd-reg}
Given \(\lambda\) satisfying \eqref{odd-frost} and \(L_N\ge R^{-o(1)}\) bounded above, we can discard \(o(L_N)\) mass and partition the rest into \(2^{o(N)}\) Borel classes of mass at least \(2^{-o(N)}\). For each class, with normalized law \(\alpha\), let \(M(p,q)\) be the base-two entropy of its cell label. Uniformly over the classes, depths and occupied cells,
\begin{equation}\label{odd-regular}
 \alpha(C)=2^{-M(p,q)+o(N)} .
\end{equation}
In particular, inside any occupied \((a,z)\)-cell the number of occupied \((p,q)\)-cells for \(p\ge a,\ q\ge z\) is \(2^{M(p,q)-M(a,z)+o(N)}\).
\end{lemma}
\begin{proof}
Here are details to ensure the lower bound in \eqref{odd-regular}. Use depth meshes of spacing \(\lfloor N^{9/10}\rfloor\), including both endpoints, in both variables. Discard cells of \(\lambda\)-mass less than \(2^{-(d+2)N}\) at any pair of mesh depths. There are \(2^{dN+o(N)}\) possible cells at each pair, so the cost is negligible. Classify the remaining points by the integer parts of the negative logarithms of their \(\lambda\)-cell masses on this mesh. There are at most \(K=(C_d N)^{O(N^{1/5})}\) signatures.

In each class iteratively remove any nonempty mesh cell whose remaining class mass is smaller than \(\lambda(C)\,L_N/(K N^4)\). At a fixed pair of depths a cell is charged at most once. The total deletion over all classes and depths is \(o(L_N)\). Discard also classes of mass below \(L_N/(KN^2)\). After normalization, masses in occupied cells at the same mesh depths differ by factors \(2^{o(N)}\). At intermediate depths use the occupied finer cells and the coarser containing cells. The two mesh masses differ by at most \(2^{o(N)}\), since every occupied coarser cell has at most \(2^{O_d(N^{9/10})}\) finer cells. Averaging the negative logarithms proves \eqref{odd-regular}.
\end{proof}

The same proof applies to a fixed finite number of nested trees of cells with bounded branching, or to one such tree at a time. If the permissible loss and the mass to be discarded are fixed powers \(R^\tau\) and \(R^{-\tau}\), respectively, take a fixed mesh of spacing \(O(\tau N)\). There are then \(N^{O_\tau(1)}\) classes, the absolute errors in log mass are \(O_d(\tau N)\), and the retained class masses are \(\ge R^{-\tau-o(1)}\).

For the true rectangular labels, \eqref{odd-frost} gives
\[
 M(p,q)\ge(S+\chi)p-h(p-q)_+-o(N).
\]
Indeed a rectangle is covered by \(O_d(2^{h(p-q)_+})\)
balls of radius \(O_d(2^{-p})\), with at most subpower changes
from the shear. Also \(M(0,B)=o(N)\) by the support condition.
We can sum over cells at the initial depths \((0,B)\), since
there are only \(R^{o(1)}\) possible labels there. For weights
in the recursion, every subdivision satisfies
\begin{equation}\label{odd-normbudget}
        \sum_{D\subset C}\alpha_C(D)\|f\|_{L^2(\alpha_D)}^2
                         =\|f\|_{L^2(\alpha_C)}^2 .
\end{equation}

\section{How the iteration gives decay}\label{gen-ledger}

This section separates the numerical estimates from the construction of
the tests. All profiles below refer to one fixed coordinate system and
one regularized measure. The entropy inequalities are exact. The
regularization errors in the analytic estimates are added only after
the numerical argument.

\subsection{The entropy profile of a rectangle}\label{depths}

In every dimension write $S=d/2$ and $R=2^N$.
In the isotropic case there is one depth, with
\[
 I(p)=\{p\},\qquad C(p,p)=Sp,\qquad D(p)=A(p,p)=M(p,p)-Sp.
\]
We set $E=B=0$ in this notation. We use only the static profile $D$,
the two coefficients $(1,1)$ and ordinary cubes. There are no normal
variables, short transitions or ceilings in this case.

We now give the definitions for the other case, in which $d=2h+1$. Write $X_p,V_q$ for
the true rectangular labels, with $h+1$ coordinates at depth $p$ and
$h$ coordinates at depth $q$. Fix $0\le E\le B$ and put
\begin{align}
 C(p,q)&=hp+q/2-(h-1)(p-q)_+,\label{gen-account-C}\\
 A(p,q)&=M(p,q)-C(p,q)+B/2,\qquad
 I(p)=[\max(B,p-E),\min(N,p+B)].\label{gen-account-A}
\end{align}
Minima are taken over the admissible discrete depths. An interval or a
profile is used only where its feasible set is nonempty. In particular,
$U(p)=A(p,p-E)$ is used when $p-E\ge B$.

The exact entropy profile satisfies, for $p\le p'$ and $q\le q'$,
\begin{equation}\label{gen-entropy-Monge}
 M(p,q)+M(p',q')\le M(p,q')+M(p',q).
\end{equation}
Indeed, $M(p',q)-M(p,q)$ is the conditional entropy of $X_{p'}$
given $X_p,V_q$. It can only decrease if we give the finer label $V_{q'}$
instead of $V_q$. This proves \eqref{gen-entropy-Monge}.
The increments in the two coordinates lie between zero and respectively
$(h+1)(p'-p)$ and $h(q'-q)$. Define
\begin{align*}
 D(p)&=\min_{q\in I(p)}A(p,q),&
 D_z(p)&=\min_{q\in I(p),\ q\ge z}A(p,q),\\
 F_x(p)&=\min_{\substack{q\in I(p)\\q\le\max(p-E,x)}}A(p,q),&
 F_x^z(p)&=\min_{\substack{q\in I(p)\\z\le q\le\max(p-E,x)}}A(p,q).
\end{align*}
Write $d_z(p)$ and $d_z^x(p)$ for the least minimizing heights in
$D_z$ and $F_x^z$. The parameter $x$ is at least $B$, and $x\ge z$ at every nonterminal
dynamic left endpoint where we impose a floor $z$. At an individual
later row the actual ceiling is $\max(p-E,x)$.

If the Frostman input gives
$M(p,q)\ge(S+\chi)p-h(p-q)_+-\epsilon N$, direct substitution on
the two sides of the diagonal gives
\begin{equation}\label{gen-account-surplus}
 A(p,q)\ge\chi p+\tfrac12(B-|p-q|)-\epsilon N
 \ge\chi p-\epsilon N.
\end{equation}
The same lower bound holds for every feasible lower envelope.

\begin{lemma}[Envelope comparisons]\label{gen-envelope}
The profile $A$ satisfies \eqref{gen-entropy-Monge}. Each of the displayed
lower envelopes is $O_h(1)$-Lipschitz in its horizontal variable.
The least minimizing height is nondecreasing in the horizontal variable,
the lower constraint, and the upper constraint. Moreover:
\begin{enumerate}
\item $D_{z'}-D_z$ is nonnegative and nonincreasing for $z'\ge z$.
The same holds for $F_x^{z'}-F_x^z$.
\item If $y\le x$, then $F_y\ge F_x$, and $F_y-F_x$ is
nondecreasing on the common domain $p\le y+E$.
\item $e_z^x=F_x^z-F_x$ is nonnegative and nonincreasing in $p$.
It increases when $z$ increases, and when $x$ decreases while $x\ge z$.
\item If $i\le j$ and $Q\le r=d_{Q'}(j)$, then
$d_Q(i)\le r$. If $b\ge r_0$, $y\le x$, and
$z'\le d_z^x(r_0)$, then
\begin{equation}\label{gen-descendant-height}
 d_{z'}^y(b)\le d_z^x(b).
\end{equation}
All assertions involving minima assume their feasibility.
\end{enumerate}
\end{lemma}

\begin{proof}
The horizontal slope of $C$ is $1$ below the diagonal and $h$ above
it. Thus $C$ is supermodular, so subtracting it preserves
\eqref{gen-entropy-Monge}. The entropy increment bounds and the bounded
slopes of $C$ bound each coordinate increment of $A$. Moving a row
changes either endpoint of its feasible interval by at most one;
moving a minimizer to the nearest feasible height proves the Lipschitz
bound.

For two rows, reversed feasible minimizing heights can be exchanged.
The Monge inequality and leastness exclude a strict reversal. The same
exchange with two lower constraints proves the first assertion. The
argument with upper constraints proves the second; the restriction
$p\le y+E$ ensures that the moving lower boundary has not passed $y$.
The first assertion gives the horizontal monotonicity in the third.
If $e_z^x(p)>0$, every unconstrained minimum is below $z$. Such a
minimum survives a reduction of the ceiling to any value at least
$z$, whereas the constrained minimum can only increase. This proves
the remaining ceiling assertion.

For the first comparison in the fourth assertion, the conclusion is
immediate if $r$ exceeds the upper strip boundary at $i$. Otherwise
use $d_r(j)=r$, monotonicity in the row, and $Q\le r$.
For \eqref{gen-descendant-height}, put $q=d_z^x(b)$.
Monotonicity gives $q\ge d_z^x(r_0)\ge z'$. If $q$ is above the new
upper boundary, the conclusion is immediate. Otherwise $q$ is feasible
in the new minimum. Any new competitor below the old floor is below
$q$; every competitor above $q$ was already allowed in the old
minimum. Leastness proves the claim.
\end{proof}

For a profile $L$ define
\begin{equation}\label{gen-drops}
 k_L(a,p)=L(p)-\min_{[a,p]}L,\qquad
 c_L(p,t)=L(p)-\min_{[p,t]}L.
\end{equation}
In particular Lemma~\ref{gen-envelope} gives
\begin{equation}\label{gen-floor-drops}
 k_{F_x^z}(a,p)\le k_{F_x}(a,p),\qquad
 c_{F_x^z}(p,t)-c_{F_x}(p,t)
 \le e_z^x(p)-e_z^x(t).
\end{equation}

\subsection{Blocks and two-point potentials}

Fix the same consecutive $K$-blocks for every profile. Its representative
in a block is its first minimum in that block. Smaller profile values have higher
priority. At equal values the earlier index has higher priority. An ordinary pivot is
the highest-priority representative strictly inside the current
interval. No new partition or trimming of blocks is made when the
profile changes.

For the static profile $D$, let $C_b,U_b$ be the nearest
higher-priority representatives on the left and right, using the
initial endpoints if none exists. As in the long catalogue, put
\[
 \cN=\{b:U_b-C_b>2B\},\qquad
 r_b=d_{C_b+B}(b),\qquad
 \rho_b^+=\min_{l>b,\ l\in\cN}r_l,
\]
with an empty minimum equal to $+\infty$. These objects remain static
when the short profile changes.

For $\alpha,\beta>0$, $\alpha+\beta=2$, put
\begin{equation}\label{gen-two-slot}
 V_L^{\alpha,\beta}([a,t])=
 \min_{\substack{a\le i<j\le t\\j-i\ge20K}}
       \bigl(\alpha L(i)+\beta L(j)\bigr).
\end{equation}
We use $(\alpha,\beta)=(1,1)$ or $(4/3,2/3)$. Whenever the interval
has length at least $20K$,
\begin{equation}\label{gen-potential-range}
 2\min_{[a,t]}L\le V_L^{\alpha,\beta}([a,t])
 \le2\min_{[a,t]}L+O_h(K).
\end{equation}
For any $b\in[a,t]$, take $i=\min(b,t-20K)$ and $j=i+20K$.
Both indices are within $20K$ of $b$. Thus Lipschitz continuity
gives the useful terminal bound
\begin{equation}\label{gen-terminal-parent}
 V_L^{\alpha,\beta}([a,t])\le2L(b)+O_h(K)
                      \qquad(a\le b\le t).
\end{equation}
Taking $b$ to be a minimum proves the upper bound in
\eqref{gen-potential-range}.

The distinction between the two depths of a cell and the two
arguments of the minimum in \eqref{gen-two-slot} will be important.
In particular, \(i,j\) are both horizontal depths. Each has its
own choice of normal depth when \(L=D\). We collect the notation
for the iteration here.

\begin{center}
\small
\begin{tabular}{@{}ll@{}}
\toprule
\(2^N,\ 2^t\) & original frequency and current frequency scale\\
\(2^{-B},\ 2^{-E}\) & width of the plate and scale of the normal graph \(F\)\\
\((a,z),\ (p,q)\) & initial and selected cell depths in a step\\
\(M(p,q)\) & entropy of the cell label at depths \((p,q)\)\\
\(A(p,q),\ D(p)\) & adjusted entropy and its minimum over \(q\in I(p)\)\\
\(F_x^z(p)\) & same minimum with floor \(z\) and ceiling \(\max(x,p-E)\)\\
\(k_L(a,p),\ c_L(p,t)\) & excess of \(L(p)\) over its left and right minima\\
\(V_L^{\alpha,\beta}([a,t])\) & weighted minimum at two separated horizontal depths\\
\bottomrule
\end{tabular}
\end{center}

\subsection{Where the power gain comes from}\label{pay:entry}

Before proving the inequalities that govern each step, let us see
how much they must save. Fix one product rectangle of
\(\mathcal R\) and one regular class from each source. We include
the two rectangle indicators in the endpoint weights.
The relevant quantity \(\mathcal J\) is the squared Fourier norm of
the distance distribution on the band \(2^{N-1}\le|\lambda|\le
2^{N+1}\), after the directional tests of Section~\ref{direction-tests}
and with each class normalized to have mass one. The first step is
different from all subsequent steps. It still sees both measures.

For the two profiles $D_1,D_2$ in Section~\ref{depths}, choose
\[
 a_* =\max\{n:\min(D_1(n),D_2(n))\le\beta N\},
\]
where $0<\beta<\min(1,\chi)/20$ and $20K<N/4$.
By $D_i(0)=o(N)$, the Lipschitz bounds and
\eqref{gen-account-surplus} with error $o(N)$,
$c_d\beta N\le a_*<N/4$ for large $N$.
For one source, say the first,
$k_{D_1}(0,a_*)\le\beta N+o(N)$. For both sources,
\begin{equation}\label{pay:entry-potential}
 V_{D_i}^{1,1}([a_*,N])\ge2\beta N-O_d(1),\qquad i=1,2.
\end{equation}
Indeed, the maximality of $a_*$ gives $D_i(n)>\beta N$ for
$n>a_*$, and Lipschitz continuity treats $n=a_*$. Nonnegativity
up to $o(N)$ gives the drop estimate for the chosen source.

Here is the calculation which organizes the proof. Let \(Z_i\)
be the normal depths chosen at \(a_*\) and put \(A_i^*=A_i(a_*,Z_i)\),
with the single depth convention in the isotropic case. Write
\(\HH_i\) for the normalized angular integral \eqref{odd-energy}
of the \(i\)-th class at this scale. We will prove the following
bounds, displaying just the exponents and allowing a total error
\(\mathcal E N+o(N)\) on the logarithmic scale, with $\lgm 0=-\infty$.
Up to that error we have
\begin{align*}
 \lgm\mathcal J
    &\le k_{D_1}(0,a_*)+\sum_{i=1}^2
       \bigl(\tfrac12\lgm\HH_i-A_i^*\bigr),\\
 \lgm\HH_i&\le 2A_i^*-V_{D_i}^{1,1}([a_*,N]).
\end{align*}
The first inequality comes from a single graph estimate with
both classes present, Lemma~\ref{ff:entry} combined with
Lemma~\ref{odd-shell}. The second is the one-measure iteration,
Proposition~\ref{odd-oneclass}. Each \(A_i^*\) cancels against the
term for its own class. Hence
\begin{align}\label{pay:entry-final}
 \lgm\mathcal J
 &\le k_{D_1}(0,a_*)-\tfrac12
       \sum_{i=1}^2V_{D_i}^{1,1}([a_*,N])+\mathcal E N+o(N)\nonumber\\
 &\le-\beta N+\mathcal E N+o(N).
\end{align}
The first graph uses the smaller of the two profiles at \(a_*\)
for its degree bound. The iteration retains both profiles, each
with coefficient \(1/2\). This is why we can afford the first
step even if the two measures have quite different entropies.

The rest of this section proves the numerical inequalities behind
the second bound. They will be applied to both a positive count
of coincidences and an oscillatory integral. In either case a step
from \((a,z)\) to \((a',z')\) contributes \(2A(a,z)-2A(a',z')\)
to the logarithm, together with a cost that depends on the interval
removed. We must bound the sum of these costs by the increase of
the two-point minimum, allowing an arbitrarily small multiple of
\(N\) in the final error.

\subsection{The cost of a change of scale}

Removing part of an interval can increase its two-point minimum.
We first quantify the increase when the profile is fixed. We then
allow the constraints defining the profile to change.

\subsubsection{Replacing one of the two depths}

\begin{lemma}[Replacement]\label{gen-replacement}
An ordinary prefix at $p\le(a+t)/2$ has cost
$\alpha k_L(a,p)$ bounded by the increase of
$V_L^{\alpha,\beta}$ on replacing $[a,t]$ by $[p,t]$.
An ordinary suffix has the analogous bound for $\beta c_L(p,t)$.
For a fixed profile and its priority intervals $C_p,U_p$, these bounds
also hold for the forced moves in \eqref{odd-triggerwindow}: a prefix,
or a right move to $[j,p]$ with $a\le j\le2p-t$.
The assertions apply while the retained potential is defined; the
last shorter interval costs $O_h(K)$ in the fixed-profile argument.
\end{lemma}

\begin{proof}
Let $(i,j)$ minimize the retained potential. For an ordinary prefix,
the block representative associated with $i$ has priority no higher
than $p$: the separation from $j$ keeps its block away from the right
cut, and the block of $p$ itself has representative $p$. Thus
$L(i)\ge L(p)$. Replace $i$ by a minimum on $[a,p]$. Separation
increases, and the potential decreases by at least $\alpha k_L(a,p)$.
For a suffix, use $L(j)\ge L(p)$ and replace $j$ by a minimum on
$[p,t]$.

For a forced suffix the retained right index lies at least $20K$
to the right of $a$. Its block representative lies strictly after
$C_p\le a$ and no later than $p$, since the block containing $p$
has representative $p$. For a forced prefix with positive cost,
some point of $[a,p]$ has value strictly below $L(p)$. Its block
representative must lie at or before $C_p$, so $a-C_p<2K$.
By \eqref{odd-triggerwindow}, $U_p>t-2K$. The retained left
index is at most $t-20K$, so its representative lies before $U_p$
and no earlier than $p$. This proves the required comparison
in both cases. A zero cost needs no comparison, since the potential is
monotone under restriction. This proves the replacements for either coefficient pair.
If a forced right move leaves fewer than $20K$ depths, then
$t-p\le p-j<20K$. Lipschitz continuity bounds its raw charge
$c_L(p,t)$ by $O_h(K)$. In this case use
\eqref{gen-terminal-parent} on the parent with $b=j$. The final
comparison is to $2L(j)$, without a potential on the short child.
\end{proof}

Changing between the two coefficient pairs costs $O_h(K)$ by
\eqref{gen-potential-range}. Decreasing $x$ increases $F_x$ pointwise
and therefore increases either fixed-coefficient potential. The first
change from $D$ to any $F_x$ costs at most $O_h(K)$, even if the
coefficient pair changes at that time, since $F_x\ge D$.

\subsubsection{Forced early pivots from a smaller window}

Put $K=\kappa N$, $D_*=\sqrt\kappa N$, and take
$\Delta\ll K\ll D_*$, with $B>100D_*$. Stop when
$t-a\le100D_*$. Rounding changes these inequalities only by fixed
mesh margins. A short owner $[r,u]$ has ceiling
\begin{equation}\label{gen-absolute-ceiling}
 y=\min\bigl(N,\lceil\max(z_{\rm in},u-E-D_*)\rceil_\Delta\bigr).
\end{equation}
Only ceilings use this mesh. Here $z_{\rm in}$ is the incoming
height after any prescribed coarsening. The actual heights and
the horizontal representatives retain their integer values.
In using this and the following numerical lemmas we take the
integer parts of $K,D_*$ and $\Delta$, unless specified otherwise.

\begin{lemma}[Forced early charge]\label{gen-forced-early}
Let $p$ be an ordinary representative for $F_y$ on $[r,u]$.
Suppose a current interval $[a,t]$ satisfies $r\le a$, $u\le t$,
and a retained test at $p$ has
\begin{equation}\label{gen-owner-X}
 (t-a)/2\le X\le\min(p-r,u-p).
\end{equation}
Let the current raw profile be either $D$ or $F_x$ with $y\le x$.
Then $p\le(a+t)/2$, $p<y+E$, and
\[
 k_L(a,p)=0\quad\hbox{if }a-r>2K,\qquad
 k_L(a,p)=O_h(K)\quad\hbox{otherwise}.
\]
Each occurrence with positive charge satisfies
$p-a\ge(t-a)/2-2K$. Thus the sum of all charges bounded by
a fixed multiple of these drops is
$O_h(K\log(2+N/K))$ on a decreasing branch.
\end{lemma}

\begin{proof}
Write $H=(t-a)/2$. Then $p\le u-H\le(a+t)/2$ and
$p<u-D_*\le y+E$, since the current interval is nonterminal.
The difference $F_y-L$ is nonnegative and nondecreasing up to $p$;
for $L=D$ use $D=F_N$. Consequently $k_L(a,p)\le k_{F_y}(a,p)$.
If $a-r>2K$, each relevant block representative lies inside the
owner window, so its priority comparison gives zero. Otherwise only
the cut left block can be smaller; compare it to the first complete
block and use Lipschitz continuity to obtain $O_h(K)$.
Finally $X\le p-r$ gives $p-a\ge H-(a-r)$ whenever the charge is
positive. Every such step contracts the remaining interval by a fixed
factor before the stopping scale. Intervening steps cannot increase
its length.
\end{proof}

For a static forced pivot the same contraction applies with $r=C_p$,
provided the retained horizontal tests satisfy $X\le p-C_p$.
This additional bound must be part of the catalogue. The broad list
\eqref{odd-horlist} alone does not imply it. Graph tests and projections
issued at a right-half owner satisfy it; a projection to an arbitrary
upper label must be checked separately. In the short part of a static
H-run, the ordinary replacement pays $k_D$ and this lemma pays the
extra $k_D/3$. For a dynamic owner embedded in that static run, its
entire forced charge may instead be paid by the lemma.

\subsubsection{Why the two coefficients are different}

Use the static profile $D$ throughout every long positive state and
the whole angular run it generates, including its short part. Change
to $F_x$ only at a new short positive entry. The catalogue must give
nonincreasing ceilings between such entries and keep the ceiling fixed
inside an angular run.

Set $Z=z+E$. In a dynamic short state use $(4/3,2/3)$ if
$t-Z>D_*+2\Delta$, and $(1,1)$ otherwise. The numerical inputs
from the short analytic estimates are the following:
\begin{enumerate}
\item A prefix costs at most $\alpha k_{F_x^z}$ in its mode.
\item A suffix costs at most $c_{F_x^z}$ in general.
In the middle mode it costs at most $(2/3)c_{F_x}$ when
$t-p\le D_*-2\Delta$.
\item The multiplier outside these charges is
\begin{equation}\label{gen-main-multiplier}
 2A(a,z)-2A(a',z').
\end{equation}
\end{enumerate}
These are hypotheses about the analytic reductions, not conclusions
of the present section. A short entry has $t-z\le B$, and its height
is feasible at $a$. Thus the middle mode also has $B-E>D_*+2\Delta$.
The normalized terminal estimates are assumed to be at most
$2^{O_h(t-a)}$; they are used only once at the end of a branch.

The improved suffix has $p-E\ge x\ge z$: the ceiling is the rounded
$t-E-D_*$ in this mode. Thus $q=p-E$ and $F_x=U$ on $[p,t]$.
In the last mode every nonterminal prefix satisfies $p<Z$, as required
for the coefficient-one physical graph. The elementary conversion
used for a prefix is worth recording. If
$J(i)=A(i,\max(z,i-E))$, $\delta_p=J(p)-F_x^z(p)\ge0$, then
\begin{equation}\label{gen-prefix-credit}
 \alpha k_J(a,p)-2\delta_p
 \le\alpha k_{F_x^z}(a,p)\le\alpha k_{F_x}(a,p)
 \qquad(\alpha\le2).
\end{equation}
Indeed $J\ge F_x^z$ gives $k_J\le\delta_p+k_{F_x^z}$.

An ordinary suffix has $c_{F_x}(p,t)=O_h(K)$: only the cut right
block can have a lower value than the ordinary representative.
Whenever the two-thirds improvement is unavailable in the middle
mode, its discarded length exceeds $D_*-2\Delta$. There are at most
$N/(D_*-2\Delta)$ such steps. The extra third of their raw charge is
therefore $O_h(KN/D_*)$. Forced early charges are handled by
Lemma~\ref{gen-forced-early}, not by this suffix count.

\subsubsection{Changes in the normal depth}

Retain the static representatives and $r_l$ of the long catalogue.
At every short positive entry apply the precise rule
\begin{equation}\label{gen-static-coarsening}
 Q=\min\bigl(z_0,\min_{l\ge t,\ l\in\cN}r_l\bigr).
\end{equation}
This is \eqref{odd-coarse} with the unchanged static catalogue.
If $Q<z_0$, a witness gives $Q\ge t-E$ and, by
Lemma~\ref{gen-envelope},
\begin{equation}\label{gen-coarsening-flat}
 d_Q(b)=Q\quad(a\le b\le t).
\end{equation}
Thus $Q$ minimizes $A(t,\cdot)$ on $[Q,z_0]$. Any constrained
dynamic minimum with ceiling at least $Q$ also equals $Q$ on this
window. An actual coarsening enters the last mode, since $Q+E\ge t$.
Consequently repeated coarsenings do not create repeated coefficient
switches back to the middle mode.

\begin{lemma}[Static barriers for a short pivot]\label{gen-static-barrier}
After \eqref{gen-static-coarsening}, let $p$ be the ordinary pivot for
$F_x$ on $[a,t]$, with $x\ge z$. Then $z\le r_l$ for every static
long representative $l>p$, and $d_z^x(p)\le r_l$.
\end{lemma}

\begin{proof}
The coarsening rule treats $l\ge t$. If $p<l<t$ and $r_l<z$, then
$d_B(i)\le d_B(l)\le r_l<x$ for every $i\le l$. Hence
$F_x(i)=D(i)$ throughout this prefix. The static representative $l$
remains the first dynamic minimum of its whole block, since $F_x\ge D$
everywhere and $F_x(l)=D(l)$. Every earlier block also keeps its static
representative. But $C_l+B\le r_l<z\le a+B$ implies $C_l<a$.
Thus $l$ has higher static, and therefore higher dynamic, priority
than every representative between $a$ and $l$. This contradicts the
choice of $p$, including the possibility of a block meeting $a$.
Finally apply the right comparison in Lemma~\ref{gen-envelope} and
then restrict the upper ceiling to get $d_z^x(p)\le d_z(p)\le r_l$.
\end{proof}

\begin{lemma}[Normalization at coarsening]\label{gen-coarsening-account}
Suppose conditional-weight transport contributes at most
$2[\Delta M_a-\Delta M_t]$, where
$\Delta M_i=M(i,z_0)-M(i,Q)$. For the short normalization
\[
 P(z)=t-a-(h-1)(t-a-2(z-a)_+)_+,
\]
the complete logarithmic multiplier is at most
\begin{equation}\label{gen-coarsening-saving}
 2[A(a,z_0)-A(a,Q)]-2[A(t,z_0)-A(t,Q)].
\end{equation}
\end{lemma}

\begin{proof}
With $m_0=(a+t)/2$, direct integration of the piecewise constant
vertical slopes of $C$ gives
\[
 \Delta C_t-\Delta C_a=(h-1)|[Q,z_0]\cap[a,t]|,
 \quad P(z_0)-P(Q)=2(h-1)|[Q,z_0]\cap[a,m_0]|.
\]
The second expression is at most twice the first. Substitute
$A=M-C+B/2$. This proves the account inequality, conditional on
the stated transport of the positive laws and their passing masks.
\end{proof}

For $L=D$ put $e_z=D_z-D$; in a dynamic state use $e_z^x$.
These excesses increase when the right endpoint decreases, the floor
increases, or the ceiling decreases. A suffix with incoming floor $z$
and outgoing floor $z'\ge z$ has excess over its raw charge at most
the increase of this right-endpoint excess, by
\eqref{gen-floor-drops}. More generally the suffix may use any floor
$Q\le z'$: if $Q<z$, replace it by $z$, since the nonincreasing
difference $D_z-D_Q$, or its capped analogue, gives
$c_{D_Q}(p,t)\le c_{D_z}(p,t)$. One then uses a floor between $z$
and $z'$. A prefix has no positive floor excess.

At a coarsening which minimizes the intervening slice,
\[
 F_x^Q(t)=\min\bigl(A(t,Q),F_x^{z_0}(t)\bigr),\qquad
 e_{z_0}^x(t)-e_Q^x(t)\le A(t,z_0)-A(t,Q).
\]
Write $\Delta A_t=A(t,z_0)-A(t,Q)\ge0$. Relative to the
telescoping factor, \eqref{gen-coarsening-saving} contributes
\[
 -2\Delta A_t\le -\Delta A_t\le e_Q^x(t)-e_{z_0}^x(t).
\]
Lowering the ceiling can only increase the new excess. The
static-to-dynamic switch also cannot decrease it. Thus the sum
of all suffix excesses and coarsening corrections is at most the
final excess minus the initial one. The latter is nonnegative.
Moving the final excess from the right endpoint to the left
bounds it by $A(a_f,z_f)-L_f(a_f)$.

\begin{prop}[Accumulated numerical charge]\label{gen-ledger-budget}
Assume the catalogue supplies the fixed-profile forced moves of
\eqref{odd-triggerwindow}, the owner conditions
\eqref{gen-owner-X} for the other forced prefixes, compatible
nonincreasing ceilings, and the analytic charges specified above.
Assume coarsening has the actual transport multiplier in
Lemma~\ref{gen-coarsening-account}. Then a branch beginning at
$(a_*,z_*)$ has total logarithmic multiplier, including the
terminal mass bound, at most
\begin{equation}\label{gen-ledger-final}
 2A(a_*,z_*)-V_D^{1,1}([a_*,N])
 -[A(a_f,z_f)-L_f(a_f)]
 +O_h\bigl(K\log(2+N/K)+KN/D_*+D_*\bigr),
\end{equation}
apart from the separately accumulated analytic and regularization
errors. Here $L_f$ is the final raw profile. If the initial state
already uses another raw profile, replace the initial potential
accordingly.
\end{prop}

\begin{proof}
Lemma~\ref{gen-replacement} pays the ordinary raw charges and the
original static forced chain charges. Lemma~\ref{gen-forced-early}
pays the exceptional forced prefixes. The exceptional ordinary short
suffixes cost $O_h(KN/D_*)$. Profile decreases of the ceiling increase
the potential. The static-to-dynamic and coefficient switches cost
$O_h(K)$ in total: there is one first short entry and at most one
transition to the last mode, including the effect of actual
coarsenings. The height account adds at most the final excess.
The terms \eqref{gen-main-multiplier} telescope. On a terminal
interval of length at least $20K$ use
$V_{L_f}^{\alpha,\beta}\le2L_f(a_f)+O_h(K)$. On a shorter
one apply \eqref{gen-terminal-parent} to the last parent with
$b=a_f$. A zero-charge restriction needs nothing further. A forced
right return has just the $O_h(K)$ raw charge in the proof of
Lemma~\ref{gen-replacement}. In both cases the terminal profile may
be kept unchanged and the height excess is counted as before.
The only terminal mass bound costs $O_h(D_*)$. This gives
\eqref{gen-ledger-final}. For $K=\kappa N$ and
$D_*=\sqrt\kappa N$, the displayed error is $o_\kappa(N)$.
\end{proof}

To apply Proposition~\ref{gen-ledger-budget}, we still need
the cost of each analytic reduction. Section~\ref{direction-tests}
checks the priority conditions, and Sections~\ref{angular-graphs}--\ref{degenerate}
prove the required estimates. In particular, Lemma~\ref{odd-transport}
gives the factor for changing the normal depth.

\section{Projections and coincidences}\label{projections}

The estimates of this section count how many points can have
nearly the same projection. We need two kinds of fibers.
Projection along a normal plane enters the angular integral.
Projection onto a line enters the coincidence count for the
distance. The first estimate is also used to prove the second
at the finest scales.

\subsection{Projection along a curved family of lines}\label{sec:line}
This section concerns the case of a curved central cone. Its only
external input is the quantitative three-dimensional projection theorem
of Gan, Guo, Guth, Harris, Maldague and Wang \cite[Corollary~2]{ggghmw}.
The dimension of the normal space will enter twice. It determines how
many variables to remove by slicing and how many lines are needed to
cover the part of a normal plane in a ball.

\subsubsection{The three-dimensional estimate}
For a finite positive measure \(\beta\) put
\[
 c_\alpha(\beta)=\sup_{x\in\R^3,\ r>0} r^{-\alpha}\beta(B(x,r)).
\]
For a unit vector \(v\) let \(\pi_v\) denote orthogonal projection
onto \(v^\perp\).
Here is the precise use of \cite[Corollary~2]{ggghmw}.
Let \(\gamma\) be a \(C^2\) curve on the two-sphere with
\(\det(\gamma,\gamma',\gamma'')\ne0\), on a fixed compact interval.
Suppose \(\beta\) is supported in the unit ball of \(\R^3\) and
\(c_2(\beta)\le1\). Fix \(0<\alpha_1<2\). At each parameter \(s\)
of a \(\delta\)-net take a union \(E_s\) of at most
\(\|\beta\|\delta^{-\alpha_1}\) disjoint discs of radius \(\delta\)
in \(\gamma(s)^\perp\), where \(\|\beta\|\) denotes total mass.
Then, for some \(c>0\),
\begin{equation}\label{line:3d}
 \delta\sum_s(\pi_{\gamma(s)})_\#\beta(E_s)
      \lesssim \delta^c\|\beta\|.
\end{equation}
The estimate for a zero measure is understood. We can take separated
subsets by completing to a net with empty collections elsewhere.
Fixed factors in the separation and the radius are harmless by a
bounded number of grid refinements and colorings. Fixed factors in
the count can also be absorbed by increasing \(\alpha_1\) slightly.

\begin{lemma}\label{line:uniform}
The bound \eqref{line:3d} holds with a uniform positive exponent and
constant for curves on a fixed interval with bounded \(C^3\) norm and
a uniform positive lower bound on the absolute determinant. It also
gives a power gain on any sequence with \(\delta\to0\) on which the
\(C^3\) norm and the reciprocal lower bound are
\(\delta^{-o(1)}\). In this last assertion the lengths, number of
intervals, and the factors multiplying the disc radius and the count
may all be \(\delta^{-o(1)}\), with the same fixed \(\alpha_1<2\).
\end{lemma}
\begin{proof}
We give the uniformity argument to avoid relying on an implicit
dependence on the curve in \eqref{line:3d}. Parametrize by arclength.
If the first assertion fails, there are examples with
\(\delta_i\to0\) whose left sides, divided by the mass, are
\(\ge\delta_i^{o(1)}\). We can assume \(\delta_i\le2^{-i^2}\).
Choose a subinterval of length \(\asymp 2^{-i-6}\) still carrying
at least a constant times \(2^{-i}\) times that amount.
For a unit-speed spherical curve with \(\mathbf n=\gamma\times\gamma'\)
the frame equations are
\(\gamma''=-\gamma+k\mathbf n,\ \mathbf n'=-k\gamma'\).
The geodesic curvature \(k\) has modulus bounded above and away from
zero and is uniformly Lipschitz. After a subsequence its values at
the chosen midpoints tend to \(k_0\ne0\).

Put copies of these curvature functions on disjoint intervals
accumulating at 0 in \([0,1]\). Interpolate linearly across the gaps
and put \(k(0)=k_0\), omitting finitely many intervals to keep one
sign. This is a continuous nowhere zero function. Solving the frame
equations from an orthonormal frame gives a single nondegenerate
\(C^2\) spherical curve which contains all the selected arcs up to
rotations. Rotate the measure and discs separately for each example.
Passing to a bounded number of separated subnets and using
\eqref{line:3d} for this one curve contradicts the lower bound, since
\(2^{-i}=\delta_i^{o(1)}\).

For the second assertion split each interval into subintervals of
length at most \(r=\delta^{o(1)}\), tending to zero sufficiently fast
relative to the subpower bounds. If \(s_0\) is a left endpoint, take
the invertible map \(L\) sending
\(\gamma(s_0),r\gamma'(s_0),r^2\gamma''(s_0)\) to the coordinate
vectors. On putting \(s=s_0+ru\), the vector \(L\gamma(s)\) is
\(C^3\)-close to \((1,u,u^2/2)\), by Taylor's theorem and
\(\|L\|\le r^{-2}\delta^{-o(1)}\), where the last subpower is fixed
before \(r\) is chosen. Normalize this vector to unit length. Subintervals
shorter than \(r\) may be extended by a third-order jet followed by
normalization, or the last interval taken to overlap the preceding
one. The resulting family satisfies the first assertion.

Apply \(L/\max(1,\|L\|)\) to the source. This maps the tubes
\(\pi_{\gamma(s)}^{-1}E_s\) into tubes in the new directions of no
greater radii and increases the ball constant by at most
\(\delta^{-o(1)}\). Divide by this last factor. The allowed count is
restored by fixing \(\alpha_1'\in(\alpha_1,2)\), since
\(\delta^{-o(1)}\delta^{-\alpha_1}\le\delta^{-\alpha_1'}\)
for all sufficiently small \(\delta\). Cover enlarged
discs by grid discs, using a bounded number of colors for disjointness
and retaining distinct discs only. The parameters remain separated
up to subpower factors. All these changes and the number of intervals
cost \(\delta^{-o(1)}\), which proves the assertion.
\end{proof}

\subsubsection{Slicing the directions and the measure}

For a positive number \(D\) write \(T(x,v,D)\) for the closed tube
of radius \(D\) about \(x+\R v\).
\begin{lemma}\label{line:slices}
Let \(d=2h+1\). Suppose a patch of unit vectors
\(v=v(t,u)\), \((t,u)\in\R\times\R^{h-1}\), has
\begin{equation}\label{line:frame}
 v,\ v_t,\ v_{u_1},\ldots,v_{u_{h-1}},\ v_{tt}
 \quad\text{linearly independent}.
\end{equation}
Take \(\delta\to0\). Allow the \(C^4\) norm on an extended patch,
the reciprocal least singular value in \eqref{line:frame}, the
reciprocal extension width, and \(D\ge1\) to be at most
\(\delta^{-o(1)}\).
If \(\alpha\) is a positive measure in a unit ball with
\(\alpha(B(x,r))\le K r^{h+1}\) for \(\delta\le r\le 2\),
then for each \(\epsilon>0\) there is \(c>0\) such that

\begin{equation}\label{line:bound}
 \int\!\!\int
 \alpha\{x:\alpha(T(x,v(t,u),D\delta))>
                       K\delta^{h+1-\epsilon}\}\dd t\dd u
 \lesssim\delta^c\|\alpha\|.
\end{equation}
Here the parameters range in a bounded set. The same estimate,
multiplied by \(L\) and with a possibly smaller \(c\), holds with an
\(x\)-dependent parameter law of mass at most \(L\delta^h\) on
each radius-\(\delta\) ball, integrated with respect to \(\alpha(x)\).
\end{lemma}
\begin{proof}
We may assume \(0<\epsilon<1/4\). Factors \(\delta^{-o(1)}\) will be
written explicitly where they affect a power estimate.
Put \(b=h-1\). Near a fixed parameter choose a linear map
\(A_0:\R^d\to\R^b\) annihilating \(v,v_t\) at that parameter
and taking the other first derivatives in \eqref{line:frame}
to the standard basis. For \(A\) near \(A_0\) solve
\(Av(t,u)=0\) for \(u=u_A(t)\) and put
\(v_A(t)=v(t,u_A(t))\). At the initial point \(u_{A_0}'=0\).
Thus \(v_A''\) agrees with \(v_{tt}\) modulo the first derivatives
there. Choose a second linear map \(P_0:\R^d\to\R^3\) which sends
the initial triple \(v_A,v_A',v_A''\) to a basis. For \(A,P\) in
small open matrix balls about \(A_0,P_0\), respectively,
\[
          \gamma_{A,P}(t)=Pv_A(t)/|Pv_A(t)|
\]
satisfies the hypotheses of Lemma~\ref{line:uniform}.

For precision, all these maps can be chosen with norms
\(\delta^{-o(1)}\) by the singular value bound. Taking ball radii
and parameter intervals equal to sufficiently large fixed powers of
the reciprocal of a common bound gives inverse radii
\(\delta^{-o(1)}\). Indeed the derivative of \(Av\) in \(u\) stays within
\(1/2\) of the identity by the mean value theorem, so the usual
contraction on a slightly larger \(u\)-ball gives the implicit solution.
Its derivatives through order three follow by implicit differentiation.
The determinant condition persists on a further such interval by the
same mean value estimate. A cover by \(\delta^{-o(1)}\) patches suffices.

Give \(A,P\) independent uniform distributions in the matrix balls.
On a smaller patch, for every nonnegative \(H\) we have
\[
 \iint H(v(t,u))\dd t\dd u
 \le\delta^{-o(1)}\mathbb E_{A,P}\int H(v_A(t))\dd t .
\]
In fact, fixing the columns of A orthogonal to the initial
\(v_0\) in a smaller box, solve \(Av(t,u)=0\) for the column along
\(v_0\). The coefficient \(v_0\cdot v(t,u)\) stays above \(1/2\);
the \(u\)-Jacobian is bounded above and below up to subpower factors by
the same derivative test. This gives the desired lower density.
For \(h=1\) we omit A and use one layer in the argument below.

Fix \(0<\epsilon'<\epsilon/10\), and put \(r\in[\delta,2]\).
For any \(C=\delta^{-o(1)}\) and \(x\),
\begin{equation}\label{line:mean}
 \mathbb E_{A,P}\alpha\{y:|A(x-y)|\le C\delta,\
                  |P(x-y)|\le Cr\}
 \le\delta^{-o(1)} K\delta^b r^2 .
\end{equation}

To see this, for \(|x-y|\asymp l>\delta\) the probability is at most
\(\delta^{-o(1)}(\delta/l)^b\min(1,r/l)^3\) by the matrix densities.
Use the \(b+2\) ball bound and sum dyadically on either side of \(r\).
For the remaining \(\delta\)-ball use its mass alone. Rescale the
entire \(P\)-ball by a common subpower factor so that the projected
measures lie in the ball of radius \(1/2\) after translation. This
does not affect the estimate.

Delete \(x\) if the mass in \eqref{line:mean} exceeds
\(K\delta^{b-\epsilon'} r^2\) for any dyadic \(r\) between \(\delta\)
and 2, including the endpoints. The average deleted mass is at most
\(\delta^{\epsilon'-o(1)}\|\alpha\|\). Partition the \(Ax\)-space into
\(\delta\)-cubes \(Q\). Denote by \(\beta_Q\) the \(P\)-image of the remaining
measure with \(Ax\in Q\), and by \(m_Q\) the original mass of an
enlarged layer. The enlargement contains every tube under consideration
parallel to \(v_A(t)\) and meeting the layer, since \(Av_A(t)=0\).
Its factor is at most \(\delta^{-o(1)}\), so
\(\sum m_Q\le\delta^{-o(1)}\|\alpha\|\).
Discard layers with \(\|\beta_Q\|<\delta^{\epsilon'}m_Q\), at
cost \(\delta^{\epsilon'-o(1)}\|\alpha\|\). With \(C\) sufficiently
large, any radius-\(r\) ball meeting a retained layer can be compared with
the ball about a retained point in \eqref{line:mean}. Consequently,
after convolving \(\beta_Q\) with a smooth probability density at
scale \(\delta\) supported on the \(\delta\)-ball,
\[
         c_2(\widetilde\beta_Q)\lesssim K\delta^{b-\epsilon'}.
\]

At smaller radii use the density bound
\(O(K\delta^{b-\epsilon'-1})\).

Fix a parameter of a \(\delta\)-net in \(t\). Every bad point for a \(t\)
within \(\delta\) of it belongs to a tube in the net direction, of
radius \(\delta^{1-o(1)}\), with mass above
\(K\delta^{h+1-\epsilon}\) in the original enlarged layer. Disjoint
selection of base discs perpendicular to this direction, followed by
a constant dilation, covers all these points by at most
\[
 m_Q K^{-1}\delta^{-h-1+\epsilon}
 \le \|\beta_Q\|K^{-1}\delta^{-h-1+\epsilon-\epsilon'}
\]
such tubes. Their \(P\)-images are covered by the same number of enlarged
tubes in direction \(\gamma_{A,P}\), allowing a margin for smoothing.
For each direction cover every enlarged projected disc by
\(\delta\)-discs from one grid of mesh \(\delta/2\) in its plane.
This costs at most \(\delta^{-o(1)}\) discs per original disc.
Remove duplicates and split the grid by its two residues modulo
six, so each color consists of disjoint discs. Apply the next
estimate separately to each color.
We shall apply Lemma~\ref{line:uniform} with
\(\alpha_1=2-\epsilon/2\). Let \(b=h-1\). The measure to which the three-dimensional theorem
is applied in a retained layer is
\[
 \beta_Q^{\rm norm}
  =\frac{\widetilde\beta_Q}{C K\delta^{b-\epsilon'}},
 \qquad c_2(\beta_Q^{\rm norm})\le1.
\]
It need not be a probability. The allowed disc count is its
\emph{actual mass} times \(\delta^{-2+\epsilon/2}\), namely
\[
 C^{-1}\|\beta_Q\|K^{-1}
               \delta^{-h-1+\epsilon'+\epsilon/2}.
\]
The cover selected using original tube masses has count at most
\(\|\beta_Q\|K^{-1}\delta^{-h-1+\epsilon-\epsilon'}\),
up to subpower factors. The slack
\(\epsilon/2-2\epsilon'>0\) pays these factors. Multiplying the
conclusion back by \(C K\delta^{b-\epsilon'}\) leaves the gain
\(\delta^c\|\beta_Q\|\). This is the reason the mass factor in
the quoted Corollary~2 cannot be replaced by one.

The remaining measure in the layer is used to normalize the theorem,
whereas the original enlarged-layer mass is used to select the tubes.
The layer-density deletion compares these two masses. The point
potential deletion is made before both operations. These are three
different measures, and none is normalized by a retained angular fiber.

Summing the resulting bounds, restoring the deleted points
and averaging proves \eqref{line:bound}.

Finally a direction bad for \(x\) remains bad in a parameter
\(\delta\)-ball about it upon a subpower enlargement of the tube
radius. Cover the parameter domain by \(\delta\)-cubes and use the
parameter mass bound in each cube that contains such a direction.
The whole cube can be charged to the Lebesgue estimate with the
larger radius. This proves the point-dependent version.
\end{proof}

\subsubsection{Tests for an affine plane}\label{sub:linetests}

Write \(\theta=(\vartheta,\theta')\) and work in the coordinates
\(\widetilde x=(X,2^{-E}V)\).
In this subsection \(\Gat=(\xi,2^E F)\) is the compressed covector
from Section~\ref{sec:geometry}. Write
\[
 \mathcal E_\theta=\operatorname{span}
       \big(\Gat,\partial_1\Gat,\ldots,\partial_h\Gat\big),
 \qquad N_\theta=\mathcal E_\theta^\perp .
\]
The first derivatives are in the \(\theta\) variables.
We assume that \(\partial_{11}\Gat\) has component of size at least
\(R^{-o(1)}\) in \(N_\theta\) and that this frame has a subpower
condition number. All fixed-order derivatives are bounded by
\(R^{o(1)}\). Use an orthonormal frame in \(N_\theta\) and write
\(v(\theta,u)\) for a unit vector in a small open patch of its
sphere, with \(u\in\R^{h-1}\). We may choose a subpower number of
charts on each of which
\[
                    |v\cdot\partial_{11}\Gat|\ge R^{-o(1)}.
\]
All chart widths and Jacobian lower bounds can be taken
\(\ge R^{-o(1)}\). Shrinking the original patch a subpower amount
if necessary, we use just one such chart at a time. The \(u\)-derivatives
span \(N_\theta\cap v^\perp\). Differentiating the vanishing inner
products with \(\Gat,\partial_1\Gat\) gives
\[
 v_\vartheta\cdot\Gat=0,\qquad
 v_\vartheta\cdot\partial_1\Gat=-v\cdot\partial_{11}\Gat,\qquad
 v_{\vartheta\vartheta}\cdot\Gat=v\cdot\partial_{11}\Gat .
\]

Thus \eqref{line:frame} holds with \(t=\vartheta\) for fixed
\(\theta'\), quantitatively up to subpower factors. Integration first
with Lebesgue measure in all parameters, and then the cube comparison
in the last paragraph of the proof, allow an \(x\)-dependent law in
\(\theta\) with an \(h\)-dimensional cap bound, times the uniform law in \(u\).
This does not condition the original law on one value of \(\theta'\).

Here and below we work with the original probability of a regular
class \(\alpha\) before any angular deletions. A compressed \(i\)-cube
means an actual \((i,i-E)\)-cell. Write
\(m(i)=M(i,i-E)\), where \(i-E\ge B\). For a segment
\([c,b]\) of length \(l=b-c\), put
\begin{align}
 u_*&=m(b)-m(c),\qquad
 e_0=\min_{c\le i\le b}\{m(i)-m(c)+(h+1)(b-i)\},\nonumber\\
 e(c,b)&=\max\{0,e_0-(h-1)l,u_*-hl\}.                 \label{line:e}
\end{align}
The following convention on errors will be used in all the directional
tests. We can multiply any of the fixed numerical constants in the
exponents of the buffers by a fixed dimensional factor, taking
\(\theta_1\) smaller if necessary.

\begin{lemma}\label{line:plane}
For a polynomial number of segments of lengths
\(\nu_0N\le l\le B\), where \(10^5\theta_1<\nu_0\), there are
tests depending on the \(b\)-cube and \(\theta\), of nominal angular
length \(l\). Except on a set of pairs of mass \(O(R^{-c_1})\) for some
\(c_1>0\), points pass all tests under the prepared direction laws.

Inside a fixed \(c\)-cube, the number of passing \(b\)-cubes meeting any
translate of \(N_\theta\) thickened by \(R^{10\theta_1}2^{-b}\)
is at most
\begin{equation}\label{line:count}
                 R^{O_d(\theta_1)+o(1)}2^{u_*-e(c,b)} .
\end{equation}
Each \(b\)-cube may pass at its own angle within
\(R^{500\theta_1}2^{-l}\) of \(\theta\).
The failure set may be enlarged by the same angular margin in the
exceptional-mass assertion.
\end{lemma}
\begin{proof}
Translate and dilate the compressed \(c\)-cube to bounded size.
By regularity of all intermediate compressed labels, its conditional
probability satisfies the \((h+1)\)-ball bound with
\(K=R^{o(1)}2^{(h+1)l-e_0}\) down to \(2^{-l}\).
Set \(\delta=R^{2000\theta_1}2^{-l}\). Use
Lemma~\ref{line:slices} with \(\epsilon=\theta_1\), comparing
the product angular law in \((\theta,u)\) with parameter cubes of
side \(\delta\). The bound on the \(\theta\)-law at this scale
follows from the \(h\)-cap bound down to \(2^{-B}\).
A \(b\)-cube fails if a tube of radius \(\delta/4\) in this direction
through its center has conditional mass above
\(K\delta^{h+1-\theta_1}\). A failure at any of the neighboring
angles forces the same lower bound for a tube of radius \(2\delta\)
through every point of the cube at the given angle. This is why
one can make the test constant in the spatial variable on that cube.

\paragraph{Fubini before transferring the angular law.}
In the application of Lemma~\ref{line:slices}, write
\(\theta=(t,\theta')\), and reserve \(u\in\R^{h-1}\) for the
auxiliary coordinate on the unit sphere of \(N_\theta\).
For each fixed \(\theta'\), apply the lemma with Lebesgue measure
in \((t,u)\), to the same positive source measure \(\alpha\).
Its constants are uniform on the enlarged patch. Integrating in
\(\theta'\) gives the exceptional-mass estimate with Lebesgue
measure in all \(2h-1\) variables \((\theta,u)\).
Only then replace Lebesgue measure by
\(\lambda_x(\dd\theta)\dd u\), where \(\lambda_x\) is the
original, unnormalized direction law and
\(\lambda_x(B(\theta,\delta))\le L\delta^h\).
Indeed this product law gives each parameter cube of side \(\delta\)
mass at most \(C L\delta^{2h-1}\). If a cube contains a bad
direction for a fixed \(x\), every parameter in that cube has the same
bad incidence with a subpower-enlarged tube. Covering by cubes
therefore gives at most \(C L\) times the already established
Lebesgue estimate. The derivatives of the full map in \(\theta'\)
are included in this enlargement. No conditional cap estimate on
\(\lambda_x(\dd t\mid\theta')\) is asserted or used.

\paragraph{Choosing the auxiliary normal parameter.}
All true rectangles and regular classes are fixed before choosing \(u\).
For a fixed regular class sum the exceptional-pair integrals over its
compressed parents, with their original class masses, and over the
polynomial catalogue of short segments and both orientations.
The preceding product-law argument bounds the average of this sum
in \(u\) by a fixed negative power of \(R\). Choose one \(u\) for which
that bound holds. The same \(u\) is then retained for every short test
of this class. The conditional source measures in
Lemma~\ref{line:slices} never depend on the varying \(u\).
Different classes may make different fixed choices, since their
exceptional masses are subsequently recombined with the original
class weights. This selection does not alter the true spatial grid.

Cover the part of the affine plane in the dilated parent by
\(O_d(\delta^{-(h-1)})\) tubes of radius \(\delta/100\) parallel
to \(v(\theta,u)\), using a grid in the orthogonal
\((h-1)\)-dimensional section of the plane. The thickening
\(R^{10\theta_1}2^{-l}\) and the candidate diameters are
\(o(\delta)\). For each occupied tube choose one passing candidate
as a witness. The direction at its passing angle differs from
\(v(\theta,u)\) by at most \(R^{500\theta_1+o(1)}2^{-l}=o(\delta)\).
Thus the \(\delta/4\)-tube through this witness's center at its own
angle contains all the candidates assigned to the tube. Their combined mass is at most
\(R^{O_d(\theta_1)+o(1)}2^{-e_0}\). Divide by the \(b\)-cube mass.
Alternatively cover the plane by
\(R^{O_d(\theta_1)}2^{hl}\) balls of radius \(2^{-l}\) in the
dilated coordinates. Together with the unrestricted count these are
the three alternatives in \eqref{line:e}.
\end{proof}

We record two consequences. Put \(L(i)=m(i)-(h+1)i\).
Split a segment at its last minimum of \(L\). On the first piece
\(e_0=u_*\), and on the second \(e_0=(h+1)l\), using the local
values of \(l,u_*\). On \emph{each} resulting piece,
\begin{equation}\label{line:twothirds}
                 e(c,b)\ge\tfrac23\big(u_*-(h-1)l\big).
\end{equation}
For the second piece, use \(e\ge\max(2l,u_*-hl)\), separating
\(u_*\le(h+2)l\) from its complement. On a piece shorter than
\(\nu_0N\), omitting the test costs at most \(O_d(\nu_0 N)\)
in the exponent.

Take \(\nu_0=10^6\theta_1\) and an auxiliary mesh of length
\(\lceil\rho_0N\rceil\), starting at \(B+E\), where
\(\nu_0\ll\rho_0^2\) and \(\rho_0 N\ll B\). Split each mesh
interval at its last \(L\)-minimum. Call the resulting tests the
\emph{short projection tests}. For arbitrary \(B+E\le c<b\le N\),
use complete mesh intervals in \([c,b]\) and omit the boundary
pieces. If all candidates pass these short tests at the angle in
question, the combined gain for a single affine \(N_\theta\)-plane
in a \(c\)-cube, at resolution \(2^{-b}\), is at least
\begin{equation}\label{line:sum}
 \tfrac23\{m(b)-m(c)-(h-1)(b-c)\}
                  -O_d(\rho_0+\theta_1/\rho_0)N-o(N).
\end{equation}
For \(c<b\), start with the global mesh of width \(\rho_0N\),
whose intervals have already been split at their last minima of
\(m(i)-(h+1)i\). Keep only complete intervals inside \([c,b]\),
and omit split pieces shorter than \(\nu_0N\).
The two boundary intervals have total length \(O(\rho_0N)\),
and all omitted short pieces have total length
\(O(\nu_0/\rho_0)N\). On every other piece the gain is at least
\(\tfrac23[\Delta m-(h-1)\Delta i]\), up to the stated test error.
At every retained intermediate label, use the full original relative
mass. The affine plane is fixed at the actual angle throughout this
multiplication; ancestor centers lie within their own resolution of
that same plane. Every occupied covering tube has its own passing
column witness. Thus the logarithmic error is
\[
 O_d\bigl(\rho_0+\nu_0/\rho_0+\theta_1/\rho_0\bigr)N+o(N).
\]
With \(\nu_0=10^6\theta_1\ll\rho_0^2\), this is \(O_d(\rho_0)N+o(N)\).
There is no new partition chosen after a conditioning on an angle.

An enlargement of the plane by \(R^{10\theta_1}2^{-b}\)
and individual angle changes of \(O(R^{100\theta_1}2^{c-b})\)
are allowed by \eqref{line:count}. In contrast, two long tests
on an interval and its \(L\)-split will be used in the two-square
estimate of Section~\ref{cg:section} to avoid adding a loss
over many oscillations of \(L\).

\paragraph{The order of fixed parameters and subpower geometry.}
First fix the coarse recursion parameters, then \(\rho_0\),
\(\theta_1\), \(\nu_0\), and the smaller smoothing parameters.
Each retained short length satisfies \(l\ge\nu_0N\), and the scale
used for the projection theorem is
\(\delta_l=R^{2000\theta_1}2^{-l}\). It tends to zero with
\(-\log_2\delta_l\ge(\nu_0-2000\theta_1)N\).
Consequently every geometric \(R^{o(1)}\) constant is also
\(\delta_l^{-o(1)}\), uniformly over all retained segments.
The radius enlargement has been incorporated into \(\delta_l\);
it is not treated as a subpower factor relative to the unmodified
scale \(2^{-l}\). The resulting threshold differs from
\(2^{-e_0}\) by at most \(R^{C_d\theta_1+o(1)}\), as used in
\eqref{line:count}.

At these fixed parameters the uniform three-dimensional estimate gives
a fixed positive deletion exponent. Take \(N\) large enough for all
subpower factors before advancing the precision diagonal. Only finitely
many derivative orders are used after the parameters are fixed; choose
the common geometric bound \(M_0\) and the separation factor \(K_0\)
to control those orders. No single finite bound for all derivatives
at once is required. When \(E=B\), the late Fourier start is
\(b=j\), so the Gaussian branch applies and no nondegenerate central
curve or projection theorem is used.

\subsection{A square integral on the central cone}\label{sec:one}

In this section we integrate one squared transform in both angle
and radius. The order of the argument is important. We integrate
by parts on terms indexed by pairs of cells, count the possible
partners at the actual angle, and return to the same integral on
smaller cells. No hypothesis on the distribution of a critical angle
created at an intermediate step is needed.

Use the compressed coordinates of Section~\ref{sub:linetests}.
On each short projection test take a smooth cutoff between two
successive angular margins of size \(R^{200\theta_1}2^{-l}\).
The cutoff is one on the stronger passing set and its support lies
inside the weaker one. For instance convolve the indicator of an
intermediate neighborhood with a smooth probability supported in
a sufficiently small ball. Use a constant cutoff for a skipped
segment. The product of these cutoffs is denoted by \(J(x,\theta)\).
For the integral starting at \(c\) we need only tests on segments with
left endpoint at least \(c\). Extra short tests may be included.
The precise convention on successive margins is given in
Section~\ref{sec:tests}. Derivatives of total order \(k\) are bounded
by \(R^{k\rho_0+o(1)}\). Products of differentiated factors divided
by \(R^{\rho_0}\) per derivative are allowed, since they satisfy
the same bounds and support conditions. All derivatives here and
below have fixed order after the parameters have been chosen.

\begin{lemma}\label{one:cone}
Suppose \(P\) is a compressed \(c\)-cube, \(j\ge c\), and
\(f\in L^2(\alpha_P)\) is independent of the frequency variables.
Let \(\psi\) be smooth and compactly supported off zero. Then

\begin{align}
 &\int\!\!\int |\psi(s)|
 \left|\int \exp(i2^j s\Gat(\theta)\cdot\widetilde x)
                         J(x,\theta)f(x)\dd\alpha_P(x)\right|^2
                                                    \dd\theta\dd s
 \nonumber\\[-2pt]
 &\hspace{20mm}\le R^{O_d(\rho_0)+o(1)}
          2^{-(j-c)+\frac23[U(c)-U(j)]}\|f\|_{L^2(\alpha_P)}^2 .
                                                        \label{one:bound}
\end{align}
The integration in \(\theta\) may be taken over our chart away
from the edge of its fixed enlargement, with subpower margins.
\end{lemma}

\begin{proof}
Use smooth nonnegative majorants in both variables, with subpower
bounds on their fixed derivatives. Expand the square first.
At a retained short segment \([a,b]\subset[c,j-4\rho_0N]\)
suppose we have reached an \(a\)-cube \(C\). Write the integral in \(C\)
as a sum over \(b\)-cubes \(D\) with weights \(p_D=\alpha_C(D)\).
In the expanded square let \(\Delta_0\) be the difference of the
compressed centers of \(D\) and \(D'\). Insert smooth cutoffs to
\begin{equation}\label{one:restr}
 |\partial_i\Gat(\theta)\cdot\Delta_0|\le R^\eta2^{-b}
       \quad(1\le i\le h),\qquad
 |\Gat(\theta)\cdot\Delta_0|\le R^\eta2^{-b},
\end{equation}
with fixed dilations understood. The complement of the first
restriction is negligible by angular integration by parts. There
the derivative of the actual phase has magnitude at least a
constant times \(2^{j-b}R^\eta\), as cell rounding costs
\(R^{o(1)}2^{j-b}\). Higher phase derivatives are bounded by
\(R^{o(1)}2^{j-a}\).

The angular derivative scale of all multipliers, including the
new cutoffs, is at most \(R^{\rho_0+o(1)}\). Thus both
\[
 \frac{R^{\rho_0+o(1)}}{2^{j-b}R^\eta},\qquad
 \frac{R^{o(1)}2^{j-a}}{(2^{j-b}R^\eta)^2}
\]
are bounded by a negative power of \(R\). This gives
\(O_T(R^{-T})\|f\|_{L^2(\alpha_C)}^2\) for any prescribed \(T\).
On the complement of the last cutoff integrate in \(s\), since the
phase is linear in \(s\) and the tests are independent of \(s\).

Now fix \(\theta,s\) and denote the conditional transforms by \(F_D\).
The constraints in \eqref{one:restr} put the possible columns for
a fixed row within \(R^{\eta+o(1)}2^{-b}\) of a translate of
\(N_\theta\). Any column with nonzero transform has a witness for
its own test on \([a,b]\). By \eqref{line:count} the total
\(p_{D'}\) of such columns is at most
\(R^{O_d(\theta_1)+o(1)}2^{-e(a,b)}\). The same holds for rows.
Consequently
\[
 \sum_{D\sim D'}p_Dp_{D'}|F_D F_{D'}|
 \le R^{O_d(\theta_1)+o(1)}2^{-e(a,b)}
                                  \sum_D p_D|F_D|^2 .
\]
This estimate follows by \(2|uv|\le|u|^2+|v|^2\).
On the right, any test factor with spatial depth at most \(b\)
is constant in each \(D\) and can be bounded by its supremum.
The integral in \(\theta,s\) of the remaining expression has the
same form as the one at \(C\).

Pass across omitted parts of the mesh by Jensen's inequality.
Apply the last step repeatedly and finish with
\(\|f\|_1\le\|f\|_2\) for the final conditional probabilities.
The sum of the squared conditional norms with their original weights
is exactly the squared initial norm. The lost length, including
the last \(4\rho_0 N\), is \(O(\rho_0+\nu_0/\rho_0)N\). Now
\eqref{line:sum} gives \eqref{one:bound}, since
\[
 -\tfrac23[m(j)-m(c)-(h-1)(j-c)]
                =-(j-c)+\tfrac23[U(c)-U(j)].
\]
\end{proof}

\subsubsection{Localization on a thick cone}\label{sub:volume}

For frequencies \(\zeta\) above our central patch, read
\(\theta(\zeta)\) from the projection onto the first \(h+1\)
coordinates, by writing this projection as \(r\xi(\theta)\).
Take one radial sign at a time. We use the Fourier convention
\(\widehat\beta(\zeta)=\int e^{i\zeta\cdot x}\dd\beta(x)\)
in all estimates below. The original and compressed variables
in the same integral are identified by pushforward.

\begin{lemma}\label{one:volume}
Let \(C\) have depths \((p,q)\), \(q\ge B\), and
\(p\le q+E\le b\le j\le N\).
Write \(\Omega\) for the portion of the thick cone
\[
     r\Gat(\theta)+(0,v),\qquad
     |r|\asymp 2^j,\qquad |v|\le R^{2\eta}2^b
\]
in compressed frequency coordinates. We allow subpower multiplicative
constants in these restrictions. If \(J\) includes all short projection
tests on complete mesh intervals in \([b,j]\), then

\begin{align}
 &\int_\Omega
  |\widehat{J(\cdot,\theta(\zeta)) f\alpha_C}(\zeta)|^2
                                                    \dd\zeta
 \nonumber\\
 &\qquad\le R^{O_d(\rho_0)+o(1)}
  2^{db+h(j-b)+M(p,q)-m(b)+\frac23[U(b)-U(j)]}
                    \|f\|_{L^2(\alpha_C)}^2.                 \label{one:vol}
\end{align}
Here \(f\) does not depend on frequency. The convention concerning
differentiated products in Lemma~\ref{one:cone} still applies.
\end{lemma}

\begin{proof}
We first give a useful elementary estimate. In a frequency box with
sides \(L_i\), the integral of \(|\widehat{f\beta}|^2\) is bounded
by
\[
 C_d \Big(\prod L_i\Big)\;\sup_W\beta(W)\int |f|^2\dd\beta,
\]
where \(\beta\) is positive and \(W\) ranges over translated spatial
boxes with sides \(1/L_i\). Majorize by a Gaussian and apply Schur's
inequality to the absolute value of the transformed kernel. If
\(j-b\le 6\rho_0 N\), enclose \(\Omega\) in a ball of radius
\(R^{O(\rho_0)}2^b\). Expand \(J\) in the angular variable on a
fixed box with a smooth extension. The sum of the supremum norms
of its coefficients is at most \(R^{O_d(\rho_0)+o(1)}\), by
\(h+1\) integrations by parts. Use the elementary estimate on each
term, with \(\sup_W\alpha_C(W)\le R^{o(1)}2^{M(p,q)-m(b)}\).
The required bound follows from the increment bounds for \(U\).

Otherwise choose a compactly supported smooth window \(\psi\) with
nonzero integral. Normalize
\(K_b(\xi)=c_\psi 2^{-db}|\widehat\psi(2^{-b}\xi)|^2\)
to have integral one. Enlarge \(\Omega\) by \(2^b\) in each direction
to get \(\Omega^+\). Then
\(\ind_\Omega\lesssim K_b*\ind_{\Omega^+}\).
Insert this majorant on the left of \eqref{one:vol}. On
\(|\omega-\zeta|\le R^\eta 2^b\), where \(\omega\in\Omega^+\),
\[
       |\theta(\omega)-\theta(\zeta)|
                              \le R^{\eta+o(1)}2^{b-j}.
\]
Taylor expand \(J(x,\theta(\zeta))\) about \(\theta(\omega)\).
Normalize each angular derivative by \(R^{\rho_0}\) per order.
Every resulting coefficient depends only on \((\omega,\zeta)\)
and is bounded. The error in supremum norm is \(O_T(R^{-T})\)
for arbitrary fixed \(T\) if we take sufficiently many terms.
This follows from \(R^{\rho_0+\eta+o(1)}2^{b-j}\le R^{-4\rho_0}\).
The far part of the kernel is negligible by rapid decay, as the
volume of the enlarged region is at most \(R^{O_d(1)}\).

Cauchy--Schwarz in the finite sum thus reduces the problem to
\[
    \int_{\Omega^+}
       (K_b*|\widehat{\beta_\omega}|^2)(\omega)\dd\omega,\qquad
    \beta_\omega=J_*(\cdot,\theta(\omega)) f\alpha_C ,
\]
where \(J_*\) is one of the admissible products. In the convolution
the measure is now fixed. Plancherel in the center \(y\) gives

\[
 (K_b*|\widehat{\beta_\omega}|^2)(\omega)
 = c'_\psi 2^{db}\int_{\R^d}
  \big|\widehat{\psi(2^b(\cdot-y))\beta_\omega}(\omega)\big|^2\dd y .
\]
A window meets \(O_d(1)\) compressed \(b\)-cubes \(P\).
Split it accordingly. For fixed \(y\) and fixed \(v\) the factor
\(\psi(2^b(\widetilde x-y))e^{iv\cdot \widetilde x_V}\)
is independent of the angular and radial variables. Apply
Lemma~\ref{one:cone} at \(c=b\), with this factor included in
\(f\). In \(\omega=2^j s\Gat(\theta)+(0,v)\) the Jacobian is
at most \(R^{o(1)}2^{(h+1)j}\) and the \(v\)-volume is at most
\(R^{O_d(\eta)}2^{hb}\). The \(y\)-integral for each \(P\)
costs \(O(2^{-db})\). Finally
\[
 \sum_P \alpha_C(P)^2\|f\|^2_{L^2(\alpha_P)}
      \le R^{o(1)}2^{M(p,q)-m(b)}\|f\|^2_{L^2(\alpha_C)}.
\]
The powers left over are
\((h+1)j+hb-(j-b)=db+h(j-b)\), as claimed.
\end{proof}

\subsection{Scalar projections on rectangles}\label{sec:collisions}

The normal thickness of a Fourier shell need not coincide with
the thickness of the rectangle supporting the measure. The excess
determines where to start the estimate of Section~\ref{sec:one}.
For a fixed height \(q\), put
\begin{equation}\label{co:L}
 L_q(j)=
 \begin{cases}
 A(j,q),& j\le q+E,\\
 \tfrac13 U(\max(q+E,j-B+E))+\tfrac23 U(j),&j>q+E .
 \end{cases}
\end{equation}
For a cell \(C\) at \((p,q)\), \(q\in I(p)\), and \(p\le n\le N\),
define
\begin{equation}\label{odd-projectionbound}
 T(p,q;n)=2^{p-n+A(p,q)-\min_{p\le j\le n}L_q(j)} .
\end{equation}
Here the subscript of \(L_q\) is a height, not a floor constraint.
In particular its second line uses two \emph{different} abscissae on
the lower edge of the strip. In the isotropic case \(q=p\) and we
use \(L_p(j)=A(j,j)\).

Write \(J_{q,n}\) for the product of the short projection cutoffs
on the split segments contained in \([q+E,n]\), with the convention
that empty products equal one. Set \(J_{q,n}=1\) if \(E=B\), or
in the isotropic case. Given an angle \(\theta\), use the positive
measure
\[
             \beta_{\theta}=J_{q,n}(\cdot,\theta)\alpha_C.
\]
The cutoffs will equal one on all the points used when we apply a
passing test. Several margins for the cutoffs are allowed.

For \(u=\eta(\theta,w)\) define
\begin{equation}\label{co:collision}
 H_C(u;n)=\iint\ind_{\{|u\cdot(x-y)|\le2^{-n}\}}
                                  \dd\beta_\theta(x)\dd\beta_\theta(y).
\end{equation}
If \(n-q\le B\), use \(\Gamma(\theta)\) in place of \(u\).
In that case \(n-p\le2B\), and on \(|w|\le R^\eta2^{-B+o(N)}\)
the error of this change on a difference within \(C\) is
\(O(R^{2\eta+o(1)}2^{-n})\), by the quadratic vanishing of \(a-1\).
There is no such change for isotropic charts.

\begin{lemma}\label{odd-projection}
Let \(\lambda\) be any of the original direction measures with
\eqref{geo:cap}. Suppose \(n-p\le N/2\) and, if \(n-q>B\),
also \(n-q\le N/2\). Then
\[
  \int H_C(u;n)\dd\lambda(u)
       \le R^{O_d(\rho_0)+o(1)} T(p,q;n).
\]
Increasing the window by a factor \(L\ge1\) costs at most an
additional factor \(O(L)\).
\end{lemma}

\begin{proof}
At each direction the sum of squared bin masses at width \(2^{-n}\)
is bounded by the original collision integral. Each bin offset
contributes at most this sum by Cauchy--Schwarz. This proves
the assertion on enlargement and also allows us to use the full
vector \(u\) in the proof, including when \(n-q\le B\).
Majorize the indicator by a constant times
\((\sin(2^{n-1}r)/(2^{n-1}r))^2\), with \(r=u\cdot(x-y)\).

By Fourier inversion we need only bound
\[
 2^{-n}\int\!\int_{|\lambda'|\le2^n}
       |\widehat{\beta_\theta}(\lambda' u)|^2
                         \dd\lambda'\dd\lambda(u).
\]
The frequencies below \(2^p\) cost \(O(2^{p-n+o(N)})\).
For a shell \(|\lambda'|\asymp2^j\), \(p\le j\le n\), denote the
image of \(2^{-p}\dd\lambda'\dd\lambda(u)\) by \(\zeta_j\).

\paragraph{The frequency density.}
Write \(l=j-p\), \(u_0=j-q\). Each frequency box of radii \(2^p\)
in \(X\) and \(2^q\) in \(V\) has \(\zeta_j\)-mass at most
\begin{equation}\label{co:box}
 R^{o(1)}2^{-hl-(u_0-B)_+/2+D_j},\qquad
 D_j=(h-1)\min((q-p)_+,(l-B)_+).
\end{equation}
Indeed, at each sign, the first \(h+1\) frequencies constrain
\(\theta\) to width \(R^{o(1)}2^{-l}\) and the radial variable
\(\lambda'a\) to an interval of length \(R^{o(1)}2^p\). For these
parameters the changes in \(F\) are bounded by
\(R^{o(1)}2^{-E-l}\le R^{o(1)}2^{-u_0}\). Radial variation
times \(F+w\) satisfies the same bound after dividing by \(2^j\).
This fixes \(w\) to the required width. Apply \eqref{geo:cap},
using just the \(h\)-cap when \(u_0<0\), which implies \(l\le B\).
The loss \(D_j\) is exactly
\((h-1)(l-\max(B,u_0))_+\).

For a fixed input measure supported on \(C\), reproduce its
Fourier transform by convolving with the transform of a smooth
cutoff equal to one on \(C\). Cauchy--Schwarz bounds the squared
modulus at \(\zeta\) by a constant times its average against a
positive Schwartz kernel centered there, with widths \(2^p,2^q\).
After integration in \(\zeta_j\) the averaged density is bounded
by \eqref{co:box} divided by \(2^{(h+1)p+hq}\), by summing the
kernel tails. We may cut off these tails at \(R^\eta\) times the
widths with an error smaller than any given inverse power of \(R\).
The input \(J_{q,n}\) still depends on the original angle, so we
explain its treatment in each case.

\paragraph{The first range.}
If \(j\le q+E\), the smoothed frequencies are confined to a box
of widths \(R^{\eta+o(1)}2^j,R^{\eta+o(1)}2^q\).
Expand the angular dependence in a Fourier series as in the proof
of Lemma~\ref{one:volume}. Each coefficient gives a fixed input.
The Gaussian estimate there, now with spatial label \((j,q)\),
bounds the logarithm of the shell integral against \(\zeta_j\)
up to \(O_d(\rho_0 N)+o(N)\) by
\[
 M(p,q)-M(j,q)+j-p+D_j
                \le A(p,q)-A(j,q).
\]
Indeed \(C(j,q)-C(p,q)=j-p+(h-1)\min(j-p,(q-p)_+)\).
The same calculation in an isotropic chart uses the cap gain
\(2^{-S(j-p)}\), the volume ratio \(2^{d(j-p)}\), and
\(d-S=S\). This proves the isotropic assertion for every shell.

\paragraph{The second range.}
Suppose \(j>q+E\), and set \(Q=q+E\),
\(b=\max(Q,j-B+E)\). Pass to compressed spatial coordinates.
The smoothing widths become \(2^p,2^Q\), the support is in
\(\Omega\) of Lemma~\ref{one:volume} when \(j-b>6\rho_0N\),
and the density bound becomes
\begin{equation}\label{co:late-density}
 R^{o(1)} 2^{-(h+1)p-hQ-h(j-p)-(b-Q)/2+D_j}.
\end{equation}
Here the factor \(2^{-hE}\) is the change in frequency density.
The belt contributes thickness \(R^{o(1)}2^{j-B+E}\).

For \(j-b>6\rho_0N\), Taylor expand the angular cutoff product
at the angle of the new frequency, just as in the proof of
Lemma~\ref{one:volume}. Indeed the change of angle is now at most
\(R^{\eta+o(1)}2^{p-j}\). This reduces the average to a fixed
finite sum of integrals against the smoothed density in
\eqref{co:late-density}. All the resulting products retain precisely
the short projection witnesses needed in that lemma. If
\(j-b\le6\rho_0N\), the shorter argument by angular Fourier series
and the Gaussian bound in a ball of radius \(R^{O(\rho_0)}2^b\)
works also for the enlarged support. This case includes \(E=B\)
and needs no curved projection estimate.

Adding the exponent in \eqref{one:vol} to that in
\eqref{co:late-density} gives

\begin{align*}
 &M(p,q)-p-(h-\tfrac12)Q+Sb-m(b)
                           +\tfrac23[U(b)-U(j)]+D_j\\
 &\qquad=A(p,q)-\tfrac13U(b)-\tfrac23U(j)
                  +D_j-(h-1)(q-p)_+\\
 &\qquad\le A(p,q)-L_q(j).
\end{align*}
We used \(U(b)=m(b)-Sb+(h-\tfrac12)E+B/2\).
Thus even the additional covering loss for \(q>p\) has been
accounted for. Summing the shells and restoring \(2^{p-n}\)
proves the lemma.
\end{proof}

\subsubsection{The fourth moment of a weighted projection}

The estimate required below for weighted measures is a fourth
moment. A second moment with the same bin factor can fail if the
weight is concentrated in one heavy bin.

\begin{lemma}\label{odd-fourth}
Let \(\beta\) be a positive finite measure and let \(l\) be a real
measurable function. Write \(a_i\) for the masses in the bins
\([i2^{-n},(i+1)2^{-n})\) of \(l_\#\beta\). For every bounded
interval \(I\) and \(f\in L^2(\beta)\),
\[
 \int_I\Big|\int e^{i2^n s l(x)} f(x)\dd\beta(x)\Big|^4\dd s
             \lesssim_I \Big(\sum_i a_i^2\Big)\|f\|_{L^2(\beta)}^4 .
\]
\end{lemma}

\begin{proof}
On bin \(i\) expand \(e^{is(2^n l(x)-i)}\) in its power series.
The sum over orders of the supremum norms of \(s^k/k!\) is finite.
The coefficients \(v_i\) of each resulting trigonometric sum satisfy
\(|v_i|^2\le a_i w_i\), where \(w_i\) is the integral of \(|f|^2\)
over the bin. H\"older gives
\(\|v\|_{4/3}^4\le(\sum a_i^2)(\sum w_i)^2\).
Apply Parseval to the square of the trigonometric sum on one period
and use \(\|v*v\|_2\le\|v\|_{4/3}^2\). Summation gives the claim.
\end{proof}

In applying the lemma with \(\beta_\theta\), all other positive
restrictions may be incorporated in \(f\) at the given angle.
Its norm is bounded by the corresponding original conditional norm.
The lemma requires independence of \(f\) from \(s\). For instance,
the factor \(e^{-i2^n s l(x)}\) would undo the oscillation. Whenever
there is such a dependence below, we first separate it by a summable
expansion with spatial factors independent of \(s\).

\section{Selecting the directional tests}\label{direction-tests}

We must remove exceptional directions before starting the
iteration. The difficulty is that conditioning on a small cell
can destroy every available estimate for the direction law.
We therefore choose all exceptional sets using the original pair
of measures. We describe first the estimates required of an
individual test and then which tests must be kept together.

\subsection{Tests at a prescribed scale}\label{sec:tests}\label{odd-tests}

We describe the tests independently of the order in which they will
be used. The measures in their construction are the probabilities
of the regular classes, with their own entropies. In contrast, the
angular law at a point is always the unnormalized restriction of the
\emph{original opposite probability}. In particular no measure with
a new direction law is needed at a later scale.

\subsubsection{Parameters and domains}

We work with fixed positive constants in the order
\[
 \sqrt\kappa\gg\kappa
         \gg\Delta/N\gg \rho_0\gg\theta_1\gg\eta\gg\sigma .
\]
Here \(B/N\) is bounded below in the anisotropic case, and
\(100\sqrt{\kappa}< B/N\le1/2\). We use
\(10^6\theta_1\ll\rho_0^2\).
The final choices are made in Section~\ref{sec:iteration}.
The charts and their fixed successive enlargements have subpower
bounds and margins. In the thin case the normal variables range
over
\begin{equation}\label{odd-belt}
                 |w|\le C_i R^\eta 2^{-B}
\end{equation}
with finitely many successively larger constants \(C_i\). These
constants can be subpower. In particular the exponent \(\eta\)
occurs just once. In the isotropic case there are \(d-1\) angular
variables and no \(w\).

The \emph{anchor} of a test is the pair of depths of the spatial
cell on which it is constant. Its \emph{lengths} \(X,Y\) are the
nominal base-two logarithms of the angular derivative scales in
\(\theta,w\), respectively. A test with \(Y=0\) will be independent
of \(w\). The letters \(X,V\) with spatial arguments or in a
displacement always denote spatial coordinates.

At anchor \((p,q)\), take the collision test of
Lemma~\ref{odd-projection} to \(n\). Its lengths are
\[
 X=n-p,\qquad Y=(n-q)\ind_{\{n-q>B\}},
\]
with \(Y=0\) throughout the isotropic case. A failure means that
\eqref{co:collision}, with window \(R^{20\theta_1}2^{-n}\),
exceeds \(R^{C_d\rho_0}T(p,q;n)\). The product \(J_{q,n}\)
in this test has slightly weaker margins than the short projection
tests on the endpoints. The precise relation is given below.

\subsubsection{Parallel tests in a full angular integral}

These tests count targets in the full grid of \((p,Q)\)-cells, even
when the tolerance in the normal variables is much larger than
\(2^{-Q}\). In particular they do not require \((p,s)\) to be in the
strip. Let \(j\le p\), \(Q\in I(p)\), and either \(s=Q\), or
\[
           j+B\le s<Q,\qquad s\ge p-B.
\]
Set \(Z=\min(s,j+B)\), so \(Z\in I(j)\). Let \(D=(D_X,D_V)\)
be the displacement of the centers of a row and a column.
Use \(|D_X|\asymp2^{-j}\), allowing subpower multiplicative
constants. Count occupied columns satisfying

\begin{equation}\label{test:parallel}
 |\eta_\theta\cdot D|\le R^{20\theta_1}2^{-p},\qquad
 |\eta_w\cdot D|\le R^{20\theta_1}2^{-s}.
\end{equation}
Here all components of the indicated derivatives are tested. For
\(s-j\le B\), put \(w=0\) on both left sides. The lengths are
\(X=p-j\), \(Y=(s-j)\ind_{\{s-j>B\}}\). In the isotropic case
use only the first test, with \(X=p-j\) and \(Y=0\).
We always require \(X,Y\le N/2\).

\begin{lemma}\label{odd-parallel}
At a fixed row the mean count under any prepared law is at most
\(R^{O_d(\theta_1)+o(1)}2^{D_*'}\), where
\begin{align}
 D_*'={}&M(p,Q)-M(j,Z)-h(p-j)-(s-j-B)_+/2 \nonumber\\
       &\qquad +(h-1)\min((p-s)_+,(p-j-B)_+).             \label{test:degree}
\end{align}
In the isotropic case the exponent is \(A(p,p)-A(j,j)\).
The same bounds hold if we count any column that can qualify for a
neighboring angle within \(R^{201\theta_1}2^{-X}\) and, when
\(Y>0\), \(R^{201\theta_1}2^{-Y}\) in the respective variables.
\end{lemma}
\begin{proof}
In the thin case the normal equation involves
\[
 \eta_w\cdot D
  =\big[a\,\mathrm{Id}+a_w\otimes(F+w)\big]D_V
    +a_w(\xi\cdot D_X).
\]
For \(s-j\le B\) the test uses \(w=0\), so this is \(D_V\).
Otherwise \(|w|\lesssim R^\eta 2^{-B}\) and
\(|a_w|\lesssim R^{o(1)}|w|\). Since \(a=1+O(R^{o(1)}|w|^2)\)
and \(|F|\le R^{o(1)}2^{-E}\), the matrix in brackets differs
from the identity by \(o(1)\). The last term is
\(O(R^{\eta+o(1)}2^{-j-B})\). Inverting the matrix and using
\(Z=\min(s,j+B)\) gives in both cases
\[
              |D_V|\le R^{21\theta_1}2^{-Z}.
\]
The number to consider is thus at most \(R^{O_d(\theta_1)+o(1)}
2^{M(p,Q)-M(j,Z)}\), by regularity.

If \(p-j\le 40\theta_1 N\), the entire angular gain is
\(O_d(\theta_1 N)\) in the logarithm since \(s\le p+B\).
Otherwise
\[
  2^{-E}|D_V|\le R^{21\theta_1}
                     (2^{-j-B-E}+2^{-p}).
\]
Indeed \(s\ge p-E\) if \(s=Q\), and \(Z=j+B\) in the other case.
On the possible angular set, \(\partial_\theta(\xi\cdot D_X)\)
is therefore small compared with \(2^{-j}\), even allowing subpower
factors. Its Hessian is definite at scale \(2^{-j}\) there, by
positive curvature of the section. If \(s-j\le B\), this confines
\(\theta\) to at most \(R^{o(1)}\) balls of radius
\(R^{21\theta_1}2^{j-p}\), by the same definiteness for the
perturbed function \(\Gamma\cdot D\). The untested \(w\)-belt
can be used in \eqref{geo:cap} at depth \(B\), since \(p-j\le2B\).

If \(s-j>B\), we have \(|D_V|\le R^{21\theta_1}2^{-j-B}\).
The \(ww\)-block of the phase Hessian is also definite of the
same sign at scale \(2^{-j}\) and the mixed block has norm at most
\(R^{22\theta_1}2^{-j-B}\), by differentiating
\(a(\theta,w)(\Gamma(\theta)\cdot D+w\cdot D_V)\).
For the mixed block one in fact has \(R^{\eta+o(1)}2^{-j-B}\),
since \(a_\theta=O(R^{o(1)}|w|^2)\).

Divide into \(R^{o(1)}\) convex patches of subpower diameter
where the block bounds persist on each relevant segment. Integrate
the Hessian between two admissible angles and invert the averaged
block matrix. Since \(|s-p|\le B\), the resulting rectangle has
widths at most \(R^{23\theta_1}2^{j-p}\) and
\(R^{23\theta_1}2^{j-s}\). In both cases the neighboring-angle
enlargement costs \(R^{O_d(\theta_1)}\) by covering.
Equation~\eqref{geo:cap} now yields \eqref{test:degree}.
The isotropic calculation uses \(2^{M(p,p)-M(j,j)+o(N)}\)
candidates and the gain \(2^{-S(p-j)}\) from the full Gauss map.
\end{proof}

When \(s-j\le B\), changing \(w\) in \eqref{odd-belt} to zero
costs at most \(R^{2\eta+o(1)}2^{-s}\) in the normal equations
and \(R^{3\eta+o(1)}2^{-p}\) in the tangential equations for an
actual graph edge with smaller, \(R^{O(\eta)}\), tolerances.
Indeed \(s+B\ge p\), \(j+2B\ge p\), and the first bound on
\(|D_V|\) in the proof holds with the actual tolerances.
We allow the constants multiplying \(\eta\) here to increase
with those tolerances. The test is failed when the count exceeds
\(R^{C_d\theta_1}2^{D_*'}\), with the isotropic substitution
where appropriate.

We use also the central parallel test in
Lemma~\ref{cg:first} with \(Y=0\). Its proof, given together
with the corresponding graph, uses only the \(h\)-cap bound of
\eqref{geo:cap}. All tests are made in both orientations, with
the same convention on reflected charts.

\subsubsection{Simultaneous margins}\label{odd-buffers}

Use the derivative scales
\begin{equation}\label{odd-derivatives}
 D_X=\max(1,2^X R^{-200\theta_1}),\qquad
 D_Y=\max(1,2^Y R^{-200\theta_1}).
\end{equation}
With \(Y=0\) omit the normal variable. A direction is excluded
initially if the failure set meets its unit ball for the metric
with coordinate multipliers \(D_X,D_Y\). In a coordinate with
scale one saturate the failure set over that coordinate, and
take cutoffs independent of it. The saturation costs at most
the same enlargements as in Lemma~\ref{odd-parallel}, with
subpower factors. In particular changes of size
\(R^{100\theta_1}2^{-X}\), \(R^{100\theta_1}2^{-Y}\)
cause no difficulty, even at zero lengths.

Here are details of the order in which these exclusions are made.
For every projection onto the complement of a line, use
Lemma~\ref{line:plane} with the full \(R^{500\theta_1}\)
angular enlargement. We may take smooth short projection cutoffs
\(J^{(1)},J^{(2)}\) such that the first is one on all passing
points used by an endpoint, and the second is one on the support
of the first even after an angular change of at most
\(R^{202\theta_1}2^{-l}\) on a segment of length \(l\).
Both retain the passing witnesses and the derivative bounds of
Section~\ref{sec:one}. Explicitly, reserve neighborhoods of radii
\(R^{240\theta_1}2^{-l}\), \(R^{220\theta_1}2^{-l}\) and
\(R^{210\theta_1}2^{-l}\) around the raw failure set, from
the strongest exclusion to the weakest. Smooth between them.
Use the first product in defining the scalar collision test,
the second to bound its exceptional set.

For instance, require all pointwise factors of the short tests
throughout the argument to be supported at distance at least
\(R^{250\theta_1}2^{-l}\) from raw failure, with a further
initial margin. This uses less than the available enlargement
since only \(l\ge\nu_0 N\) are tested.

For a projection to \(n\), each contributing segment has
\(l\le n-p=X\). The preceding support comparison thus applies
when transferring a failure from a neighboring angle to the given
one. On the spatial cell,
\[
 |\partial_\theta\eta\cdot(x-y)|\le R^{o(1)}2^{-p},\qquad
 |\partial_w\eta\cdot(x-y)|\le R^{\eta+o(1)}2^{-q},
\]
using \(p-E\le q\le p+B\). The enlarged collision window is
at most \(R^{203\theta_1}2^{-n}\). Consequently
Lemma~\ref{odd-projection} for the second product and Markov's
inequality give an exceptional mass bounded by a negative power
of \(R\), for \(C_d\) large enough. The parallel tests have
the same conclusion by Lemma~\ref{odd-parallel} and its central
counterpart. The projection tests on line complements already
have this conclusion from their construction.

In each regular class these estimates can be integrated in the
tested endpoint using its original mass. There are polynomially
many parameter choices per point, and we sum the class masses,
never their inverses. Thus the total mass of excluded pairs
is \(O(R^{-c})\) for some fixed \(c>0\), allowing subpower losses.
For sets specified by quantifying over angles one can use compact
supports and closed windows with slightly larger tolerances, or
take universally measurable projections with the completed
measures. A Borel superset with the same mass then suffices.

Choose a finite decreasing sequence of positive fractions of each
initial margin, with successive gaps fixed after all parameters.
The maximum number needed is bounded independently of \(N\)
in Section~\ref{sec:iteration}. At each level use a smooth cutoff
between zero and one, equal to one on that passing set and supported
inside the next passing set. Convolution at a sufficiently small
fraction of the gap in the rescaled coordinates supplies such a
cutoff. Derivatives of orders \(k,l\) are bounded by
\(C_{k,l}D_X^kD_Y^l\) and have the same support implication.
All our original tests are independent of the radial frequency.
We call their products \emph{admissible}, also after replacing
finitely many factors by derivatives divided by their indicated
scales. Bounds by fixed constants can be absorbed by normalization.
Leibniz's rule costs at most \(N^{O_{k,l}(1)}\) for a given
derivative, since only polynomially many tests are used.
An auxiliary smooth angular cutoff with subpower bounds on each
fixed derivative is harmless. Once an integral has become
nonnegative on the diagonal of a cell, a factor constant throughout
the cell can be removed by its supremum. Before that step, passage
of a spatial label alone does not justify discarding a factor in an
oscillatory integral.

\paragraph{Where the direction law is used.}
If \(E_0\) is a set of pairs discarded at entry, \(0\le\chi_0\le1\)
and \(|f|,|g|\le1\), the change in the band norm is bounded by
\[
 \|P_N(D_\rho)_\#(\chi_0\ind_{E_0}(f\otimes g)\pi)\|_1
            \le C\int_{E_0}\chi_0\dd\pi.
\]
This follows by integrating the absolute convolution kernel.
After entering the recursion the weights have only conditional
\(L^2\) bounds. We make no new exceptional-set deletion for them.
Instead every derivative of a prepared factor is supported on its
original closed support. Moving the argument by less than the
reserved margin therefore preserves the required passing implication.
The new critical angles need not have a known direction law.

\subsection{The order of the tests}\label{sec:schedule}

The lists are fixed before an oscillatory integral is formed. They
contain the tests for every admissible later demand, including the
reset tests of the central graph. A positive transition may discard
restrictions and select the contained child list. Inside an angular
run, a point-dependent factor is removed only after reaching its
actual spatial label and taking the positive diagonal expression.

\subsubsection{The lists and their spatial labels}\label{odd-list}

All horizontal depths use the blocks of Section~\ref{gen-ledger}.
The objects $C_b,U_b,r_b,\rho_b^+$ always refer to the static profile
$D$. An owner is a scale label; it need not be the actual spatial
anchor of every test assigned to it.

\begin{lemma}[Static order]\label{cat:static-order}
The heights $r_b$, $b\in\cN$, are nondecreasing. Moreover
\begin{equation}\label{odd-rightcomparison}
 i\le j,\quad Q\le r=d_{Q'}(j)\quad\Longrightarrow\quad d_Q(i)\le r
\end{equation}
whenever the minimum is feasible.
\end{lemma}
\begin{proof}
The second assertion is Lemma~\ref{gen-envelope}. If $b<l$ are in
$\cN$, either $C_l\ge b$ or $U_b\le l$. In the first case
$r_l\ge b+B\ge r_b$. In the second,
$r_l\ge l-E\ge U_b-E>C_b+B$. If $r_l<r_b$, both reversed
heights can be exchanged in their minimizing rows: the lower strip
boundary at $l$ ensures feasibility at $b$, and
$r_b\le b+B<l+B$. Monge and leastness exclude this reversal.
\end{proof}

For a static long state $[c,t]$ put $U=t-B$ and
\[
 e_U(b)=d_{\min(U,b+B)}(b),\qquad
 c_b=\max(c,C_b),\qquad L_b=\tfrac12(\min(t,U_b)-c_b).
\]
The function $e_U$ is nondecreasing, and equals $b+B$ when
$b+B\le U$. Set
\begin{equation}\label{cat:static-cap}
 H_U(b)=\min(e_U(b),\rho_b^+).
\end{equation}
Include the static tests required by the ordinary, forced, and chain
estimates, subject to the following bounds at actual anchor $(b,s')$:
\begin{align}
 s'&\le H_U(b),&X&\le\min(L_b,t-b,b-C_b),\label{odd-horlist}\\
 Y>0&\quad\Longrightarrow\quad
 Y\le\min(L_b,t-s',t-d_{c_b+B}(b)).\label{odd-vertlist}
\end{align}
A test with $Y=0$ is independent of the unresolved normal angle.
The additional bound $X\le b-C_b$ is intentional; arbitrary
projections permitted by a larger list are not inserted.
Compressed auxiliary tests for a static graph may have actual anchor
$(b',b'-E)$ with $b'\le b$. They retain owner $b$ and its angular
bounds in \eqref{odd-horlist}; no priority interval is assigned to
$b'$. Normal tests retain their displayed actual horizontal anchor.
For each static owner also prepare central parallel and two-test
reset families of lengths at most $\min(B,L_b,t-b,b-C_b)$, with
every current start permitted by this allowance. Their actual
parallel heights are at most $H_U(b)$; compressed auxiliary heights
are as above. These families have $Y=0$ and keep the original static
owner and priority window. An old static $X$ may exceed $B$, but
after physical transition a midpoint graph has length at most $B$;
its new reset tests therefore fit this smaller completion.

The full parallel test with tolerance $s$ has actual anchor $(p,Q)$:
\begin{equation}\label{cat:true-parallel-anchor}
 Q=\min(q,t-B),\quad s=\min(Q,t+j-Q),\quad
 X=p-j,\quad Y=(s-j)\ind_{\{s-j>B\}}.
\end{equation}
Only $Q$, not $s$, must lie in $I(p)$. All targets are true
$(p,Q)$-cells. No cell $(p,s)$ is introduced when $s<p-E$.

\paragraph{Short owners.}
A short owner has a window $[r,u]$, feasible incoming height $z_0$
with $u-z_0\le B$, coarsened height
\begin{equation}\label{odd-coarse}
 z=\min\bigl(z_0,\min_{l\ge u,\ l\in\cN}r_l\bigr),
\end{equation}
ceiling $y$ as in \eqref{gen-absolute-ceiling}, and ordinary
$F_y$-representative $p\in(r,u)$. Its length bound is
\begin{equation}\label{cat:short-owner-budget}
 X_p^*=\min(p-r,u-p)\le B.
\end{equation}
Keep this owner for every later forced graph to $p$.
In a parent window $[c,t]$ only labels with
$c\le r<p<u\le t$ are included.
Include the current-start completion of Lemma~\ref{cg:owner} for
every start in $[\max(r,p-X_p^*),p]$: the last-minimum two-test pair,
its crossing boundaries, and its central parallel annuli. All have
$Y=0$ and $X\le X_p^*$. The two projection tests are anchored at
$(b,b-E)$, $b\le p$. A central parallel test is anchored at
$(p,\max(z_{\rm run},p-E))$. An ordinary suffix projection is
anchored at $(p,d_z^y(p))$ and has $n\le u$, hence
$X=n-p\le X_p^*$ and $n-d_z^y(p)\le B$.

\paragraph{Full tests of short owners.}
In addition to its central parallel and two-test reset families, each
short owner is assigned every full parallel test that can occur
when it overtakes an unresolved full run. The actual anchor is
\((p,Q)\), with \(Q\in I(p)\) below the parent's height cap;
its parameters obey
\[
 s_j=Q,\qquad X=p-j\le X_p^*,\qquad Q-j\le B,\qquad Y=0.
\]
Include both orientations and the margins of
Lemma~\ref{odd-parallel}. All these tests are prepared initially,
not inserted after observing an oscillatory integral. Their number
is polynomial in \(N\), they keep the same owner and length budget,
and they create no new normally active family. The height bound
follows from right comparison: \(d_z(p)\le e_U(p)\) and
\(d_z(p)\le r_l\) for every future static \(l>p\), hence
\(Q\le H_U(p)\).

In a static parent retain short parallel heights only up to $H_U(p)$.
In a dynamic parent with initial floor $z_*$ and fixed ceiling $x$,
use the cap
\begin{equation}\label{cat:dynamic-path}
 H_x(p)=d_{z_*}^x(p),\qquad
 H_x^{\rm adm}(p)=\min(H_x(p),\rho_p^+).
\end{equation}
Every prepared central parallel height is at most $H_x^{\rm adm}(p)$.
Short owners in that parent satisfy
\begin{equation}\label{cat:owner-inheritance}
 z_0\le H_x(r),\qquad y\le x.
\end{equation}
In a static parent the incoming-height bound is $z_0\le e_U(r)$.
All admissible owners and reset tests are prepared, not just the ones
subsequently selected. Compressed anchors $(b,b-E)$ need no further
height cap: every feasible state at depth at least $b$ reaches them.
A newly selected dynamic short positive list consists of these short
owner test families and the universal short tests below. The static $r_l$
remain barriers in its definitions, but the old static normal and
macroscopic test families need not be retained after this positive change.
They are retained in the static angular run up to that change;
deleting them earlier inside an oscillatory expression is not allowed.

\paragraph{Universal short tests.}
At every positive or angular state $[a,t]$ retain all prepared
microsegment tests with fine endpoint $a<b\le t$ and $b-E\ge B$.
Their anchors
are $(b,b-E)$; their intervals have length at most $\rho_0N$;
their $\theta$ length is at most $\rho_0N$ with the prescribed
margins, and $Y=0$. This includes every segment of $J_{q,n}$:
$[c,b]\subset[q+E,n]$ implies $c\ge a$ and $b\le t$.
It also implies $b-E\ge q\ge B$. The compressed two-test graph
starts at $z+E\ge B+E$, so no smaller compressed label is needed.
Since $\rho_0N\ll D_*$, they never activate before termination.
For $b\le a$, their labels have been reached because
$b-E\le a-E\le z$; removal is allowed after diagonalization.
At a positive restart the universal family is restored with its new
endpoint range. No required projection uses a discarded segment
ending at or before the current left endpoint.

\begin{lemma}[Reset completion]\label{cat:reset-completion}
The short-owner completion is closed under every forced restart of
that owner. It introduces polynomially many tests and no length
exceeding $X_p^*$. All compressed auxiliary anchors are reached at $p$.
\end{lemma}
\begin{proof}
Activation gives $X\ge(t-a)/2$ and $X\le u-p\le t-p$.
Hence $p\le(a+t)/2$, $p-a\le X\le X_p^*$, and
$r\le p-X\le a$. The completed range contains the current start.
A new two-test split has endpoints $b\le p$ and lengths at most
$p-a\le X_p^*$. The same applies to a crossing at $z_{\rm run}+E$.
Every $(b,b-E)$ anchor is reached at $(p,q)$ for $q\ge p-E$.
For each prepared chart, the starts, heights, and endpoints range
over polynomial-size finite sets. Any atlas enlargement is included
in the separately reserved preparation error.
\end{proof}

\subsubsection{Height barriers and containment}

\begin{lemma}[Short barriers]\label{cat:short-barrier}
An ordinary short pivot $p$ reaches a height $q=d_z^x(p)$ with
$q\le r_l$ for every static $l>p$. Every admissible short angular
run has the invariant
\begin{equation}\label{cat:H-barrier}
 z\le r_l\qquad\hbox{for every static }l>a.
\end{equation}
It is preserved by advancing to $d_z^x(i)$, $i\ge a$.
\end{lemma}
\begin{proof}
Use Lemma~\ref{gen-static-barrier}. An ordinary positive prefix
completes its graph to $p$ before creating an admissible angular
state. Its output therefore has the asserted barrier. For $l>i$,
right comparison gives $d_z^x(i)\le d_z(i)\le r_l$.
For a short owner in a static parent, $z_0\le e_U(r)$ also gives
$d_{z_0}(p)\le e_U(p)$. If $r+B\le U$, compare the two lower
floors; otherwise use $d_{d_U(r)}(p)=d_U(p)$. Thus its ordinary
parallel height satisfies both caps. At a later forced graph,
$\max(z_{\rm run},p-E)\le d_{z_{\rm run}}(p)$ and the invariant
gives the same static barrier. In a dynamic run the current path
gives the other cap in \eqref{cat:dynamic-path}.
Coarsening occurs only at a positive entry; the next ordinary graph
establishes the barrier anew.
\end{proof}

\begin{lemma}[Reached owners]\label{cat:reached}
In either a static or dynamic angular run, all macroscopic tests of
a reached owner become scalar after the prescribed refinement and
diagonal operation. This includes auxiliary anchors $b<p$.
\end{lemma}
\begin{proof}
Before the static transition the height is
$\min(a+B,U,\min_{l>a}r_l)$. If $p\le a$ and $H_U(p)\le U$,
then $H_U(p)$ is at most each term in this minimum, using
$p+B\le a+B$ and $\rho_p^+\le\min_{l>a}r_l$.
If $H_U(p)>U$, all future static heights exceed $U$, so the physical
transition is available. The resulting height $d_U(a)$ is at least
$d_U(p)=e_U(p)\ge H_U(p)$. The actual horizontal anchor is at most
$p$. Compressed anchors are covered by $b-E\le a-E\le z$.
In a dynamic run use the monotonicity of $H_x$.
Removal takes place only in the resulting positive diagonal expression.
\end{proof}

\begin{lemma}[Positive-child containment]\label{cat:containment}
The lists are inherited under the following transitions:
\begin{enumerate}
\item a dynamic child beginning at $r$, with incoming height at most
$H_x(r)$ and ceiling at most $x$;
\item a static-to-short child with incoming height at most $e_U(r)$
at its left endpoint, including heights between $U$ and $d_U(r)$
when the latter is defined;
\item a partial child $[j,p]$ with height $W=\min(j+B,r_p)$,
where $W\le r_p<U$;
\item genuine coarsening $z_0\to Q$ in \eqref{odd-coarse}.
\end{enumerate}
In the last case every required vertical anchor is at most $Q$.
\end{lemma}
\begin{proof}
In the first case \eqref{gen-descendant-height} bounds every child
path by its parent's. Owner windows and angular allowances only
shrink. In the second case right comparison bounds later minimizing
heights by $d_U(b)$ wherever $U$ is feasible; otherwise the upper
strip boundary $b+B=e_U(b)$ gives the bound immediately.
The short barrier supplies the additional
$\rho_b^+$ bound at ordinary pivots and throughout admissible
angular runs. Thus all parallel heights obey the parent cap.
The compressed auxiliary labels are independent of the incoming floor.

For a partial child, $W\le\min(j+B,r_p)$ and $W\le U$ imply
$W\le e_U(j)$. Right comparison at $p$ gives $d_W(b)\le r_p$ on
$[j,p]$. Its long upper parameter is $p-B\le p-E\le r_p$.
If it is short, restricting any upper ceiling can only decrease the
least minimizer. Thus its actual minimizing labels remain at most
$r_p$, even if upward mesh rounding puts its formal ceiling slightly
above $r_p$. All its labels are reached
by the partial chain before completing the positive child.

At genuine coarsening, \eqref{gen-coarsening-flat} makes every
constrained minimum equal to $Q$ on the descendant window. Its
parallel labels are at most $Q$. Compressed and micro anchors have
$b-E\le t-E\le Q$, and all horizontal anchors are at most $t$.
Transport through horizontal $t$-cells therefore preserves their
spatial labels. Actual transport of the pooled law and its aperture
remains the analytic input of Lemma~\ref{gen-coarsening-account}.
\end{proof}

\paragraph{Conditions for an ordinary prefix.}
The angular expression immediately after an inverse formula is not
yet an admissible angular state. The ordinary prefix graph must move
all the way to its chosen $p_0$, including its close configurations,
and refine to $d_z(p_0)$ or $d_z^x(p_0)$. Only its output enters the
angular loop. A reduction returning an earlier close angular state
would need a separate proof of \eqref{cat:H-barrier} there.
No such earlier output is used in this catalogue.

\subsubsection{Ordinary transitions}

A short positive entry has
\begin{equation}\label{odd-slice}
 \max(B,a-E,t-B)\le z\le a+B.
\end{equation}
Coarsening precedes the choice of its ordinary pivot.

\begin{lemma}[The ordinary pivot]\label{odd-ordinary}
At a static long positive state $[c,t]$, let $p$ be the ordinary
$D$-pivot and $q=d_{c+B}(p)$. The list contains the following tests.
\begin{enumerate}
\item For a suffix, the projection to $n\in[p,t]$ at
$s'=\max(q,n+c-q)$. Its heights and the labels of a positive
child at upper endpoint $p$ are at most $q$ after the prescribed
child coarsening, except for this explicitly displayed projection
height $s'$.
\item For a prefix, the full first-neighbor tests at the true
$(p,Q)$-labels, $Q=\min(q,U)$, and all annuli $c\le j\le p$,
with tolerance
\begin{equation}\label{odd-graphheight}
 s_j=\min(Q,t+j-Q).
\end{equation}
Their lengths satisfy \eqref{cat:true-parallel-anchor}. The auxiliary
kernel tests use only true source parents and compressed fine labels.
\item A short ordinary prefix has the reset-completed central
tests of its owner, and completes the move to its actual minimizing
height before the angular iteration starts.
\end{enumerate}
The parallel tests above never require a source cell at tolerance
depth $s_j$ outside the strip.
\end{lemma}
\begin{proof}
Ordinary priority gives $C_p\le c$, $U_p\ge t$, and
$C_l\ge p$ for $p<l<t$. Hence $r_l\ge p+B$ there. For $l\ge t$,
$r_l\ge l-E\ge U$. Right comparison proves
$e_U(p)\le\rho_p^+$. For the suffix, $s'\le p+B$ follows from
$q\ge p-E\ge p-B$ and $n+c<2p$. If $q\le U$, then
$s'\le U$ since $q\ge c+B$; if $q>U$, then $s'=q=e_U(p)$.
The angular lengths are bounded by $t-p$ and
$\min(q-c,t-q)\le(t-c)/2$. Since $p$ is on the right,
$t-p\le p-c\le p-C_p$. Thus the added horizontal cap does not
exclude the projection.

For a prefix, $X=p-j\le p-c\le p-C_p$ and
$X\le(t-c)/2\le t-p$. If $q\le U$, then
$Y\le\min(q-j,t-q)$. If $q>U$, then $Q=U$ and
$s_j=\min(U,j+B)$, so $s_j-j\le B$ and the new test has $Y=0$
on every annulus. Old normal factors are treated separately by
Lemma~\ref{sch:normal-factors}. In the full long range $p\le U$,
so $Q\in I(p)$; the transition range is treated below.

At a positive child of upper label $p$, its incoming floor is at
most $c+B\le q$, after coarsening. Right comparison against
$q=d_{c+B}(p)$ bounds every full minimizing height on the child
window by $q$; an upper cutoff can only decrease it. This also
handles a rounded ceiling slightly above $q$. The constant-height
witness applies when coarsening is genuine. Hence its actual labels,
including its compressed auxiliary
and micro labels, are contained in the coarse product used by the
suffix argument. The short statement follows from
Lemma~\ref{cat:reset-completion} and the hypotheses for an ordinary prefix.
\end{proof}

\subsubsection{Static angular runs}

The upper label $t$ stays fixed during an angular run. In a run
generated by a long positive state keep the static profile, also after
its physical transition. Before that transition use
\begin{equation}\label{odd-floor}
 z(a)=\min\bigl(a+B,U,\min_{l>a,\ l\in\cN}r_l\bigr),
 \qquad U=t-B.
\end{equation}
If $z(a)=U$, pass to the central integral at height $d_U(a)$.
Thereafter the path is the static $d_U(a)$, not a capped dynamic
minimum. More generally an entry already at $d_U(a_0)>U$ uses that
same path. Leastness gives
\begin{equation}\label{odd-free}
 d_{d_U(a_0)}(a)=d_U(a),\qquad
 A(a,d_U(a))\le A(a,d_U(a_0))\quad(a\ge a_0).
\end{equation}
It is only at the next short positive entry that the ceiling may
be changed to the one in \eqref{gen-absolute-ceiling}.

For a surviving static owner $b$, retain the provisional lengths
\[
 X_b\le\min(L_b,t-b,b-C_b),\qquad
 Y_b=\min(L_b,t-r_b)\quad(b\in\cN),
\]
using $Y_b$ only when it is greater than $B$. The latter may be a
virtual scheduling mark even if no actual test attains the bound.
All actual normal lengths obey it. In a short or dynamic owner take
the maximum of its retained actual $X$ lengths, bounded by
\eqref{cat:short-owner-budget}. Microsegment tests are not active.
An owner is active when one of these lengths is at least
$(t-a)/2$, with the fixed strict margins in the analytic estimates.

\begin{lemma}[Trigger windows]\label{odd-triggers}
Every active static representative satisfies
\begin{equation}\label{odd-triggerwindow}
 a<p<t,\qquad C_p\le a,\qquad
 \min(t,U_p)-C_p\ge t-a.
\end{equation}
Every active short owner satisfies the hypotheses of
Lemma~\ref{gen-forced-early}; in particular its pivot is at most
$(a+t)/2$. In the full angular run, if $z<U$ and $t-a\le2B$,
there is an active static normal representative.
\end{lemma}
\begin{proof}
The static window inequalities follow from $L_p\ge(t-a)/2$.
For a short owner, $X\le\min(p-r,u-p)$ implies
$u-r\ge t-a$, $r\le a$, and $p\le u-(t-a)/2\le(a+t)/2$.
For the last assertion, \eqref{odd-floor} gives $l>a$ with $r_l<U$.
It has $l<t$, $C_l+B\le r_l<t-B$, and hence
$C_l<t-2B\le a$. If $U_l\le t$, use $U_l-C_l>2B$;
if $U_l>t$, use $t-C_l>2B$. In either case $L_l>B$ and
$t-r_l>B$. Thus its provisional $Y_l>B\ge(t-a)/2$ is active.
\end{proof}

\begin{lemma}[Short marks in a full run]\label{sch:short-overtake}
A short owner cannot activate while $t-a>2B$. When it first
activates in an unresolved full run, all additional full parallel
tests demanded by its forced graph have $Y=0$. Thus short-owner
completion introduces no new normally active family.
\end{lemma}
\begin{proof}
The owner bound gives $X\le B$. Activation therefore requires
$a\ge t-2B$. In every forced annulus $j\ge a$ the physical height
$Q\le U=t-B$ satisfies $Q-j\le B$ and $t+j\ge2U\ge2Q$.
Consequently $s_j=Q$ and the declared length is $Y=0$.
If unresolved static normal marks remain, choose the earliest active
owner among all types. The last part of Lemma~\ref{odd-triggers}
provides a static active $l$ with $r_l<U$. The selected short pivot
is at most $l$, so right comparison gives its full graph height
$q\le r_l<U$. At equality use the static representative first.
In particular $p-E\le Q$ and the true source grid is feasible.
If no such mark remains, the transition to the central run is
already available.
\end{proof}

\begin{lemma}[Normal factors at a left pivot]\label{sch:normal-factors}
Take the earliest active owner on the left, and let $q=d_z(p)$
be its full static graph height. Put $Q=\min(q,U)$. Every retained
factor whose normal length exceeds $t-Q$ has actual anchor $(b,s')$
with
\begin{equation}\label{sch:chirp-anchor}
 b\le p,\qquad s'<Q.
\end{equation}
It is therefore scalar on the true $(p,Q)$-cells before it is put
into the normal oscillatory multiplier. Every other unreached factor has
normal length at most $t-Q$. If $q>U$, every surviving ordinary
factor after this diagonal step has $Y=0$.
\end{lemma}
\begin{proof}
All nonstatic and micro tests have $Y=0$, including the completion
in Lemma~\ref{sch:short-overtake}. A positive normal length belongs
to a static owner and obeys both $Y\le t-s'$ and $Y\le t-r_b$.
The current floor is at most every future static $r_l$, so right
comparison gives $q\le r_l$ for $l\ge p$ (with the selected static
case interpreted by its ordinary minimizing row). If $Y>t-Q$,
then $s'<Q$ and $r_b<Q\le q$, which forces $b\le p$.
This proves the actual-label assertion, stronger than $s'\le q$.
When $q>U$, every $Y>0$ is greater than $B=t-U=t-Q$ by the test
convention. All such factors have just become scalar and can be
removed after the degree estimate and diagonal operation. The
remaining factors have $Y=0$ before the refinement from $U$ to $q$.
\end{proof}

The normal length bound in \eqref{odd-vertlist} is also preserved
when a forced full graph is added to the static list. If its new
test has $Y>0$, then $t-a>2B$; the last layer has $Y=0$ by the
calculation in Lemma~\ref{sch:short-overtake}. At an active static
$p$, the trigger window implies $p\in\cN$. Also $C_p\le a$ and
every static $r_l$ with $a<l<p$ is at least
$C_p+B$, by priority. The later heights are at least $r_p$.
Consequently \eqref{odd-floor} gives $C_p+B\le z\le r_p$, and
leastness gives $q=d_z(p)=r_p$. A positive new $Y$ also forces
$q\le U$, because $Q=U$ would give $s_j-j\le B$. Thus
$Y\le t-q=t-r_p=t-d_{C_p+B}(p)$, with actual anchor $(p,q)$.
The ordinary graph uses $c_p=c$ and the identical argument with
$q=d_{c+B}(p)$. Short-owner overtaking adds only $Y=0$ tests.

\subsubsection{The right partial step and its chain}

Suppose no active owner lies on the left. Then every active owner
is static and normally active. Choose $p$ with largest provisional
$Y_p$, put $r=r_p$, and let $X_*$ be the largest retained horizontal
length of all types. The static argument gives
\[
 X_*<(t-a)/2,\quad Y_*\le t-r,\quad
 C_p+B\le z\le r<U,\quad r\le(a+t)/2.
\]
For
\begin{equation}\label{sch:partial-range}
 a\le j\le\min(2p-t,t-2X_*),\qquad
 W=\min(j+B,r),\qquad H_0=\min(U,t+j-r),
\end{equation}
one has
\begin{equation}\label{sch:partial-heights}
 z\le W\le r\le H_0\le p+B,\qquad H_0=U+W-r.
\end{equation}
Indeed $2r\le t+a\le t+j$, $t+j\le2p$, and $r\ge p-E\ge p-B$.
If $p-j>2B$, then $W=j+B$; otherwise $W$ is a feasible short
incoming height. The positive child $[j,p]$ is selected only after
the chain and the positive diagonal comparison, and has a contained
list by Lemma~\ref{cat:containment}.

Start with $b_1=p,r_1=r$. Take successive static representatives
$b_{i+1}>b_i$ in $\cN$ while their heights $r_{i+1}=r_{b_{i+1}}$
are below $H_0$. Stop at $b_m$ and set $r_{m+1}=H_0$.

\begin{lemma}[The partial chain]\label{odd-chainlist}
For $i<m$ the projection to $b_{i+1}$ at $(b_i,r_{i+1})$ is
present, and the final projection to $t$ at $(b_m,H_0)$ is present.
They satisfy the additional horizontal bound in \eqref{odd-horlist}.
Moreover
\begin{equation}\label{odd-slicemin}
 \min_{b_i\le n\le b_{i+1}}A(n,r_{i+1})
       =A(b_{i+1},r_{i+1})\qquad(i<m).
\end{equation}
Every later static normal factor has length at most $t-r_{i+1}$.
All added short and micro factors have $Y=0$.
\end{lemma}
\begin{proof}
Put $l=b_{i+1}$. Since $C_l+B\le r_l<H_0\le p+B$, one has
$C_l<p$. Thus $l$ has higher priority than $p$ and every representative
between $b_i$ and $l$; in particular $C_l\le C_p$, $U_l\ge U_p$.
The representatives of all blocks meeting $[b_i,l]$ lie in that
interval, so $D(n)\ge D(l)$. The nonincreasing floor excess gives
the same comparison for $D_{C_l+B}$. The slice $r_l$ is feasible
throughout: $r_l\ge l-E\ge n-E$ and $r_l\le H_0\le p+B\le n+B$.
Therefore $A(n,r_l)\ge D_{C_l+B}(n)\ge A(l,r_l)$, proving
\eqref{odd-slicemin}.

All visited owners have $L_{b_i}\ge L_p\ge(t-a)/2$ and
$C_{b_i}\le C_p\le a$. The horizontal projection lengths are at
most $t-p<(t-a)/2\le b_i-C_{b_i}$. Intermediate projections have
$b_{i+1}-r_{i+1}\le E\le B$, so $Y=0$. If the final normal length is positive, then $H_0<U$ and
that length is $t-H_0=r-j\le(t-a)/2$, also at most $t-r_m$.
The heights are at most $H_0\le U$, at most $p+B$, and below the
next static height. Thus both the spatial and angular list bounds
hold. Static height order proves the final bandwidth assertion.
\end{proof}

Write $A_i^-=A(b_i,r_i)$, $A_i^+=A(b_i,r_{i+1})$. Let $M_f$ denote
the final projection denominator supplied by Lemma~\ref{odd-projection}.
Every reference rectangle in that denominator is feasible and has
height at least $H_0\ge C_p+B$; hence
$M_f\ge\min_{p\le n\le t}D_{C_p+B}(n)$.
The analytic partial estimate must give the same account as the
original chain, namely
\begin{equation}\label{sch:chain-account}
 A_1^- -M_f+\sum_i(A_i^- -A_i^+)
 \le c_{D_{C_p+B}}(p,t).
\end{equation}
The last inequality is now rigorous: every $r_i$ minimizes its row
over all allowed heights above it, since this chain uses the full
static envelope. Thus $A_i^-\le A_i^+$. There is no dynamic-ceiling
slice or upward-minimum assertion in this argument.

For the new account the normal residual in the partial estimate is
compatible with this input. Put $L=H_0-r$. Since $L\le2(p-r)$
and every $b_i\ge p$, the total vertical increment obeys
\[
 \sum_i\Delta C_i\ge L/2+(h-1)\min(L,p-r)\ge hL/2.
\]
Thus $hL-2\sum_i\Delta M_i\le2\sum_i(A_i^- -A_i^+)$; the extra
term $-(h-1)(B-|j-W|)$ is nonpositive. This verifies the numerical
conversion required in \eqref{sch:chain-account}, without changing
the analytic mixed-norm statement of the partial step.

\subsubsection{The angular loop and positive restarts}

At a static left activation choose the earliest active owner, including
short owners. Use the full graph before physical resolution and the
central graph afterwards. At a dynamic short activation use the
earliest active owner and the central graph. The physical graph first
uses the actual height required by its estimate; only after its
diagonal comparison is the normal height raised to the minimizing
path. Retain a column test until the corresponding reverse degree
has been bounded. Lemmas~\ref{cat:reached} and
\ref{sch:normal-factors} then justify removal.

In the static central part the new graph charge is at most
$\tfrac43 k_{D_z}$, while the static account pays $k_D$.
The additional third is paid by the contraction argument in
Lemma~\ref{gen-forced-early}, using $X\le p-C_p$.
A short owner which activates in that same static run uses its
original $F_y$-priority; Lemma~\ref{gen-forced-early} applies with
current raw profile $D$. It pays its entire forced charge if needed.
No priority is assigned to the smaller endpoint of a two-test split.

If only right normal owners are active, use
\eqref{sch:partial-range}. The shallow close contribution advances
to
\[
 a'=\min(2p-t,t-2X_*,a+\lceil\theta_1N\rceil)>a.
\]
Its far contributions return to the positive children $[j,p]$ of
\eqref{sch:partial-range}. Each such return starts a new positive
step, with the old static coarsening rule if it is short. It does
not retain the old angular run's dynamic ceiling. The actual chain
and all normal refinements precede this positive restart.

If no owner is active before physical resolution, set
$L=\max(B,X_*,Y_*)$ and restrict full stationary phase to annuli
$j\le t-2L$ with its strict buffers. A bounded short advance supplies
the close term. In particular a full positive return at $j$ has
$j+B\le U$. This verifies its incoming-height condition in
Lemma~\ref{cat:containment}. If $z<U$ and $t-a\le2B$, the virtual
normal marks prevent this rule from being applied prematurely.

After physical resolution, or in a dynamic short run, the nonactive
central rule uses only annuli
$j\le\min(t-2X_*,z+E)$ with strict buffers. At the compressed
boundary the near graph and its complementary one-variable
stationary construction are used; no definite full angular Hessian
is asserted there. The needed analytic outputs have incoming heights
at most the current minimizing path at their new left endpoints.
This condition is explicit: a new positive state of height $j+B$
may not be produced by this rule unless it satisfies that bound.

Test for termination before selecting a new pivot or coarsening a
positive state. At a continuing state take only its contained list and apply
\eqref{odd-coarse}. An ordinary prefix is then completed before
returning to the angular loop. An ordinary suffix or a lower frequency
band creates another positive state. Decreasing an upper label shrinks
the static allowances and $e_U$; in a dynamic run it decreases the
absolute ceiling. Coarsening decreases the incoming floor. At the left depth $i$
of a nonterminal dynamic child the old minimizing path is at most
$x$ because $i\le t-100D_*<x+E$. The new ceiling is at most $x$ whenever
its incoming height obeys \eqref{cat:owner-inheritance}.

\begin{prop}[Catalogue closure]\label{sch:closure}
Assume the analytic reductions have the following footprints:
\begin{enumerate}
\item an ordinary prefix completes the move to its selected pivot
before giving an admissible angular state;
\item full first-neighbor tests use the true anchor
\eqref{cat:true-parallel-anchor}; auxiliary compressed tests have
endpoints at most their owner and its permitted angular lengths;
\item the central graph uses the completed tests of
Lemma~\ref{cg:owner}, with compressed anchors $(b,b-E)$ and central
parallel anchor $(p,\max(z,p-E))$;
\item partial right returns have precisely
\eqref{sch:partial-range}--\eqref{sch:partial-heights}; nonactive
returns have the incoming-height bounds stated above;
\item the micro selectors defining each $J_{q,n}$ use only
$[c,b]\subset[q+E,n]$ and the universal short family;
\item positive coarsening transports the pooled law, margins, and
endpoint norms with the bound of Lemma~\ref{gen-coarsening-account}.
\end{enumerate}
Then every test used by the schedule is in its incoming list. All
removals are made at reached actual anchors after diagonalization.
The schedule satisfies the owner, ceiling, activation, and height
conditions of Proposition~\ref{gen-ledger-budget}. In particular,
no spontaneously active short mark creates a right-normal branch or
a new normally active family.
\end{prop}
\begin{proof}
Ordinary transitions are covered by Lemma~\ref{odd-ordinary}.
Every reset is covered by Lemma~\ref{cat:reset-completion}; its
added lengths are no greater than the original owner allowance, so
iterating the completion introduces no new kind of activation.
Lemma~\ref{cat:short-barrier} bounds all central parallel heights by
the static barrier as well as the current minimizing path. Thus the
height caps do not exclude an actual demanded central graph.

Before the transition, short overtaking is exactly
Lemma~\ref{sch:short-overtake}; its new full parallel tests have
$Y=0$. At a full left graph, Lemma~\ref{sch:normal-factors} puts
every old high-normal-bandwidth factor at an actually reached
$(p,Q)$ label. This is the required scalar property for the normal
oscillatory multiplier,
and it also clears every $Y>0$ factor before a jump with $q>U$.
Static normal test completion was checked immediately after that lemma.
The right branch is entirely static, and Lemma~\ref{odd-chainlist}
provides every link and every spatial comparison. The new positive
list is contained before its weights are completed.

Universal short factors with endpoint at most the current left
depth have already been reached. Required projection factors have
larger endpoints and remain present, including after a partial
restart. At genuine coarsening their vertical labels are at most
$Q$, so no fine short-projection cutoff violates the spatial transport.
The remaining positive transitions and shrinking ceilings follow
Lemma~\ref{cat:containment}. All actual angular runs begin after
the hypotheses for an ordinary prefix, so their static barrier has an
established initial value. Finally \eqref{odd-triggerwindow} and
\eqref{cat:short-owner-budget} are the two trigger conditions used
by the numerical account.
\end{proof}

\begin{corollary}\label{odd-horizontalpay}
For a branch using the static profile, the sum of the ordinary
prefix, suffix, and partial-chain raw charges is at most
$2D(a_f)-V_D^{1,1}([a_*,N])+O_h(K)$, before the additional central
forced charges are added. Those additional charges have the bound
in Lemma~\ref{gen-forced-early}.
\end{corollary}
\begin{proof}
Apply Lemma~\ref{gen-replacement} with the trigger windows proved
above and \eqref{sch:chain-account}. The proof is the fixed-profile
replacement argument, not a change of priority at a short mark.
\end{proof}

The distinction between prepared tests and steps taken on a single
branch will matter when we sum the losses. A test can be prepared
at many potential starting depths and used only once.
Sections~\ref{sfix:section} and~\ref{pay:section} count these
uses after the analytic reductions have been proved.

\section{Oscillatory integrals and the two graph estimates}\label{angular-graphs}

Expanding two squared Fourier transforms introduces two
displacements and two independent angles. For fixed angles, regard
a pair of fine cells as a vertex and join two vertices when their
displacements satisfy the stationary equations. A degree estimate
then turns the integral into a sum of integrals on finer cells.
The mechanism depends on which normal angles are still present.
In the full integral their oscillation cancels an excess in the
degree. In the central integral the projection bound of
Section~\ref{projections} takes its place.

\subsection{From distance coincidences to angular integrals}\label{odd-angular}

The recursion alternates between a positive coincidence count and
an angular integral. Each change of representation is made before
taking the supremum over endpoint weights. In particular an
inequality proved by completing a positive measure does not assert
monotonicity for the square of a Fourier transform.

\subsubsection{The quantities in the recursion}\label{os:states}

Except at the initial step, fix a single regular probability
\(\alpha\). In a cell \(C\) we use arbitrary Borel weights \(f\)
of \(L^2(\alpha_C)\)-norm at most one, independent of the integration
parameters. Fix a subpower number \(K_0\) sufficiently large
relative to the geometric bounds of the chart, its extension
widths and the constants in the implicit function theorem below.
For definiteness one may use a slowly growing subpower bound
\(M_0\) for all these quantities and their requisite fixed powers,
and then take \(K_0=M_0^{100}\).
Only fixed powers are needed. On a pair of cells at \((a,z)\)
in an ordinary positive state require the distance of their
\(X\)-centers to be in
\[
       [K_0/M_0,\,8K_0]\,2^{-a}.
\]
For isotropic states use the full centers. In short states we
require the \(V\)-centers to be at distance at most \(M_0 2^{E-a}\).
The constants in these allowances may be increased by fixed
factors on passing to the next level. In a long state actual
pair directions must belong to the enlarged belt.
All angular and spatial conditions are imposed at the current
level on both endpoints, using the lists of
Section~\ref{sec:schedule}. The cutoff charts, as well as their
reflections when used, have successively larger domains within
the chart extension. One may always subdivide a chart by subpower
factors before fixing these domains.

For \(D=x-y\) write \(\Phi(D)\) for the critical value of
\(\Ga(\theta)\cdot D\) on the positive branch near the maximum of
\(\xi(\theta)\cdot D_X\). We use it only when its critical angle
lies on the chosen chart and
\[
             2^{-E}|D_V|\le 2M_0 2^{-a}.
\]
In this range the function is a small perturbation, relative
to \(|D_X|\), of the support phase in \(T\). Its positive
critical point \(\Theta(D)\) is unique in the enlarged patch,
with negative definite Hessian comparable to \(2^{-a}\) up
to subpower factors. Indeed the unperturbed angular derivative
controls the distance to the two critical points by the lower
curvature bound; in their neighborhoods use the definite
Hessian and the implicit function theorem. We always keep the
appropriate branch, reflecting the chart for the negative one.
This convention includes neighborhoods of pairs contributing on
the edge of a cutoff. We take \(M_0\) large before fixing \(K_0\),
so that the whole enlarged cell product about any such pair is
covered by this construction. For normalized variables
\[
                    (2^a D_X,\,2^{a-E}D_V)
\]
the derivatives of \(\Theta\) and \(2^a\Phi\) of every fixed
order are subpower, and \(\nabla_D\Phi=\Ga(\Theta)\).
Use the corresponding statement for \(\rho(D)\) in the full
case, restricting to separated directions.

For a finite positive measure \(\lambda\) on the real line put
\[
 \mathcal B_t(\lambda)
   =\sum_{m\in\mathbb Z}\lambda([2^{-t}m,2^{-t}(m+1)))^2 .
\]
Take the product of the two conditional probabilities with
nonnegative endpoint weights, restricted to the passing pairs.
Use the image \(\lambda\) by \(\rho(D)\) in a long state
(\(t-a>2B,\ z=a+B\)), or by \(\Phi(D)\) in a short state
(\(z\in I(a),\ t-z\le B\)).

Define
\begin{align}
 G(a,z;t)&=2(t-a)+(h-1)\min(2(z-a)_+,t-a),\nonumber\\
 \nu(a,z;t)&=G(a,z;t)-h(t-a), \label{os:nu}\\
 \PP(a,z;t)&=2^{P(a,z;t)}\sup\mathcal B_t(\lambda),
 \qquad
 P(a,z;t)=
 \begin{cases}t-a&\text{long},\\\nu(a,z;t)&\text{short}.
 \end{cases}                                             \label{odd-positive}
\end{align}
Suprema are over the cells and normalized weights. We distinguish
the incoming quantity, with a possible coarsening pending, from
the quantity after coarsening. Both use the list determined by
the latter. The additional positive quantity at the compressed
boundary will be defined in Section~\ref{pool:section}.
In the isotropic case only the long version is needed.

For two positive measures, the mass of pairs in any strip
\(|r-r'-u|\le L2^{-t}\), \(L\ge1\), is at most
\[
       C L \mathcal B_t(\lambda)^{1/2}
                          \mathcal B_t(\lambda')^{1/2}.
\]
This follows by Cauchy--Schwarz at each bin offset and holds
also with the kernel \((1+2^t|r-r'-u|/L)^{-2}\), by summation
on annuli. We shall use the same observation for reflected or
shifted measures.

For the angular expression put \(t-\sigma N\le v\le t\)
and let \(u=\eta(\theta,w)\) in the full angular integral,
\(u=\Gamma(\theta)\) in the central one. For an occupied
\((a,z)\)-cell \(C\) let
\[
  Z_C(s)=\int\left|\int e^{i2^v s u\cdot x} b_x(u) f(x)
                         \dd\alpha_C(x)\right|^2\dd\Omega(u).
\]

Here \(b_x\) is an admissible product for the retained tests.
Use Lebesgue measure in the angular variables with squared
smooth cutoffs equal to one on the current chart and supported
in the next, including the belt in the full case. The belt
cutoff has derivative scale \(2^B R^{-\eta}\), up to subpower
factors. Other fixed angular cutoffs have subpower derivative
bounds. Let \(\phi\ge0\) be smooth, supported in \((1/4,4)\),
and at least one on \([1/2,2]\). Define
\begin{align}
 \HH(a,z;t)&=2^{\mathcal L(a,z;t)}
      \sup\int\phi(s) Z_C(s) Z_{C'}(s)\dd s,\label{odd-energy}\\
 \mathcal L(a,z;t)&=
 \begin{cases}
 dt-2C(a,z)+B&\text{full},\\
 G(a,z;t)&\text{central},\\
 d(t-a)&\text{isotropic}.
 \end{cases}                                             \label{odd-normalization}
\end{align}
We use \(\mathcal L\) here simply for a real exponent.
The supremum includes cells, admissible products and weights.
The actual \(v\) stays fixed during an angular run.
We can bound this supremum by the one with identical factors by
Cauchy--Schwarz, and conversely. There is no separation hypothesis
on the two cells in \eqref{odd-energy}. In particular, the
differences in its expansion are within each cell separately.

All recursion bounds use the multiplier
\begin{equation}\label{odd-mult}
  2^{2A(a,z)-2A(a',z')+\text{charge}}
\end{equation}
times the indicated errors. A negligible error means
\(O_T(R^{-T})\) for any prescribed \(T\) after fixing the small
parameters. The number of spatial labels at one step is at most
\(R^{O_d(1)}\). We choose all truncation orders accordingly.

Trivially \(\PP\le2^{t-a}\) and
\(\HH\le R^{O_d(\eta)+o(1)}2^{d(t-a)}\).
For the latter bound on the full belt use its volume twice and
\(da-2C(a,z)\le(2h-1)B\).

\subsubsection{A finite inverse with a parameter}\label{odd-sp}

We record the inverse needed to return from a positive estimate
to a full angular integral. In the central case several different
displacements can have the same critical angle. The coefficients
below will be smooth functions of the displacement itself.

Let \(\Psi_\zeta(u)\) be a smooth family of phases on an
\(m\)-dimensional angular chart, with a definite critical point
\(u_\zeta\). Work on a single branch with a fixed extension, with
subpower bounds for the derivatives in both variables and for the
inverse Hessian. Assume outside a neighborhood of the critical
point there is a subpower lower bound for the gradient, and inside
it the Hessian is definite with the same quantitative bounds.
The radii and margins of these neighborhoods may have subpower
reciprocals. In the integral
\[
       \mathcal J_\Lambda b
         =\int e^{i\Lambda\Psi_\zeta(u)}b(u)\dd u
\]
all amplitudes are compactly supported within the chart.
If a branch lies outside the amplitude support we extend by zero
near that point. We use \(1\le F\le R^{O(1)}\), with
\(\|\partial^j b\|_\infty\le R^{o(1)}F^j\).
The expansion and its inverse, up to errors
\(O(R^{o(1)}\Lambda^{-J}F^{2J+m+2})\), are

\begin{align}
 \Lambda^{m/2}\mathcal J_\Lambda b
  &=e^{i\Lambda\Psi_\zeta(u_\zeta)}
         \sum_{i<J}\Lambda^{-i}(L_i^\zeta b)(u_\zeta)
                            +\text{error}, \label{odd-spformula}\\
 e^{i\Lambda\Psi_\zeta(u_\zeta)} b(u_\zeta)
  &=\Lambda^{m/2}\sum_{i<J}\Lambda^{-i}
              \mathcal J_\Lambda(C_i^\zeta b)
                            +\text{error}. \label{odd-spinv}
\end{align}
Both sets of operators have order at most \(2i\). For fixed
\(\zeta\) we use constant coefficients in the angular coordinates,
depending smoothly on \(\zeta\) with subpower derivative bounds.

Indeed, translate the critical point to zero and use the square
root of the averaged definite Hessian in Taylor's formula to put
the phase in the form \(\Psi_\zeta(u_\zeta)\pm|y|^2/2\). The
averaged Hessian here is \(2\int_0^1(1-r)\Psi_\zeta''(u_\zeta+
r(u-u_\zeta))\dd r\), with its definite sign factored out.
The inverse function theorem gives the required coordinates on
a subpower neighborhood with all fixed derivative bounds subpower,
also in \(\zeta\). Integrate by parts on the remainder of the
patch. For the local integral take the Fourier transform of the
quadratic exponential and expand \(e^{\mp i|\xi|^2/(2\Lambda)}\)
through degree \(J-1\) in \(\Lambda^{-1}\). If \(\widetilde b\)
includes the Jacobian and cutoff, the normalized remainder is
bounded by a constant times
\[
   \Lambda^{-J}\int|\xi|^{2J}|\widehat{\widetilde b}(\xi)|\dd\xi
       \lesssim R^{o(1)}\Lambda^{-J}F^{2J+m+2}.
\]

This gives the first formula, with \(L_0^\zeta\) the nonzero scalar
\((2\pi)^{m/2}e^{\pm i\pi m/4}|\det\Psi_\zeta''(u_\zeta)|^{-1/2}\).
Each \(L_i^\zeta\) is specified by its coefficients at \(u_\zeta\).
Extend these as constants in \(u\), and define
\[
 C_0^\zeta=(L_0^\zeta)^{-1},\qquad
 C_i^\zeta=-(L_0^\zeta)^{-1}\sum_{k=1}^i L_k^\zeta C_{i-k}^\zeta .
\]
Apply the first formula to \(F^{-2i}C_i^\zeta b\) with \(J-i\)
terms and multiply by \(\Lambda^{-i}F^{2i}\). All positive
orders below \(J\) cancel. This proves \eqref{odd-spinv} with
the asserted error, without differentiating a family of
coefficients along changing displacements.

In the applications \(F^2/\Lambda\le R^{-c}\) for fixed \(c>0\).
Normalize each derivative of a product factor by its own scale.
The at most \(2i\) derivative factors are paid for by
\(\Lambda^{-i}\). Thus increasing \(J\) to force arbitrarily small
errors costs no fixed positive power in the retained terms.
For two branches we use the direct formula separately on each.
In the inverse we work on one branch by restricting the angular
support, which is possible for the separated products above and
for the original cross directions.

\paragraph{Separating smooth coefficients.}
On a fixed box of \(D\) real variables a smooth coefficient
admitting an extension with \(C^{D+2}\)-norm at most \(M\)
has a Fourier expansion into products of coordinate characters.
On a common larger box after imposing a fixed cutoff the
coefficient at \(k\) is at most
\(C_D M(1+|k|)^{-D-2}\).

Hence even the sum of suprema over auxiliary parameters is
\(O_D(M)\) when the bounds are uniform. We use this in normalized
cell variables or normalized grid indices, leaving all measurable
endpoint weights untouched. The characters on one endpoint are
independent of the angular and radial variables. If the box or
the reciprocal extension margin is subpower, a rescaling and
cutoff introduce at most a subpower factor.

\begin{lemma}[Upper bands]\label{odd-shell}
Consider a nonterminal ordinary positive quantity, with its pair
indicators replaced by smooth passing cutoffs at the next level,
including the chart and the belt when required. Let \(\lambda_0\)
be this positive measure on the line. For \(t-\sigma N\le v\le t\),
up to a negligible error,
\begin{equation}\label{odd-shellbound}
  2^{P(a,z;t)-t}\int_{2^{v-1}\le|\lambda|\le2^{v+1}}
                |\widehat{\lambda_0}(\lambda)|^2\dd\lambda
        \le R^{o(1)}\HH(a,z;t).
\end{equation}
Here the right side is the angular expression with the full
list before its ordinary prefix. The same statement holds for
the entry with two possibly different measures, complex weights,
a smooth angular factor as in Lemma~\ref{geo:patch}, \(a=0\),
\(z=B\), \(v=t=N\), \(P=N\), and the full or isotropic
normalization, provided the nominal lengths are at most \(N/2\).
\end{lemma}
\begin{proof}
For a positive frequency \(2^v s\) take \(\Lambda=2^{v-a}s\)
and use \eqref{odd-spinv} with phase \(2^a u\cdot(x-y)\)
and \(m=d-1\) or \(h\). In the long case the actual directions
of pairs meeting a cutoff lie in the belt.

On any cell product with such a pair,
\(|D_V|\le R^{\eta+o(1)}2^{-a-B}\) throughout. In the short
case we use the \(2^{-E}V\) variables in the displacement phase
and the critical angle defined above. At the entry the directions
belong to the original separated chart. For all three uses one
can insert a smooth spatial cutoff supported on the region where
the relevant critical branch lies in a fixed chart extension, equal
to one whenever the angular amplitude at that critical point can
be nonzero. It has subpower derivative bounds in the normalized
variables: use the inverse widths of the chart extension, not
the reciprocal width of the thin belt. The same observation allows
products whose directions leave the support of the angular cutoff.
The opposite branch cannot meet the same angular patch.

The nominal lengths are at most \((t-a)/2\), including those
of short owners. Thus the derivative scale can be taken as
\[
 F=R^{o(1)}
   \max(1,2^{(t-a)/2}R^{-200\theta_1},2^B R^{-\eta}),
\]
omitting the last term if there is no belt. In its presence
\(2B\le t-a\), even at the entry. Hence \(F^2/\Lambda\le R^{-\eta}\).
Separate the smooth coefficients of \eqref{odd-spinv} in the two
spatial variables. On the short product derivatives are bounded
because \(2^{-z-E}\le2^{-a}\). Use the product rule on the
test cutoffs, keeping the normalized factors, and use
Cauchy--Schwarz in the full angular integral. After squaring,
this gives \(Z_C(s)Z_{C'}(s)\) with admissible endpoint
modulations and possibly differentiated cutoffs, summed with
coefficient bounds of total size \(R^{o(1)}2^{m(v-a)}\).
The negative sign follows by conjugation.

The exponent left after the radial integration is at most
\[
       P(a,z;t)-t+v+m(v-a)\le P(a,z;t)+m(t-a).
\]
In the full case \(z=a+B\) makes this \(d(t-a)\), the full
normalization. In the short case the right side is precisely
\(G(a,z;t)\). This proves the lemma.
\end{proof}

\subsubsection{Normal almost orthogonality}\label{odd-vertical}

At fixed tangential angle and fixed \(s\asymp1\), let
\(\Upsilon(w)=\eta(\theta,w)\). The partial stationary step
also requires \(\Upsilon(w)=\eta(\Theta(w),w)\) with
\[
 |\partial_w^k(\Theta(w)-\Theta(0))|
                 \le R^{3\eta+o(1)}2^{(k-2)B}
                  \quad(k\ge0).
\]
In coordinates \(2^B w\) the perturbation has size
\(O(R^{3\eta+o(1)}2^{-2B})\) with its fixed derivatives.
Thus after subtracting the constant and the linear term
\((0,w)\) the same bounds apply to \(\Upsilon\), by
\eqref{geo:quadratic}.

\begin{lemma}\label{odd-verticallemma}
At horizontal depth \(b\) refine all normal coordinates from
\(z\) to \(Z\), where \(z\le Z\le\min(b+B,t-B)\).
In the \(w\)-integral of one squared transform use a nonnegative
smooth weight supported on the belt of derivative scale at most
\(R^{4\eta+o(1)}2^{t-Z}\). Suppose each factor left in the
integral has this bandwidth, or has spatial anchor \((c,r)\)
with \(c\le b,\ r\le Z\) and derivative scale at most
\begin{equation}\label{os:anchor-slack}
 R^{o(1)}\max\{R^{C_0\eta}2^{t-Z},\, R^{-150\theta_1}2^{t-r}\}.
\end{equation}
Here \(C_0\ge 4\) is an absolute constant, or one depending
only on the dimension. It may also replace 4 for the exterior
weight and the first type of factor.

Up to \(R^{O_d(\eta)+o(1)}\) and a negligible additive error,
the integral is bounded by the sum of its diagonal terms at
depth \(Z\), with each conditional transform squared multiplied
by the square of its relative mass. Remove blocking factors in
anchor order and retain the ones of the first type that are needed
subsequently.
\end{lemma}

\begin{proof}
At the start remove the blocking factors already constant on the
cell, by taking their supremum outside the square. Advance by
steps of size at most \(\lfloor\eta N\rfloor\) up to
\(Z-\lceil (C_0+20)\eta N\rceil\), omitting the procedure if this
is below \(z\). Remove the newly constant blocking factors after
each diagonalization. At a step ending at \(g\), every blocking
factor left at its start has \(r\ge g-\eta N-O(1)\). Thus all
derivatives of the amplitude, including the exterior weight, have
scale at most \(2^{v-g} R^{-10\eta}\), by
\eqref{os:anchor-slack}. There are only \(O_\eta(1)\) steps.

For two nonneighboring \(g\)-cells put \(L=|\Delta V|\gtrsim
2^{-g}\). The phase with its frequency removed is
\(\psi=s\Upsilon\cdot\Delta x\), where \(|\Delta X|\lesssim2^{-b}\).
Its derivative in direction \(\Delta V/L\) has magnitude
\(\gtrsim L\), since the error is bounded by
\(R^{3\eta+o(1)}2^{-B}(2^{-b}+L)=o(L)\). For \(k\ge2\),
\[
 \frac{|\nabla^k\psi|}{L}\lesssim
 R^{3\eta+o(1)}2^{(k-2)B}(1+2^{g-b})
 \lesssim (2^{v-g}R^{-10\eta})^{k-1}.
\]
Indeed \(t-g\ge B+(C_0+20)\eta N\) and
\(2g\le t+b-2(C_0+20)\eta N\). Integration by parts now gains
\(R^{-10\eta}\) per step up to subpower factors. The integral
of all nonneighbor terms is negligible, by the \(L^1\) bound
on the weights. Neighboring terms cost a bounded factor by
\(2|uv|\le |u|^2+|v|^2\). For the final \(O_d(\eta N)\)
bits use Cauchy--Schwarz on all children at once. This incurs
the stated loss only once.
\end{proof}

For an unmoved angle the lemma applies by
\eqref{odd-derivatives} whenever every factor with \(Y>t-Z\)
satisfies the anchor condition and \(Y\le t-r\).
For the moving angle it suffices in addition that
\(X-B\le t-Z\). Indeed a derivative of order \(k\ge1\)
of the inner angle, multiplied by \(D_X\), costs at most
\[
 R^{3\eta+o(1)}
            (1+2^{X-B})2^{(k-1)B}.
\]
The chain rule and \(B\le t-Z\) give
\eqref{os:anchor-slack}, also for the normalized derivatives
of the original cutoffs.

\subsubsection{Leaving the full belt}\label{os:central}

Suppose \(z\ge U=t-B\), \(t-a\le2B\), and all remaining
tests have \(Y=0\). At fixed \(s,\theta,w\) subtract the
phase at the cell center. Its difference from the corresponding
central phase is
\[
     2^v s(\eta(\theta,w)-\Gamma(\theta))\cdot(x-c_C).
\]
By \eqref{geo:quadratic} this is bounded in the rescaled
cell, together with all its fixed spatial derivatives, by
\[
 R^{2\eta+o(1)}(2^{t-2B-a}+2^{t-B-z}).
\]
Expand its exponential in a Fourier series in the normalized
spatial coordinates with a padded smooth cutoff. A fixed number
of derivatives depending only on \(d\) gives
\(R^{O_d(\eta)+o(1)}\) for the sum of suprema of the coefficients
in all other variables. Cauchy--Schwarz with these suprema gives
the central integral with endpoint modulations independent of all
angles and of \(s\). Two belt volumes contribute \(2^{-2hB}\)
up to the same losses. The resulting exponent satisfies
\begin{align}
 dt-2C(a,z)+B-2hB
 &=2(t-a)+2(h-1)(U-\min(a,z))+U-z\nonumber\\
 &\le G(a,z;t). \label{odd-spare}
\end{align}
Here \(U\le z\) and \(2U\le t+a\). For one factor the calculation
uses one half of each exponent. This also applies in a product
where different endpoints need different normal refinements.

It remains permissible to raise \(z\) to any feasible \(z'\)
with \(A(a,z')\le A(a,z)\). Indeed the central exponent is
nondecreasing in \(z\); apply Jensen with the relative masses
to the transform, retaining the weights. The weighted sum of
the squares of the child \(L^2\) norms equals the corresponding
parent square. Thus the unnormalized integral cannot increase
under this majorization by the child supremum. Only after this
step remove the factors constant at the new depth. The account
\eqref{odd-mult} allows the resulting factor one.

\subsection{The graph with all normal variables}\label{fg:section}

We keep all normal coordinates at the same spatial resolution.
Counting at that resolution and retaining normal oscillation are both
essential: replacing either by a count of coarse normal cells gives
an incorrect mass factor. All measures in this section are the original
conditional probabilities of regular classes, before angular deletion.

\subsubsection{Spatial scales and angular cutoffs}\label{fg:interfaces}

Write \(d=2h+1\), \(S=h+\tfrac12\), and use the true rectangular
profile \(M\) and accounts \(C,A,U\) of
\eqref{gen-account-C}--\eqref{gen-account-A}.
The angular parametrization is
\[
 \eta(\theta,w)=a(\theta,w)(\xi(\theta),F(\theta)+w),\qquad
 a=1+O(|w|^2),\quad |w|\lesssim R^\eta2^{-B}.
\]
Here \(\theta,w\in\R^h\), fixed derivatives of \(F\) are
\(O(R^{o(1)}2^{-E})\), and the normal Hessian of \(a\) is
uniformly definite, up to subpower constants. We use the opposite
stationary branch separately when its sign is reversed.
Set \(w_*=t-B\). The logarithm of the full angular normalization is
\begin{equation}\label{fg:normalization}
             \mathcal L(a,z;t)=dt-2C(a,z)+B.
\end{equation}
Thus \(\HH(a,z;t)\) bounds \(2^{\mathcal L(a,z;t)}\) times
\(\int\psi(s)Z_1(s)Z_2(s)\dd s\), where
\[
 Z_i(s)=\int\!\int
 \left|\int e^{i2^v s\eta(\theta,w)\cdot x}
                b_x(\theta,w)f_i(x)\dd\alpha_{C_i}(x)\right|^2
                  \dd\theta\dd w,\qquad |v-t|\le\sigma N.
\]
The cells \(C_i\) have depths \((a,z)\), the weights have conditional
\(L^2\)-norm at most one and are independent of \(s,\theta,w\).
The envelope includes fixed-order normalized derivatives of admissible
cutoffs and spatial modulations independent of the frequency variables.

Here are the precise tests and bandwidth assumptions used below.
Their preparation is in Sections~\ref{sec:line} and \ref{sec:tests};
the recursive catalogue must verify their availability. Whenever the
compressed projection tests are used, their nondegenerate-frame
hypothesis from Section~\ref{sub:linetests} is assumed. It is needed
below only in the case \(s<p-E\).
\begin{enumerate}
\item For each annulus used below include the parallel test
\eqref{test:parallel} at the \emph{true} anchor \((p,Q)\), with
parameters \((j,s)\). Its lengths are \(p-j\) and
\((s-j)\ind_{s>j+B}\). Use its buffered version in both orientations.
\item The short product \(J\) includes the tests of
\eqref{line:sum}, on true anchors \((b,b-E)\). It is independent
of \(w,s\). Each segment has length at most \(\rho_0N+O(1)\).
Only complete short segments in a specified interval are used for
its gain; omitted boundary segments are charged, not filled by a
conditional change of measure.
\item After removal of already scalar factors, all tangential
bandwidths are at most \(R^{o(1)}2^{t-p}\), with the strict slack
provided by \eqref{odd-derivatives}. For the normal operator,
factors left inside a cell transform have bandwidth at most
\(R^{o(1)}2^{t-Q}\). Every other factor placed in its multiplier
is constant on the true \((p,Q)\)-cell and has bandwidth at most
\(R^{O(\theta_1)+o(1)}2^{(t-j)/2}\).
\end{enumerate}
For an ordinary graph these are the ordinary catalogue bounds. In an
active graph old scalar factors of bandwidth at most
\(2^{(t-a)/2}\) are allowed only on the shallow annuli
\(j\le a+\theta_1N+O(1)\). A scalar factor requires both anchor
coordinates to have been reached: an anchor \((b,r)\) must satisfy
\(b\le p\) and \(r\le Q\), not merely \(r\le q\).
In a nonterminal graph \(t-p\gg\rho_0N\), so \(J\) satisfies
the tangential bandwidth bound.

Write
\begin{equation}\label{fg:error}
 \epsilon_{\rm g}N=O_d(\rho_0+\theta_1/\rho_0)N+o(N).
\end{equation}
This includes the accumulated short-test error in \eqref{line:sum}.
All graph estimates below allow \(2^{\epsilon_{\rm g}N}\).
The number of graph steps is bounded after choosing the coarse mesh;
thus this error must be summed with that number in the final choices.

\subsubsection{Edges and their two degrees}\label{fg:edges-section}

Let \(a<p\le(t+a)/2\), \(z\le w_*\), \(p\le w_*+E\),
and \(q=d_z(p)\) for the static envelope. Put
\begin{equation}\label{fg:depths}
 Q=\min(q,w_*),\quad s_j=\min(Q,t+j-Q),\quad
 Z_j=\min(s_j,j+B),\quad \delta=A(p,Q)-A(p,q)\ge0.
\end{equation}
Then \(Q\ge\max(z,p-E)\). Below write \(s=s_j,Z=Z_j\).
If \(s<Q\), then
\begin{equation}\label{fg:scale-relations}
 Q>(t+j)/2\ge p,\quad s=t+j-Q\ge j+B,\quad
 s\ge p-B,\quad 2p\le t+j,\quad 2s\le t+j.
\end{equation}
In all cases \(s\ge z\), \(s\le Q\), and \(Z\in I(j)\).

Expand the two squares on the full grid of \((p,Q)\)-descendants.
A row consists of two descendants, as does a column. Decompose into
annuli \(\max(|D_{1,X}|,|D_{2,X}|)\asymp2^{-j}\), and one group
with both lengths \(O(2^{-p})\). Partition the tangential variables
at width \(2^{j-p}\). In the normal variables use width
\(2^{j-s}\) if \(s>j+B\), and otherwise the whole belt.
Use squared smooth partitions with bounded overlap.

Up to a negligible error, the center differences obey
\begin{equation}\label{fg:edges}
 \begin{split}
 |\eta_\theta(\theta_i,w_i)\cdot D_i|&\lesssim R^{O(\eta)}2^{-p},\\
 |\eta_w(\theta_i,w_i)\cdot D_i|&\lesssim R^{O(\eta)}2^{-s},\qquad i=1,2,\\
 |\eta(\theta_1,w_1)\cdot D_1+
               \eta(\theta_2,w_2)\cdot D_2|
                                      &\lesssim R^{O(\eta)}2^{-p}.
 \end{split}
\end{equation}
Indeed cell rounding costs \(O(2^{-p})\) in the first and last
forms, since \(Q+E\ge p\), and \(O(2^{-Q})\) in the normal
form. We explain the order of localization. Use first the normal
equations, then the tangential equations and finally the radial one.
In both applications the actual bandwidth of an earlier scalar
normal factor is at most
\[
    R^{o(1)}\max(1,R^{-100\theta_1}2^{(t-j)/2})
\]
by \eqref{odd-derivatives} and Lemma~\ref{ff:bandwidths}.
We include this sharper bound in the hypotheses for the localization.
All other normal factors have derivative scale at most
\(R^{o(1)}2^{t-Q}\). The normal cap cutoffs have scale
\(O(\max(2^B,2^{s-j}))\le O(2^{t-s})\).

For \(L=|D_V|\gg R^{C\eta}(2^{-j-B}+2^{-s})\), differentiate
in its unit direction. The derivative of the unscaled phase has
size comparable to \(L\), by
\(\eta_w\cdot D=aD_V+(a_w/a)\eta\cdot D\). Higher derivatives
are \(O(R^{o(1)}(2^{-j}+L))\). Thus both the inverse derivative
times the amplitude scale and the ratio of the second derivative
to the squared first derivative, with frequency included, gain
a fixed power of \(R\), since \(2s\le t+j,\ v\ge t-\sigma N\).
Higher derivatives give the same integration by parts. This proves
\begin{equation}\label{fg:normal-displacement}
 |D_V|\lesssim R^{O(\eta)}(2^{-j-B}+2^{-s}).
\end{equation}
On the remaining pairs the same estimates hold outside the
enlarged normal equations, now with first derivative bounded
below by \(R^{C\eta}2^{-s}\). Use the same constant in the two
normal cutoffs up to fixed factors.

Next, all pure tangential phase derivatives before multiplication
by the frequency are \(O(R^{O(\eta)+o(1)}2^{-j})\). Here use
\(s+E\ge p\) if \(s=Q\), and \(s\ge j+B\) otherwise.
Each tangential derivative of \(\eta_w\cdot D\) is
\(O(R^{O(\eta)+o(1)}2^{-j-B})\), by the quadratic vanishing
of \(a-1\) and the identity above. Thus the normal cutoff
has tangential derivative scale at most
\(R^{O(\eta)+o(1)}\max(1,2^{s-j-B})\), bounded by
\(R^{O(\eta)+o(1)}2^{p-j}\). Use a sufficiently larger fixed
buffer exponent in the tangential cutoffs. Since \(2p\le t+j\)
and the old tangential bandwidth is at most \(R^{o(1)}2^{t-p}\),
integration by parts now imposes the first equations.
Normal motion across a patch changes the radial form by at most
\(R^{O(\eta)+o(1)}2^{-p}\). Indeed \(s+B\ge p\) since
\(Q\ge p-E\) and \(Q\le p+B\). For \(s>j+B\) the linear
and quadratic changes across a cap are both
\(O(R^{O(\eta)+o(1)}2^{j-2s})\) by the normal equation.
Here \(2s\ge p+j\) follows by adding \(s+B\ge p\) and
\(s-B\ge j\). On the whole belt when \(s\le j+B\),
the two exponents are \(-s-B\) and \(-j-2B\), again at most
\(-p\).
Tangential motion has the same bound. Integration in the radial
variable now gives the last restriction. These operations precede
absolute values; they apply to fixed spatial points in each product.
All inserted cutoffs are independent of the radial variable.

The radial restriction, the invertibility of
\((\xi,\xi_1,\ldots,\xi_h)\), and
\eqref{fg:normal-displacement} show that either both lengths are
\(R^{O(\eta)}2^{-p}\), or both are comparable to \(2^{-j}\).
For comparable lengths the signed radial forms are comparable in
absolute value to \(2^{-j}\). Bounded enlargements of annuli absorb
the subpower constants. Center cutoffs can be kept outside the
conditional transforms. If smooth spatial errors are retained,
expand them in rescaled cell variables, with a summable coefficient
majorant and frequency-independent endpoint characters.

\begin{lemma}[Two degrees]\label{fg:degrees}
Suppose the pivot has the static priority comparisons
\(A(p,q)\le U(c)\) for the compressed depths \(c=s_j+E<p\)
that occur. Then the row and column degrees for a comparable annulus
are at most
\begin{equation}\label{fg:degree-total}
 2^{\epsilon_{\rm g}N}
 2^{A(p,q)-A(j,Z)+2\delta+h(Q-s)}.
\end{equation}
\end{lemma}
\begin{proof}
Lemma~\ref{odd-parallel}, using a passing witness before any cutoff
is removed, bounds the first-neighbor exponent by
\begin{align}
 D_1={}&A(p,Q)-A(j,Z)+(Q-s)/2\nonumber\\
 &+(h-1)\{\min((p-s)_+,(p-j-B)_+)
                       -(p-Q)_++(j-Z)_+\}.             \label{fg:first}
\end{align}
This is just \eqref{test:degree} with \(M=A+C-B/2\).
The neighboring-angle version makes the count uniform on a cap;
the witness is not assumed to be its center. If \(s=Q\), the
braces are nonpositive. After the first column is fixed, all angular
and radial equations determine the second center up to its cell
widths. This follows by solving first for \(X\), and then \(V\);
the error fed back into \(X\) is \(O(2^{-s-E})\le O(2^{-p})\).
The second degree is bounded, proving this case.

Suppose \(s<Q\), and put \(L=Q-p\), \(l=(p-s)_+\).
Then \(Z=j+B\) and the braces in \eqref{fg:first} are at most \(l\).
Also \(2l\le Q-s\). It suffices to prove
\begin{equation}\label{fg:second-target}
 D_2\le\delta+(h-\tfrac12)(Q-s)-(h-1)l+\epsilon_{\rm g}N.
\end{equation}
If \(s\ge p-E\), the second centers lie in boundedly many
\((p,s)\)-cells, by the same invertible equations. Hence
\[
 D_2\le M(p,Q)-M(p,s)
 \le\delta+(Q-s)/2+(h-1)l.
\]
Here \((p,s)\) is feasible and \(s\ge z\), so row minimality
applies. The last expression is bounded by \eqref{fg:second-target}
because \(2l\le Q-s\).

If \(s<p-E\), put \(c=s+E\), \(m=p-c=l-E\), and
\(u=M(p,p-E)-M(c,s)\). The second centers lie in boundedly many
true compressed \(c\)-cubes. Subtract two sets of the angular and radial
equations for these centers. Replacing \(\eta,\eta_\theta\)
by \(\Gamma,\Gamma_\theta\) changes those differences by
\(O(R^{O(\eta)}2^{-s-B})=O(R^{O(\eta)}2^{-p})\).
Indeed their normal displacement is \(O(2^{-s})\), and their
horizontal displacement is \(O(2^{-c})\); also \(s+B\ge p\).
Thus in compressed coordinates they meet one affine
\(N_\theta\)-plane at thickness \(R^{O(\eta)}2^{-p}\).
Apply \eqref{line:sum} down the actual compressed tree and then
refine its \(p\)-cubes to true \((p,Q)\)-cells. This gives
\[
 D_2\le M(p,Q)-M(c,s)-e,\qquad
 e\ge\tfrac23[u-(h-1)m]-\epsilon_{\rm g}N.
\]
Every occupied covering tube uses its own passing column witness.
The angle variation of the cap, \(O(2^{j-p})\), is allowed since
\(c\ge j\). A segment \([b_0,b_1]\subset[c,p]\) of \(J\) has
length at most \(p-c\); its anchor \((b_1,b_1-E)\) is reached
by \((p,Q)\). No tilted or conditional new grid is involved.

Row minimality gives \(A(p,q)\le U(p)\), and priority gives
\(A(p,q)\le U(c)\). Consequently
\[
 M(p,Q)-M(c,s)
 \le\delta+L/2+(h-\tfrac12)E+\min(u,Sm).
\]
For every \(u\ge0\),
\(\min(u,Sm)-\tfrac23[u-(h-1)m]\le(h-\tfrac12)m\).
The resulting bound \(\delta+L/2+(h-\tfrac12)l\) implies
\eqref{fg:second-target}, since its difference from the target
is \((h-1)(L-l)\ge0\). This proves the row count. Reverse the
roles to prove the column count, and add \eqref{fg:first}.
\end{proof}

\subsubsection{The full normal operator}\label{fg:operator-section}

When \(s<Q\), the degree estimate \eqref{fg:degree-total}
contains the extra factor \(2^{h(Q-s)}\). We recover exactly
its reciprocal by retaining the oscillation in both normal
variables. The radial cutoff couples the two blocks, so we
estimate them together.

\begin{lemma}[Oscillation in the normal variables]
\label{rt:joint-chirp}
Let $w_i\in\mathbb R^{m_i}$, $i=1,2$, and let $\Phi_i$ be
real phases on convex patches. Suppose the Hessian of each $\Phi_i$
is definite, with either sign, and its eigenvalue moduli are between
$H^{-1}\Lambda_i$ and $H\Lambda_i$. Take $\Lambda_i\ge1$, and suppose all derivatives of $\Phi_i$
of orders $k\ge2$ needed below are bounded by $H\Lambda_i$ with
a common factor $H\ge1$.
Let $B(w_1,w_2)$ be a smooth compactly supported amplitude; it need
not be a product. Assume
$|\partial_1^\alpha\partial_2^\beta B|\le H F_1^{|\alpha|}F_2^{|\beta|}$,
with derivative scales $F_i\ge\sqrt{\Lambda_i}$, and suppose $H$ and
$F_i/\sqrt{\Lambda_i}$ are bounded by a fixed small power of $R$.
For four functions whose Fourier supports lie in balls of radii
$K_i$ in their respective blocks, one has
\begin{align}
 &\left|\iint e^{i\Phi_1(w_1)+i\Phi_2(w_2)}B(w_1,w_2)
             u_1(w_1)\overline{v_1(w_1)}
             u_2(w_2)\overline{v_2(w_2)}\,dw_1dw_2\right|
 \nonumber\\
 &\qquad\le C H^{C_d}\prod_{i=1}^2
       \left(K_i^{m_i}F_i^{m_i}\Lambda_i^{-m_i}
                         \|u_i\|_2\|v_i\|_2\right).
 \label{rt:joint-bound}
\end{align}
There is also a one-block version with every second-block factor
and integration variable omitted. Only a fixed number of amplitude derivatives, depending on
$m_1+m_2$, is used in this bound. The same conclusion holds after
adding negligible errors from smooth Fourier truncation, measured
against the original conditional endpoint norms.
\end{lemma}

\begin{proof}
Write $\Phi(w_1,w_2)=\Phi_1(w_1)+\Phi_2(w_2)$ and
$M=e^{i\Phi}B$. The two blocks may have opposite signs. Nevertheless its gradient map is
injective on the product patch, since each block gradient is
injective on its convex patch. The block Jacobians have determinants
bounded below by $H^{-C_d}\Lambda_i^{m_i}$.

For arbitrary Fourier shifts $\zeta_i$, decompose according to
$|\nabla\Phi_i+\zeta_i|\lesssim F_i$ and the smooth dyadic
annuli of sizes $2^{k_i}F_i$. A block sublevel set has volume at most
$H^{C_d}(2^{k_i}F_i/\Lambda_i)^{m_i}$. Repeated integration by
parts in each noncentral block gains $2^{-Tk_i}$, with $T>m_1+m_2+2$.
Amplitude derivatives are admissible because $F_i^2\ge\Lambda_i$;
the fixed higher phase bounds give the same estimates on the
partition derivatives. Summing both annular indices gives
\[
 \|\widehat M\|_\infty
  \le C H^{C_d}\prod_{i=1}^2F_i^{m_i}\Lambda_i^{-m_i}.
\]
This argument uses mixed derivatives of $B$ but never separates it.

Let $P$ be the Fourier projection to the product of the two
frequency balls. The Fourier kernel of $P M P$ is
$\widehat M(\xi-\zeta)$ on that product. Its row and column
integrals are bounded by the preceding supremum times
$C K_1^{m_1}K_2^{m_2}$. Schur's test gives the same operator norm.
Apply it to $u_1\otimes u_2$ and $v_1\otimes v_2$ to obtain
\eqref{rt:joint-bound}. Orthogonal Fourier projections are
contractions on $L^2$, so the four norms remain the actual
diagonal transform norms. Fourier-tail errors are treated before
this argument by the original endpoint norm bounds. With a single
block the same proof uses just one annular sum and one frequency ball.
\end{proof}

\paragraph{Frequency truncation on a cell.}
When \(s=Q\) use Cauchy--Schwarz. Otherwise fix the radial parameter
and the actual tangential angle. Remove each cell-center phase.
The internal phase has first normal derivatives bounded by
\[
 R^{O(\eta)+o(1)}2^t(2^{-Q}+2^{-B-p})
                    \lesssim R^{O(\eta)+o(1)}2^{t-Q}.
\]
Its higher normal derivatives are bounded by
\(R^{O(\eta)+o(1)}(2^{t-p}+2^{t-Q-E})\).
Since \(Q\le\min(t-B,p+B)\),
\(2(t-Q)\ge t-p\). Thus the two internal transforms, including
one copy of the squared cap cutoffs, have Fourier truncations in
\(\R^h_w\) at radius
\(K'=R^{O(\eta)+o(1)}2^{t-Q}\), with negligible error. The error
is controlled by the original conditional \(L^2\)-norms, using
integration by parts in the Fourier transform and \(L^1\le L^2\).
The truncation acts on the entire normal frequency space.

Keep every previously scalar high-bandwidth factor in the multiplier.
Its center phase is \(\Phi(w)=2^v s_0\eta(\theta,w)\cdot D\),
where \(s_0\) denotes the radial parameter. By
\eqref{fg:normal-displacement}, now \(|D_V|\lesssim R^{O(\eta)}2^{-j-B}\),
its normal Hessian is definite with eigenvalues comparable to
\(\Lambda=2^{v-j}\). The leading term is
\(a_{ww}(\Gamma\cdot D+w\cdot D_V)\). The other terms are
\(O(R^{O(\eta)}2^{-j-2B})\) before multiplication by \(2^v\).
All fixed higher derivatives are \(O(R^{o(1)}\Lambda)\).
The multiplier amplitude has derivative scale
\(F_0=R^{O(\theta_1)+o(1)}\sqrt\Lambda\).
For earlier scalar masks this is precisely where the shallow-annulus
restriction is used. The inserted edge cutoffs also obey this bound. In particular \(2s\ge p+j\), which follows from
\(2Q\le t+p\) and \(2p\le t+j\).

For one such block Lemma~\ref{rt:joint-chirp} gives the factor
\[
 (K')^h F_0^h\Lambda^{-h}
 \lesssim R^{O_d(\theta_1)+o(1)}
           2^{h(t-Q)-h(v-j)/2}
 \le R^{O_d(\theta_1)+o(1)}2^{-h(Q-s)/2},
\]
since \(s=t+j-Q\) and \(|v-t|\le\sigma N\).

\paragraph{Application to the full graph.}
The radial edge condition in \eqref{fg:edges} introduces, for
example, an amplitude factor
\[
 \chi\!\left(2^p\bigl[
   \eta(\theta_1,w_1)\cdot D_1+
   \eta(\theta_2,w_2)\cdot D_2\bigr]\right).
\]
Apply Lemma~\ref{rt:joint-chirp} with this joint amplitude,
the remaining edge cutoffs and the scalar masks. Estimating the first
integral in absolute value separately would lose access to the
second phase.

In the deep-normal case $s<Q$ set $m_1=m_2=h$,
$\Lambda_i\asymp2^{v-j}$,
$K_i=R^{O(\eta)+o(1)}2^{t-Q}$ and
$F_i=R^{O(\theta_1)+o(1)}\sqrt{\Lambda_i}$.
The result is
\[
 R^{O_d(\theta_1)+o(1)}
 2^{2h(t-Q)-h(v-j)}
 =R^{O_d(\theta_1)+o(1)}2^{-h(Q-s)}.
\]
The last equality absorbs $2^{h(t-v)}$, since
$|t-v|\le\sigma N$ and $\sigma\ll\theta_1$.
This is exactly the combined gain required to cancel the
$h(Q-s)$ in \eqref{fg:degree-total}.

Here is an explicit check of the edge-amplitude derivative budget.
From $Q\le p+B$ and $Q\le t-B$ one gets $2Q\le t+p$.
As $s=t+j-Q$, the relevant inequalities are
\[
 2s\le t+j,\qquad 2s\ge p+j,\qquad 2p\le t+j.
\]
Normal cap derivatives have scale $2^{s-j}\le2^{(t-j)/2}$.
For the normal edge, one derivative of its defining function
has scale at most $2^{s-j}$; its higher derivatives are no
larger than the corresponding powers of $2^{(t-j)/2}$.
For the radial edge the first derivative on the normal-edge
support has scale at most $R^{O(\eta)}2^{p-s}$; derivatives
of order at least two are bounded using
$R^{O(\eta)}2^{p-j}$ and $p\le t$.
For a tangential edge, a first normal derivative has scale at
most $R^{O(\eta)}2^{p-j-B}$, since $a_w=O(w)$,
$a_\theta=O(w^2)$ and $|D_V|\lesssim R^{O(\eta)}2^{-j-B}$.
Its higher derivatives again use $2^{p-j}$.
All these are admissible for the displayed $F_i$.
The mixed derivatives of the radial cutoff obey the same bounds
by the product rule. High-bandwidth scalar factors satisfy this
budget by Lemma~\ref{ff:bandwidths}.

\paragraph{The asymmetric entry.}
In Proposition~\ref{fg:entry}, the second side has $s_2=Q_2$.
If the first side is deep, apply the one-block Fourier--Schur
bound in $w_1$, uniformly with $w_2$ as a parameter, then use
Cauchy--Schwarz in $w_2$. No oscillatory gain is requested on the
second side. The resulting gain is
$R^{O_d(\theta_1)+o(1)}2^{-h(Q_1-s_1)/2}$, exactly as required
by the first-side degree calculation. If both sides are shallow,
use Cauchy--Schwarz in both blocks.

\subsubsection{Summation, normalization, and the boundary}\label{fg:summation}

\begin{prop}[Full prefix]\label{fg:prefix}
Under the scale and priority conditions above, the full graph
step from \((a,z)\) to \(p\) has multiplier
\begin{equation}\label{fg:prefix-bound}
 2^{\epsilon_{\rm g}N}
 2^{2A(a,z)-2A(p,q)+k_{D_z}(a,p)}.
\end{equation}
For \(q\le w_*\) the resulting energy is full angular energy at
\((p,q)\). For \(q>w_*\) it is central energy at \((p,q)\),
provided that every surviving nonscalar ordinary test has \(Y=0\)
at the boundary \((p,w_*)\). In an active step the same assertion
holds on the shallow annuli; the complementary close part is
passed to the separate close-change estimate.
\end{prop}
\begin{proof}
Fix the tangential angles and a pair of normal caps. Use a single
graph, taking the union of the permitted edges over the buffered
supports of these caps. The neighboring-angle assertion of
Lemma~\ref{odd-parallel} bounds its first degree. The second
degree allows the same enlargement by the variation bounds in
Section~\ref{fg:edges-section}. Keep the tests certifying these
degrees in the multiplier. Their anchors have been reached, so
they are scalar on the target cells.

For any smooth spatial cutoffs use the Fourier basis of the
rescaled target cells. Integration by parts in those coordinates,
also after any of the required normal derivatives, gives a summable
majorant in the Fourier indices after division by the derivative
bounds above. Thus each endpoint character depends only on its
cell and index, independently of the radial and angular parameters.
Project only the remaining cell transforms in the normal variables.

Apply Lemma~\ref{rt:joint-chirp} to the two normal variables
together when \(s<Q\), and Cauchy--Schwarz otherwise.
At each fixed pair of tangential angles and fixed radius, every edge
is bounded by a product of four diagonal norms. Because the Fourier
projection in \(\R^h_w\) is an \(L^2_w\) contraction at each fixed
radius and tangential angle, each projected norm is bounded directly
by the original cell-transform norm at that same radius and
tangential angle without re-optimizing the endpoint weights
pointwise in the radius.
In particular the endpoint characters stay fixed throughout the
radial integration in \eqref{odd-energy}. Apply \(2uv\le u^2+v^2\)
and the row and column degrees. The normal oscillatory bounds cancel
\(h(Q-s)\) in \eqref{fg:degree-total}. Summation over the squared cap partitions
restores the original full angular integrals. The short tests used
for the degrees are removed only at this point, on reached cells.
All other masks remain in those diagonal integrals.

The diagonal sum still carries the true masses. If
\(\lambda_C=\alpha_{C_0}(C)=2^{-\Delta M+o(N)}\), its two squares
carry four such factors. Extracting one factor on each endpoint
leaves the original probability weights; their weighted conditional
squared norms sum to at most one. The extracted multiplier is
\(2^{-2\Delta M+o(N)}\), not the mass of the passing labels.
Together with \eqref{fg:normalization} this is exactly
\(2^{2A(a,z)-2A(p,Q)+o(N)}\).

Since \(A(p,Q)=A(p,q)+\delta\), the extra \(2\delta\) in the
degree is canceled already in this physical mass calculation.
Also \(A(j,Z)\ge D_z(j)\) and \(A(p,q)=D_z(p)\).
This proves \eqref{fg:prefix-bound} with physical energy at
\((p,Q)\). The group with both lengths \(O(R^{O(\eta)}2^{-p})\)
has bounded degree after an \(O(\theta_1N)\) rounding of depths:
\(s_p=Q\), since \(2Q\le t+p\). Its physical multiplier is
no larger, because \(\delta\ge0\). The \(O(N)\) annuli cost
only \(R^{o(1)}\).

If \(Q=w_*<q\), then \(p\ge t-2B\), since \(q\le p+B\).
On a true \((p,w_*)\)-cell, after removal of its center modulation,
the difference between the full and central phases has
fixed-order derivatives in normalized spatial variables bounded by
\[
 R^{2\eta+o(1)}2^t\bigl(2^{-2B-p}+2^{-B-w_*}
                     +2^{-2B-E-w_*}\bigr)\lesssim R^{2\eta+o(1)}.
\]
The initial factor allows for the enlarged belt. Expand the
exponential of this remainder in the normalized spatial variables.
Only a fixed number of spatial derivatives depending on \(d\) is
required, so the sum of coefficient suprema over \(s,\theta,w\)
is \(R^{O_d(\eta)+o(1)}\). The endpoint characters are independent
of these variables.
The \(Y=0\) hypothesis keeps the passing cutoffs unchanged.
Minkowski's inequality and Cauchy--Schwarz in the belt variables give
its squared volume factor \(R^{O_d(\eta)+o(1)}2^{-2hB}\).
The exact identity
\begin{equation}\label{fg:boundary-identity}
 dt-2C(p,w_*)+B-2hB=G(p,w_*;t)
\end{equation}
holds also when \(w_*<p\), since \(p\ge t-2B\).
We have therefore obtained the central energy at \((p,w_*)\).
Weighted Jensen raises its true normal depth to \(q\), without a new
mass normalization, and \(G(p,q;t)\) is nondecreasing in \(q\).
Thus this last change has multiplier at most one.
\end{proof}

\begin{remark}[Labels at a partial stationary step]\label{fg:partial}
The full graph uses the actual tangential angles, not a common frozen
angle for all short tests. A partial stationary step is a separate
operation: it must reach the true \((p,r)\)-labels with
\(r\ge p-E\). Every short anchor ending at \(b\le p\) is then
reached in both coordinates. In this application the annuli
satisfy \(p>(t+a)/2\), \(j\le a+\theta_1N+O(1)\), and
\(t-a>100D_*\). Consequently
\(p-j>49D_*\gg\rho_0N\). Its critical-angle change
\(R^{O(\theta_1)}2^{j-p}\) lies inside the prescribed
\(R^{200\theta_1}2^{-l}\) margin for every short length
\(l\le\rho_0N+O(1)\). The short product can therefore be
transferred there with the next margin. This verifies the conditions on labels
and short tests. Section~\ref{pa:section} proves the partial
stationary phase estimate.
\end{remark}

\subsubsection{Two sources at the entry}\label{fg:entry-section}

\begin{prop}[The entry with two profiles]\label{fg:entry}
Let \(t=N\), \(a=0\), \(z=B\), and \(0<p<N/4\). Let the
two regular classes have profiles \(A_1,A_2\), and set
\[
 q_1=d_{1,B}(p),\qquad q_2=\max(p,B),\qquad
 Q_i=\min(q_i,w_*).
\]
Use the first class's parallel tests at true anchors \((p,Q_1)\).
Assume the entry bandwidth conditions of Section~\ref{fg:interfaces}
on both sides. The normalized entry is at most
\begin{equation}\label{fg:entry-bound}
 2^{\epsilon_{\rm g}N+k_{D_{1,B}}(0,p)}
 \prod_{i=1}^2
 \left(2^{A_i(0,B)-A_i(p,q_i)}
                   \HH_i(p,q_i;N)^{1/2}\right).
\end{equation}
Use the central interpretation on a side with \(q_i>w_*\),
under the boundary hypothesis in Proposition~\ref{fg:prefix}.
Bounded initial supports may be split into a subpower number of
occupied depth-\((0,B)\) cells; their original masses are summed.
\end{prop}
\begin{proof}
Now \(q_2\le N/2\le w_*\), so \(Q_2=q_2\ge p\) and
\(s_{2,j}=Q_2\). After the first column is fixed, the second angular
and radial equations determine the second column to its true
\((p,Q_2)\) precision. Its degree is bounded. No minimizing
property for the second profile is needed.

For the first side put \(s=s_{1,j}\), \(Q=Q_1\).
If \(s=Q\), \eqref{fg:first} is at most
\(A_1(p,Q)-A_1(j,Z)\). If \(s<Q\), its extra exponent is at
most \((Q-s)/2+(h-1)(p-s)_+\). The single first-side normal
oscillatory bound pays this amount, since
\[
 (Q-s)/2+(h-1)(p-s)_+\le h(Q-s)/2.
\]
This is again \(2(p-s)_+\le Q-s\). Hence the net degree after
oscillation is at most
\[
       2^{\epsilon_{\rm g}N+A_1(p,Q_1)-A_1(j,Z)} .
\]
The small-length group has bounded degree on both true grids.

There is one physical mass and half-normalization change per side,
namely \(A_i(0,B)-A_i(p,Q_i)\). On the first side its excess
\(A_1(p,Q_1)-A_1(p,q_1)\) cancels the identical excess in the
net degree; on the second \(Q_2=q_2\). Finally
\(A_1(j,Z)\ge D_{1,B}(j)\). This gives the exponent in
\eqref{fg:entry-bound}. To separate the two energies after the
diagonalization, use
\[
 \int\psi(s)Z_{C_1}(s)Z_{C_2}(s)\dd s
 \le\prod_{i=1}^2\left(\int\psi(s)Z_{C_i}(s)^2\dd s\right)^{1/2}.
\]
This uses original conditional measures, without conditioning either
source on a new angular sector. The boundary change on the first
side is the one-sided square root of
\eqref{fg:boundary-identity}. This proves the assertion.
\end{proof}

When \(B=0\) the isotropic graph is simpler. Use the full
\((d-1)\)-dimensional angular chart and true \(p\)-cubes. Its angular
and radial equations determine the second neighbor, while the first
parallel test has exponent \(A(p,p)-A(j,j)\). There is no normal
oscillatory multiplier or normal transition. The same diagonal mass calculation gives
\eqref{fg:prefix-bound}, and its two-profile version gives
\eqref{fg:entry-bound} with \(q_1=q_2=p\).

\subsubsection{The graph hypotheses in the recursion}\label{ff:sub}
\begin{lemma}[Ordinary and active normal multiplier bandwidths]\label{ff:bandwidths}
The ordinary long prefix catalogue and the earliest-active-left
catalogue satisfy the bandwidth hypotheses of
Section~\ref{fg:interfaces}. More precisely, a factor with normal
length \(Y>t-Q\) has true anchor \((b,s')\) with
\(b<p\) and \(s'<Q\). Its normal derivative scale is at most
\(R^{O(\theta_1)+o(1)}2^{(t-j)/2}\) on every annulus to which
the respective graph is applied. No short or micro test has positive
normal length.
\end{lemma}
\begin{proof}
First consider an ordinary long positive state \([c,t]\), with
ordinary pivot \(p\le(c+t)/2\) and \(q=d_{c+B}(p)\).
Tests of already reached owners can be removed on the initial positive
side. For an owner \(b>p\) in the current window, ordinary priority
gives \(C_b\ge p\), and hence \(r_b\ge p+B\ge q\).
At \(b=p\), the actual normal bound in \eqref{odd-vertlist} is
\(Y\le t-q\). Therefore \(Y>t-Q\) is possible only for
\(b<p\). Its actual anchor satisfies \(Y\le t-s'\), so
\(s'<Q\). The same ordinary priority gives \(U_b\le p\), whence
\[
 Y\le L_b\le(p-c)/2\le(t-j)/2\qquad(c\le j\le p).
\]
The last inequality follows from \(2p\le t+c\) and \(j\le p\).
Thus the square-root-phase bandwidth holds on all ordinary annuli,
without imposing the shallow-annulus restriction.

For the earliest active left owner, Lemma~\ref{sch:normal-factors}
gives the actual anchor inequalities. An owner with \(b<p\) is
not active, so its normal length is less than \((t-a)/2\), up to
the fixed activation margin. At \(b=p\), right comparison gives
\(q\le r_p\) when there is a static normal mark, so a positive
length exceeding \(t-Q\) is again impossible. The active graph is
used only for \(j\le a+\theta_1N+O(1)\). Thus
\[
 Y\le(t-a)/2\le(t-j)/2+\theta_1N/2+O(1).
\]
This is exactly the permitted small-power multiplier loss.

Every other normal factor has length at most \(t-Q\) and stays
inside the internal transform. In an ordinary prefix all tangential
lengths are at most \((t-c)/2\le t-p\). In an active prefix,
owners \(b\ge p\) satisfy \(X\le t-b\le t-p\), and earlier
owners have \(X<(t-a)/2\le t-p\). Micro lengths are at most
\(\rho_0N\ll t-p\). The derivative reductions in
\eqref{odd-derivatives} provide the strict integration-by-parts
margins. Products and normalized derivatives cost only subpower
factors. This proves all the asserted bandwidth conditions.
\end{proof}

\begin{lemma}[The deep second-degree comparison]\label{ff:priority}
For an ordinary or a static forced full prefix, every depth
\(c_0=s_j+E<p\) used in the deep case of Lemma~\ref{fg:degrees}
satisfies \(A(p,q)\le U(c_0)\), up to any separately charged mesh
rounding error. A full graph forced by a short owner has no such case.
\end{lemma}
\begin{proof}
A deep case has \(s_j<Q\), so
\(s_j\ge j+B\), \(c_0\ge a+B\), and \(s_j\ge z\).
For an ordinary pivot the blocks at \(c_0\) lie inside the ordinary
priority window. For a static forced pivot, \(C_p\le a\), and
\(c_0\ge C_p+B\). Since \(B\gg K\), this is beyond the block
cut by the left priority endpoint. Every representative strictly
between \(C_p\) and \(p\) has priority no higher than \(p\);
its value, and every value in its block, is at least \(D(p)\).
Thus \(D(c_0)\ge D(p)\) in either case. By
Lemma~\ref{gen-envelope}, \(D_z-D\) is nonincreasing, giving
\[
 A(p,q)=D_z(p)\le D_z(c_0)\le A(c_0,c_0-E)=U(c_0).
\]
The last competitor is feasible because \(c_0-E=s_j\ge z\).
For a short-owner activation, Lemma~\ref{sch:short-overtake} gives
\(a\ge t-2B\) and \(s_j=Q\) for every relevant annulus.
There is no deep second-degree test in that case.
\end{proof}

The same comparisons prove availability of the
true-anchor tests in a static forced graph. Their angular bounds are
\(p-j\le p-a\le\min(L_p,t-p,p-C_p)\), and the normal bounds
are those verified after Lemma~\ref{sch:normal-factors}.

\subsection{The graph for the central phase}\label{cg:section}

The central phase has fewer angular variables than the original support
surface.  Its prefix graph nevertheless has the required normalization.
The reason is that, after the first displacement has been chosen, the
angular equations and the radial equation place the second displacement
in one compressed coarse cube.  Only the subsequent refinement of that
cube requires the curved projection tests.

\subsubsection{The states and the prepared tests}\label{cg:setup}

Write \(d=2h+1\), \(S=h+\tfrac12\), and
\(x=(X,V)\in\R^{h+1}\times\R^h\).  A \((p,q)\)-rectangle has
side lengths \(2^{-p}\) in \(X\) and \(2^{-q}\) in \(V\).
Its regular mass exponent is denoted by \(M(p,q)\).  Set
\begin{equation}\label{cg:accounts}
 C(p,q)=hp+\frac q2-(h-1)(p-q)_+,
 \qquad A(p,q)=M(p,q)-C(p,q)+\frac B2,
 \qquad U(i)=A(i,i-E).
\end{equation}
All conditional measures below use the original mass of their rectangle.
In particular, passing a test does not change their normalization.
Throughout the central estimates the state satisfies \(z\ge B\)
and \(t-z\le B\). Thus \(t-a\le 2B\) by \(z\le a+B\).

On the fixed chart the central dual map is
\(\Gamma(\theta)=(\xi(\theta),F(\theta))\), \(\theta\in\R^h\).
The second fundamental form of \(\xi\) is definite on the selected branch, and
the fixed-order derivatives of \(F\) are \(O(2^{-E})\).
In the coordinates \(W=2^{-E}V\), put
\(\widetilde\Gamma=(\xi,2^E F)\).  The vectors
\(\widetilde\Gamma,\widetilde\Gamma_1,\ldots,
\widetilde\Gamma_h\) are uniformly independent.  The quantitative
curvature assumption needed for the projection tests is imposed on
\(\widetilde\Gamma\).  Constants in these statements may be
\(R^{o(1)}\), uniformly over the retained charts.

For an endpoint weight \(f\) of conditional \(L^2\)-norm at most one,
let
\begin{equation}\label{cg:energy}
 Z_Q(s)=\int\left|\int_Q
 e^{i2^v s\Gamma(\theta)\cdot x}b_x(\theta)f(x)
 \dd\mu_Q(x)\right|^2\dd\theta,
 \qquad |v-t|\le\sigma N.
\end{equation}
The envelope \(\HH(a,z;t)\) is the supremum of
\(2^{G(a,z;t)}\int\psi(s)Z_{Q_1}(s)Z_{Q_2}(s)\dd s\), where
\(Q_1,Q_2\) are \((a,z)\)-rectangles and
\begin{equation}\label{cg:normalization}
 G(a,z;t)=2(t-a)+(h-1)\min\{2(z-a)_+,t-a\}.
\end{equation}
The envelopes include the admissible normalized derivatives of the
passing cutoffs and endpoint modulations of modulus one.  The function
\(\psi\) is a fixed nonnegative smooth majorant supported in a compact subinterval of
\((0,\infty)\).  The passing list and its level are implicit.

We use \(\sigma\ll\eta\ll\theta_1\ll\rho_0\).
Test windows have nested enlargements bounded by \(R^{200\theta_1}\).
Every assertion in this section allows a factor
\(R^{O_d(\theta_1)+o(1)}\) per graph step.  Intervals of length
\(O_d(\theta_1N)\) can consequently be rounded or treated by the
trivial finite-cell estimate.  This convention also absorbs the
regularity errors.  For a function \(f\) on the depth mesh write
\begin{equation}\label{cg:k}
 k_f(r,p)=f(p)-\min_{r\le i\le p}f(i).
\end{equation}

Two prepared estimates are required.  First, the original endpoint
direction law has the cap bound \(L_{\mathrm{cap}}r^h\), with
\(L_{\mathrm{cap}}=R^{o(1)}\),
for \(2^{-B}\le r\le1\).  This is a statement about the original
pair relation, not a direction law conditioned on a small source cell.
Second, write
\begin{equation}\label{cg:projection-exponents}
 \begin{split}
 m(i)&=M(i,i-E),\\
 \mathcal E(r,b)&=\min_{r\le i\le b}
       \{m(i)-m(r)+(h+1)(b-i)\},\\
 e(r,b)&=\max\{0,\mathcal E(r,b)-(h-1)(b-r),
                         m(b)-m(r)-h(b-r)\}.
 \end{split}
\end{equation}
The prepared projection test on \([r,b]\) has spatial anchor
\((b,b-E)\) and angular length \(b-r\).  Inside an original
compressed \(r\)-cube, the conditional mass of passing
\(b\)-candidates in an affine tube parallel to
\[
 N_\theta=\operatorname{span}
 (\widetilde\Gamma,\widetilde\Gamma_1,\ldots,
 \widetilde\Gamma_h)^\perp
\]
is at most \(R^{O_d(\theta_1)+o(1)}2^{-e(r,b)}\).
The tube radius is a permitted enlargement of \(2^{-b}\).
An affine tube is certified by a passing candidate in that tube.
The witness need not be the row endpoint.  The same implication holds
for the normalized derivatives of the cutoffs.  These are the precise
projection-test properties used below.
Each cutoff is constant in space on its anchor rectangle and smooth
in angle. If \(p>c=z+E\) occurs at a nonterminal central prefix,
then \(t-a\le2B\) and \(t-c\le B-E\). Thus no compressed projection
is needed when \(E=B\). At an actual boundary
\(a=c\), even \(B-E\le100D_*\) implies the stopping condition.

\subsubsection{The pointwise graph}\label{cg:localization}

\begin{lemma}[Graph localization]\label{cg:localization-lemma}
Suppose \(a<p\le(t+a)/2\), \(a-E\le z\le a+B\), and
\(q_0=\max(z,p-E)\).  Assume that every surviving point-dependent
angular factor has derivative scale at most
\(R^{-10\theta_1}2^{t-p}\), with the harmless addition of a fixed
chart scale. Write \(c=z+E\), so \(a\le c\). In the expansion
of the integral of \(Z_{Q_1}Z_{Q_2}\) in \eqref{cg:energy}, write
\(\Delta_\ell=x_\ell-y_\ell\) for the two displacements.
Up to an arbitrarily small inverse power of \(R\), one may
insert smooth cutoffs to the relations
\begin{equation}\label{cg:edges}
 \begin{split}
 |\Gamma_i(\theta^{(\ell)})\cdot\Delta_\ell|
       &\lesssim R^{O_d(\theta_1)}2^{-p}
       \qquad(1\le i\le h,\ \ell=1,2),\\
 |\Gamma(\theta^{(1)})\cdot\Delta_1+
       \Gamma(\theta^{(2)})\cdot\Delta_2|
       &\lesssim R^{O_d(\theta_1)}2^{-p}.
 \end{split}
\end{equation}
For every fixed pair of angles, form the matrix whose rows
and columns are pairs of \((p,q_0)\)-labels. If its row and
column degrees are at most \(2^\delta\) on the enlarged supports
of the cutoffs and tests, the multiplier is at most
\begin{equation}\label{cg:degree-multiplier}
 R^{O_d(\theta_1)+o(1)}
 2^{G(a,z;t)-G(p,q_0;t)-2[M(p,q_0)-M(a,z)]+\delta}.
\end{equation}
The same degree estimate holds for a smooth spatial kernel alone,
provided its derivatives are bounded in the rescaled cell variables.
Here the graph uses the support of that kernel, with no requirement
of the fine relations \eqref{cg:edges}.
\end{lemma}

\begin{proof}
Expand $Z_{Q_1}(s)Z_{Q_2}(s)$ before localizing. Its phase is
\[
 2^v s\{\Gamma(\theta)\cdot(x_1-y_1)
              +\Gamma(\omega)\cdot(x_2-y_2)\}.
\]
We have two angular gradients and a single radial derivative.
Use windows of radii \(R^{2\theta_1}2^{-p}\) for the angular
equations and \(R^{4\theta_1}2^{-p}\) for the radial equation.
After the prescribed enlargements and the change of coordinates,
the thickness needed in \eqref{line:count} is at most
\(R^{10\theta_1}2^{-p}\).

The phase derivatives before multiplication by $2^v$ are bounded by
$R^{o(1)}2^{-a}$, since $z+E\ge a$. On the complement of a
buffered angular relation the derivative of the full phase is at least
$R^{2\theta_1}2^{v-p}$. The old amplitude scale is at most
$R^{o(1)}(1+R^{-10\theta_1}2^{t-p})$. The new angular cutoffs
have derivative scale at most $R^{o(1)}(1+R^{-2\theta_1}2^{p-a})$.
The inequalities
\[
 t-v\le\sigma N,\qquad 2p-v-a\le\sigma N
\]
give strict powers of slack for both amplitude derivatives and the
higher phase derivatives. Repeated angular integration by parts is
therefore uniform. The inserted cutoffs do not depend on $s$.
Radial integration by parts gives the final equation of \eqref{cg:edges}.
Any already separated radial coefficients have bounded normalized
fixed-order derivatives and cause the same estimate.

Partition into target cells. On each four-cell product expand only
the smooth pair-localization kernel in the four normalized spatial
variables. Do not expand or differentiate the spatially discontinuous
endpoint tests. The target displacement changes each relation by
$R^{o(1)}2^{-p}$ because $q_0+E\ge p$. The normalized spatial
derivatives of the smooth kernel are bounded, uniformly in the four
labels and in the angles. Its Fourier coefficients consequently have
a summable uniform majorant. Every endpoint character depends only
on its own cell and Fourier index, independently of the partner.
Coefficients vanish unless the cell centers satisfy the relations
with the reserved enlarged windows.

For a fixed Fourier index write \(I=(i_1,i_2)\) and \(J=(j_1,j_2)\).
Set \(w_I=\mu_{Q_1}(Q_{i_1})\mu_{Q_2}(Q_{i_2})\), and let
\(T_I\) and \(T'_J\) be the corresponding products of two
conditional transforms, at \((\theta,s)\) and \((\omega,s)\).
Both products retain the actual masks. The row and column characters
may differ. Regularity gives
\(w_I=2^{-2[M(p,q_0)-M(a,z)]+o(N)}\) on occupied pairs.
After dividing out the summable coefficient majorant, we have
\begin{align*}
 &\left|\sum_{I,J} w_Iw_J K_{IJ}T_I\overline{T'_J}\right|\\
 &\quad\le
 2^{\delta-2[M(p,q_0)-M(a,z)]+o(N)}
 \frac{\sum_I w_I|T_I|^2+\sum_J w_J|T'_J|^2}{2}.
\end{align*}
Indeed \(2|T_IT'_J|\le |T_I|^2+|T'_J|^2\) on each edge.
Integrate now in both angles and in \(s\). For each family the
weighted average of the squared conditional norms of each endpoint
weight is at most one, since the characters have modulus one.
This gives \eqref{cg:degree-multiplier} after normalization.

If a test anchored at depth at most $(p,q_0)$ fails at an angle,
the corresponding conditional transform is zero there. A normalized
derivative of its cutoff has the same support implication. Thus
passing-candidate degree bounds remain valid throughout this
argument. After the positive diagonal expression has been obtained,
spatially scalar factors can be bounded by their uniform suprema.
Their removal before diagonalization would not be justified.
\end{proof}

\begin{lemma}[The first-neighbor test]\label{cg:first}
Let \(a\le j<p\) with \(j\le c-C_d\theta_1N\), for a sufficiently
large dimensional constant \(C_d\). Restrict to
\(|\Delta X|\asymp2^{-j}\), \(|\Delta V|\lesssim2^{-z}\).
There are prepared parallel tests at anchor \((p,q_0)\), of angular
length \(p-j\), for which the first-neighbor degree is at most
\begin{equation}\label{cg:first-degree}
 R^{O_d(\theta_1)+o(1)}
 2^{M(p,q_0)-M(j,z)-h(p-j)}.
\end{equation}
\end{lemma}

\begin{proof}
When \(p-j=O_d(\theta_1N)\) the count of all labels suffices.
Otherwise, on the angular support in \eqref{cg:edges} we have
\[
 |\xi_i(\theta)\cdot\Delta X|
   \lesssim R^{O_d(\theta_1)}2^{-p}+R^{o(1)}2^{-c}.
\]
Thus the direction of \(\Delta X\) is close to a unit normal to
the strictly convex section. The Hessian of
\(\xi(\theta)\cdot\Delta X\) is definite there, with eigenvalues
of size \(2^{-j}\) up to subpower factors. Adding
\(F(\theta)\cdot\Delta V\) perturbs it by \(R^{o(1)}2^{-c}\).
Cover this angular set by \(R^{o(1)}\) convex patches of subpower
inverse diameter on which definiteness persists, using the third
derivative bound. On each patch the gradient has inverse Lipschitz
constant at most \(R^{o(1)}2^j\). The candidate difference therefore
restricts the angle to subpower many caps of radius
\(R^{O_d(\theta_1)}2^{j-p}\).
The candidate annulus meets boundedly many \((j,z)\)-rectangles and
contains at most \(2^{M(p,q_0)-M(j,z)+o(N)}\) fine labels.
Averaging against the original endpoint direction law gives
\eqref{cg:first-degree}.  Here \(p-j\le p-a\le B\), since the
short interval has \(t-a\le2B\).

Markov's inequality with the reserved small power, followed by the
nested window construction, gives the test in both orientations.
Fine-cell errors fit its margin because \(q_0\ge p-E\).
Summing the deletion over the finite polynomial catalogue and the
original source masses requires no conditional direction law.
If the threshold is less than one, a passing label has no neighbor
in this annulus.
\end{proof}

\subsubsection{Ordinary and crossing prefixes}\label{cg:prefixes}

For fixed incoming height \(z\), define the continuous account
\begin{equation}\label{cg:J}
 J_z(i)=
 \begin{cases} A(i,z),&i\le c=z+E,\\ U(i),&i\ge c.\end{cases}
\end{equation}

\begin{prop}[Central prefix graph]\label{cg:prefix}
Assume \(z\ge B\), \(t-z\le B\), the localization hypotheses
and the prepared tests above, including the current-start projection
tests specified below.
The physical move from \((a,z)\) to \((p,q_0)\) has multiplier at most
\begin{equation}\label{cg:prefix-bound}
 R^{O_d(\theta_1)+o(1)}
 2^{2A(a,z)-2A(p,q_0)+\kappa},
 \qquad
 \kappa\le
 \begin{cases}
 k_{J_z}(a,p),&p\le c,\\
 \frac43 k_{J_z}(a,p),&p>c.
 \end{cases}
\end{equation}
After this physical move, an admissible increase of the normal height
can be made by weighted Jensen and the monotonicity of \(G\).
\end{prop}

\begin{proof}
The normalization identity that will be used is
\begin{equation}\label{cg:G-identity}
 G(a,z;t)=2t+(2h-1)z-2C(a,z)-\mathfrak s(a,z;t),
 \quad \mathfrak s(a,z;t)=(h-1)(2z-t-a)_+.
\end{equation}
For \(q_0=\max(z,p-E)\), one has
\(\mathfrak s(p,q_0;t)\le\mathfrak s(a,z;t)\). This follows directly
when \(q_0=z\), and when \(q_0=p-E\) the former quantity is zero.
Thus the exponent in \eqref{cg:degree-multiplier}, before the degree,
is at most
\begin{equation}\label{cg:normal-height-gain}
 2A(a,z)-2A(p,q_0)-(2h-1)(q_0-z).
\end{equation}

Split at \(s_0=\min(p,c)\). Take \(C_*>C_d+10\) with \(C_d\)
as in Lemma~\ref{cg:first}. Before inserting any fine relation,
use smooth spatial cutoffs \(\chi_i\) equal to one for
\(|\Delta_{i,X}|\le R^{C_*\theta_1}2^{-s_0}\) and zero beyond
twice that radius. Write
\[
 1=\chi_1\chi_2+(1-\chi_1)\chi_2+(1-\chi_2).
\]
In the last two terms there is a designated displacement of size
\(2^{-j}\), \(a\le j\le s_0-C_d\theta_1N\), after a smooth annular
decomposition. The first annulus may be enlarged by a fixed factor.
Interchanging the pairs if needed, call the designated displacement
the first. These cutoffs have bounded derivatives in the normalized
\((p,q_0)\)-cell coordinates.

\emph{A large displacement before the boundary.}
Suppose \(p\le c\), so \(q_0=z\). Apply Lemma~\ref{cg:first}
to the first displacement.
Once that column is fixed, the radial equation and the \(h\) angular
equations determine the second \(X\)-coordinate for each \(V\).
Indeed the matrix with rows \(\xi,\xi_1,\ldots,\xi_h\) is invertible.
Changing \(V\) throughout the original normal cell changes this
solution by at most \(R^{o(1)}2^{-c}\), with \(c\ge p\).
The enlarged windows allow \(R^{O_d(\theta_1)+o(1)}\) second
labels. The first degree exponent is
\begin{equation}\label{cg:ordinary-degree}
 \begin{split}
 M(p,z)-M(j,z)-h(p-j)
 &=A(p,z)-A(j,z)\\
 &\quad -(h-1)\bigl[(p-z)_+-(j-z)_+\bigr]
 \le A(p,z)-A(j,z).
 \end{split}
\end{equation}
Together with \eqref{cg:normal-height-gain}, this gives the desired bound
for the terms with a large displacement.

\emph{A large displacement across the boundary.}
Now let \(p>c\). The first degree exponent is
\begin{equation}\label{cg:cross-first}
 \delta_1=m(p)-M(j,z)-h(p-j).
\end{equation}
Write \(\widetilde\Delta_i=(\Delta_{i,X},2^{-E}\Delta_{i,V})\).
With the first column label fixed, the second center solves
\[
 \widetilde\Gamma_i(\omega)\cdot\widetilde\Delta_2
     =O(R^{5\theta_1}2^{-p}),\qquad
 \widetilde\Gamma(\omega)\cdot\widetilde\Delta_2
     =\tau+O(R^{5\theta_1}2^{-p}),
\]
where \(\tau=-\widetilde\Gamma(\theta)\cdot\widetilde\Delta_1\).
Here \(\theta,\omega\) are still independent. The second candidate
lies in a thickened translate of \(N_\omega\). Its \(\Delta_{2,X}\)
varies by at most \(R^{o(1)}2^{-c}+O(R^{6\theta_1}2^{-p})\)
as \(\Delta_{2,V}\) varies over the normal cell. Thus the candidates
lie in \(R^{O_d(\theta_1)+o(1)}\) compressed \(c\)-cubes for
every offset \(\tau\).

Put
\begin{equation}\label{cg:L-profile}
 L(i)=m(i)-(h+1)i,
\end{equation}
and let \(b\) be its last minimum on \([c,p]\).
Write \(\ell=p-c\), \(r=p-b\), and \(H=L(p)-L(b)\).
The projection tests are on \([c,b]\) and \([b,p]\).
On the first interval \(\mathcal E(c,b)=m(b)-m(c)\), so that
\(m(b)-m(c)-e(c,b)\le(h-1)(b-c)\). On the second,
\[
 \mathcal E(b,p)=(h+1)r,\qquad m(p)-m(b)=(h+1)r+H,\qquad
 e(b,p)\ge\max(2r,r+H).
\]
Thus \(m(p)-m(b)-e(b,p)\le(h-1)r+\min(H,r)\).

Coarsen the affine tube to depth \(b\) and count the passing
\(b\)-labels in each compressed \(c\)-cube. Inside each of these
labels count the passing \(p\)-labels. At each level a passing
candidate in the tube certifies its enlarged translate through that
candidate, using its original ancestor and original conditional mass.
This also works for the reverse degrees. An interval of length less
than \(\nu_0N\) can be counted trivially at cost
\(O_d(\nu_0N)=O_d(\theta_1N)\) in the exponent, at most twice.
Multiplying the two counts gives
\begin{equation}\label{cg:cross-second}
 \delta_2\le(h-1)\ell+\min(H,r),
 \qquad \min(H,r)\le\min\{\ell,\tfrac23 k_U(c,p)\}.
\end{equation}
For the second assertion use
\(k_U(c,p)\ge U(p)-U(b)=H+r/2\).

The exact account identity for \eqref{cg:cross-first} is
\begin{equation}\label{cg:cross-account}
 \delta_1=U(p)-A(j,z)+\frac\ell2
                    -(h-1)\bigl[c-\max(j,z)\bigr].
\end{equation}
Combining \eqref{cg:cross-second}, \eqref{cg:cross-account}, and the
gain \(-(2h-1)\ell\) in \eqref{cg:normal-height-gain}, the charge is at most
\[
 U(p)-A(j,z)-(h-\tfrac12)\ell
                  +\min\{\ell,\tfrac23 k_U(c,p)\}.
\]
For \(k,\ell\ge0\) and \(h\ge1\),
\begin{equation}\label{cg:cross-scalar}
 \min\{\ell,\tfrac23 k\}-(h-\tfrac12)\ell\le\tfrac13 k.
\end{equation}
For \(h=1\) split at \(k=3\ell/2\). Increasing \(h\) only improves
the inequality.  The resulting charge is at most
\(U(p)-A(j,z)+\tfrac13 k_U(c,p)\le\tfrac43k_{J_z}(a,p)\).

\emph{Two small displacements.}
For \(\chi_1\chi_2\) use the spatial part of
Lemma~\ref{cg:localization-lemma} directly at \((s_0,z)\).
No fine angular cutoffs have been inserted in this term.
The kernel has bounded derivatives in the coarse spatial variables.
Both row and column degrees are \(R^{O_d(\theta_1)}\) by the two
horizontal support bounds. If \(s_0=a\), use the same smooth expansion
on the parent itself. By \eqref{cg:normal-height-gain} the multiplier
is at most
\[
 R^{O_d(\theta_1)+o(1)}2^{2A(a,z)-2A(s_0,z)}.
\]
This treatment includes the entire region in which the Hessian of
the angular phase might become singular. If \(s_0=p\) we are done.
Otherwise \(s_0=c\), and the diagonal starts on actual compressed
cubes of depth \(c\). Retain the necessary tests and apply the
localized estimate at \(p\), permissible since \(2p\le t+a\le t+c\).

On either segment \([c,b]\) or \([b,p]\) let \(l\) be the length,
\(u\) the entropy increment and \(e\) the projection gain.
The first candidate satisfies the \(h\) derivative equations.
Inside one coarse cube the resulting strip is covered by
\(R^{O_d(\theta_1)+o(1)}2^l\) translates of \(N_\theta\)
at the finer resolution, by subdividing the one free radial
coordinate. Each occupied translate uses its own passing witness.
For the second candidate the radial offset is fixed once the first
has been chosen. The same argument as for the large displacement
applies with \(N_\omega\). The two degree exponents therefore sum
to at most \(2u-2e+l\). One can count the first labels at both
resolutions before counting the second labels for each fixed first
one. This keeps the offset fixed when the second count is refined.

The normalization ratio over the segment is \(2^{2l}\) and the
two relative masses give \(2^{-2u+o(N)}\). Subtracting
\(2Sl-2u\), the corresponding difference of \(2U\), leaves
\begin{equation}\label{cg:late-excess}
                    2\{u-e-(h-1)l\}.
\end{equation}
This is nonpositive on the first segment. On the second it is at most
\[
 2\min(H,r)\le\tfrac43(H+r/2)\le\tfrac43 k_U(c,p)
                         \le\tfrac43 k_{J_z}(a,p).
\]
Since \(A(c,z)=U(c)\), this proves \eqref{cg:prefix-bound} also for
the small-displacement term. The height assertion follows by weighted
Jensen as detailed below.
\end{proof}

\begin{lemma}[Raising the actual height]\label{cfix:height}
Let $q_0=\max(z,p-E)$ and let $q\ge q_0$ be a feasible target
with $A(p,q)\le A(p,q_0)$. A central prefix bound at $q_0$ with
raw charge $\alpha k_{J_z}(a,p)$, $\alpha\le2$, gives a bound at
$q$ with charge
\[
 \alpha k_{J_z}(a,p)-2[A(p,q_0)-A(p,q)].
\]
In particular, $q=d_z^x(p)$ gives at most
$\alpha k_{F_x^z}(a,p)\le\alpha k_{F_x}(a,p)$.
The same assertion holds with the static lower envelope.
\end{lemma}

\begin{proof}
Apply weighted Jensen inside each $q_0$-cell. Conditional squared
norms satisfy the exact identity
$\sum_Q\mu_{Q_0}(Q)\|f\|_{L^2(\mu_Q)}^2
=\|f\|_{L^2(\mu_{Q_0})}^2$. After the diagonal estimate the
angular integrands are nonnegative, and $G(p,q;t)$ is nondecreasing
in $q$. The normalized envelope at $q_0$ is therefore bounded by
the admissible envelope at $q$, with factor at most one. Rewriting
its old account $2A(a,z)-2A(p,q_0)$ relative to
$2A(a,z)-2A(p,q)$ gives the displayed credit. Since
$J_z(p)=A(p,q_0)$, inequality \eqref{gen-prefix-credit} proves the
last claim. All old masks are retained during this refinement;
only masks with both anchors reached are subsequently removed.
The ordinary or forced catalogue must supply the target-height
barrier independently of this analytic argument.
\end{proof}

\subsubsection{Forced prefixes and reset tests}\label{cg:forced}

Each auxiliary projection test is assigned to its pivot owner \(p\),
rather than being assigned a separate recursive step.  The tests for a
prefix \([s,p]\) have endpoints \(b\le p\), anchors \((b,b-E)\),
and lengths \(X\le p-s\).  In an admissible current window they satisfy
\begin{equation}\label{cg:owner-budget}
 p+X\le t.
\end{equation}

\begin{lemma}[Owner activation and reset completion]\label{cg:owner}
Suppose an unreached auxiliary test of owner \(p\), originally based
after depth \(r\), blocks stationary phase at depth \(a\).
Thus \(2X\ge t-a\), up to the reserved buffers.
Then the entire prefix to \(p\) is an admissible midpoint graph and
all its auxiliary anchors are reached there.  Choose the smallest
blocking pivot.  Every remaining factor then satisfies the bandwidth
required by Lemma~\ref{cg:localization-lemma}.

To obtain the current-start charge in Proposition~\ref{cg:prefix}, it
suffices to attach to each owner the last-\(L\)-minimum two-test pair
for every admissible reset start
\begin{equation}\label{cg:reset-range}
 \max(r,p-X_*)\le s\le p,
\end{equation}
where \(X_*\) is that owner's maximum allowed angular length.
Include the analogous first-neighbor annuli and crossing boundaries
whose lengths do not exceed \(X_*\).  This completion introduces only
polynomially many tests and no larger angular length.
\end{lemma}

\begin{proof}
The two length inequalities give
\begin{equation}\label{cg:activation}
 p\le t-X\le(t+a)/2,
 \qquad r\le p-X\le t-2X\le a.
\end{equation}
An auxiliary anchor \((b,b-E)\) is reached at \((p,p-E)\).
If another owner \(q\ge p\) carries length \(Y\), then
\(Y\le t-q\le t-p\).  An owner \(q<p\) is not blocking by the
choice of \(p\), so \(Y<(t-a)/2\le t-p\).
The smoothing margins supply the required strict slack.
Already reached auxiliary factors are scalar because
\(b\le a\) implies
\(b-E\le a-E\le z\).  They can first be removed on the diagonal.

At an activation \eqref{cg:activation} gives \(a\ge p-X_*\).
The completed family therefore contains the two tests based at the
current \(a\).  Each reset length is at most \(p-s\le X_*\),
and each endpoint remains at most \(p\).  The same is true of a
crossing boundary \(c\ge a\) and of its first-neighbor annuli.
Proposition~\ref{cg:prefix} now applies with the current account.
All these factors become scalar at the same pivot.  Summing their
preparation losses and derivative product factors costs only a
polynomial.  A reset test may activate the owner earlier, but the same
argument still applies and creates no additional owner.
\end{proof}

\begin{remark}\label{cg:reset-necessity}
The reset completion is substantive.  Two aggregate plane thresholds
based at an earlier start do not automatically imply the optimal
conditional thresholds at a later start.  One may instead prove a
separate bound for the original owner's charge, but
\eqref{cg:activation} alone proves no such bound.  The completion
above allows the auxiliary tests to be removed together and avoids
requiring an individually free removal at every auxiliary anchor.
\end{remark}

For completeness, when no owner blocks at \(a\), ordinary
\(h\)-variable stationary phase is used only on annuli
\(j\le\min(t-2X_*,z+E)\), where \(X_*\) now denotes the
maximum surviving length. The derivative saving in
\eqref{odd-derivatives} supplies strict slack even at the
first equality. At the second equality the factor \(K_0\) in
the horizontal displacement supplies the required separation
from the normal error, as detailed in Lemma~\ref{st:far}.
Advance the close part to the
earlier frontier and recheck activation.  At the compressed boundary
use the near-caustic graph and its complementary one-variable
stationary-phase construction.  No definite \(h\)-variable Hessian is
asserted there.  The global priority-window lemma is used separately
to bound the forced charge in \eqref{cg:prefix-bound}. The activation lemma
establishes its analytic admissibility.

\section{Reducing the interval of scales}\label{reductions}

The graph estimates move the lower endpoint of the interval of
scales. To move the upper endpoint we use positivity. Here we
show how to choose between the two moves, and how to recover a
positive measure from an angular integral. The one case left for
Section~\ref{degenerate} is the loss of a definite Hessian at the
compressed boundary.

\subsection{The two reductions for positive measures}\label{odd-positiveSec}

An ordinary positive quantity has a single phase on its cell
product. It uses the true distance on a long interval and the
critical value of the central surface on a short interval. The
second kind of positive quantity, with an additional integration
before the bin masses are squared, is treated separately in
Section~\ref{pool:section}.

\subsubsection{A change of height}\label{pos:transport}

\begin{lemma}[Coarsening]\label{odd-transport}
For a short positive entry with initial height \(z_0\) use the
list selected at \(Q\) in \eqref{odd-coarse}. The passage to \(Q\)
with a relaxation of margins has logarithmic multiplier at most
\[
      2[A(a,z_0)-A(a,Q)]-2[A(t,z_0)-A(t,Q)]+o(N).
\]
\end{lemma}

\begin{proof}
Suppose \(Q<z_0\), so \(Q\ge t-E\). On one side let
\(\beta,\gamma\) be the probabilities conditional on the original
\((a,z_0)\)-cell and its \((a,Q)\)-ancestor, respectively. For a
\((t,Q)\)-cell \(L\) inside that ancestor of positive \(\beta\)-mass
(so that \(L\) meets the \((a,z_0)\)-cell in a single occupied
\((t,z_0)\)-cell), \eqref{odd-regular} gives
\[
  \frac{\beta(L)}{\gamma(L)}
   \le 2^{\Delta M_a-\Delta M_t+o(N)},\qquad
  \Delta M_i=M(i,z_0)-M(i,Q).
\]
On \(L\) take the new weight
\(\gamma(L)^{-1}\int_L f\dd\beta\), zero if \(\beta(L)=0\).
Its squared \(L^2(\gamma)\) norm is at most the displayed
bound by Cauchy--Schwarz.

Couple the original weighted law on each \(L\) to the new one
by their normalized product. The coupled endpoints differ by
\(O(2^{-t})\) in \(X\) and \(O(2^{-Q})\) in \(V\).
Consequently their contributions to the normalized displacement
differ by \(O(2^{a-t})\). This changes the critical angle by
at most \(R^{o(1)}2^{a-t}\), and \(\Phi\) by
\(R^{o(1)}2^{-t}\). The enlarged product meets the same separation
requirements, with the allowed enlargement of constants.
By Lemma~\ref{cat:containment} every required anchor is unchanged.
The angular changes are within the next margins. Thus each old
passing pair gives new passing pairs with phase in a subpower
number of neighboring bins. This argument uses the product of the
two couplings, even though acceptance is a joint condition.
The bin comparison and the two squared norm bounds give
\(2(\Delta M_a-\Delta M_t)+o(N)\) in the logarithm before
normalization. Lemma~\ref{gen-coarsening-account} proves the
claim.
\end{proof}

\subsubsection{Moving the covector}\label{pos:moving}

The following facts will also be used on the way back to positive
quantities. In a long product write the supporting covector as
\(\eta(\theta(D),w(D))=\nabla\rho(D)\).
Here and below we allow \(R^{o(1)}\) in the scale of a separated
displacement. When \(|D_X|\asymp2^{-a}\) and
\(|D_V|\le R^{\eta+o(1)}2^{-a-B}\), we have
\begin{align}
 |\rho_{XX}|+|\rho_{VV}|&\le R^{o(1)}2^a,\qquad
 |\rho_{XV}|\le R^{\eta+o(1)}2^{a-E},\label{pos:hess}\\
 |\theta_X|+|w_V|&\le R^{o(1)}2^a,\quad
 |\theta_V|\le R^{\eta+o(1)}2^{a-E},\quad
 |w_X|\le R^{\eta+o(1)}2^{a-B}. \label{pos:angle}
\end{align}
In fact at \(D_V=0\) differentiate \(F(\theta(D_X,0))\)
in \(X\), using the sheared coordinates of Lemma~\ref{geo:patch}.
Extend to the belt by the third derivative bound for the norm.
The angle \(\theta\) is read off from the \(X\)-component of
the covector, and \(w\) vanishes on \(D_V=0\). This proves
\eqref{pos:hess}--\eqref{pos:angle}. The bounds persist with
fixed derivatives in \(2^aD_X,2^{a+B}D_V\), using higher
derivatives of the same identities. In particular
\(|\rho_V|\le R^{\eta+o(1)}2^{-E}\). On this product
\begin{equation}\label{pos:replace}
 |\rho(D)-\Phi(D)|\le R^{2\eta+o(1)}2^{-a-2B},\qquad
 |\theta(D)-\Theta(D)|\le R^{2\eta+o(1)}2^{-2B}.
\end{equation}
Indeed the tangential critical equation changes by at most
\(R^{2\eta+o(1)}2^{-a-2B}\) at fixed angle, by
\eqref{geo:quadratic} and \(|w||D_V|\). Apply the inverse
Hessian bound on the critical branch, and use the same value
comparison for the phases. In a central product one uses
\(\nabla\Phi=\Gamma(\Theta)\) and the derivative bounds of
Section~\ref{os:states} in the compressed displacement coordinates.

\subsubsection{The positive suffix}\label{pos:suffix}

For the current interval \([a,t]\) put \(L=D_z\) and
\(q=d_z(p)\) in the long case, \(L=F_x^z\) and \(q=d_z^x(p)\)
in the short case, where \(p\) is the ordinary pivot.
In the isotropic case \(q=p\) and \(L(i)=A(i,i)\).
Set
\begin{equation}\label{pos:cost}
 e=\begin{cases}
 \tfrac23 c_{F_x}(p,t)&\text{short, }p-E\ge x\ge z,\\
 c_L(p,t)&\text{otherwise}.
 \end{cases}
\end{equation}

\begin{prop}\label{odd-suffixprop}
If \(2p>a+t\), the incoming positive quantity on \([a,p]\)
before any further coarsening bounds the present one with
multiplier \(R^{O_d(\rho_0)+o(1)}2^e\). The left spatial labels
are unchanged and we pass to the next margins.
\end{prop}

\begin{proof}
Partition into products of \((p,q)\)-cells. Retain just the
products \(C\times D\) containing at least one pair passing the
parent conditions, called a witness. Write \(u_C,v_D\) for the
conditional \(L^2\) norms of the original weights on these cells;
they do not depend on the other cell. On a retained product
keep precisely the endpoints which occur in some passing pair
in this product. Use these two indicators with the original
weights against the full conditional laws \(\alpha_C,\alpha_D\).
Their product dominates the accepted pairs.
Measurability follows by completed projections as in
Section~\ref{odd-buffers}. The enlarged conditional image will
be denoted by \(\gamma_{CD}\).

\paragraph{Filling the product at the child.}
In a long state \(q\ge a+B\), so the entire retained product
lies in the enlarged belt. By \eqref{pos:angle} and
\(\max(a+B,p-E)\le q\le p+B\), its angular oscillations are at most
\[
       R^{\eta+o(1)}2^{a-p},\qquad R^{\eta+o(1)}2^{a-q},
\]
in \(\theta,w\), respectively. The phase varies by at most
\(R^{\eta+o(1)}2^{-p}\). In a short state the same first and
last estimates follow from \(q+E\ge p\). For a change of phase
use \eqref{pos:replace} and \(p-a\le2B\). The isotropic
estimates follow directly from the derivative bounds on \(\rho\).

Every pair in a retained product passes the child conditions at
the next margins. In fact the spatial anchors fit in \((p,q)\)
by the ordinary and containment lemmas of Section~\ref{sec:schedule}:
the long suffix child uses its own range ending at \(p\), and in
the short case its height path is bounded by the old one through
\(p\). In each case include the universal tests since \(b-E\le
p-E\le q\) for \(b\le p\). The lengths of these child tests are
at most \((p-a)/2\) and \(q-a\ge(p-a)/2\) when \(w\) occurs.
Thus even a single witness verifies the child conditions on the
whole product. This assertion concerns only the child, whose
cutoffs have shorter lengths.

\paragraph{The local Fourier estimate.}
We claim
\begin{equation}\label{odd-localfour}
 \int_{|\lambda|\le2^t}|\widehat\gamma_{CD}(\lambda)|^2
                      \dd\lambda
 \le R^{O_d(\rho_0)+o(1)}2^{p+e}u_C^2v_D^2.
\end{equation}
Below \(2^p\) use the mass bound. For \(\lambda=2^n s\),
\(p\le n\le t,\ 1/2\le |s|\le1\), put
\[
 r=\max(q,n+a-q)\ \text{ in a long state},\qquad
 r=q\ \text{ otherwise}.
\]
Here and below a long state excludes the isotropic case unless
expressly indicated. We have \(q\le r\le p+B\) when anisotropic.
In the long case this follows from \(2p\ge n+a\) and
\(q\ge p-E\). Subdivide each normal side of \(C,D\) to
depth \(r\); let \(L'=2^{r-q}\) and
\[
             W=2^{M(p,r)-M(p,q)}.
\]
Write \(c_i,d_j\) for the centers of the fine cells, with
\(i,j\in\{0,\ldots,L'-1\}^h\), and \(c,d_0^*\) for the two
coarse centers. With a single cell take \(L'=W=1\).
Let \(\Psi\) denote the current phase as a function of displacement.
Use the row and column covectors
\[
          u_i=\nabla\Psi(c_i-d_0^*),\qquad
          u'_j=\nabla\Psi(c-d_j).
\]
The letters \(u_i,u'_j\) here are vectors, distinct from the
conditional norm \(u_C\).

For \(x,y\) in row \(i\) and column \(j\) write
\begin{equation}\label{odd-rowphase}
 \Psi(x-y)=\Psi(c_i-d_j)+u_i\cdot(x-c_i)-u'_j\cdot(y-d_j)
                                      +\mathcal E_{ij}(x,y).
\end{equation}
On a fixed padding the remainder \(2^n\mathcal E_{ij}\)
is \(O(R^{2\eta+o(1)})\) with all fixed derivatives in normalized
fine spatial variables and in \(i/L',j/L'\). In a short state
use the compressed variables, \(r+E\ge p\), and \(2p\ge n+a\).
The isotropic assertion uses the same Taylor formula.
In a long state use
\begin{equation}\label{pos:heights}
          2p,\ 2r,\ r+q,\ p+q+E\ \ge n+a .
\end{equation}
The first two control the quadratic Taylor error at
\(c_i-d_j\). The linear correction in the horizontal covector
coming from the opposite coarse center is at most
\(R^{\eta+o(1)}2^{a-E-q}\); its normal counterpart is at most
\(R^{o(1)}2^{a-q}\). The last two inequalities pay for these
by \eqref{pos:hess}. In the integral Taylor remainders every
normalized index derivative moves \(D_V\) by \(O(2^{-q})\),
and \(q\ge a+B\), so the differentiated Hessian estimates
there apply without further losses.

\paragraph{What is fixed on a row.}
For each row that occurs choose one witness with first endpoint
in the row. The \((p,r)\) projection test to \(n\) at that
witness is available by Section~\ref{sec:schedule}. Its angular
changes in passing to \(u_i\) are at most
\(R^{\eta+o(1)}2^{a-p}\), and in a full chart also
\(R^{\eta+o(1)}2^{a-q}\) for the normal coordinate.
By \eqref{pos:heights} these are within the test margins
of lengths \(n-p,n-r\) when used. In particular the angular
change in the projected difference on the fine row costs at most
\[
 R^{2\eta+o(1)}
 \big(2^{a-2p}+2^{a-r-q}+2^{a-E-p-q}\big)
       \lesssim R^{2\eta+o(1)}2^{-n}.
\]
When \(n-r\le B\) the central test is sufficient, by the
comparison after \eqref{co:collision}. The central and
isotropic cases cost \(R^{o(1)}2^{a-2p}\) directly.
Thus for the measure \(J_{r,n}(\cdot,\theta_i)\alpha_{C_i}\)
on this row the bin sum for \(u_i\cdot x\) is at most
\(R^{O_d(\rho_0)+o(1)}T(p,r;n)\), where \(\theta_i\) denotes the
tangential angle of \(u_i\).

Moreover, every kept endpoint on the row has its \emph{own}
witness in \(C\times D\). Each required microsegment lies in
\([r+E,n]\subset[p,n]\); the angular movement from this witness
to \(u_i\) is within its margin too. Therefore \(J_{r,n}=1\)
on the row weights at \(\theta_i\).

Here we have used the scalar collision test at the new angle,
which lies outside its failure set by the initial enlarged
exclusion and the intervening margin gaps. Thus it uses
\(J^{(1)}\) at that angle. Alternatively one may keep the
selector at the witness and enlarge the window as above.
The identical argument applies to columns, with reflected
angles as necessary.

\paragraph{The complete grid.}
Expand the exponential of the remainder in \eqref{odd-rowphase}
in the two normalized spatial variables and the two normalized
indices as in Section~\ref{odd-sp}. The sum of the suprema of
the coefficients in \(s\) is \(R^{O_d(\eta)+o(1)}\).
The index characters multiply individual rows and columns by
unimodular constants. The remaining matrix is
\[
            \mathsf M_{ij}(s)=\exp(i2^ns\Psi(c_i-d_j)).
\]
On the complete normal grids, uniformly for \(1/2\le|s|\le1\),
\begin{equation}\label{odd-matrix}
          \|\mathsf M(s)\|_{\ell^2\to\ell^2}^2
                \le R^{o(1)}(L')^h .
\end{equation}
The assertion is immediate for \(L'=1\), so assume \(L'>1\).
Then \(\Psi=\rho\) and \(2^{n+a-2r}=1/L'\).
The \(VV\)-block of \(2^{-a}\rho''\) is uniformly positive
definite up to subpower factors throughout the padded product.
Indeed the displacement makes an angle bounded away from zero
with the normal space, and the only null line of the Hessian is
the displacement line.

Partition the rows into a subpower number of blocks of diameter
at most \(c L'\), where \(c^{-1}=R^{o(1)}\) is large enough
for the gradient bound below. Single rows are allowed.
Extend the columns by multiplication by a fixed smooth function
of \(j/L'\), equal to one on the grid and supported in its padding.
In the inner product of rows \(i,i'\) in a block the phase
difference \(\psi(y)\), with \(y=j/L'\), satisfies
\[
 R^{-o(1)}|i-i'|\le|\nabla_y\psi|
 \le R^{o(1)}|i-i'|,\qquad |\nabla_y\psi|\le L'.
\]
The first pair of inequalities follows by integrating the
definite normal Hessian between the rows, with scale
\(L'2^{n+a-2r}=1\). Take \(c\) small for the last one.
Every higher derivative is bounded by \(R^{o(1)}|i-i'|\),
since each additional derivative costs \(2^{a-q}\le1\).
In Poisson summation with mesh \(1/L'\), the zero mode is
bounded by \(R^{o(1)}(L')^h(1+|i-i'|)^{-T}\) by integration by
parts. For the mode \(m\ne0\), the gradient after subtracting
\(2\pi L'm\) has size at least \(L'|m|\), and the bound is
\(R^{o(1)}(L')^h(L'|m|)^{-T}\). Take \(T>2h+2\).
Schur's test and summation over the row blocks prove
\eqref{odd-matrix}. Restricting rows or columns to occupied
indices is then harmless. There is no joint indicator on the matrix.

\paragraph{Paying for the rows.}
A term in the separated series has row vector
\(\alpha_C(C_i)F_i(s)\), where \(F_i\) is the transform of
the conditional row weight in direction \(u_i\), multiplied
inside by a spatial character independent of \(s\). By
Lemma~\ref{odd-fourth} at the fixed row angle,
\[
 \|F_i\|_{L^4_s}^2\le R^{O_d(\rho_0)+o(1)}T(p,r;n)^{1/2}
                                      \|f\|_{L^2(\alpha_{C_i})}^2.
\]
Since \(\max_i\alpha_C(C_i)\le R^{o(1)}W^{-1}\),
\eqref{odd-normbudget} bounds the \(L^2_s\) norm of the squared
row-vector length by
\[
        R^{O_d(\rho_0)+o(1)}W^{-1}T(p,r;n)^{1/2}u_C^2 .
\]
Use the same estimate for columns, apply \eqref{odd-matrix} at
each \(s\), and use Cauchy--Schwarz in \(s\). Summing the
separated series by the triangle inequality before squaring,
we obtain for the band
\[
 R^{O_d(\rho_0)+o(1)}2^n(L')^hW^{-2}T(p,r;n)\,u_C^2v_D^2.
\]

To see the gain from this estimate put
\(\Delta M=M(p,r)-M(p,q)\), \(\Delta C=C(p,r)-C(p,q)\).
If \(r>q\), we have \(q<p\) and \(r-p\le p-q\);
thus at least half of \([q,r]\) lies below \(p\).
The two slopes \(h-\tfrac12,\tfrac12\) give
\(\Delta C\ge h(r-q)/2\).

Minimality gives \(\Delta M\ge\Delta C\), so in all cases
\[
      h(r-q)-2\Delta M+A(p,r)
       =A(p,q)+h(r-q)-\Delta M-\Delta C\le L(p).
\]
For \(p\le j\le n\), both branches in \eqref{co:L} give
\(L_r(j)\ge\min_{[p,t]}L\). Indeed in the first branch \(r\)
is feasible in the row \(j\), also with a short ceiling since
then \(r=q\). In the second branch the two abscissae are
between \(p\) and \(t\), and their lower-edge heights are at
least \(r\). In the improved case in \eqref{pos:cost},
\(q=p-E\), \(j-B\le t-B\le q\), and
\(F_x^z(i)=F_x(i)=U(i)\) on \([p,t]\). Thus
\(L_q(j)=U(p)/3+2U(j)/3\) even at \(j=p\).
These facts and \eqref{odd-projectionbound} prove
\eqref{odd-localfour} after summing the bands.

\paragraph{The final positive comparison.}
Group the retained products according to the \(2^{-p}\)-bin
of their center phase. In each group add their relative masses
times \(u_Cv_D\) to obtain \(W_l\). A squared sinc majorant
at \(2^{-t}\), followed by Minkowski in the Fourier integral
and \eqref{odd-localfour}, bounds the sum of squared fine-bin
masses of group \(l\) by
\(R^{O_d(\rho_0)+o(1)}2^{p-t+e}W_l^2\).
At most \(R^{O(\eta)+o(1)}\) groups meet any fine bin.

Conversely the weights constant on \(C,D\) with values
\(u_C,v_D\) have parent norm at most one by
\eqref{odd-normbudget}. Every product in the group contributes
its entire weighted mass to the child within
\(R^{O(\eta)+o(1)}\) neighboring bins. Hence
\[
       \sum_l W_l^2\le R^{O_d(\eta)+o(1)}
                        2^{-P(a,z;p)}\PP(a,z;p).
\]
Finally \(P(a,z;t)-P(a,z;p)\le t-p\), as is seen by writing
\(\nu(a,z;t)=t-a-(h-1)(t-a-2(z-a)_+)_+\).
At a change from long to short, \(2(z-a)=2B\ge p-a\).
The estimate follows.
\end{proof}

\subsubsection{The positive prefix}\label{pos:prefix}

\begin{prop}\label{odd-prefixprop}
For the ordinary pivot \(2p\le a+t\) the positive quantity is
bounded by a sum of \(O(N)\) terms, up to a negligible error:
\begin{enumerate}
\item a bounded term;
\item an incoming positive quantity on \([a,v]\), with
\(a<v\le t-\sigma N\), the same spatial labels and multiplier
\(R^{o(1)}\), or \(R^{O_d(\eta)+o(1)}\) at the single change
of phase;
\item angular energy at the new left endpoint \(p\), height
\(q\), and multiplier
\[
  R^{O_d(\rho_0)+o(1)}2^{2A(a,z)-2A(p,q)+\alpha k_L(a,p)}.
\]
Here \(\alpha=1\) in a long or isotropic state and otherwise
is the current coefficient from Section~\ref{gen-ledger}.
\end{enumerate}
\end{prop}

\begin{proof}
Smooth the passing indicators in the sense of
Lemma~\ref{odd-shell}. A squared sinc majorant bounds the positive
quantity by
\[
 C2^{P(a,z;t)-t}\int_{|\lambda|\le2^t}
                       |\widehat{\lambda_0}(\lambda)|^2\dd\lambda.
\]
The mass estimate suffices below \(2^a\). On a band ending at
\(2^v\) with \(v\le t-\sigma N\), dominate the frequency indicator
by a smooth function whose inverse transform is bounded in
modulus by \(C 2^v(1+2^v|r|)^{-2}\). Apply the bin comparison
and \(P(a,z;t)-t\le P(a,z;v)-v\). The shorter list is contained
at the new margins, including the case where the upper endpoint
does not coincide with a block endpoint. When the phase changes
use \eqref{pos:replace} with \(v\le a+2B\).
This proves the second alternative.

For the upper bands use Lemma~\ref{odd-shell}. Perform the
ordinary graph estimate immediately, with all the factors still
present. In the full case use Proposition~\ref{fg:prefix}.
Indeed all lengths are at most \((t-a)/2\), the heights and
new tests are given by Lemma~\ref{odd-ordinary}, and
Lemma~\ref{sch:normal-factors} applies also to the ordinary
pivot: later normal owners have \(r_l\ge q\) by right comparison.
For the isotropic version use the same graph with a single
angular block.

In a central state \(q_0=\max(z,p-E)\le q\). Apply
Proposition~\ref{cg:prefix}, with \(p\le z+E\) if the
coefficient is one. Raise \(q_0\) to \(q\) by the diagonal
comparison at the end of Section~\ref{os:central}.
Equation~\eqref{gen-prefix-credit} gives the claimed multiplier:
the graph actually ends at height \(q_0\) with the physical
entropy there, and the difference \(A(p,q_0)-A(p,q)\) pays
for using the minimizing profile. This proves the third alternative.
\end{proof}

\paragraph{Entering the angular run.}
In the static full case with \(q\le U=t-B\), put
\(Z=z(p)\) from \eqref{odd-floor}. Then \(Z\ge q\).
Every normal factor with \(Y>t-Z\) has anchor \((b,s')\)
with \(b\le p\), \(s'<Z\): a later static owner obeys
\(r_b\ge Z\). Apply Lemma~\ref{odd-verticallemma} to the
positive diagonal, from \(q\) to \(Z\). The two relative
mass squares after \eqref{odd-normbudget} and the change of
\(\mathcal L\) give exactly \(2^{2A(p,q)-2A(p,Z)+o(N)}\)
apart from \(R^{O_d(\eta)}\).
If \(Z=U\), all \(Y>0\) factors are now scalar; perform
the change of phase in Section~\ref{os:central} and raise the
height to \(d_U(p)\). If \(q>U\) the full graph has already
made that change and \(q=d_U(p)\). Thus no separate positive
restart occurs before the first prescribed pivot has been reached.

\subsection{Stationary phase with the normal angles retained}\label{pa:section}

When a normal cutoff becomes active before its horizontal representative,
we resolve only the \(h\) central angular variables.  The remaining
\(h\) normal variables are kept in a Hilbert space throughout the
successive projection estimates.  This preserves normal cancellation
while allowing the upper frequency label to decrease.

\subsubsection{The chain and its geometric scales}\label{pa:chain-data}

We use the coordinates, accounts, and central map of
Section~\ref{cg:section}.  On the full belt \eqref{odd-belt}, write
\begin{equation}\label{pa:chart}
 \eta(\theta,w)=a(\theta,w)(\xi(\theta),F(\theta)+w),
 \quad a=1+O(|w|^2),\quad F=O(2^{-E}),\quad |w|\le R^{\eta+o(1)}2^{-B}.
\end{equation}
The differentiated bounds and the definite normal support Hessian hold
on a fixed extension of the chart, with constants \(R^{o(1)}\).
Absorb subpower factors in geometric bounds. Put
\(\delta=R^\eta 2^{-B}\) and \(w_*=t-B\).
The full angular normalization is \(2^{dt-2C(a,z)+B}\).

Here are the chain properties used in the analytic argument.  They are
requirements on the all-normal static catalogue.  Suppose
\begin{equation}\label{pa:initial-scales}
 p>\frac{t+a}{2},\qquad r\le\frac{t+a}{2},\qquad
 p-E\le r<w_*,
\end{equation}
and choose a shallow displacement annulus with
\begin{equation}\label{pa:j-range}
 a<j\le\min\{2p-t,t-2X_*,a+\theta_1N\}.
\end{equation}
The stationary expansions have the strict slack supplied by the nested
cutoff margins.  Set
\begin{equation}\label{pa:WH}
 W=\min(j+B,r),\qquad
 H_0=\min(w_*,t+j-r)=w_*+W-r.
\end{equation}
The chain is
\(b_1=p\le\cdots\le b_m\),
\(r_1=r\le\cdots\le r_{m+1}=H_0\), with \(b_{m+1}=t\).
Each \((b_i,r_i)\) and \((b_i,r_{i+1})\) is feasible, and
\begin{equation}\label{pa:early-chain}
 b_{i+1}\le r_{i+1}+E\quad(i<m).
\end{equation}
The chain length is bounded independently of \(N\).

At each normal refinement, a factor whose native normal length exceeds
\(t-r_{i+1}\) has both spatial anchors reached and is removed in
anchor order, except that the current test and its required witnesses
are retained.  The horizontal lengths are at most \(X_*\), with
\(X_*\le(t-j)/2\); the micro lengths satisfy this as well since
we are on a nonterminal interval. In particular
\[
 X_*-B\le t-H_0.
\]
Indeed \(t-H_0\ge r-j\ge p-E-j\ge(t-j)/2-E\).
The projection test on \((b_i,r_{i+1})\) is present and constant on
that parent label.  The child positive list is contained after the
direction changes proved below.  These are spatial as well as angular
conditions; a bound on a normal length alone does not reach a horizontal
anchor.

For the static account comparison write \(q_*=C_p+B\), where \(C_p\)
is the left priority neighbor, and let \(D_{q_*}\) be the constrained
row minimum of \(A\).  The chain supplies
\begin{equation}\label{pa:priority-data}
 \begin{gathered}
 q_*\le W,\qquad
 A(b_1,r_1)=D_{q_*}(p),\\
 A(b_i,r_i)\le A(b_i,r_{i+1}),\\
 \min_{b_i\le n\le b_{i+1}}A(n,r_{i+1})
       =A(b_{i+1},r_{i+1})\quad(i<m).
 \end{gathered}
\end{equation}
All equalities may have the usual regularity and mesh errors.
The projection bounds themselves are those of Lemma~\ref{odd-projection}
and \eqref{odd-projectionbound}, with the selectors from
Section~\ref{sec:tests}.

Several consequences will be used repeatedly:
\begin{equation}\label{pa:consequences}
 \begin{gathered}
 H_0\le p+E,\qquad H_0-r\le2(p-r),\\
 r_{i+1}\le\min(t-B,b_i+B),\qquad
 2(t-r_{i+1})\ge t-b_i.
 \end{gathered}
\end{equation}
The first two follow from \(j\le2p-t\) and \(r\ge p-E\).
For the last inequality use both bounds in the preceding minimum.

\subsubsection{The moving critical point}\label{pa:critical}

\begin{lemma}\label{pa:critical-lemma}
For a displacement \(D=(\Delta X,\Delta V)\) in the annulus
\(|\Delta X|\asymp2^{-j}\), the normal integration can be restricted to
\begin{equation}\label{pa:normal-displacement}
 |\Delta V|\lesssim R^{\eta+o(1)}
                         (2^{-j-B}+2^{-r}).
\end{equation}
On this restriction the \(h\)-variable critical point
\(\Theta(D,w)\) is nondegenerate on each signed branch.  Its critical
value \(\Phi(D,w)=\eta(\Theta(D,w),w)\cdot D\) has definite
\(w\)-Hessian of magnitude comparable to \(2^{-j}\).
After imposing the center cutoff \(|\nabla_w\Phi|\lesssim
R^{\eta/2}2^{-r}\), the remaining normal set lies in a ball
\(J\) with
\begin{equation}\label{pa:J}
 |J|\lesssim R^{h\eta+o(1)}2^{h(H_0-t)}.
\end{equation}
For every fixed multi-index \(\alpha\),
\begin{equation}\label{pa:critical-jets}
 |\partial_w^\alpha[\Theta(D,w)-\Theta(D,0)]|
       \lesssim_\alpha R^{o(1)}\delta^{2-|\alpha|}.
\end{equation}
\end{lemma}

\begin{proof}
The normal phase gradient is, up to bounded invertible factors,
\(\Delta V+O(\delta)[\xi\cdot\Delta X+(F+w)\cdot\Delta V]\).
Absorb its small coefficient of \(\Delta V\).
The native normal scales are at most \(R^{o(1)}2^{t-r}\),
including the belt cutoff. Outside \eqref{pa:normal-displacement}
the gradient is comparable to \(|\Delta V|\) and
\(2^v|\Delta V|\gtrsim R^{\eta-\sigma}2^{t-r}\).
Derivatives of order \(k\ge2\) of the phase without frequency
are \(O_k(R^{o(1)}(2^{-j}+|\Delta V|))\).
Their ratio to the gradient is
\(O_k(R^{o(1)}(1+2^{r-j}))\), with \(r-j\le t-r\).
Iterating integration by parts therefore gives negligible error.
The same elimination applies to a second, shorter horizontal
displacement using the larger scale \(2^{-j}\) in this bound.  This argument uses the original
parent height and does not assume that it equals \(W\).

Since \(r+E\ge p\) and \(E\le B\),
\[
 (2^{-E}+\delta)|\Delta V|
 \lesssim R^{O_d(\theta_1)}(2^{-j-E-B}+2^{-p}).
\]
This is small relative to \(2^{-j}\) on the buffered shallow annulus.
The tangential support Hessian is therefore definite.  The normal
Hessian before eliminating \(\theta\) has leading term \(a_{ww}\)
times a signed radial value of size \(2^{-j}\).  Its other terms are
\(O(\delta|\Delta V|)\).  The mixed block is
\(O(\delta2^{-j})\), so its Schur-complement correction is smaller.
This proves definiteness of \(\Phi_{ww}\).
Use a smooth cutoff on the gradient at the product center
with tolerance \(R^{\eta/2}2^{-r}\). Its sublevel set lies in
a ball of radius \(R^{\eta/2+o(1)}2^{j-r}\), by uniform
definiteness on a convex extension. Intersect with the belt of
radius \(O(R^{o(1)}\delta)\). This proves \eqref{pa:J}.
An enclosing smooth cutoff has scale \(R^{o(1)}2^{t-H_0}\).

For the last assertion put \(w=\delta\zeta\) in the tangential
critical equation.  Relative to its value at \(w=0\), that equation
and every fixed \(\zeta\)-derivative change by \(O(\delta^2)\)
after division by \(2^{-j}\).  The potentially larger normal
displacement is harmless because
\(\delta2^{j-W}\) and \(2^{-E}2^{j-W}\) are small by the preceding
estimate.  The implicit function theorem in these rescaled variables
gives \eqref{pa:critical-jets}.
\end{proof}

\begin{remark}\label{pa:jets-warning}
Only the first two normal derivatives in
\eqref{pa:critical-jets} are uniformly bounded as \(B\) varies.
For example the local phase
\([1+w^2g(\theta)](\cos\theta+wV)\) has a critical point whose
third derivative contains a nonzero multiple of \(V\).
The scale-dependent bound is essential when \(W<j\).
\end{remark}

\begin{lemma}[Composed masks and linearization]\label{pa:composition}
A mask of tangential length \(X\) and native normal length \(Y\),
evaluated at \((\Theta(D_0,w),w)\), has normal derivative scale at most
\begin{equation}\label{pa:mask-budget}
 R^{o(1)}\max\{\delta^{-1},D_X\delta,D_Y\},
\end{equation}
with the inherited smoothing allowances.  On a \((p,r)\)-product,
the phase can be linearized in the spatial variables with a remainder
having bounded normalized derivatives after multiplication by \(2^v\).
\end{lemma}

\begin{proof}
In a term of total normal derivative order \(l\), with \(k\)
tangential derivatives on the mask, \eqref{pa:critical-jets} gives
\(D_X^k\delta^{2k-l}\) if all \(l\) derivatives act through
the angle. This is bounded by the \(l\)-th power
of \(\max(\delta^{-1},D_X\delta)\); native normal derivatives give
the last term of \eqref{pa:mask-budget}.

We justify at this point the gradient restriction in
Lemma~\ref{pa:critical-lemma}. The change of \(\nabla_w\Phi\)
within one \((p,r)\)-product is \(O(R^{o(1)}2^{-r})\):
differentiate \(\nabla_D\Phi=\eta(\Theta,w)\) and use
\eqref{pa:critical-jets} and \(r<p\). On rescaling \(w=\delta\zeta\),
the critical value after subtracting the constant and \(w\cdot\Delta V\)
has fixed-order derivatives \(O(R^{o(1)}2^{-j}\delta^2)\), by the
same calculation as for \(\Theta\). Hence for \(k\ge2\),
\[
 |\partial_w^k\Phi|\lesssim R^{o(1)}2^{-j}\delta^{2-k}.
\]
The center-gradient cutoff has derivative scale at most
\(R^{o(1)}\max(2^{r-j},2^B)=R^{o(1)}2^{t-H_0}\).
Outside it the true phase gradient before multiplication by
\(2^v s\) is \(\gtrsim R^{\eta/2}2^{-r}\).
The displayed higher derivatives divided by this lower bound
are at most \(R^{o(1)}(2^{t-r})^{k-1}\), since
\(r-j\le t-r\) and \(B\le t-r\).
The composed cutoffs have scale at most \(R^{o(1)}2^{t-r}\)
by \eqref{pa:mask-budget} and \(X_*-B\le t-H_0\).
After extraction of the stationary prefactor, the coefficients
have subpower derivative bounds in \(\zeta=w/\delta\). Each
\(w\)-derivative therefore costs at most \(R^{o(1)}2^B\),
which is admissible since \(B\le t-r\). Integration by parts now
gains \(R^{-\eta/2+\sigma+o(1)}\) per step.

The spatial Hessian of \(\Phi\) has blocks of sizes
\(O(2^j)\), \(O(2^{j-E})\), and \(O(2^{j-2E})\) in the
\(XX,XV,VV\) positions.  These follow from the critical-point
formula and the factor \(2^{-E}\) in each normal component of
\(\eta_\theta\).  The same rescaling controls higher derivatives.
The normalized Taylor remainder is thus
\begin{equation}\label{pa:spatial-remainder}
 O\bigl(2^{t+j}(2^{-p}+2^{-E-r})^2\bigr)
                 =O(2^{t+j-2p})=O(1).
\end{equation}
On one padded $(p,r)$-product, put
$\Theta_0(w)=\Theta(D_0,w)$ and
$q(D,w)=\Theta(D,w)-\Theta_0(w)$. Every fixed derivative of $q$
in normalized spatial coordinates has size
$R^{o(1)}2^{j-p}$. Indeed the inverse of the tangential Hessian costs
$O(R^{o(1)}2^j)$ and the critical equation varies by at most
$O(R^{o(1)}(2^{-p}+2^{-E-r}))$, with $r+E\ge p$.
Implicit differentiation gives the same bound at each higher order. For an endpoint mask $b_x$, Taylor-expand only its
\emph{angular argument}:
\[
 b_x(\Theta_0+q,w)
 =\sum_{|\alpha|<L}\frac{q^\alpha}{\alpha!}
        \partial_\theta^\alpha b_x(\Theta_0,w)
       +\mathcal R_{x,L}(D,w).
\]
No spatial derivative of $b_x$ is taken. The same expansion applies
to every normalized derivative appearing in a stationary summand.
The product rule expands derivatives of a product of masks into
polynomially many terms for each fixed order.

The strict cutoff allowances and
$2X_*\le t-j$, $2p\ge t+j$ give
$D_X2^{j-p}\le R^{-c\theta_1+o(1)}$ on the nonterminal interval,
for a fixed $c>0$; if $D_X=1$, the nonterminal gap supplies the
same strict power bound. The remainder is consequently
$O(R^{-cL\theta_1+o(1)})$. We bound this error absolutely before further differentiation. Choose $L$ after the desired error exponent and
before $N$. Cauchy--Schwarz bounds all endpoint $L^1$ norms by
their original conditional $L^2$ norms, so the integrated remainder
is negligible after the crude powers for all spatial
labels and normalizations have been included.

In each retained term keep
$D_X^{-|\alpha|}\partial_\theta^\alpha b_x(\Theta_0(w),w)$
as an endpoint factor. It is independent of $s$ and satisfies
the composed bandwidth estimate~\eqref{pa:mask-budget}, by the
chain rule. Its passing support implication is that of the next
margin. Separate only the smooth factors $(D_Xq)^\alpha$, the
stationary coefficients, and the exponential of the spatial phase
remainder by Fourier series in the normalized spatial coordinates.
Their fixed derivative bounds give a summable majorant for the
coefficient suprema in $(s,w)$. The resulting spatial characters
are independent of both parameters. Thus the endpoint transforms
to which Lemma~\ref{odd-hilbert} is applied have exactly its
required linear phase and $s$-independent masks; their measurable
endpoint weights have never been spatially differentiated.
\end{proof}

\subsubsection{A vector-valued estimate}
\begin{lemma}\label{odd-hilbert}
Let \(I\) be a fixed bounded interval strictly inside \(I'\), and let \(\mathcal V\) be a Hilbert space. Let \(a_C\ge0\), \(\sum a_C=1\), and \(\xi_C\) be real numbers. Group the latter into bins of width \(K'\ge1\) with masses \(p_l\) under the weights \(a_C\). Suppose \(\sum p_l^2\le \beta\). Suppose the bounded functions \(A_C:\R\to\mathcal V\) have Fourier support in \([-L K',L K']\) with \(L\ge1\). Then
\begin{align}
 \left\|\sum_C a_C e^{is\xi_C} A_C(s)\right\|_{L^4(I;\mathcal V)}^2
 &\lesssim L^{1/2}\beta^{1/2}\sum_C a_C
 \big(\|A_C\|_{L^4(I';\mathcal V)}^2
       +O_T((LK')^{-T})\|A_C\|_\infty^2\big).
 \label{odd-mixed}
\end{align}
\end{lemma}

\begin{proof}
Multiply by a scalar cutoff \(\chi\) obtained by smoothing the indicator of an intermediate interval with a nonnegative Schwartz approximate identity of bandwidth \(LK'\). Take a squared modulus of a band-limited Schwartz function to construct this identity. Then \(\chi\gtrsim1\) on \(I\), with arbitrarily fast polynomial decay in \(LK'\) in \(L^4\) outside \(I'\). For \(\xi_C\) in bin \(l\), absorb \(e^{is(\xi_C-lK')}\chi(s)\) into \(A_C\) and let \(B_l\) be the sum in that bin, including the \(a_C\). Thus \(B_l\) has bandwidth at most \(3LK'\). Let \(F(s)=\sum e^{islK'} B_l(s)\). The Hilbert tensor square satisfies \(\|F\otimes F\|_2^2=\|F\|_4^4\). Group its terms by \(l+l'\). These groups have Fourier overlap \(O(L)\). Plancherel and the triangle inequality give
\[
 \|F\|_4^4\lesssim L\int_\R\sum_n
  \left(\sum_{l+l'=n}\|B_l(s)\|\,\|B_{l'}(s)\|\right)^2\dd s .
\]
By Young's inequality and the same two applications of H\"older as in Lemma~\ref{odd-fourth}, the integrand is bounded by
\(\beta(\sum_C a_C\|\chi(s)A_C(s)\|^2)^2\).
Minkowski gives \eqref{odd-mixed}. One can first take finite-dimensional projections and pass to the limit. In this application the envelopes are superpositions of exponentials with frequency in a compact interval, so the support assertions also follow directly by multiplication.
\end{proof}

\subsubsection{Preserving the mixed norm}\label{pa:mixed}

Fix one center product and one signed branch, and set
\(\eta_0(w)=\eta(\Theta(D_0,w),w)\),
\(\gamma_0=\Gamma(\Theta(D_0,0))\).
Consider an endpoint transform on a \((p,r)\)-cell,
\[
 F_0(s,w)=\int e^{i2^v s\eta_0(w)\cdot x}
                 b_x(\Theta(D_0,w),w)f(x)\dd\alpha_Q(x).
\]
The Hilbert space is \(L^2(J)\), with the square of the smooth
\(J\)-cutoff as weight.  Define
\begin{equation}\label{pa:beta}
 \Delta M_i=M(b_i,r_{i+1})-M(b_i,r_i),\qquad
 \beta_i=T(b_i,r_{i+1};b_{i+1}).
\end{equation}

\begin{lemma}\label{pa:chain-estimate}
On a fixed compact positive radial interval,
\begin{equation}\label{pa:chain-bound}
 \|F_0\|_{L^4_s(L^2_w)}^2
 \lesssim R^{O_d(m\rho_0)+o(1)}|J|
 2^{-\sum_i\Delta M_i}\prod_i\beta_i^{1/2}
                           \|f\|_{L^2(\alpha_Q)}^2,
\end{equation}
up to negligible errors.  The final late projection is applied to
the finite measure \(J_{H_0,t}\alpha_Q\), and every required selector
is retained in the contributing amplitudes.
\end{lemma}

\begin{proof}
First refine normally at fixed horizontal depth \(b_i\).
The actual anchors and \eqref{odd-vertlist} give the hypotheses of
Lemma~\ref{odd-verticallemma} by Lemma~\ref{odd-chainlist}.
For a later static normal factor use \(Y\le t-r_{i+1}\).
For an earlier or current owner with \(Y>t-r_{i+1}\),
its horizontal anchor is at most \(b_i\) and its normal anchor
is at most \(t-Y<r_{i+1}\). Thus the blocking factors can be
removed in anchor order, one at a time on the positive diagonal
when both coordinates of the anchor have been reached. The current projection and all required
later projections remain in place. For the composed angle use
\eqref{pa:critical-jets} and \(X_*-B\le t-H_0\) for all held
horizontal factors, including the universal microsegments.
Apply Lemma~\ref{odd-verticallemma} with its smooth exterior
weight on \(J\). The scale \(2^{t-H_0}\) is admissible at every
stage. This gives the diagonal sum with relative mass squares.

For \(i<m\), put \(q=r_{i+1}\), \(l=b_{i+1}\), and refine in
\(X\).  Demodulate by the parent center and assign a horizontal child
\(Q'\) the scalar carrier
\[
 \xi_{Q'}=2^v\gamma_0\cdot(c_{Q'}-c_Q),\qquad
 K'=\max(1,2^{v-l}).
\]
The remaining radial frequencies, divided by \(2^v\), have size at most
\begin{equation}\label{pa:carrier-error}
 O\bigl(2^{-l}+2^{-E-q}+\delta2^{-q}
                              +\delta^22^{-b_i}\bigr)\le R^{2\eta+o(1)}2^{-l}.
\end{equation}
Here \(l\le q+E\) and
\(l\le H_0+E\le p+2E\le b_i+2B\).
The whole vector \(\gamma_0\), including its normal component, is
used. Multiplication by \(e^{-i2^v s\eta_0(w)\cdot c_Q}\) is
unitary in \(L^2(J)\) at each \(s\), so the demodulation does not
change the mixed norm. The masks are independent of \(s\).
By \eqref{pa:carrier-error} the residual envelopes have Fourier
support in \(\{|\xi|\le R^{2\eta+o(1)}K'\}\), uniformly in \(w\).
This verifies Lemma~\ref{odd-hilbert} for \(L=R^{10\eta}\).
After its application, the child demodulations can again be
removed in the child mixed norms.

The current test can be read at \(\Theta(D_0,0)\): its angular
displacement is \(O(\delta^2)\), whereas its length is at most
\(l-b_i\le2B\).  Its enlarged margins therefore control the carrier
bins. In fact the difference of two projected child centers in
one bin is at most \(2^{-l}R^\sigma\), and replacing the centers
by arbitrary points in those cells costs \(O(R^{o(1)}2^{-l})\).
The current test is scalar on the parent. Unless its factor is
identically zero on \(J\), one point of support gives the passing
bound at \(\Theta(D_0,0)\) by the margins. Here \(l\le q+E\),
so there is no selector in that test. These observations bound
the bin sum by \(R^{O_d(\rho_0)+o(1)}\beta_i\).
Take \(L=R^{10\eta}\) in Lemma~\ref{odd-hilbert} so that its
cutoff tail is negligible by the mass bound. The lemma gives \(\beta_i^{1/2}\) and the
average of child mixed norms with relative masses to the first power.
The radial intervals can be enlarged finitely many times inside a fixed
compact interval because the chain length is bounded.

At the last step use Lemma~\ref{odd-fourth} for the projection at
\(\eta_0(w)\), followed by
\[
 \|F_0\|_{L^4_s(L^2_w)}^2
       \le\int_J\|F_0(\cdot,w)\|_{L^4_s}^2\dd w.
\]
If \(t>H_0+E\), this application is on
\(J_{H_0,t}\alpha_Q\).  A segment \([c',b']\) defining this
selector lies in \([H_0+E,t]\) and has \(b'>c'\).
Since \(b_m\le H_0+E\), its anchors satisfy
\(b'>b_m\), \(b'-E>H_0\).  They have not been reached at any
stage of the chain.  Every contributing point consequently still
passes these tests, so the amplitude is supported on \(J_{H_0,t}=1\).
This finite measure is not renormalized, and its weighted \(L^2\)-norm
is at most the original conditional norm.  An erased scalar envelope,
if used, must preserve this passing implication.

The final test is evaluated at the true \(\eta_0(w)\).  If the
catalogue makes it normal-independent, the central comparison uses
\(H_0=t-B\) and \(b_m\ge H_0-E\ge t-2B\); both error terms
\(\delta2^{-H_0}\), \(\delta^22^{-b_m}\) are then at most
\(R^{2\eta}2^{-t}\), within the enlarged window.  Otherwise keep its full normal dependence.

Induct backwards through the chain.  The \(L^2_s\) triangle
inequality after normal refinement turns the relative mass squares
into \(2^{-\Delta M_i+o(N)}\) times the original norm budget.
Horizontal refinement uses that budget without another mass gain.
Each endpoint uses the unnormalized space \(L^2(J)\) with its fixed
smooth weight. No stage divides by \(|J|\). Normal refinements
extract true relative-mass squares; horizontal refinements use the
Hilbert inequality without a new volume factor. Only the last fourth
moment, integrated over \(J\), contributes \(|J|\) to the squared mixed
norm. Thus the four endpoints contribute \(|J|^2\), not a power
of \(|J|\) depending on the number of links.

Multiplying these factors proves \eqref{pa:chain-bound}.
\end{proof}

\subsubsection{The positive child and the exponent}\label{pa:positive}

\begin{prop}[Partial-stationarity reduction]\label{pa:reduction}
Assume the chain, mask, and priority conditions above, including the
positive-child list containment.  The partially stationary contribution
is bounded by a sum of positive estimates \(\PP(j,W;p)\), with multiplier
\begin{equation}\label{pa:result}
 R^{O_d(m\rho_0)+o(1)}
 2^{2A(a,z)-2A(j,W)+c_{D_{q_*}}(p,t)}.
\end{equation}
The child is long when \(p-j>2B\).  Otherwise it uses the central
critical value and normalization
\(2^{\nu(j,W;p)}\), where
\(\nu(j,W;p)=G(j,W;p)-h(p-j)\).
\end{prop}

\begin{proof}
Use the far restriction of Section~\ref{odd-near} at the
shallow depth in \eqref{pa:j-range}, classifying products by the
larger horizontal displacement. Work throughout on entire
\((p,r)\)-products; \eqref{pa:normal-displacement} can be imposed
on centers with an enlarged constant. It is imposed separately
for both displacements, before stationary phase. Consequently
the contribution of the normal variables to either phase is
smaller than \(2^{-j}\) by a fixed power.
Expand in the \(h\) tangential angles for the larger displacement.
Its signed phase has magnitude comparable, up to subpower
factors, to the horizontal length. For a second length less than
a sufficiently small subpower fraction of the larger one,
integrate by parts in \(s\) before expanding the second integral.
The gap times \(2^v\) is at least \(2^{v-j-o(N)}\). Otherwise
expand both; their factors together contribute
\(2^{-h(t-j)}R^{O_d(\sigma)+o(1)}\).
The finite expansion is valid by \eqref{pa:j-range} and
\eqref{odd-derivatives}. All cutoffs or their normalized derivatives
remain present, and all nonconstant radial prefactors at this stage
are fixed powers of \(s\) times smooth exterior weights.
In the following phase comparisons allow factors \(R^{4\eta+o(1)}\).
For the direction comparisons in a long child we specify the belt
loss separately.

If \(p-j>2B\), then \(r\ge p-E\ge p-B>j+B\), and \(W=j+B\).
Use the actual distance as reference.  The retained \(w\) differs
from the full normal critical point by \(O(2^{j-r})\); Taylor's
theorem gives a critical-value error \(O(2^{j-2r})=O(2^{-p})\),
since \(2r\ge p+j\).  Its tangential displacement is
\(O(2^{j-p}+2^{j-r-B})\), and its normal displacement is
\(O(2^{j-r})\), within the long child's midpoint margins.
More precisely the distance to that point is at most
\(R^{\eta/2+o(1)}2^{j-r}\). Indeed the gradient is at most
\(R^{\eta/2+o(1)}2^{-r}\) and the inverse normal Hessian has
size \(R^{o(1)}2^j\). The full normal point exists in the
extended chart by \eqref{pa:normal-displacement} and
\eqref{pos:angle}. The center displacement bound and \(j+B<r\)
keep it inside a fixed subpower enlargement of the same belt.
The tangential estimate follows by integrating
\eqref{pa:critical-jets} and using \(r+B\ge p\).
The critical normal point itself need not be \(O(2^{j-r})\)
from zero. If the present belt has radius
\(C_iR^\eta2^{-B}\), the new point therefore belongs to
\((C_i+1)R^\eta2^{-B}\) for large \(N\). Choose the finite list of
constants \(C_i\) before \(N\). The exponent \(\eta\) is not added
again at each return.

If \(p-j\le2B\), use \(\Phi(D,0)\).  Its error from \(\Phi(D,w)\)
is \(O(2^{-j-2B}+2^{-B-r})=O(2^{-p})\), and the extra tangential
motion \(O(2^{-2B})\) is \(O(2^{j-p})\).
The short child has normal-independent tests.  In either case
\(r+E\ge p\) shows that completing the entire \((p,r)\)-product
changes the reference value by \(O(2^{-p})\).  The child anchors
are below \((p,r)\); the assumed list containment and these direction
estimates therefore justify completion at the next passing level.

\paragraph{Freeze the positive-child relation before erasing masks.}
For each fixed signed stationary term and coarse \((p,r)\)-product,
allow the product only if there are spatial points and a remaining
normal parameter at which the critical angle belongs to the common
closed support of the undifferentiated endpoint cutoffs. Take the
intersection of their individual closed supports, so this condition
is necessary even for a term containing normalized derivatives of
the cutoffs. A zero of an undifferentiated value at one point alone
does not imply that a differentiated term vanishes. Declare the
product ineligible if the stated support condition fails. This indicator depends on the spatial
labels and the stationary term, not on the radial variable. Do not
replace an ineligible product by a new edge when a scalar factor is
subsequently removed by an upper bound.

For an eligible product choose a parameter only to certify its passing
implication. Every test of the positive child has both spatial anchors
at or below \((p,r)\). The direction comparisons in the proof of
Proposition~\ref{pa:reduction}, and the change of the reference direction
across that product, lie inside its next angular margin. Hence the
entire product passes the child tests at that weaker level. This
certificate is established before normal almost orthogonality or the
mixed-norm upper bounds erase any old factors. No measurable choice
of a certifying parameter is used in an integral: one may define the
indicator by existence and take a measurable enlargement at the next
margin. Retaining the indicator can only decrease subsequent graph
or positive-bin sums.

For pairs with reference values separated by more than
\(R^{10\eta}2^{-p}\), the derivative of the exact signed phase in
\(s\) has magnitude at least \(cR^{10\eta}2^{v-p}\). Indeed the
positive reference values have sum at least their absolute
difference and the errors are only \(R^{4\eta+o(1)}2^{-p}\).
Since \(v\ge t-\sigma N\), the derivative is at least
\(cR^{10\eta-\sigma}\), even for \(p>v\). Integrate by parts
before separating the spatial variables. All the original
coefficients have bounded fixed radial derivatives after their
explicit powers have been extracted.

On nearby bins attach the cellwise conditional \(L^2\)-norms before
any partner-dependent expansion. These are admissible positive
weights with the original squared norm. Use Lemma~\ref{pa:composition}
to separate the smooth coefficients and remainders.
After spatial Fourier separation a typical factor has the form
\[
 \int_J c(s,w)F(s,w)\overline{G(s,w)}\dd w,
 \qquad \sup_{s,w}|c(s,w)|\le c_0,
\]
with a summable majorant for the constants \(c_0\). Apply
Cauchy--Schwarz in \(w\), using this supremum, before applying the
Hilbert-space estimate to \(F\) and \(G\). Thus the functions used
in Lemma~\ref{odd-hilbert} are the pure linear-phase endpoint
transforms with masks independent of \(s\); they do not include
an arbitrary smooth coefficient \(c(s,w)\).
Apply H\"older in \(s\) and Lemma~\ref{pa:chain-estimate}
to the two pairs of transforms. The resulting factor is
\begin{equation}\label{pa:local-factor}
 R^{O_d(m\rho_0)+o(1)}
 2^{2h(H_0-t)-2\sum_i\Delta M_i}\prod_i\beta_i.
\end{equation}
Apply Cauchy--Schwarz in the neighboring bins. The bin comparison
then gives \(2^{j-p}\PP(j,W;p)\) for a long child, and
\(2^{-\nu(j,W;p)}\PP(j,W;p)\) for a short child.
Equation~\eqref{pa:normal-displacement} gives boundedly many normal
neighbors at \((j,W)\), hence the two coarse relative-mass factors.

Write \(A_i^-=A(b_i,r_i)\), \(A_i^+=A(b_i,r_{i+1})\), and
\(M_f=\min_{b_m\le n\le t}L_{H_0}(n)\), with \(L_q\) as in
\eqref{odd-projectionbound}.  The early-chain condition and
\eqref{pa:priority-data} give
\[
 \lgm\prod_i\beta_i
 \le p-t+\sum_{i<m}(A_i^+-A_{i+1}^-)+A_m^+-M_f
                                  +O_d(m\rho_0)N+o(N).
\]
First use the ordinary bin factor \(2^{j-p}\).
Subtracting \(2A(a,z)-2A(j,W)\) from the full normalization,
the coarse mass factors, the stationary factors,
\eqref{pa:local-factor}, and the two baseline bin exponents leaves
\begin{equation}\label{pa:residual}
 h(H_0-r)-(h-1)(B-|W-j|)-2\sum_i\Delta M_i.
\end{equation}
This is an identity, using \(H_0=t-B+W-r\).
At least half the total height interval lies below its corresponding
\(b_i\): use \(b_i\ge p\) and \(H_0-r\le2(p-r)\).
The two slopes of \(C(b_i,\cdot)\) are \(h-\tfrac12\) below
\(b_i\) and \(\tfrac12\) above it.  Consequently
\(\sum_i\Delta C_i\ge h(H_0-r)/2\).
Thus \eqref{pa:residual} is at most
\(2\sum_i(A_i^--A_i^+)\), minus its displayed saving.

For a short child the correction to the bin normalization is
\begin{equation}\label{pa:short-correction}
 (p-j)-\nu(j,W;p)
 =(h-1)\{p-j-\min[2(W-j)_+,p-j]\}
 \le(h-1)(B-|W-j|).
\end{equation}
Here \(W\ge p-B\) and \(|W-j|\le B\); splitting at \(W=j\)
proves the inequality.  It includes the capped case
\(D_0=(h-1)(2W-p-j)_+\).  For a long child \(W=j+B\), and both
the correction and the saving vanish.

After cancellation, the total charge is at most
\[
 A_1^--M_f+\sum_i(A_i^--A_i^+)\le D_{q_*}(p)-M_f.
\]
Every denominator in \(M_f\) is at least
\(\min_{p\le n\le t}D_{q_*}(n)\).  In the early range it is
\(A(n,H_0)\).  In the late range it is a convex combination of
\(U(n)\) and \(U(\max(H_0+E,n-B+E))\); both arguments are at
least \(p\), and their normal heights are at least
\(H_0\ge q_*\).  This proves \eqref{pa:result}.
The bounded chain length keeps the accumulated chart constants
subpower and the smoothing loss at \(O_d(m\rho_0)\).
\end{proof}

\subsection{Returning to positive measures}\label{odd-near}

Fix the upper label \(t\) and the actual shell \(v\) of a
nonterminal angular state. An angular run starts at the entry
or just after an ordinary prefix, with the height adjustments of
Section~\ref{pos:prefix} already performed. In this section use
\(U=t-B\) for the normal boundary and reserve \(U(i)\), with
an argument, for the compressed profile.

\subsubsection{The close part}

At an integer depth \(a'>a\) split the \(X\)-coordinates of the
current cells. The isotropic case uses all coordinates.
Expand the two squared transforms in \eqref{odd-energy}.
A pair is close if its two \(a'\)-centers are at distance at most
\(2K_0 2^{-a'}\). The close contribution requires both pairs
to be close. Its complement is a restriction on whole label
products at every finer depth. In particular the division does
not insert a cutoff between the internal positions in two
descendant cells.

\begin{lemma}\label{odd-nearlemma}
For a full step advance to \(a'\) and use \eqref{odd-floor},
including its change to the central integral when appropriate.
For a central step take \(a'\le z+E\) and, initially, keep height
\(z\). In the isotropic case use \(z'=a'\).
Then the close contribution is bounded by the respective new
angular energy with multiplier
\[
          R^{O_d(\eta)+o(1)}2^{2A(a,z)-2A(a',z')}.
\]
In a central run one may subsequently raise the height to the current
minimizing path. A convention for doing so at \(a'=z+E\) is given
below.
\end{lemma}

\begin{proof}
For each fixed angle and radius expand in the child transforms.
The neighbor graph has row and column degrees at most
\(O_d(K_0^d)\). Apply \(2|uv|\le |u|^2+|v|^2\) with the two
relative masses inside \(u,v\), separately in the two squares.
At this stage the diagonal expressions are nonnegative.
In a full state take
\[
 Z=\min(a'+B,U,\min_{l>a',\ l\in\cN}r_l).
\]
All full steps below have \(a'\le U+E\), so \(Z\in I(a')\)
and \(Z\ge z\). If a remaining normal factor has \(Y>t-Z\),
its owner \(b\) satisfies \(r_b<Z\), hence \(b\le a'\), and
its actual normal anchor is below \(Z\). Apply
Lemma~\ref{odd-verticallemma} from \(z\) to \(Z\) after the
horizontal diagonal step. This is valid even when \((a',z)\)
is outside the strip: it uses only the horizontal size and
the target height. The relative masses multiply to the actual
ones for the simultaneous refinement.

In each of the two squares, \eqref{odd-regular} and
\eqref{odd-normbudget} therefore extract
\(2^{M(a,z)-M(a',Z)+o(N)}\) from the sum of relative mass
squares, with one relative mass left for the norm budget.
The difference of full exponents is \(2C(a',Z)-2C(a,z)\),
giving the assertion before any boundary transition.
At \(Z=U\) all remaining positive normal lengths have been
reached. Use Section~\ref{os:central}, with
\(z'=d_U(a')\), which preserves the desired bound.
The same isotropic calculation uses \(2S=d\).

At fixed central height use instead
\[
 G(a,z;t)-G(a',z;t)\le2C(a',z)-2C(a,z).
\]
This follows from \eqref{cg:G-identity}: the nonnegative
subtracted term there is nonincreasing in the first coordinate.
The old height \(z\) is feasible at \(a'\), and the minimizing
height on the static central or dynamic path is at least \(z\).
It has no larger value of \(A\), so we may apply the last
paragraph of Section~\ref{os:central}. Only after reaching the
new actual labels do we discard scalar factors. This includes
the situation \(z>U\) in a static angular run.
\end{proof}

\subsubsection{When a test is active}\label{st:active}

Use the activation rule in Section~\ref{sec:schedule}.
In all depth minima below, a shallow increment means
\(d_1=\lceil\theta_1N\rceil\). We use the nominal frontiers,
with \(\sigma\ll\eta\ll\theta_1\); the strict analytic inequalities
come from the factors in \eqref{odd-derivatives} and the smooth
enlargement of the belt. Put \(X_*,Y_*\) equal to the maximum
remaining lengths, including the provisional normal marks of
the schedule. Tangential lengths count the full completed families.
Microsegments satisfy \(X\le\rho_0N\), so cannot themselves
activate. In the isotropic case take \(Y_*=0\).

\paragraph{A left owner.}
Choose the least active pivot \(p\) when some active pivot is at
most \((t+a)/2\). In a full run with \(t-a>2B\) we have
\(p\le U\); in its last \(2B\) levels
Lemma~\ref{odd-triggers} supplies an active \(l\) with
\(l-E\le r_l<U\). Thus \(p\le U+E\) also in this case.

For a full graph set \(a'=\min(p,a+d_1)\). Use the close lemma
to depth \(a'\) on the close part. On the complement subdivide
to the true grid of Proposition~\ref{fg:prefix}. One of the
horizontal lengths is at least \(K_0 2^{-a'}\), even allowing
the diameter error of its cells. Thus every needed annulus has
\(j\le a+d_1\), with fixed rounding. The retained label
relation can only reduce the two degrees, and the internal
integrals are unchanged on each product. Lemmas~\ref{ff:bandwidths}
and \ref{ff:priority} give the hypotheses of that proposition.
Use it to reach \(p\) with \(q=d_z(p)\), and then perform
the same adjustment to \eqref{odd-floor} or to \(d_U(p)\) as
at the end of Section~\ref{pos:prefix}. Indeed right comparison
gives \(q\le r_l\) for every future \(l>p\). The logarithmic
charge in \eqref{odd-mult} is at most \(k_{D_z}(a,p)\).
An isotropic left owner uses the whole one-block graph at once
with charge \(k_D(a,p)\).

For a central left owner use Proposition~\ref{cg:prefix} on the
entire expression. The bounds \(X\le t-p\) on the other masks
follow from earliest activation and the owner lengths as in
Lemma~\ref{cg:owner}. For the static central path use raw profile
\(D\), for the dynamic one \(F_x\), and in either case impose
the current lower height on its minimum. At an admissible height
on that path, imposing this floor gives the same later minimizers
as the initial floor, by monotonicity and leastness.

After the final diagonal and Jensen's inequality the charge is
at most \(4/3\) times the corresponding prefix drop, and once
the physical prefix stops at or before \(z+E\) the coefficient
is one. This is \eqref{gen-prefix-credit}, equally valid with
\(x=N\) for \(D\). Only the dynamic last mode needs the latter
coefficient; there \(2p\le t+a\) and \(t-a>100D_*\)
give \(p\le z+E\). For a forced dynamic owner in a static run
its own priority window is used as in
Lemma~\ref{gen-forced-early}.

\paragraph{Only right owners.}
They occur only in a full integral. Choose the \(p\) in
\eqref{sch:partial-range} and take
\[
             a'=\min(2p-t,t-2X_*,a+d_1).
\]
Here \(a<a'\le p\le U+E\). Apply the close lemma on its part.
Decompose the remainder using the two horizontal lengths of
the \((p,r)\)-products. Choose \(j\) by putting their maximum
in \([K_0,2K_0]2^{-j}\) with a consistent convention at ties.
A change of bounded factors at the extreme annuli is harmless.
The lower bound from the nonclose condition gives \(j\le a'\);
the parent size gives \(j>a\). Proposition~\ref{pa:reduction}
therefore applies on every nonclose annulus. The static
conditions and the positive child at \((j,W)\) are exactly
\eqref{sch:partial-heights} and Lemmas~\ref{odd-chainlist}
and \ref{cat:containment}. In particular the right endpoint
becomes \(p\), and the only charge is \(c_{D_{C_p+B}}(p,t)\).

\subsubsection{Ordinary stationary phase}\label{st:ordinary}

Assume now there is no activation. In a full state
\(t-a>2B\) by Lemma~\ref{odd-triggers}. Let
\[
 L_*=\max(X_*,Y_*,10\lceil\eta N\rceil),
\]
including \(B\) as a further entry of the maximum in a full
state only. In the central case assume for now \(a<z+E\).
Use \(a'=t-2L_*\) in a full or isotropic state, and
\(a'=\min(t-2L_*,z+E)\) in a central state.
In all cases \(a'>a\). Take the close term as in
Lemma~\ref{odd-nearlemma}; in the central case also use the
boundary convention below.

\begin{lemma}\label{st:far}
The nonclose contribution in this case is bounded, up to a
negligible error, by the sum over \(a<j\le a'\) of
\[
 R^{O_d(\eta)+o(1)}
       2^{2A(a,z)-2A(j,W)}\PP(j,W;t),
 \qquad
 W=
 \begin{cases}
 j+B&\text{full},\\
 z&\text{central},\\
 j&\text{isotropic}.
 \end{cases}
\]
The quantities are incoming ones before coarsening. No charge
is needed.
\end{lemma}

\begin{proof}
Use the same convention for \(j\) as for a right activation,
now using the \(a'\)-cell labels. Thus the larger horizontal
displacement has size between
\((K_0-O_d(1))2^{-j}\) and \((2K_0+O_d(1))2^{-j}\).
A signed branch means one of the two charts corresponding
to the maximum and minimum for that displacement.

\paragraph{Which displacements can contribute.}
In the full case apply the direct expansion \eqref{odd-spformula}
on the polar surface at the actual displacement \(D\), with
large parameter \(2^v s|D|\). The geometric bounds are uniform
in \(D/|D|\), using a finite covering of directions and a
slightly larger chart to allow critical points near the cutoff.
Away from both critical neighborhoods integrate by parts in
the angle. The largest derivative scale \(F_0\) satisfies
\[
 F_0^2\le R^{-\eta}2^{v-j}
\]
by the choice of \(L_*\), \eqref{odd-derivatives}, and the
derivative scale \(R^{-\eta+o(1)}2^B\) of the belt.
This applies to every displacement of magnitude at least
\(R^{-o(1)}2^{-j}\), reducing the slack slightly to absorb
subpower factors. Thus it applies to the larger horizontal
displacement even if its normal component is much larger.
A term survives only at a critical point in the enlarged
belt. The inverse Gauss map at \(w=0\) points into \(T\);
hence
\begin{equation}\label{st:normal-far}
               |D_V|\le R^{\eta+o(1)}2^{-B}|D_X|.
\end{equation}
The isotropic case uses the same expansion without the belt.

If the second full displacement is smaller than a sufficiently
small subpower fraction of the first horizontal length, the
radial derivative of the total phase after the first expansion
is bounded below by \(2^{v-j-o(N)}\). Indeed the absolute
critical value is \(\rho(D)\), whereas the other linear form
is at most a subpower constant times the second length.
Integrate by parts in \(s\) on these pairs before expanding the
other integral. Otherwise expand the second integral as well.

In the central case each displacement satisfies
\[
              2^{-E}|D_V|\lesssim 2^{-z-E}\le 2^{-j}.
\]
The large factor \(K_0\) now ensures the perturbative
nondegeneracy in Section~\ref{os:states} for the larger
horizontal displacement. Its critical value is bounded below
in absolute value by \(K_0 2^{-j}\) divided by a subpower
geometric constant. The normal term of either linear form is
at most another such constant times \(2^{-j}\). Thus for a small
enough second horizontal length the same radial argument applies.
In all other cases that length is at least
\(2K_0M_0^{-1}2^{-j}\) after fixing \(M_0\) sufficiently large.
This gives nondegeneracy on the second displacement too. There
is no requirement of definite central Hessian on displacements
with vanishing horizontal component. The same choice of \(M_0\)
works for the preceding full and isotropic comparison.

\paragraph{The retained tests.}
Both displacements now lie in separated pairs of \((j,W)\)-cells
of the allowed kind. The two horizontal center distances lie
between \(K_0/M_0\) and \(8K_0\) in units \(2^{-j}\).
For \(W=z\) the normal centers in each pair agree; in the full
case use \eqref{st:normal-far}. If \(j=t-2B\), the positive
child uses the central phase. Apply \eqref{pos:replace} with
\(a=j\), at a cost of \(R^{2\eta+o(1)}\) bins. The angular
change is within the margins of every such child, whose
lengths are at most \((t-j)/2=B\).

All terms of the finite expansion retain the original endpoint
cutoffs or their normalized derivatives, with exactly the same
support implication. In a full return the long catalogue shrinks
on increasing the left endpoint, and \(j+B\le U\) for a short
return at equality. In a central return the height \(z\) is
bounded by the current path at \(j\), allowing
Lemma~\ref{cat:containment}. Thus the tests used by the positive
child are present. For a negative critical point use the reflected
lists. In particular a test removed earlier has either an owner no
longer in the child interval or a microsegment endpoint at most
the current left depth. The required implication holds pointwise
on each of the surviving terms; no extension from a witness to
an entire product is needed here.

\paragraph{The radial integral and the cost.}
The two stationary factors give \(2^{-m(t-j)}\) up to
\(R^{O_d(\sigma)+o(1)}\), where \(m=d-1\) in the full and
isotropic cases and \(m=h\) in the central case. After this
extraction every fixed radial derivative of each coefficient
has a subpower bound. Integrating in \(s\) gives the positive
majorant
\[
 R^{o(1)}\left(1+2^v|\varepsilon_1 r_1+\varepsilon_2 r_2|\right)^{-2},
\]
where the \(r_i\) are the positive critical values before any
change of phase and \(\varepsilon_i\in\{-1,1\}\). Use the bin
comparison at scale \(2^{-t}\) on the positive endpoint laws
weighted by absolute values. This introduces
\(R^{O_d(\eta)+o(1)}2^{-P(j,W;t)}\PP(j,W;t)\), with the
four conditional norm factors retained.

In each original cell the row and column degrees of this
neighbor relation are \(R^{O_d(\eta)+o(1)}\) by the two center
bounds, including \eqref{st:normal-far}. Apply
\(2|uv|\le |u|^2+|v|^2\) with the relative masses and the
conditional norms. By \eqref{odd-normbudget} the two relations
together extract
\(2^{-2[M(j,W)-M(a,z)]+o(N)}\), apart from the degree loss.
Now \(m(t-j)+P(j,W;t)=\mathcal L(j,W;t)\), with the angular
normalization evaluated on the incoming branch. In particular at
\(j=t-2B\) in a full return, \(W=j+B\) and
\(\nu(j,W;t)=t-j\), so even with the new central phase the sum
on the left is \(d(t-j)\), the old full normalization.
As for close terms,
\(\mathcal L(a,z;t)-\mathcal L(j,W;t)\le2C(j,W)-2C(a,z)\).
This proves the lemma.
\end{proof}

\subsubsection{When to change the normal height}\label{st:boundary}

There is a small issue concerning the number of steps. At a
central close refinement ending at \(c=z+E\), the minimizing
height at \(c\) could exceed \(z\) by only one. Repeating this
refinement and reselecting a height need not advance by a
positive fraction of \(N\). We use the following convention.

If the advance to \(c\) crosses or reaches a macroscopic owner,
raise the height to the current path before removing the
newly scalar factors. The horizontal label alone does not suffice. Such a step consumes one of the finitely
many possible owner depths. Otherwise keep height \(z\) through
the next decision at \(c\). The newly reached microsegments have
actual normal labels at most \(c-E=z\). No unreached
macroscopic owner is discarded. The old height is feasible;
we have only deferred the optional Jensen step. If terminal,
use the trivial bound. If an owner has just become active,
perform its graph, then resume the minimizing path.

This graph is legitimate even before that Jensen step. At any
later \(i\), the incoming minimizing path (for the original
floor of the run) lies above \(z\). Raising that original floor
to \(z\) does not alter the later minimizers. The compressed
prefix thus uses \(J_z(i)=U(i)\) and precisely the credit
\eqref{gen-prefix-credit}. This reasoning applies also to a
static central run, using \(D\).

If no owner is active and \(a=z+E\) in a nonterminal state,
then \(E<B\): for \(E=B\) the condition \(z\ge t-B\)
would imply \(a\ge t\). The independent frame in
\eqref{geo:curvature} is therefore available. Apply the guard
and the one-variable split of the following section. Its near
part advances by \(d_1\) on the compressed diagonal. After taking
the diagonal sum at \(g=a+d_1\), one can raise the height
\(g-E\) to the current minimizing path by Jensen. Its far part
ends this angular run. For either part, every newly demanded
compressed height \(i-E\) is bounded by the path at \(i\).
In particular a short advance to the diagonal without crossing
an owner is followed by a counted operation before another such
advance. This supplies the boundary convention used in
Lemma~\ref{odd-nearlemma}.

\section{A degenerate central phase}\label{degenerate}

The obstruction here is local. Even on one angular patch a
normal displacement can cancel the whole tangential Hessian.
The remedy is to count displacements for which a chosen second
derivative is small, and to use just that derivative on the
complement. We explain why the remaining angles have to be
integrated before the positive count is squared.

\subsection{Eliminating one angular variable}\label{pool:section}

Fix all angular variables but the first. Near a zero of the
first derivative we have a choice. A small second derivative
gives an additional linear constraint on the displacement.
A large one lets us apply stationary phase in the first variable
and keep the critical value, including its sign.

\subsubsection{The second derivative test}\label{pool:guard-section}

Use compressed coordinates at \(a=z+E\), and abbreviate the compressed
central map by \(\Gamma\).  On the fixed extended chart assume that
\(\Gamma,\Gamma_1,\ldots,\Gamma_h,\Gamma_{11}\) are linearly
independent, with subpower quantitative constants.  Write
\(m(i)=M(i,i-E)\); the increments of \(U(i)\) are those of
\(m(i)-Si\).  Put
\begin{equation}\label{pool:scales}
 \delta_p=\lceil\theta_1N\rceil,\qquad
 g=a+\delta_p,\qquad a'=a+8\delta_p.
\end{equation}
We consider \(t-a\ge100\delta_p\); shorter intervals belong to the
terminal convention.  The actual shell satisfies \(|v-t|\le\sigma N\).
For a conditional source on one \(a\)-cube let
\[
 Z(s)=\int\left|\int e^{i2^v s\Gamma(\theta)\cdot x}
                         b_x(\theta)f(x)\dd\mu_Q(x)\right|^2\dd\theta,
 \qquad \|f\|_{L^2(\mu_Q)}\le1.
\]
The effective angular quantity is \(2^{2(t-a)}\|Z\|_{L^2_s}^2\),
with the usual fixed smooth radial weight understood.

For the far stationary expansion we require the guarded inactivity
condition
\begin{equation}\label{pool:guard}
 2X_*\le t-g-C\eta N,
\end{equation}
with a sufficiently large fixed \(C\) and the prescribed smoothing
slack.  Here \(X_*\) is the largest surviving genuine angular length.
Literal inactivity at \(a\), namely a bound by \((t-a)/2\), does not
imply \eqref{pool:guard}.

If \eqref{pool:guard} fails and no owner is yet active,
take \(X=X_*\) and the earliest pivot among maximizers.
Refine by Jensen to \(a_0=t-2X\). Thus
\begin{equation}\label{pool:guard-pivot}
 0<a_0-a\le\delta_p+O_d(\eta N),\qquad p_0\le t-X=(t+a_0)/2.
\end{equation}
Refine both coordinates on the compressed diagonal and then
raise the height to the minimizing path, as in
Section~\ref{st:boundary}. The first refinement has unnormalized
cost one by Jensen. By the Lipschitz bounds, the change of
normalization and account on that short interval costs
\(R^{O_d(\theta_1)+o(1)}\). The second change is free relative
to the account. If \(p_0\le a_0\), its anchors have been reached
and its factors can be removed there. Otherwise \(p_0\) is now
the earliest active left owner, with its reset tests available
by Section~\ref{sec:schedule}. Apply the central graph to this
owner and only then continue. Thus each guard failure consumes
an owner depth. If that first refinement reaches a terminal state,
end the branch there instead.

There is a restriction on the order of these steps. If we are
reconstructing an angular integral from a positive measure, we must
first reach the pivot already chosen for that measure. Only then
may we split according to the second derivative. This prevents
repeated subdivisions of the same critical chart.

\begin{lemma}[The small-second-derivative contribution]\label{pool:near}
Let \(Z_{\rm n}\) denote the part of \(Z\) selected by the
smooth cutoff described below, supported where
\begin{equation}\label{pool:near-window}
 |\Gamma_{11}(\theta)\cdot(x-y)|
                       \lesssim R^{O_d(\eta)}2^{-g}.
\end{equation}
Up to the negligible remainder of Section~\ref{os:states}, we have
\begin{equation}\label{pool:near-bound}
 2^{2(t-a)}\int\phi(s)|Z_{\rm n}(s)|^2\dd s
 \le R^{O_d(\eta)+o(1)}2^{2U(a)-2U(g)}\HH(g,g-E;t).
\end{equation}
\end{lemma}

\begin{proof}
Split the expansion of one \(Z\) by a smooth even cutoff evaluated
on the centers of the \(g\)-cube labels.  Give its window enough
margin to contain the pointwise rounding error.  The near and far
pieces need not be nonnegative; use the \(L^2_s\) triangle inequality
before estimating them.

In the square of the near piece, both displacements satisfy
\eqref{pool:near-window}.  Angular and radial integration by parts
give the equations of \eqref{cg:edges} at depth \(g\), now with
widths \(R^{2\eta}2^{-g}\) and \(R^{4\eta}2^{-g}\), respectively.
Indeed, off the angular strip the phase derivative has size at least
\(cR^{2\eta}2^{v-g}\). The center cutoff and the new angular
localizations have derivative scale at most \(R^{o(1)}2^{g-a}\).
For the higher phase derivatives the relevant ratio is at most
\(R^{o(1)}2^{2g-v-a}\), and \(2g-v-a\le-98\delta_p+\sigma N\).
The inherited factors satisfy \eqref{pool:guard}. These bounds
justify repeated integration by parts with the smaller parameter
\(\eta\) in place of \(\theta_1\). This distinction matters because
the near step can be repeated \(O(1/\theta_1)\) times.

The first candidate satisfies \(h+1\) independent scalar conditions,
from \(\Gamma_1,\ldots,\Gamma_h,\Gamma_{11}\), and has at most
\(R^{O_d(\eta)+o(1)}2^{h(g-a)}\) possible labels.
After it is fixed, the radial equation supplies \(\Gamma\) as an
additional independent form for the second candidate.  There are at
most \(R^{O_d(\eta)+o(1)}2^{(h-1)(g-a)}\) second labels.
The reverse degree has the same bound.  Spatial Fourier separation
and weighted Schur, exactly as in Lemma~\ref{cg:localization-lemma},
give the exponent
\[
 2(g-a)+(2h-1)(g-a)-2[m(g)-m(a)]
                         =2U(a)-2U(g).
\]
On the final diagonal the pair cutoff is bounded by one and can be
discarded.  Genuine endpoint tests are removed only when their full
anchors have been reached.  Products of two resulting angular energies
reduce by Cauchy--Schwarz to the same-cell envelopes.  No angular patch
count of size \(R^{c\theta_1}\) occurs in this argument.
\end{proof}

\subsubsection{Uniform critical charts on the complement}\label{pool:charts}

Write \(\theta=(u,\vartheta)\in\R\times\R^{h-1}\), with
\(u\) the first angular coordinate, and put \(\rho=2^{-(g-a)}\).

\begin{lemma}\label{pool:critical-chart}
The complementary contribution is a sum over
\(R^{O_d(\theta_1)+o(1)}\) charts and pairs of \(a'\)-cubes.
On each nonnegligible chart there is a smooth critical point
\(u=\Theta(D,\vartheta)\), defined on an extension of the entire
endpoint product and passive patch.  Its signed critical value
\begin{equation}\label{pool:phase}
 \Phi_\vartheta(D)
        =\Gamma(\Theta(D,\vartheta),\vartheta)\cdot D
\end{equation}
satisfies
\begin{equation}\label{pool:phase-derivatives}
 \nabla_D\Phi_\vartheta
       =\Gamma(\Theta(D,\vartheta),\vartheta),\qquad
 \|D_D^2\Phi_\vartheta\|\lesssim R^{o(1)}2^g.
\end{equation}
For spatial cells of depth \(p\ge a'\), the quadratic Taylor
remainder at frequency \(2^v\), including its fixed-order normalized
spatial derivatives, is
\begin{equation}\label{pool:taylor}
 O(R^{o(1)}2^{v+g-2p}).
\end{equation}
No lower bound on \(|\Phi_\vartheta|\) is asserted.
\end{lemma}

\begin{proof}
The far cutoff guarantees
\(|\Gamma_{11}\cdot D|\gtrsim R^{c\eta}2^{-g}\).
Subdivide the \(u\)-variable into intervals of length \(c\rho\),
the passive variables into boxes of side \(c\rho^2\), and the
source into \(a'\)-cubes.  Fixed sign and dyadic size partitions of
the second derivative are allowed.  All counts are
\(R^{O_d(\theta_1)+o(1)}\).

On an extended chart the second derivative keeps its sign and size.
Where the first derivative is not small enough to have a critical
point on the extension, integration by parts is uniform.  Otherwise
strict monotonicity gives a unique critical point.  A passive change
of size \(c\rho^2\) moves it by \(O(\rho)\); a spatial change of
size \(2^{-a'}\) moves it by \(O(2^{g-a'})=O(\rho^7)\).
Choose the nested extensions before the partition so that these
statements hold on each full endpoint product.

Write $u=u_*+\rho w$ and
$D=D_0+2^{-a}\rho^2 z$. Divide the critical equation
$\Gamma_1(u,\vartheta)\cdot D=0$ by $2^{-a}\rho\ell$, where $2^{-a}\ell$ is the dyadic size of
$|\Gamma_{11}\cdot D|$ on this chart, so $\ell\gtrsim\rho$.
The sign and size persist on the extension.
Its $w$-derivative is bounded below by a subpower factor,
and every fixed derivative in $w,z$ has a subpower bound.
For example, two $w$-derivatives contribute
$\rho^2\Gamma_{111}\cdot D/(2^{-a}\rho\ell)=O(R^{o(1)})$;
each further $w$-derivative gains another $\rho$.
The same estimate applies to rescaled passive derivatives, of
scale $\rho^2$. The implicit function theorem bounds all fixed
$z$-derivatives of $w$ by subpower constants. The Morse coordinate
has the same bounds when the phase difference is divided by
$2^{-a}\ell\rho^2$.

Differentiating at the critical point gives
\[
 D_D^2\Phi_\vartheta
 =-\frac{\Gamma_1\otimes\Gamma_1}{\Gamma_{11}\cdot D}.
\]
This has size $R^{o(1)}2^a\rho^{-1}$. Each additional
$D$-derivative costs at most $R^{o(1)}2^a\rho^{-2}$
by the preceding normalized implicit-function bounds. This gives
\eqref{pool:phase-derivatives} and controls all higher orders. After scaling to a $p$-cell, the ratio of its
$k$th derivative contribution to $2^{v+g-2p}$ is at most
\[
 (2^{a-p}\rho^{-2})^{k-2}\le\rho^{6(k-2)}.
\]
The first and zeroth derivatives of the Taylor remainder are bounded
by integrating its Hessian on the fixed normalized cell box.
This proves \eqref{pool:taylor} at every fixed order.
\end{proof}

The stationary factor on such a chart is
\((2^v|\Gamma_{11}\cdot D|)^{-1/2}\).
In the rescaled Morse coordinate the effective parameter is at least
\(2^{v-g}\rho^2\).  The ratio for a native angular bandwidth
\(2^{X_*}\) is bounded by \(2^{2X_*-(v-g)}\).
Thus \eqref{pool:guard} gives a fixed power of slack.
The geometric chart bandwidth in \(u\) is \(O(\rho^{-1})\), which
also satisfies the criterion because \(t-a\ge100\delta_p\).
Finite expansion and its finite inverse consequently have negligible
remainders after sufficiently many terms.  Normalized differentiated
endpoint masks retain the prescribed passing witnesses.

\subsubsection{The positive measure includes the passive pool}\label{pool:definition}

Fix one of the charts in Lemma~\ref{pool:critical-chart} and two of
its \(a'\)-cubes \(Q_1,Q_2\).  Both lie in the original \(a\)-cube. The lower bound
on \(|\Gamma_{11}\cdot D|\) forces their separation to be at
least \(R^{-o(1)}2^{-g}\), which is much larger than \(2^{-a'}\).
We will use the critical chart without imposing a further annular
restriction on this separation.
The old labels \(a,g\), the critical chart, and its passive patch
are part of the positive-state data.

Choose smooth nonnegative passing envelopes at the required enlarged
level, dominating the finitely many normalized derivatives in the
forward expansion.  Let \(\chi(x,y,u,\vartheta)\) be the fixed
nonnegative chart weight.  For common nonnegative endpoint weights
\(f_1,f_2\), of original conditional \(L^2\)-norm at most one,
define \(\lambda_\vartheta\) as the pushforward under
\(\Phi_\vartheta(x-y)\) of
\[
 \chi(x,y,\Theta(x-y,\vartheta),\vartheta)
 b_x(\Theta(x-y,\vartheta),\vartheta)
 b_y(\Theta(x-y,\vartheta),\vartheta)
 f_1(x)f_2(y)\dd\mu_{Q_1}(x)\dd\mu_{Q_2}(y).
\]
Set
\begin{equation}\label{pool:positive}
 \Lambda=\int\lambda_\vartheta\dd\vartheta,
 \qquad
 \PP_{\mathrm{pool}}(a',t)
      =2^{t-a'}\sum_{|I|=2^{-t}}\Lambda(I)^2.
\end{equation}
The intervals partition the whole real line.  In particular negative
critical values present no difficulty.  The supremum uses common endpoint weights, chosen before
integrating \(\vartheta\). In dimension \(h=1\) the passive
space is a singleton of mass one. In higher dimensions use
Lebesgue measure on the chosen passive patch, allowing a fixed
bounded smooth cutoff. On passage to a positive quantity enlarge
the geometric factor to a plateau as in Section~\ref{ps:section}.
It is one on the critical graph for the whole product considered
and has support strictly inside its smooth extension. Only the
tests of the contained short positive list at depth \(a'\) are
then required. They have actual anchor heights allowed by
Lemma~\ref{cat:containment} since \(a'-E\) lies below the
incoming path. At every ensuing positive restart discard
obsolete tests and use the next margins.

\begin{prop}[Far conversion]\label{pool:forward}
Under \eqref{pool:guard}, the far contribution is bounded by a sum of
states \eqref{pool:positive}, with total multiplier at most
\begin{equation}\label{pool:forward-bound}
 R^{O_d(\theta_1)+o(1)}2^{2U(a)-2U(a')}.
\end{equation}
\end{prop}

\begin{proof}
Apply the one-variable stationary expansion while retaining
\(\vartheta\).  Upon taking the squared radial norm, retain a
second independent passive parameter \(\varpi\).
Radial integration by parts bounds the kernel by a summable function
of \(2^v[\Phi_\vartheta(D)-\Phi_\varpi(D')]\).
Since \(v\ge t-\sigma N\), the comparison with bins of width
\(2^{-t}\) loses at most \(O(R^\sigma)\).
The radial coefficients have bounded fixed-order derivatives after
their stationary scales have been extracted.  Taking their bounds
and the passing envelopes gives precisely the coincidence energy of
\(\int\lambda_\vartheta\dd\vartheta\), with an enlarged-bin
kernel.  This is the square in \eqref{pool:positive}.

The two stationary factors cost at most \(2^{-(v-g)}\).
Compared with the normalization \(2^{t-a'}\), the angular normalization
contributes at most \(2^{g+a'-2a+O(\sigma N)}\).
The chart and cell counts and all relative-mass comparisons on the
shallow interval \([a,a']\) are \(R^{O_d(\theta_1)+o(1)}\).
The Lipschitz bound for \(U\) permits writing the resulting multiplier
in the form \eqref{pool:forward-bound}.  No fine-cell gain beyond this
explicit shallow loss is needed.  All weights remain those of the
original conditional measures.
\end{proof}

\subsubsection{Inversion followed by an ordinary pivot}\label{pool:inverse-section}

For a fixed state \eqref{pool:positive}, keep its phase chart and pool
unchanged when its upper label decreases.  Its shell quantity at \(v\)
is
\begin{equation}\label{pool:shell}
 \mathcal Q_v=2^{v-a'}\int\phi(s)
                           |\widehat\Lambda(2^v s)|^2\dd s.
\end{equation}

\begin{lemma}[High-frequency reconstruction]\label{pool:inverse}
Let \(t\) be the current nonterminal upper label, let
\(t-\sigma N\le v\le t\), and let \(a'<p_0\le(t+a')/2\).
Suppose the inherited positive list has native angular lengths at most
\((t-a')/2\), and the new prefix tests have lengths at most
\(p_0-a'\), with the prescribed margins.
Then
\begin{equation}\label{pool:inverse-bound}
 \mathcal Q_v\lesssim R^{O_d(\theta_1)+o(1)}
                                  \HH(a',a'-E;t).
\end{equation}
The envelope on the right has common endpoint weights and retains the
genuine endpoint passing tests.  The geometric pair-chart cutoffs do
not become additional point-dependent tests there.
\end{lemma}

\begin{proof}
Apply the finite one-dimensional inverse to each fixed
\(\vartheta\) before squaring or taking a supremum, inserting a
fixed smooth cutoff in \(u\) equal to one on the range of
\(\Theta(\cdot,\vartheta)\) over \(Q_1\times Q_2\times\Omega\)
and supported in the uniform critical interval of width \(O(\rho)\).
Writing \(X_{\mathrm{old}}\) for the inherited maximum, the native
derivative criterion has the strict spare
\[
 2\max\{X_{\mathrm{old}},p_0-a'\}\le t-a'\le v-g-6\delta_p,
 \qquad a'-g=7\delta_p.
\]
The geometric \(u\)-bandwidth is \(O(2^{\delta_p})\), also much
smaller than \(2^{(v-g)/2}\), even when \(p_0-a'\) is small.
Thus a lower bound on \(p_0-a'\) proportional to \(\delta_p\) is
not required.  In particular, inherited lengths need not be bounded
by \(p_0-a'\).  All these lengths are also at most \(t-p_0\),
as required by the immediately following ordinary graph.

The inverse differentiates the endpoint masks in the angular variable;
their derivatives still have passing witnesses.  Separate only the
smooth pair-chart weights and geometric inverse coefficients in the
normalized spatial variables of \(Q_1\times Q_2\).
The Fourier coefficients have summable suprema on the entire angular
chart, and the endpoint characters are independent of
\((u,\vartheta)\).  After this separation a typical term is an
angular integral of the product of two endpoint transforms with a
bounded coefficient.  Cauchy--Schwarz on the full
\((u,\vartheta)\)-domain bounds it by the product of their angular
\(Z\)-energies.  This is done before any parameterwise optimization.
The chart-only coefficients are discarded by their uniform bounds at
this stage; the endpoint passing masks remain.

The inverse stationary factor is at most
\(R^{O_d(\theta_1)}2^{(v-a)/2}\).  Its square, followed by
\(2^{v-a'}\), differs from \(2^{2(v-a')}\) by
\(2^{a'-a}=R^{O(\theta_1)}\).  Radial integration and
Cauchy--Schwarz reduce the product of the two angular energies to
same-cell envelopes.  This proves \eqref{pool:inverse-bound}.
\end{proof}

In the recursive use of Lemma~\ref{pool:inverse}, the state on its
right is an intermediate operator bound.  Apply the ordinary prefix
graph to the prescribed \(p_0\) immediately, using its current-start
tests, before resuming the second-derivative split.  Thus the high-frequency
branch can be recorded directly as
\begin{equation}\label{pool:gated-inverse}
 \mathcal Q_v\lesssim R^{O_d(\rho_0)+o(1)}
 2^{2U(a')-2U(p_0)+\frac43 k_U(a',p_0)}
                         \HH(p_0,p_0-E;t).
\end{equation}
This is the physical height just before a Jensen refinement.
For \(z=a'-E\) the upper label satisfies \(t-z\le B\), and
\(t-z-E=t-a'>100D_*\). Raise the true normal height
\(p_0-E\) to \(d_z^x(p_0)\), with the credit in
\eqref{gen-prefix-credit}; the precise exponent is given in
\eqref{pay:pooled-prefix}. This step removes the ordinary owner even if its distance from \(a'\)
is small.  Restarting with a new far conversion at \(a'\) before that
graph would not justify the global count of shallow chart losses.

\subsubsection{The suffix estimate at lower frequencies}\label{pool:suffix}

\begin{lemma}[Positive low-band comparison]\label{pool:low}
For the same pooled measure and \(a'\le v\le t\),
\begin{equation}\label{pool:low-bound}
 2^{t-a'}2^{-t}\int_{|\lambda|\lesssim2^v}
                   |\widehat\Lambda(\lambda)|^2\dd\lambda
       \lesssim\PP_{\mathrm{pool}}(a',v).
\end{equation}
The comparison remains valid when the descendant passing measure
dominates the old one at the same phase chart and passive pool.
\end{lemma}

\begin{proof}
The Fourier-bin comparison for a positive finite measure gives an
upper bound for the integral of
\[
             C2^v\sum_{|I|=2^{-v}}\Lambda(I)^2 .
\]
Multiplication by \(2^{-a'}\) gives \eqref{pool:low-bound}.
Pointwise domination of positive measures preserves bin coincidence
bounds.  Frequencies below \(a'\) give a trivial endpoint term.
Neither a phase replacement nor normal coarsening is used.
\end{proof}

\paragraph{Which tests survive a decrease in frequency.}
First apply \eqref{pool:low-bound} to the old positive measure.
Only in its bin count do we pass to the next, larger passing
measure. Keep the two cubes, their conditional probabilities,
the signed phase, the chart and the passive measure fixed.
By Lemma~\ref{cat:containment} we may discard the old tests
outside the new list and enlarge all remaining margins. For
nonnegative weights this gives domination on every Borel set
of the line. No such comparison is made between the moduli
of two Fourier transforms.

In the new state with upper label \(v\), the surviving short
owners have windows \([r,u]\subset[a',v]\). By
\eqref{cat:short-owner-budget}, each of their lengths is at most
\((u-r)/2\le(v-a')/2\). If the new state is nonterminal, its
universal short tests have lengths at most \(\rho_0N<(v-a')/2\)
as well. These are the lengths used in the next application of
Lemma~\ref{pool:inverse}. The gap \(a'-g=7\delta_p\) is unchanged.
This explains why the comparison can be repeated without paying
for another far chart.

For a suffix at depth \(p\ge a'\) and upper frequency \(v\), the
sufficient geometric condition is
\begin{equation}\label{pool:suffix-condition}
 2p\ge v+g+C\eta N.
\end{equation}
Indeed \eqref{pool:taylor} controls the phase remainder, and the
critical angle changes by \(O(R^{o(1)}2^{g-p})\) in the fine product.
This fits a projection test of length \(v-p\) under
\eqref{pool:suffix-condition} and its nested margins.
The ordinary suffix condition \(2p\ge v+a'\) already gives the
stronger spare \(a'-g=7\delta_p\).  The shallow spatial reset has
therefore removed the shifted-midpoint issue of a pooled state based
at the old \(a\).

The suffix estimate must keep the pair-chart restriction, the original
conditional \(L^2\)-weight budget, and both passive parameters until
their cross-coincidences have been estimated.  Its projection tests
are evaluated at
\(\Gamma(\Theta(x-y,\vartheta),\vartheta)\), with the required
selectors retained under the preceding angle movement.  No new
full-dimensional cap law for the critical-angle image of
\(\vartheta\) follows from this construction.  A bound obtained by
optimizing weights separately for each passive parameter would not
provide the pooled suffix required here.

The global recursion uses two further scheduling statements: the
guard's ordinary forced graph is paid by its priority window, and the
number of completed far-conversion/ordinary-pivot cycles is bounded
by the declared owner count.  Near moves cost only
\(O_d(\eta N)\) each; far chart changes and these guard graphs cost
\(O_d(\theta_1N)\) each.  These distinct errors must not be combined
by allowing an uncounted return to the split before
\eqref{pool:gated-inverse} has reached its pivot.

\subsection{Counting coincidences of signed critical values}\label{ps:section}

The two passive parameters in a coincidence need not agree.  We keep
both of them by grouping positive measures according to their critical
values, and apply Minkowski's inequality only after this grouping.
No ordering of pairs and no directional estimate for the image of the
passive parameter are required.

\subsubsection{The data retained by a positive state}

Use the chart and compressed coordinates of Section~\ref{pool:section}.
Write $a_0=a'$ for the left endpoint of the positive state, retaining
the older labels $a,g$ and the gap $a_0-g=7\delta_p$.
The two source cubes $Q_1,Q_2$ are fixed $a_0$-cubes.  On a fixed
enlargement of their product and of a passive patch $\Omega$, the root
$\Theta(D,\vartheta)$ and phase $\Phi_\vartheta(D)$ are defined.
Their quantitative bounds include
\begin{align}
 \nabla_D\Phi_\vartheta(D)&=
       \Gamma(\Theta(D,\vartheta),\vartheta),\label{ps:gradient}\\
 |\Theta(D,\vartheta)-\Theta(D',\vartheta)|
       &\le R^{o(1)}2^g|D-D'|.\label{ps:root}
\end{align}
All spatial coordinates in these two formulas are compressed.
No prescribed annulus at scale $2^{-a_0}$ is used. The derivative
lower bound implies $|D|\gtrsim R^{-o(1)}2^{-g}$, but gives no
positive lower bound for $|\Phi_\vartheta(D)|$.

We use a fixed positive measure $\dd\nu(\vartheta)$ on
$\Omega$ of mass at most $R^{o(1)}$, given here by Lebesgue measure
times a bounded passive cutoff (a unit atom if $h=1$).
The measure, the chart, and the source cubes do not change in a suffix.
The endpoint probabilities $\mu_1,\mu_2$ are the original conditional
probabilities of the same regular class on these source cubes, with
the common profile $M$.  The weights
$f_1,f_2\ge0$ obey $\|f_i\|_{L^2(\mu_i)}\le1$ and are chosen
before $\vartheta$ is integrated.

At upper depth $t$ let $b_t(x,y,\vartheta)\in[0,1]$ be the
positive passing weight, evaluated at the actual critical angle.
It includes any old endpoint factors which have not yet been removed.
Define
\begin{equation}\label{ps:law}
 \Lambda_t=\int_\Omega (\Phi_\vartheta(x-y))_\#
  \bigl(b_t(x,y,\vartheta)f_1(x)f_2(y)
                     \dd\mu_1(x)\dd\mu_2(y)\bigr)\dd\nu(\vartheta).
\end{equation}
Let $\mathcal E_n(\lambda)=\sum_{|I|=2^{-n}}\lambda(I)^2$,
with half-open bins partitioning all of $\R$.
The positive envelope at $t$ is the supremum of
$2^{t-a_0}\mathcal E_t(\Lambda_t)$ over the common endpoint weights.

There is one necessary convention concerning the geometric cutoff.
Choose a plateau on the enlarged root chart equal to one on the entire
fixed product $Q_1\times Q_2\times\Omega$.  A positive state may
replace a smaller geometric cutoff by this plateau.  This is a
positive enlargement at the time of conversion, not an estimate of
Fourier transforms by pointwise domination.  The root and its
quantitative bounds must hold throughout the enlarged product.
The chart construction in Lemma~\ref{pool:critical-chart} supplies
this condition after the stated finite subdivision.  Subsequently the
same plateau suffices at every depth; repeated chart subdivisions are
not used in the suffix proof.

\subsubsection{Which tests must be retained}\label{ps:list}

Fix an ordinary suffix pivot $a_0<p\le t$, a feasible height
$q\ge p-E$, and suppose
\begin{equation}\label{ps:scales}
 2p\ge t+a_0,\qquad t-q\le B,\qquad t-p\le N/2.
\end{equation}
In compressed coordinates a $(p,q)$-cell has all side lengths at
most $2^{-p}$.  We need the following two consequences of the catalogue.
They are stated explicitly to distinguish an analytic suffix estimate
from a claim about an unspecified inherited list.

\begin{enumerate}
\item If $b_t(x,y,\vartheta)>0$ and $(x,y)\in C\times D$,
the scalar projection tests on both $C,D$, to every depth
$p\le n\le t$, pass at
$(\Theta(x-y,\vartheta),\vartheta)$.  The same endpoints pass
the stronger universal tests defining $J_{q,n}$.  Passing includes
the nested margins of Section~\ref{sec:tests}.
\item Every test required by the positive child at upper depth $p$
belongs to the parent list at a stronger level.  Its actual spatial
anchor is reached by $(p,q)$, its normal length is zero, and its
angular length is at most $p-a_0$.  The child's passing envelope
equals one when these stronger tests pass within their allowed
angular displacement.
\end{enumerate}

The second assertion concerns the child's required list, not every
old cutoff factor of the parent.  Parent cutoff factors with finer spatial anchors, or
with owners outside the child window, may be discarded in the positive
child.  They are not erased inside an oscillatory integral.  A cutoff factor
which remains required must satisfy the second assertion.  In
particular one cannot silently retain an arbitrarily fine old cutoff factor
and then complete a product of coarse cells.

The universal factors in the first assertion are needed even when
their anchors exceed $p$.  They are retained at the endpoint throughout
the local Fourier estimate below.  Those ending after $p$ need not
occur in the child list.  Those required by that list have anchors
$(b,b-E)$ with $b\le p$ and are reached.

\begin{lemma}[Moving the critical direction]\label{ps:movement}
Fix $\vartheta$ and a product $C\times D$ containing a parent
witness.  Every pair in this product satisfies all required child
conditions.  Moreover, with $c_C,c_D$ the cell centers and
$\theta_{CD,\vartheta}=(\Theta(c_C-c_D,\vartheta),\vartheta)$,
the projection tests at the witness control the scalar collision
of $J_{q,n}(\cdot,\theta_{CD,\vartheta})\mu_{i,C}$ at the
center direction, for every $n\in[p,t]$.
\end{lemma}
\begin{proof}
The change of the critical angle on the product is at most
$R^{o(1)}2^{g-p}$, by \eqref{ps:root}.  The passive parameter
does not change.  For a suffix projection of length $n-p$ the
product of this change and its nominal derivative scale is
\[
 R^{o(1)}2^{n+g-2p}\le R^{o(1)}2^{g-a_0}.
\]
It fits the reserved margins.  The same applies to each factor of
$J_{q,n}$, since every nonempty segment has length at most
$n-q-E\le n-p$. When $n<q+E$ there is no such factor.  On a difference of points in $C$ the change
of the projected linear form is at most
$R^{o(1)}2^{g-2p}\le R^{o(1)}2^{-n}2^{g-a_0}$.
Thus the prescribed enlarged collision window contains the change.

For a child test of length $X\le p-a_0$, the analogous bound is
$R^{o(1)}2^{X+g-p}\le R^{o(1)}2^{g-a_0}$.
Its spatial labels are unchanged because its anchor is reached by
$(p,q)$.  The weaker child envelope consequently equals one on
the whole product.  These comparisons are made at fixed
$\vartheta$ and are uniform in it.  They require no comparison
between two distinct passive parameters.
\end{proof}

\subsubsection{A local Fourier estimate with the witnesses retained}

Put
\begin{equation}\label{ps:cost}
 K_q(p,t)=A(p,q)-\min_{p\le j\le t}L_q(j),
\end{equation}
where $L_q$ is defined in \eqref{co:L}.  In particular $K_q(p,t)\ge0$.
All projection test losses, including their enlarged windows, will
be denoted by
$\mathfrak L=R^{O_d(\rho_0+\theta_1)+o(1)}$.

For fixed $C,D,\vartheta$ let $G_{CD,\vartheta}$ be the set of
parent witnesses in $C\times D$.  If it is empty, discard this
triple.  Otherwise let $S_1,S_2$ be its two coordinate projections.
One may use universally measurable projections and completed
probabilities; equivalently, discard null fibers first.
Every original contributing pair is contained in $S_1\times S_2$.
This enlargement is independent of the band $n$.

Write $\mu_{1,C},\mu_{2,D}$ for the full conditional probabilities,
without renormalizing their restrictions to $S_1,S_2$.  Set
\[
 w_C=\|f_1\|_{L^2(\mu_{1,C})},\quad
 w_D=\|f_2\|_{L^2(\mu_{2,D})},\quad
 \gamma_{CD,\vartheta}=(\Phi_\vartheta(x-y))_\#
   \bigl(\ind_{S_1}f_1\dd\mu_{1,C}\,
         \ind_{S_2}f_2\dd\mu_{2,D}\bigr).
\]
The two sets can depend on both coarse cells and on $\vartheta$;
the upper bounds $w_C,w_D$ do not.

\begin{lemma}\label{ps:local}
Uniformly over all retained triples,
\begin{equation}\label{ps:local-bound}
 \int_{|\lambda|\le c2^t}|\widehat\gamma_{CD,\vartheta}(\lambda)|^2
       \dd\lambda
 \le \mathfrak L\,2^{p+K_q(p,t)}w_C^2w_D^2,
\end{equation}
where $c>0$ is any fixed constant, with the customary fixed
enlargement of the projection windows.
\end{lemma}
\begin{proof}
The frequencies below $2^p$ cost $O(2^pw_C^2w_D^2)$.
For a band $\lambda=2^ns$, write $D_0=c_C-c_D$ and expand
\[
 \Phi_\vartheta(x-y)=\Phi_\vartheta(D_0)
  +u\cdot(x-c_C)-u\cdot(y-c_D)+\mathcal R(x,y),
 \qquad u=\Gamma(\theta_{CD,\vartheta}).
\]
The quantitative critical chart gives, in the normalized cell
coordinates and for every fixed derivative order,
\begin{equation}\label{ps:remainder}
 \|2^n\mathcal R\|_{C^k}
       \le R^{o(1)}2^{n+g-2p}\le R^{o(1)}2^{g-a_0}.
\end{equation}
The cells may be thinner in the normal variables, which improves
these estimates.  This uses the higher-order chart bounds, not
merely a pointwise bound on its Hessian.

Expand $\exp(i2^ns\mathcal R)$ on fixed enlarged normalized
boxes in the two endpoint variables and $s$.  Its Fourier
coefficients have summable absolute values uniformly in
$\vartheta$.  Endpoint characters in this expansion are independent
of $s$ and $\vartheta$.  No differentiation of $\ind_{S_i}$ is
performed.  Every $x\in S_1$ has a witness partner; therefore
Lemma~\ref{ps:movement} gives
$J_{q,n}(x,\theta_{CD,\vartheta})=1$, and similarly on $S_2$.
Use the positive finite measures
$\beta_1=J_{q,n}(\cdot,\theta_{CD,\vartheta})\mu_{1,C}$ and
$\beta_2=J_{q,n}(\cdot,\theta_{CD,\vartheta})\mu_{2,D}$.
Their collision sums are at most $\mathfrak L T(p,q;n)$.
Here the compressed linear form is exactly the original scalar form:
$(\xi,2^EF)\cdot(X,2^{-E}V)=(\xi,F)\cdot(X,V)$.
The conditional probabilities are pushed forward, not replaced by
Lebesgue densities.  Thus no Jacobian or extra factor $2^E$ occurs
when applying the projection test at its original label $(p,q)$.

Apply Lemma~\ref{odd-fourth} separately to the two linear transforms
in each separated term.  Their $L^2(\beta_i)$ weight norms are at
most $w_C,w_D$, because $J_{q,n}=1$ on their supports.  Cauchy--Schwarz
in $s$ then bounds the band integral by
\[
 \mathfrak L\,2^n T(p,q;n)w_C^2w_D^2
 \le \mathfrak L\,2^{p+K_q(p,t)}w_C^2w_D^2.
\]
Summing $O(N)$ bands is a subpower loss.  This is where the fourth moment is needed. A collision estimate
for the unweighted projection alone need not bound the second
moment with an arbitrary \(L^2\) weight. Keeping \(J_{q,n}\) on
each endpoint allows us to take the fourth moments separately.
\end{proof}

\subsubsection{Pooling all unordered cross coincidences}

\begin{prop}[Pooled suffix]\label{ps:suffix}
Under \eqref{ps:scales} and the conditions on the tests in
Section~\ref{ps:list}, the positive envelope satisfies
\begin{equation}\label{ps:bound}
 \PP_{\mathrm{pool}}(a_0,t)
 \le \mathfrak L\,2^{K_q(p,t)}
                         \PP_{\mathrm{pool}}^{+}(a_0,p).
\end{equation}
The child has the same source cubes, phase chart and passive measure,
the weaker required list, and common endpoint weights.  It uses no
coarsening.  In particular, if $q=p-E$ and $t-p\le B-E$, then
\begin{equation}\label{ps:improved}
 K_{p-E}(p,t)=\tfrac23 c_U(p,t),\qquad
 c_U(p,t)=U(p)-\min_{p\le j\le t}U(j).
\end{equation}
\end{prop}
\begin{proof}
For each retained triple use the center value
$v_{CD}(\vartheta)=\Phi_\vartheta(c_C-c_D)$, of either sign.
Let $\mathcal B_l$ be the triples whose center belongs to the
$l$th $2^{-p}$-bin.  Set $m_C=\mu_1(C)$, $m_D=\mu_2(D)$ and
\begin{align*}
 \gamma_l&=\int\sum_{(C,D,\vartheta)\in\mathcal B_l}
                    m_Cm_D\gamma_{CD,\vartheta}\dd\nu(\vartheta),\\
 W_l&=\int\sum_{(C,D,\vartheta)\in\mathcal B_l}
                    m_Cm_Dw_Cw_D\dd\nu(\vartheta).
\end{align*}
Positivity gives $\Lambda_t\le\sum_l\gamma_l$ as measures.
By \eqref{ps:gradient}, each $\gamma_l$ is supported in at most
$R^{o(1)}$ neighboring coarse bins.  Thus each fine bin is met
by at most $R^{o(1)}$ different $l$'s, independently of the
number of cell products or passive parameters.

A nonnegative squared sinc majorizes coincidences in a fine bin;
its Fourier transform is bounded by $C2^{-t}$ and supported in
$[-c2^t,c2^t]$.  Minkowski's inequality and
Lemma~\ref{ps:local} consequently give
\begin{equation}\label{ps:group}
 \mathcal E_t(\gamma_l)
 \le C2^{-t}\|\widehat\gamma_l\|_{L^2([-c2^t,c2^t])}^2
 \le\mathfrak L\,2^{p-t+K_q(p,t)}W_l^2.
\end{equation}
This estimate includes the cross terms with
$\vartheta\ne\varpi$, $C\ne C'$, or $D\ne D'$.
No restriction has been placed on their signs or order.

Define $\bar f_1=w_C$ on $C$ and $\bar f_2=w_D$ on $D$.
They are independent of the passive parameter and satisfy
\[
 \sum_Cm_Cw_C^2=\|f_1\|_{L^2(\mu_1)}^2\le1,
 \qquad \sum_Dm_Dw_D^2\le1.
\]
Let $\Lambda_p^+$ be the child measure with these weights.
For every retained triple the entire product $C\times D$
passes the weaker child tests, by Lemma~\ref{ps:movement}.
Its child mass is therefore $m_Cm_Dw_Cw_D\dd\nu(\vartheta)$,
and its phase lies within $R^{o(1)}2^{-p}$ of the same center.
Since the triples form disjoint pieces of the integration domain,
the bounded-neighbor comparison gives
\begin{equation}\label{ps:coarse}
 \sum_l W_l^2\le R^{o(1)}\mathcal E_p(\Lambda_p^+).
\end{equation}
Combining this with \eqref{ps:group}, the overlap bound, and the
factor $2^{t-a_0}$ proves \eqref{ps:bound}.  At no stage did we
replace the pooled energy by the integral of the separate energies.

Finally, for $q=p-E$ and $j\in[p,t]$ we have
$j-B+E\le p$.  Hence
$L_{p-E}(j)=U(p)/3+2U(j)/3$, with the same value $U(p)$
at $j=p$.  Substitution in \eqref{ps:cost} proves
\eqref{ps:improved} without an additional entropy comparison.
\end{proof}

\subsubsection{When the suffix estimate applies}\label{ps:scheduling}

In the recursion take \(z=a_0-E\). Thus \(z\ge t-B\) on
entry and this inequality persists as the upper label decreases.
Keep \(a_0,z\), the two source cubes, the extended critical chart,
and the passive measure fixed during all positive returns. In
particular \eqref{odd-coarse} does nothing: an actual change
would require \(z>Q\ge t-E\), contradicting \(a_0<t\).

Choose the ordinary pivot for \(F_x\) on \([a_0,t]\). On a suffix
take \(q=d_z^x(p)\). Then \(t-q\le B\) and the three conditions
in \eqref{ps:scales} hold. In the parent positive state use all
the short tests of Section~\ref{sec:schedule}. For \(p\le n\le t\)
the projection at \((p,q)\) has \(n-p\le t-p\le p-a_0\);
its normal length is zero, and the selectors for \(J_{q,n}\)
are universal. This proves the first requirement in
Section~\ref{ps:list}. For the second, the child ceiling is no
larger than \(x\) and its incoming height is still \(z\).
By \eqref{gen-descendant-height} its height path up to \(p\)
lies below the parent's and hence below \(q\). All child labels
are thus reached on \((p,q)\), including the compressed ones
since \(b-E\le p-E\). This proof also covers \(q=p-E\)
without a separate assumption on the rounded ceiling. The child
length bound follows from its window, using \(\rho_0 N\ll p-a_0\)
for the universal factors of a nonterminal child. Terminal
children need no tests.
For the numerical bound, \(F_x^z=F_x\) on \([a_0,t]\).
For \(j\le q+E\), \(q\) is feasible in the minimum for
\(F_x(j)\) on \([p,t]\). For \(j>q+E\), the two compressed
rows in \eqref{co:L} have abscissae in \([p,t]\), and those
heights are feasible too. Therefore
\[
                K_q(p,t)\le c_{F_x}(p,t).
\]
When \(p-E\ge x\) one has \(q=p-E\), \(t-p\le B-E\)
and \(U=F_x\) on \([p,t]\). Thus \eqref{ps:improved} gives
the improved coefficient exactly.

For a prefix first apply the positive sinc majorant as in
Proposition~\ref{odd-prefixprop}. All bands below the upper
group use Lemma~\ref{pool:low} and the contained list on
\([a_0,v]\), with no change to the chart, including its plateau
on the entire source product. On each upper band apply
Lemma~\ref{pool:inverse} and complete the prescribed ordinary
graph at once as in \eqref{pool:gated-inverse}. All required
cutoffs were present before reconstruction. A pooled suffix
consumes an ordinary owner and a lower-band return decreases
the upper label by at least \(\sigma N\); neither constructs
another chart. Only after reaching the prescribed pivot may
the angular estimates again use Section~\ref{st:boundary}.

\section{Proof of the band estimate}\label{endgame}

We now prove Proposition~\ref{bandprop}. The local estimates
have different costs. We first show how often each can occur,
then choose the parameters, and finally return to the two original
probabilities. The last step uses the gain calculated in
Section~\ref{pay:entry}.

\subsection{Termination of the iteration}
\label{sfix:section}

We record explicitly the invariant used when a central close step
reaches its compressed boundary. A path is fixed for an entire
angular run. It is $H(i)=d_U(i)$ in the static central part, or
$H(i)=d_{z_*}^x(i)$ in a dynamic run, with its original floor $z_*$
and fixed ceiling $x$. Changing the actual height does not recompute
this ceiling.

\begin{lemma}[A height below the path]\label{sfix:deferred}
Suppose the current actual height $z$ satisfies
\begin{equation}\label{sfix:invariant}
 z_*\le z\le H(a),\qquad z\in I(a),\qquad z\ge t-B.
\end{equation}
In the static case take $z_*=U=t-B$ and omit the ceiling.
Then, for all later feasible rows $i\ge a$,
\begin{equation}\label{sfix:same-minimum}
 d_z^x(i)=H(i),\qquad F_x^z(i)=F_x^{z_*}(i),
\end{equation}
with the corresponding static identities. In particular the
constrained account and the future minimizing labels are unchanged
when a Jensen refinement to $H(a)$ is deferred.

If the run has the static barriers $H(i)\le r_l$ for $l>i$,
every temporary actual height in \eqref{sfix:invariant} also
satisfies them. For a dynamic nonterminal descendant,
$H(i)\le x$ whenever $i\le t-100D_*$.
\end{lemma}

\begin{proof}
The old least minimizer $H(i)$ is at least $H(a)\ge z$, by
monotonicity. It therefore survives the restriction of the old
feasible set to heights at least $z$. Restriction cannot improve
the minimum or create an earlier minimizing height. This proves
both identities. The barrier assertion follows immediately.
In the dynamic case the upper constraint is
$\max(i-E,x)$. At a nonterminal row,
$i-E<t-E-D_*\le x$, so it equals $x$.
\end{proof}

There are two permissible actual-height operations. One may raise
$z$ to $H(a)$ by weighted Jensen. Alternatively, at $a=z+E$ a
compressed near move replaces $(a,z)$ by $(g,g-E)$, where
$g=a+\lceil\theta_1N\rceil$. This new height is at least $z$
and at most $H(g)$ because $g-E$ is the lower strip boundary.
Both operations preserve \eqref{sfix:invariant}. The near step
has its stated $2U(a)-2U(g)$ account; a subsequent Jensen refinement
only adds the usual nonnegative height credit.

\paragraph{Removal convention.}
Maintain the invariant that every retained macroscopic owner has
pivot greater than the current left depth. Whenever a close move
reaches or crosses an owner, raise to $H$ at its new left endpoint
before declaring that owner reached and removing its factors.
The catalogue caps put every such factor below that height.
For a close move to $c=z+E$ that crosses no owner, keep $z$ until
the next decision at $c$. Micro tests with endpoint at most $c$
are already scalar since $b-E\le c-E=z$. No factor of a future
macroscopic owner is removed solely because one auxiliary anchor
has become scalar. It may instead be retained with its owner; either
choice must retain every test still used by the next degree bound.

\begin{lemma}[No uncounted boundary cycle]\label{sfix:progress}
Use the removal convention above and the rule requiring an ordinary prefix.
Within a bounded number of consecutive close moves, at least one of
the following events occurs.
\begin{enumerate}
\item the left depth increases by at least $c_d\theta_1N$;
\item a previously unconsumed macroscopic owner is reached;
\item an angular run ends at a positive state;
\item the full integral changes to the central one;
\item the branch terminates.
\end{enumerate}
Consequently the close-move and run counts in
Lemma~\ref{pay:branch-count} remain valid with deferred heights.
\end{lemma}

\begin{proof}
In a full left branch a close move has endpoint
$\min(p,a+\lceil\theta_1N\rceil)$. It therefore either makes
the stated advance or reaches its owner. In a right branch the
other two possible endpoints are $2p-t$ and $t-2X_*$. At the
first, the right pivot becomes a left pivot. At the second, a
maximizing horizontal owner is a left pivot because $p+X\le t$.
The next left graph either consumes an owner or its close branch
makes the stated advance.

At a nonactive frontier determined by $Y_*$ a normal owner becomes
active. If it is on the right, the preceding right-to-left argument
applies. A frontier determined by $B$ is the physical boundary
$a=t-2B$. It either permits the full-to-central transition or has
an active virtual normal mark by Lemma~\ref{odd-triggers}.
A frontier determined by $10\lceil\eta N\rceil$ or a microsegment
length alone leaves a terminal interval, since
$\eta\ll\rho_0\ll\sqrt\kappa$.

It remains to consider arrival at a compressed boundary. If the
close move crosses an owner, it consumes that owner after the
prescribed height refinement. If it crosses none, do not reselect
the height: the state has exactly $a=z+E$. An active central
owner is necessarily a left owner and its whole graph consumes
it. If no owner is active, perform the pooled guard. A guard
failure reaches an owner, or terminates. A successful guard is
followed by the near/far split: the near part increases $a$ by
$\lceil\theta_1N\rceil$, and the far part ends the angular run.
There is no permitted step from this boundary straight to a newly
reselected boundary without one of these events.

The left depth increases by at most $N$ in total. Every consumed
owner depth is permanently outside the next open interval. Each
full-to-central transition occurs once per angular run, and a new
run requires an ordinary prefix reaching a new owner. The stated
counts follow. Fixed endpoint-rounding errors are absorbed in the
activation convention; smoothing slack is supplied by the prepared
derivative scales, rather than by an uncounted repeated retreat.
\end{proof}

\paragraph{Why the choice of height is deferred.}
For $q\ge B$ on a range where
$p-E+1\ge B$ and $E>1$, consider the entropy profile
\[
 M(p,q)=(h+1)p+h(q-B)-\min\{q-B,(p-E+1-B)_+\}.
\]
It has the required coordinate increment bounds and is submodular.
Take the horizontal coordinates uniform on a unit cube and the
normal coordinates uniform on a cube of side $2^{-B}$. In the first
normal coordinate, take bit $B+k$ to be horizontal bit $B+E-1+k$
of the first horizontal coordinate, for $k\ge1$. All other free
bits are independent. This has exactly the displayed entropy. Below the diagonal the vertical
slope of $C$ is $h-\tfrac12$. The vertical slope of $A=M-C+B/2$
is therefore $-1/2$ before $q=p-E+1$, $1/2$ between there and
$q=p$, and positive above $p$. Its least unconstrained minimizing
height is exactly
\[
                         H(p)=p-E+1.
\]
Thus a state at $(a,H(a))$ has compressed boundary $a+1$.
Immediately raising at that boundary to $H(a+1)$ would create
another boundary one bit later. On an interval with no owner this
could repeat a number of times growing with $N$, despite the
fixed $O(\eta N)$ error at each close estimate. The deferred rule
instead reaches the first boundary once and then invokes a counted
near/far or owner operation. No stronger spacing property of
minimizing heights is assumed.

\begin{lemma}[No return of a removed demand]\label{sfix:no-return}
Under the catalogue containment statements, deferred heights create
no new demand for a removed test. Every nonterminal dynamic positive
descendant has ceiling at most that of its parent run.
\end{lemma}

\begin{proof}
An owner crossed on the left at depth $p$ has $p\le a$ thereafter and cannot
belong to a later open owner window. A compressed auxiliary test
whose fine endpoint is at most $a$ is never needed for a later
nonempty segment beginning at or after $a$. Its reuse as a coarse
starting label is not a demand for that old test. A microsegment
required by a later $J_{q,n}$ has fine endpoint greater than the
current left depth and is retained in the universal family.

During a deferred step no unreached owner is discarded, and
\eqref{sfix:same-minimum} gives exactly the old path for every
later graph. In particular no higher parallel anchor is introduced.
A near-boundary or ordinary central positive return has incoming
height at most $H$ at its new left depth. For a nonterminal child
this is at most the parent's mesh ceiling $x$. Its new upper label
is at most the old $t$, so
\[
 \min\{N,\lceil\max(z_{\rm child},t_{\rm child}-E-D_*)
                       \rceil_\Delta\}\le x.
\]
Only $x$ needs to lie on the mesh; the actual minimizing heights
need not. Coarsening decreases the incoming height and preserves
this inequality. Partial returns are static and instead use their
proved comparison against $r_p$ before selecting a new ceiling.
\end{proof}

\begin{lemma}[Bounded positive leaves]\label{sfix:bounded-leaf}
The bounded low-frequency alternative of a positive prefix may
terminate a branch even when $t-a>100D_*$. Such a leaf has no
additional length-dependent error in \eqref{pay:total-bound}.
It is not necessary to construct a zero-length successor state.
\end{lemma}

\begin{proof}
The positive law has mass at most a subpower constant by the common
conditional $L^2$ norm budgets. Its frequencies below $2^a$ give
at most $R^{o(1)}$, since $P(a,z;t)\le t-a$; the pooled
normalization gives the same conclusion. At this leaf use directly
$V_L^{\alpha,\beta}([a,t])\le2L(a)+O_h(K)$.
Write $A_*=A(a_*,z_*)$. Before the leaf the main factors telescope to
$2A_* -2A(a,z)$, the raw charges are bounded by
$V_L([a,t])-V_D([a_*,N])$ and the already declared numerical
errors, and the height excess is at most $A(a,z)-L(a)$.
Their sum is at most
\[
 2A_*-V_D([a_*,N])-[A(a,z)-L(a)]+O_h(K),
\]
as required. The bounded estimate adds only $o(N)$. There is one
leaf on a branch, whether it is this low-frequency alternative or
the short-interval terminal estimate.
\end{proof}

\paragraph{Endpoint cases.}
If $E=B$, a central state has $z\ge t-B$ and hence $z+E\ge t$.
It cannot reach a nonterminal compressed boundary, so no curved
pooled construction is invoked there. Its nonterminal prefix is
in the coefficient-one range. At $t-a=2B$, either the full state
has a future static height below $U=t-B$, in which case the
virtual normal mark is active, or the refinement to $U$ permits
the central transition. Thus equality is not a third inactive
full case. If $B=N/2$, there is no strict long interval inside
$[0,N]$ and no static window of length greater than $2B$.
The long catalogue and its partial chains are then empty; the
initial angular entry then goes directly to the central case.
All later states are short. Empty future-barrier minima are
interpreted as $+\infty$, and no coarsening is triggered by an
absent witness.

\subsection{Accumulation of errors}\label{pay:section}

We distinguish the number of prepared tests from the number of
reductions on one branch. The former is polynomial in $N$; the latter
is bounded independently of $N$, once the scale parameters have been
fixed. Different reductions have different errors. In particular a
decrease of the upper frequency label must not have a fixed positive
power loss.

Write $\delta_c=\Delta/N$ for the relative ceiling mesh in
\eqref{gen-absolute-ceiling}; integer rounding changes the following
bounds by a fixed factor. The shallow length in the pooled construction
will instead be denoted by $\delta_p=\lceil\theta_1N\rceil$.
These are different scales. Put
\begin{equation}\label{pay:counts}
 \begin{split}
 n_0&=C_d(1+\kappa^{-1}),\\
 n_1&=C_d(1+\kappa^{-1})(1+\delta_c^{-1}),\\
 n_2&=C_d(n_1+1)(n_0+1).
 \end{split}
\end{equation}
The constants are enlarged below without changing their dependence.
The quantity $n_0$ bounds a static chain, $n_1$ bounds the set of
possible owner depths, and $n_2$ bounds the uses of estimates with a
projection or graph loss. None depends on $\rho_0,\theta_1,\eta,\sigma$.

\subsubsection{Counting reductions, rather than tests}

\begin{lemma}\label{pay:branch-count}
Use the catalogue of Section~\ref{sec:schedule}, stop when
$t-a\le100D_*$, and require the ordinary prefix after every
positive high-frequency reconstruction. On a branch the following
bounds hold:
\begin{enumerate}
\item There are at most $n_1$ owner moves and at most $n_1+1$
angular runs. A static right chain has at most $n_0$ links.
\item There are at most $C_d(n_1+1)$ stationary conversions to
positive quantities. There are at most $C_d(n_1+1)$ failed
tests of \eqref{pool:guard} and at most this many far branches
using pooled critical charts.
\item There are at most $C_d(1+\theta_1^{-1}+n_1)$ close moves,
including the near moves at the compressed diagonal. The same
bound holds for the total number of tests of \eqref{pool:guard}.
\item There are at most $C_d(1+\sigma^{-1})$ positive low-band
returns, and at most $C_d(1+\delta_c^{-1})$ changes of the mesh ceiling.
\end{enumerate}
Internal normal refinements in pieces of length $\eta N$ require at
most $C_d((n_1+1)(1+\eta^{-1})+n_2)$ operations. Their account factors
compose before their error is estimated.
\end{lemma}

\begin{proof}
For each ceiling there is one earliest minimizing representative in
each of the common $K$-blocks. There are at most $1+N/\Delta$
ceilings and $1+N/K$ blocks. Include the static representatives. Every
owner move replaces an endpoint by its strictly interior owner depth.
The left endpoint never decreases and the right endpoint never
increases, so a depth already discarded cannot be used again.
Auxiliary test endpoints are not owners. Their owner is reached in
the same graph operation, including when that endpoint lies strictly
before the pivot. Universal short tests have length at most
$\rho_0N\ll D_*$ and cannot activate on a nonterminal interval.
The static right chain uses only the static block representatives.

An angular run starts only after an ordinary positive prefix has
physically reached its pivot. It ends at its first positive return.
A full stationary conversion ends that run. A pooled far conversion
also ends it, although its positive descendants retain its chart and
passive pool. Before another angular run can start, a positive prefix
must consume a new owner. Positive suffixes consume owners too, and
low-band returns do not start angular runs. A failure of
\eqref{pool:guard} reaches an offending owner or terminates the
branch. Successful tests need a different count. Each is followed
by a far conversion or a near move. The test itself is a comparison
of two labels and has no power loss. In splitting the integral, use
$\|Z\|_2^2\le 2\|Z_{\rm near}\|_2^2+2\|Z_{\rm far}\|_2^2$
\emph{before} introducing any far charts. Thus a near descendant
pays no part of the far partition, even if the test succeeds at
many consecutive depths.

For close moves apply Lemma~\ref{sfix:progress}. Every advance
of at least $c_d\theta_1N$ is charged to the increase of the left
endpoint, whose total is at most $N$. The other events in that
lemma have already been counted.

Each low-band return decreases $t$ by at least $c\sigma N$.
All other moves also leave $t$ nonincreasing. The ceiling is
nonincreasing on the dynamic part and lies on its fixed mesh.
The sum of normal height increases during a run is at most $N$.
Use consecutive increments of $\lfloor\eta N\rfloor$ bits and a
last, possibly shorter one. Weighted Jensen and exact relative
masses telescope within each application. The number of full
increments is $O_d((1+n_1)/\eta)$. Allow one last strip per
application, including the links inside a partial chain, hence
$O_d(1+\theta_1^{-1}+n_2)$ such strips in \eqref{pay:error}.
\end{proof}

\subsubsection{Boundary errors and the required ordinary prefix}

Three conventions are needed to apply this count. First, a long
positive state and the entire angular run it creates use the static
profile $D$, including the part after crossing the physical short
threshold. A ceiling is first chosen at a short positive entry.
The left and right static chains before that entry use
\eqref{odd-triggerwindow} and \eqref{sch:chain-account}. One cannot
change their priority midway through a chain. The extra central
forced charge is covered by Lemma~\ref{gen-forced-early}, with the
static owner bound $X\le p-C_p$ included in the catalogue.

Second, use the nominal frontiers in Section~\ref{st:ordinary}.
Since $t-\sigma N\le v\le t$, \eqref{odd-derivatives} and the cutoff
$10\lceil\eta N\rceil$ in $L_*$ give strict slack at the angular
frontier. At the compressed diagonal use \eqref{pool:guard}. If it
fails, take the earliest maximizer of $X$ and refine to
$a_0=t-2X_*$ as in \eqref{pool:guard-pivot}. The Lipschitz loss
$O_d(\theta_1N)$ is charged to that owner or to termination.
There is no separate buffer move which could repeat indefinitely.

Third, the high-frequency reconstruction of a pooled positive state
must be followed immediately by its prescribed ordinary prefix.
Let its compressed base be $a'$, put $z=a'-E$, and choose the
ordinary pivot $p$ for the current raw profile $F_x$. Its actual
target is $q=d_z^x(p)$, not necessarily $p-E$. Apply the compressed
case of Proposition~\ref{cg:prefix}, then the permitted normal
refinement to $q$. Set $\epsilon_p=U(p)-F_x^z(p)\ge0$.
Relative to $2A(a',z)-2A(p,q)$ the charge is at most
\begin{equation}\label{pay:pooled-prefix}
 \frac43 k_U(a',p)-2\epsilon_p
       \le\frac43 k_{F_x^z}(a',p)
       \le\frac43 k_{F_x}(a',p).
\end{equation}
The first inequality is \eqref{gen-prefix-credit}; on this interval
$J_z=U$. The extra normal refinement is weighted Jensen and can only
improve the normalized central bound. The factors of the prescribed
owner are reached before any new near/far split is allowed. This
supplies both the correct numerical charge and the count of far cycles.
A bound terminating at $(p,p-E)$ with the unmodified charge $k_U$
would give neither conclusion.

\subsubsection{The errors with a fixed positive power}

Define
\begin{equation}\label{pay:error}
 \mathcal E=C_d\left\{
  \sqrt\kappa+\kappa\log(2+\kappa^{-1})
  +n_2\left(\rho_0+\frac{\theta_1}{\rho_0}\right)
  +\eta\left(1+\theta_1^{-1}+n_2\right)\right\}.
\end{equation}
This deliberately overestimates several local losses. In particular,
the scalar collision threshold is $R^{C_d\rho_0}$, so a partial
chain of $m$ projection steps must be allowed a loss
$R^{O_d(m\rho_0)+o(1)}$. Counting only its chart smoothing loss
$R^{O_d(m\theta_1)}$ would miss that threshold.

\begin{prop}[Complete branch bound]\label{pay:total}
Suppose the analytic reductions have the charges in
Section~\ref{gen-ledger}, satisfy the conditions on the lists of tests in
Proposition~\ref{sch:closure}, and obey the conventions above.
For low frequencies and pooled measures we also assume the following.
\begin{enumerate}
\item Apart from a separately counted full-to-central transition,
a low-band return retains the same positive measure, phase
chart, and passive pool until comparison with a dominating positive
descendant. Its multiplier, outside the displayed normalization, is
$R^{o(1)}$, with no fixed positive-power loss.
\item A pooled suffix keeps common endpoint weights and both passive
parameters through its collision bound. It has the same numerical
suffix charge as the corresponding ordinary positive state.
\item Any coarsening of a positive state has the actual transport
factor of Lemma~\ref{gen-coarsening-account}. A pooled state either
needs no such coarsening or has this transport for its same pooled law.
\end{enumerate}
Then the complete logarithmic multiplier on a branch starting at
$(a_*,z_*)$ is at most
\begin{equation}\label{pay:total-bound}
 2A(a_*,z_*)-V_D^{1,1}([a_*,N])
 -[A(a_f,z_f)-L_f(a_f)]+\mathcal E N+o(N).
\end{equation}
The $o(N)$ is uniform over all labels and branches once the parameters
are fixed. The single terminal estimate is included in this bound.
\end{prop}

\begin{proof}
The exact numerical factors are those of
Proposition~\ref{gen-ledger-budget}. Its error is bounded by the first
two terms of \eqref{pay:error}, since $K=\kappa N$ and
$D_*=\sqrt\kappa N$. Nonincreasing ceilings increase the numerical
potential. The height excess and all coarsening savings are charged
by the single telescoping height account, not by their number.
The middle-to-last coefficient switch occurs at most once: decreasing
$t$ or increasing the floor preserves the last-mode condition, and
any genuine coarsening has new floor at least $t-E$.

There are at most $n_2$ scalar projection, one-square, and graph
uses, counting the links of each static partial chain. The short
projection mesh loses at most
$O_d(\rho_0+\nu_0/\rho_0)N$, where
$\nu_0=10^6\theta_1$, including the omitted end segments. Its
other local losses have the same bound. All macro graph and chart
losses $O_d(\theta_1N)$ are smaller. The first-neighbor and
collision thresholds are consequently covered by the $n_2$ term in
\eqref{pay:error}. The costs of guard failures and far conversions are covered
there as well, by Lemma~\ref{pay:branch-count}.

Every pure close move has error $O_d(\eta N)$, including the
small-second-derivative contribution \eqref{pool:near-bound}.
Its count gives $O_d(\eta(1+\theta_1^{-1}+n_1)N)$.
Normal refinements telescope before estimating their last
$O_d(\eta N)$ strip. Full-to-central comparisons and fixed-shell
errors occur at most once per run. Since $\sigma\ll\eta$, these
are covered by the last term of \eqref{pay:error}.

A low-band comparison has no fixed-power error by hypothesis.
Its fixed constants and its subpower constants, used at most
$O(1+\sigma^{-1})$ times, still have logarithm $o(N)$.
This is why no term $\eta/\sigma$, $\theta_1/\sigma$, or
$\rho_0/\sigma$ appears in \eqref{pay:error}. A new pooled chart
is never constructed just to lower a frequency label.
Finally, the number of recursive terms at each reduction is
$N^{O(1)}$ after its explicitly displayed cell and chart powers have
been accounted for. A bounded-depth expansion thus contributes only
$N^{O(1)}=R^{o(1)}$. All regularity errors have the same property.
\end{proof}

\subsubsection{Order of choices and remainders}

Fix a target error $\varepsilon>0$. First choose $\kappa$ so that
the first two terms of \eqref{pay:error} are less than
$\varepsilon/10$ and $100\sqrt\kappa<B/N$ in the anisotropic
subsequence under consideration. Next fix a ceiling mesh ratio
$0<\delta_c\ll\kappa$. This fixes $n_0,n_1,n_2$. Choose
$\rho_0\ll\delta_c$ so that $C_dn_2\rho_0<\varepsilon/10$.
Next choose $\theta_1$ with
\[
 10^6\theta_1\ll\rho_0^2,\qquad
 C_dn_2\theta_1/\rho_0<\varepsilon/10.
\]
Choose $\eta\ll\theta_1$ so that
$C_d\eta(1+\theta_1^{-1}+n_2)<\varepsilon/10$, and finally
$\sigma\ll\eta$. Make each fixed geometric slack inequality
strict in this order. No later step asks for a smaller earlier
parameter. Proposition~\ref{odd-prep} gives either the isotropic
case, where the condition involving $B/N$ is omitted, or a
subsequence with $\liminf B/N>0$, where it is available.

For clarity, a bound for the number of elementary analytic operations
is
\begin{equation}\label{pay:operation-count}
 Q_0=C_d\{n_2(1+\eta^{-1})+
            \theta_1^{-1}+\sigma^{-1}+\delta_c^{-1}+1\}.
\end{equation}
This is allowed to be large, but is fixed before $N$ tends to infinity.
Choose the negligible remainder power after this bound, large enough
to dominate every finite label sum and every crude normalization on
a branch. Then choose the stationary expansion order and the number
of integrations by parts. Finally choose enough nested cutoff levels
for all operations and their finitely many differentiated products.
Levels change fixed constants, not the exponents in
\eqref{pay:error}. If a finite-order derivative bound contributes a
fixed positive power depending on that order, it must instead be
included in \eqref{pay:error}; it cannot be called subpower.
The finite expansions used here avoid that problem by extracting the
stationary scale and normalizing each differentiated mask before
using its common passing envelope. The retained geometric coefficients
have subpower fixed-order norms on their rescaled charts. In the
pooled case the fixed spatial reset $a'=a+8\delta_p$ works at every
fixed order; no order-dependent multiple of $\theta_1N$ is required.

Choose the small input losses in the ball, cap, and regularity
estimates after these finite choices. Equivalently, when these input
losses are subpower, take $N$ sufficiently large that their sum over
$Q_0$ operations is less than $\varepsilon N/10$. The finite
preparation catalogue can then be deleted with its asserted negative
power of mass. This establishes the required noncircular order.

\subsection{Combining the two measures}\label{sec:iteration}
\label{odd-iteration}

We first iterate within a single regular class. Only the first
application of the graph estimate has to accommodate two different
profiles. We return to this step once the one-measure bound is
available.

\subsubsection{Closing the one-measure estimates}

Use the following stopping convention throughout. If \(t-a\le100D_*\),
stop before further coarsening, list selection or completion. The
mass bounds for \(\PP,\HH\) from Section~\ref{os:states} cost
\(2^{O_d(D_*)}\) up to \(R^{O_d(\eta)+o(1)}\), as does the
pooled mass bound with the fixed bounded passive measure.
For a terminal positive child requiring no tests the bin
comparison uses the entire coarse product.

For a nonterminal entry at \(a_*\) make the fixed blocks on
\([a_*,N]\), of \(K\) consecutive integer depths, allowing
one shorter last block. Only representatives strictly inside
a current interval can be its pivots; the priorities of the
blocks themselves are unchanged. A nonterminal interval always
contains at least one full block in its interior. Initially
restrict the static owners to \((a_*,N)\), using \(a_*,N\)
as priority endpoints. At a positive state take the ordinary
representative for its raw profile. A positive suffix has
\(2p>a+t\), a prefix \(2p\le a+t\). At a nonterminal angular
state use the decisions of Section~\ref{odd-near}, with the
compressed split of Section~\ref{pool:section}. Use the heights
of Section~\ref{sec:schedule}, including the possible deferral
in Section~\ref{st:boundary}.

We recall the alternatives in Table~\ref{it:table}.
The common factor in \eqref{odd-mult} is suppressed. The drop
is for the indicated constrained profile \(L\), and \(\alpha\)
is the applicable prefix coefficient. A separate row records
the right move for which the floor is the priority floor.

\begin{table}[htbp]
\centering
\caption{The main terms for one probability. The short suffix
has the improvement in \eqref{pos:cost}.}\label{it:table}
\small
\begin{tabular}{@{}lll@{}}
\toprule
Operation on \([a,t]\)&New interval and type&Charge at most\\
\midrule
Positive suffix & \([a,p]\), positive & \(c_L(p,t)\)\\
Positive lower band & \([a,v]\), positive & \(0\)\\
Positive upper band & \([p,t]\), angular & \(\alpha k_L(a,p)\)\\
Close displacements & \([a',t]\), angular & \(0\)\\
Resolved critical points & \([j,t]\), positive & \(0\)\\
Active left pivot & \([p,t]\), angular & \(\alpha k_L(a,p)\)\\
Active right pivot & \([j,p]\), positive & \(c_{D_{C_p+B}}(p,t)\)\\
Small second derivative & \([g,t]\), angular & \(0\)\\
One critical variable & \([a',t]\), pooled positive & \(0\)\\
\bottomrule
\end{tabular}
\end{table}

Here is the verification of the recursive hypotheses.
\begin{enumerate}
\item For ordinary positive entries use Lemma~\ref{odd-transport}
and Propositions~\ref{odd-suffixprop} and~\ref{odd-prefixprop}.
A lower-band return keeps the phase except possibly at the unique
passage from long to short. Its loss is subpower away from that
passage. The entry height before coarsening is unchanged.
A high band consumes the prescribed ordinary pivot in the graph,
so there is no change of priorities at an intermediate angular
expression.

\item Lemmas~\ref{odd-nearlemma} and~\ref{st:far} give the
ordinary close and stationary returns. For active left moves
Section~\ref{st:active} uses the actual anchors of
Proposition~\ref{fg:prefix} or~\ref{cg:prefix}.
For a central crossing the close contribution is diagonalized
at \(c=z+E\) before imposing the finer angular relations. In a static central run the possible
coefficient \(4/3\) at forced pivots is covered as explained
after Lemma~\ref{gen-forced-early}. The partial right return
is Proposition~\ref{pa:reduction}. Its \(W\) is at least the
current height; its floor \(C_p+B\) in the charge is at most
the current height. Therefore \eqref{sch:chain-account} is
precisely the required suffix comparison.
\item On the compressed diagonal use Lemma~\ref{pool:near}
and Proposition~\ref{pool:forward}. The new heights are the
lower strip endpoints, no smaller than the incoming height.
By Section~\ref{ps:scheduling} a pooled positive quantity
has the ordinary positive alternatives with its phase and
passive measure kept fixed, and its high-frequency branch
satisfies \eqref{pay:pooled-prefix}. It never needs a genuine
coarsening. Its full geometric cutoff is removed only after
the spatial expansion and angular Cauchy--Schwarz in the inverse.
\end{enumerate}

These are the analytic inputs of Proposition~\ref{sch:closure}.
They also verify the low-band and pooled hypotheses of
Proposition~\ref{pay:total}. If a return leaves less than \(20K\)
depths, use \eqref{gen-terminal-parent} on the last parent.
For a lower band or an early bounded term take \(b=a\).
For a forced right return to \([j,p]\), take \(b=j\).
In that case \(t-p\le p-j<20K\), so even the constrained charge
\(c_{D_{C_p+B}}(p,t)\) is \(O_d(K)\). No two-point minimum
on an empty set occurs.

\paragraph{The isotropic case.}
Here \(I(i)=\{i\}\), \(C(i,i)=Si\), \(D(i)=A(i,i)\).
Use only the static profile and the pair of coefficients \((1,1)\).
Use the scalar and parallel tests with only \(X\), in the
same static priority windows \(C_b,U_b\), without any height
constraints. At owner \(b\) in \([c,t]\) the length is bounded by
\[
 \min\big((\min(t,U_b)-\max(c,C_b))/2,\ t-b,\ b-C_b\big).
\]
These bounds contain a suffix projection and all the ordinary
and forced prefix parallel tests by the same midpoint inequalities.
All tests are on the true cubes of depth \(b\). A lower-band
return shrinks the windows. An active owner is always on the
left since \(X\le t-b\); its graph has the bandwidth in
Lemma~\ref{ff:bandwidths}. At a nonactive step use the full
polar expansion and the ordinary close estimate without normal
variables. Thus only the first six rows of Table~\ref{it:table}
occur. The replacement proof uses just the common blocks and the
Lipschitz bound for \(D\), and the number of possible owners is
at most \(1+N/K\). This verifies the same bound without the
condition \(100\sqrt\kappa<B/N\) or any compressed estimates.

\begin{prop}\label{odd-oneclass}
For either setting, suppose the initial angular expression is at
the height \(Z\) of its static path at \(a_*\), with its retained
list and initial priorities as above. Then
\[
 \HH(a_*,Z;N)
  \le 2^{\,2A(a_*,Z)-V_D^{1,1}([a_*,N])+\mathcal E N+o(N)} .
\]
\end{prop}
\begin{proof}
Iterate the alternatives above. The preceding verification
permits us to use \eqref{pay:total-bound}. The final excess is
nonnegative for every retained state: the true height is
admissible in the final raw minimum. In particular a deferred
normal refinement keeps the old height, still within the
ceiling. A terminal move without a new raw profile can be
counted at its incoming profile. The terms per step, the
remaining errors, and the depth count are those in
Lemma~\ref{pay:branch-count} and Proposition~\ref{pay:total}.
This proves the assertion also for a branch ending at a
bounded positive term.
\end{proof}

\subsubsection{The graph at the first depth}

Take $p=a_*$ from Section~\ref{pay:entry}, with $\beta<\chi/20$,
so $0<p<N/4$ for large $N$ by \eqref{gen-account-surplus}.
For each source separately form its static priority tree on $[p,N]$,
using the common blocks and the endpoints $p,N$. Its static labels
$C_b,U_b,r_b$ refer to this tree. Prepare all its descendant test
families before applying the first inverse formula, together with the entry
parallel tests of the first source. There is no requirement that
$p$ be a block representative. It is the exceptional first graph
depth, followed by an ordinary descendant tree.

Set
\begin{equation}\label{ef:heights}
 w_*=N-B,\qquad q_1=d_{1,B}(p),\qquad
 q_2=\max(B,p),\qquad Q_i=\min(q_i,w_*).
\end{equation}
Then $q_i\le p+B$ and $Q_2=q_2\le N/2\le w_*$.
Every descendant static normal test family satisfies
\begin{equation}\label{ef:normal-bandwidth}
 Y\le N-d_{C_b+B}(b)\le N-p-B\le N-Q_i,
\end{equation}
because $C_b\ge p$. All descendant tangential lengths are at most
$(N-p)/2$, and the entry parallel lengths are at most $p$.
The universal micro lengths are at most $\rho_0N\ll p$.
For the entry first-neighbor test use
$s_j=\min(Q_1,N+j-Q_1)$. Its normal length is at most $N-Q_1$,
and its true anchor is $(p,Q_1)$. These tests are removed only
after the first graph has taken its positive diagonal.

If $N-p\le2B$, there are no static normal owners in the descendant
tree: its every priority window has length at most $2B$.
One can equivalently prepare only the short test families, all with $Y=0$.
For integer half-scale rounding the same assertion holds for large
$N$, since $p\ge c_d\beta N$.

\begin{lemma}[Entry output at an admissible height]\label{ff:entry}
Define separately for the two profiles
\begin{equation}\label{it:Z}
 Z_i=\begin{cases}
 p+B,&p+B<w_*,\\
 d_{i,w_*}(p),&p+B\ge w_*.
 \end{cases}
\end{equation}
The normalized two-source entry is at most
\begin{equation}\label{ef:entry-bound}
 2^{\epsilon_{\rm g}N+O_d(\eta N)+o(N)+k_{D_1}(0,p)}
 \prod_{i=1}^2
    2^{A_i(0,B)-A_i(p,Z_i)}\HH_i(p,Z_i;N)^{1/2}.
\end{equation}
The outputs have the descendant catalogues based on $[p,N]$.
They are full when $p+B<w_*$ and central otherwise. Each output
retains its own profile; no equality of the profiles is asserted.
\end{lemma}
\begin{proof}
Apply Proposition~\ref{fg:entry} with \eqref{ef:heights} and the
bandwidths \eqref{ef:normal-bandwidth}. The second degree is bounded
because $Q_2\ge p$ and its normal tolerance is $s_{2,j}=Q_2$.
On the first side the net degree, after its normal oscillatory
gain, is bounded
by $2^{\epsilon_{\rm g}N+A_1(p,Q_1)-A_1(j,Z)}$.
There is one extracted mass and half-normalization per source,
giving $A_i(0,B)-A_i(p,Q_i)$. The excess between $Q_1$ and
$q_1$ cancels on the first side; $Q_2=q_2$ on the second.
This is exactly the normalization of \eqref{fg:entry-bound}.
Only after taking the graph diagonal do we apply
\[
 \int\phi Z_{C_1}Z_{C_2}
 \le\left(\int\phi Z_{C_1}^2\right)^{1/2}
       \left(\int\phi Z_{C_2}^2\right)^{1/2}.
\]
In particular the two source energies were not separated before
the first graph.

If $p+B<w_*$, then $q_i\le p+B$. Normal almost orthogonality
advances to $Z_i=p+B$, using \eqref{ef:normal-bandwidth}.
Its normalization and relative-mass factors are
$2^{2A_i(p,q_i)-2A_i(p,Z_i)+O_d(\eta N)+o(N)}$.
After the square roots these are precisely the factors needed in
\eqref{ef:entry-bound}. All future static heights are at least
$p+B$, so this is the initial floor of the descendant angular run.

Suppose instead $p+B\ge w_*$. For a side with $q_i\le w_*$,
advance first to $w_*$. All positive normal descendant lengths
would exceed $B$, but \eqref{ef:normal-bandwidth} bounds them
by $N-p-B\le B$. Thus none remain. The reached entry tests are
removed after diagonalization. Apply the full-to-central comparison
at $(p,w_*)$, and then raise to $Z_i=d_{i,w_*}(p)$ by weighted
Jensen. Since $A_i(p,Z_i)\le A_i(p,w_*)$, this last change has
no cost beyond the account factor already allowed in
\eqref{ef:entry-bound}.

If $q_1>w_*$, the graph already returns central energy at $q_1$.
Leastness of the original minimizer gives $d_{1,w_*}(p)=q_1$,
so no further change is necessary. The second side always has
$q_2\le w_*$. The central descendants use the static path
$d_{i,w_*}(b)$ until their first short positive return, as required
by the schedule. The two independent height changes therefore
establish \eqref{ef:entry-bound} in every case.
\end{proof}

At equality $p+B=w_*$ the second case of the lemma is used.
Indeed $N-p=2B$ and
both spatial error terms are bounded. No strict inequality is needed
there. At $B=\lfloor N/2\rfloor$, the descendant interval is short,
the normal descendants have $Y=0$, and the entry also uses only the
horizontal directional estimates. For odd $N$, if $Q_1=N-B=B+1$,
then $s_j-j\le N-Q_1=B$; this rounding does not introduce a
forbidden normal test. Its bounded one-bit cost is harmless.

\paragraph{The isotropic entry.}
Use true $p$-cubes, $A_i(p)=M_i(p)-Sp$, and full angular dimension
$d-1$. Both entry targets are $q_i=p$. There is no normal height,
normal oscillatory multiplier, belt volume, or physical transition. The first parallel degree
is $2^{A_1(p)-A_1(j)+o(N)}$ and the second degree is bounded.
The same mass calculation gives \eqref{ef:entry-bound} with
$Z_i=p$ and without its normal-transition loss. This argument
applies to isotropic preparation in either parity of $d$.

\subsubsection{Contradiction to the bad sequence}

\begin{proof}[Proof of Proposition~\ref{bandprop}]
Suppose the assertion fails. Take the separated laws of
Lemma~\ref{odd-reduce} and make the restrictions in
Proposition~\ref{odd-prep}. Select the chart and shear of
Lemma~\ref{geo:patch} in the anisotropic case.
For an isotropic sequence select a small polar chart using
the same positive partition and the last argument of that
lemma, without any deletion for curvature. In either case
write \(\chi_0\) for its angular cutoff and
\[
 L=\left\|P_N(D_\rho)_\#
    \big(\chi_0\ind_{\mathcal R}(f\otimes g)\pi\big)\right\|_1
      \ge R^{-o(1)} .
\]
We have \(\int_{\mathcal R\setminus G}\chi_0\dd\pi=o(L)\).
Apply Lemma~\ref{odd-reg} to both probabilities with this
tolerance \(L\). Choose
\(0<\beta<\min(1/20,\chi/20)\). For each pair of classes
choose \(p=a_*\) as in Section~\ref{pay:entry}, ordering them
so \(D_1(p)\le\beta N\). The lower bound
\eqref{gen-account-surplus} and the Lipschitz bound give
\(c_d\beta N\le p<N/4\).
In particular the choice of all the error parameters can be
made uniformly over these pairs. Take \(\mathcal E<\beta/4\)
including the entry errors, using Section~\ref{pay:section}.

Multiply on each class pair by the two endpoint cutoff products
of Lemma~\ref{ff:entry} at the actual direction of the pair,
using the isotropic list in that case. The entry chart and belt
have room for these factors, with a smooth belt cutoff equal
to one on the relevant directions. Let \(\tau\) be the sum of
the resulting measures on the distance line, retaining
\(\chi_0\ind_{\mathcal R}\), the original weights and the
original masses of the classes. The change in total variation
is \(o(L)\).
Indeed, besides the two endpoint deletions and the weighted
error off \(G\), the loss is a negative power by
Section~\ref{odd-buffers}. At a fixed endpoint one can take
the union over all possible opposite classes and all choices
of first depth. This costs only \(R^{o(1)}\) under the original
direction law on \(G\). The same argument works on the other
side. This is why partitioning into product classes need not
preserve a normalized conditional direction estimate.

The separated initial supports need not satisfy the later
$K_0$-separation convention for ordinary positive states when
$K_0$ grows subpolynomially. The entry clause in
Lemma~\ref{odd-shell} is the appropriate exception. Its actual
cross displacements have fixed positive Euclidean separation,
and the polar critical phase has subpower inverse-Hessian bounds.
Insert a smooth spatial cutoff equal to one wherever the critical
point can meet $\chi_0$ and supported where that branch exists on
the extended chart. Its derivatives in the initial endpoint boxes
are subpower. Separate this geometric coefficient in the endpoints,
leaving the test factors intact. The endpoint characters are independent
of all frequency variables. This gives common endpoint $L^2$ weights
and does not require the entire initial product to lie inside the
support of the small angular patch. In particular no angular-sector
conditioning of a source measure is made.

For a fixed rectangle of \(\mathcal R\), put its two indicators
in the endpoint weights. For each class pair the squared Fourier
norm on \(2^{N-1}\le|\lambda|\le2^{N+1}\), with the two
probabilities normalized, has logarithm at most
\[
 k_{D_1}(0,p)-\tfrac12\sum_{i=1}^2 V_{D_i}^{1,1}([p,N])
                     +\mathcal E N+o(N).
\]
In fact use Lemma~\ref{odd-shell} with the two factors kept
distinct, then Lemma~\ref{ff:entry} with \eqref{it:Z},
and finally Proposition~\ref{odd-oneclass}. Each \(A_i(p,Z_i)\)
cancels separately, and \(A_i(0,B)=o(N)\).
Here \(D_{1,B}=D_1\), since \(B\) is the original lower
strip constraint. The mixed graph is taken before passing to two
one-probability envelopes.

By \eqref{pay:entry-final} this logarithm is at most
\(-3\beta N/4+o(N)\). Sum by Minkowski, using that the
products of class masses sum to at most one and the number of
rectangles is subpower. In particular the squared Fourier norm
of \(\tau\) on the band is at most \(R^{-\beta/2}\).

The support lies in an interval of subpower length. Use
Plancherel and Cauchy--Schwarz on its unit enlargement and
the rapid decrease of the convolution kernel on the complement.
Then \(\|P_N\tau\|_1\le R^{-\beta/4+o(1)}=o(L)\), contradicting
the definition of \(L\) and the bounded action of \(P_N\) from
finite measures to \(L^1\). This contradiction proves
\eqref{red:band}. The choices made after fixing a subsequence,
including the lower bound on \(B/N\), need not be uniform over
all sequences. Failure of one exponent valid for every compact
family produced a single sequence by Lemma~\ref{odd-reduce};
the contradiction excludes that failure.
\end{proof}

\section{Consequences for distance distributions}\label{consequences}

We return to the original, unmodified measures. First we sum
the band estimates, either over all frequencies or up to a finite
resolution. We then show how absolute continuity extends to norms
that fail the curvature hypothesis in certain directions.

\subsection{From frequency bands to distance densities}\label{sec:conclusion}

\begin{proof}[Proof of Theorem~\ref{rate}]
Use \(A_*=[I_s(\mu)I_s(\nu)]^{1/2}\) in place of \(A\)
in this proof. We have \(2^{-s}\le A_{2^{-N}}\le A_*\le A/2\).
Write \(\lambda=\law_\rho(f\mu,g\nu)\). Add to the series
\(\sum_{N\ge1}P_N\lambda\) the low-frequency term
\(P_0\lambda\) with multiplier \(\psi\) from
Section~\ref{sec:reduction}. Its \(L^1\) norm is bounded by
a constant, hence by \(C A_*\).
By \eqref{red:band} the sum converges absolutely in \(L^1\).
Its partial sums tend to \(\lambda\) in distributions, by
telescoping and the approximate identity. Thus their \(L^1\)
limit \(H\) is a density of the full complex measure.

Each term \(H_N=P_N\lambda\) is reproduced by convolution
with \(2^N\omega(2^N\,\cdot)\), where \(\omega\) is Schwartz
with Fourier transform one on \([-2,2]\). Consequently
\[
 \|H_N\|_\infty\lesssim A_*2^{(1-\varepsilon)N},\qquad
 \|\partial_tH_N\|_1\lesssim A_*2^{(1-\varepsilon)N}.
\]
Summing \(CA_*2^{-\varepsilon N}\min(1,2^N|\tau|)\) gives
\eqref{holder}. For \(|\lambda'|\ge\pi\), take
\(\tau=\pi/|\lambda'|\) and Fourier transform the difference
at \(\lambda'\) to obtain \eqref{osc}. For the remaining
frequencies use the mass bound. For \(b=|J|\in(0,1]\), splitting
the series at \(2^N\simeq b^{-1}\) gives
\[
 \int_J|H|\le \sum_{N\ge0}\min(\|H_N\|_1,b\|H_N\|_\infty)
 \lesssim A_*\sum_{N\ge0}2^{-\varepsilon N}\min(1,b2^N)
 \lesssim A_* b^\varepsilon .
\]
For \(b>1\) use \(\|H\|_1\le1\le2^s A_*\). Taking
\(J=\{|H|>u\}\) gives \(u|J|^{1-\varepsilon}\lesssim A_*\)
when \(|J|>0\). Interpolation of the bounds for each \(H_N\) gives
\(\|H_N\|_q\lesssim A_*2^{(1-1/q-\varepsilon)N}\), which is
summable in the asserted range.
\end{proof}

\begin{proof}[Proof of Corollary~\ref{uniform}]
The set \(J=D_\rho(\Sigma)\) is analytic and hence Lebesgue
measurable. Its mass under the completed, unweighted distance law
is at least \(\delta\), since its preimage contains \(\Sigma\).
Theorem~\ref{rate} gives \(\delta\le CA|J|^\varepsilon\).
\end{proof}

\begin{proof}[Proof of Corollary~\ref{main}]
Choose \(d/2<s<\min(s_1,s_2)\). The \(s\)-energies are finite
by splitting at distance one. First restrict the two measures
to a fixed closed ball. If either restriction has zero mass
the assertion is immediate. Otherwise normalize each to mass
one and dilate into the unit ball. By homogeneity and
Theorem~\ref{rate} this gives a uniform \(L^1\) translation
bound for the densities of the restricted products, with a
constant allowed to depend on the ball and the two measures.
The support of these densities lies in a common bounded interval.

On these restrictions weak-\(*\) convergence of both weights,
together with convergence of the norms, gives weak convergence
of the distance measures against continuous test functions.
Indeed the composed test functions converge uniformly on the
product of the two balls; approximate the limit by finite sums
of products of continuous functions.

Convolving on the distance line with a fixed smooth compactly
supported approximate identity gives a continuous map into \(L^1\):
the integrands converge pointwise, with a common compact support
and uniform bound. The translation estimate gives convergence to
the densities in \(L^1\), uniformly in all three parameters, as
the convolution scale tends to zero. The parameter spaces here
are compact metrizable, by separability of the corresponding
\(L^1\) spaces and weak-\(*\) compactness.

On letting the ball increase to \(\R^d\), the total variation
error is bounded by the product mass outside its Cartesian
square. This tends to zero independently of the bounded weights
and of \(\rho\). The restricted densities are uniformly Cauchy
in \(L^1\) and their limits represent the required measures.
The limit map is continuous, with compact image.
\end{proof}

\begin{proof}[Proof of Corollary~\ref{sets}]
Take \(d/2<s<u<\min(\dim_{\rm H}E,\dim_{\rm H}F)\).
By Frostman's lemma \cite[Theorem~8.8]{mat} there are compactly
supported probability measures carried by the respective sets,
with mass \(O(r^u)\) on every ball of radius \(r\le1\).
Summing on dyadic annuli gives finite \(s\)-energies.
Corollary~\ref{main} gives an absolutely continuous probability
carried by \(D_\rho(E\times F)\), which is analytic. It therefore
has positive length.
\end{proof}

The estimate for sets of pairs permits one to discard an arbitrary
part of a product while retaining a lower bound in terms of the
remaining mass. A single fiber \(\{x\}\times F\) has zero product
mass under the energy hypothesis. Control of the distance
distribution from a pin would require an estimate on such fibers.

\subsection{Finite configurations}\label{finite-configurations}

Use the truncated energies \(I_{s,r}\) and their geometric mean
\(A_r\) from Section~\ref{sec:reduction}. For uniform mass on \(m\)
distinct points the diagonal alone contributes \(r^{-s}/m\) to
each such energy. We include it throughout.

\begin{corollary}[Finite resolution]\label{finite}
Fix \(0<r\le1\). Let \(d,s,\cK,\rho,f,g\) be as in
Theorem~\ref{rate} and let
\(\mu,\nu\) be any probabilities on the unit ball.
For \(1\le|\lambda|\le r^{-1}\), estimate \eqref{osc} holds
with \(A_r\) in place of \(A\). For every union \(J\) of \(n\)
intervals of length \(r\),
\begin{equation}\label{finite:cover}
   (\mu\otimes\nu)\{(x,y):\rho(x-y)\in J\}
                  \le C_{d,s,\cK} A_r(nr)^\varepsilon .
\end{equation}
\end{corollary}

In particular, if \(A_r\) is bounded, covering the distances of
a fixed positive proportion of pairs requires at least a constant
times \(r^{-1}\) intervals. The exponent in \eqref{finite:cover}
is the same as in Theorem~\ref{rate}.

\begin{proof}
Choose \(N\ge0\) with \(r/2<2^{-N}\le r\).
For \(0\le j\le N\) we have \(A_{2^{-j}}\le2^s A_r\).
With \(\lambda=\law_\rho(f\mu,g\nu)\), set
\(S_N\lambda=\sum_{j=0}^N P_j\lambda\).
Its Fourier transform equals \(\widehat\lambda\) on \([-2^N,2^N]\).
At \(1\le|\xi|\le r^{-1}\) only boundedly many terms contribute,
all with \(2^j\asymp|\xi|\). Their \(L^1\) bounds in
\eqref{red:band}, and the trivial low-frequency bound for \(j=0\),
give the Fourier assertion.

For the covering bound take \(\lambda=\law_\rho(\mu,\nu)\).
Choose a nonnegative Schwartz probability density \(\zeta\) with
Fourier support in \([-1,1]\) and positive integral over \([-1,1]\).
One may take a normalized squared modulus of the inverse transform
of a smooth nonnegative bump on \([-1/2,1/2]\). Write
\(\zeta_N=2^N\zeta(2^N\cdot)\). Then
\[
        \zeta_N*\lambda=\zeta_N*S_N\lambda .
\]
Each term on the right has \(L^1\) norm at most
\(C A_r2^{-\varepsilon j}\) and \(L^\infty\) norm at most
\(C A_r2^{(1-\varepsilon)j}\), by frequency localization.
For \(J^*=J+[-2^{-N},2^{-N}]\) we have \(|J^*|\le3nr\).
Positivity and the same summation as above give
\[
   \lambda(J)\int_{-1}^1\zeta
       \le\int_{J^*}\zeta_N*\lambda
       \lesssim A_r(nr)^\varepsilon .
\]
This uses no density hypothesis on the original distance law.
\end{proof}

\subsection{Stability under transport and discretization}\label{stability}

Write \(d_{\rm BL}\) for the dual distance on complex measures
obtained by testing against functions with supremum norm and
Lipschitz constant at most one. Consider two inputs
\(\alpha_i=f_i\mu_i,\ \beta_i=g_i\nu_i,\ \rho_i\), \(i=1,2\),
as in Corollary~\ref{finite}, with the same compact family of norms.
Put \(\lambda_i=\law_{\rho_i}(\alpha_i,\beta_i)\) and
\[
 D=d_{\rm BL}(\alpha_1,\alpha_2)+d_{\rm BL}(\beta_1,\beta_2)
             +\|\rho_1-\rho_2\|_{L^\infty(\Sph^{d-1})}.
\]
Let \(B_r\) be the larger of their two geometric means \(A_r\).
For \(r/2<2^{-N}\le r\) one has
\begin{equation}\label{stab:bound}
 \|S_N\lambda_1-S_N\lambda_2\|_1
        \le C B_r^{1/(1+\varepsilon)}D^{\varepsilon/(1+\varepsilon)}.
\end{equation}
For unweighted probabilities the two dual distances can be replaced
by the corresponding \(1\)-Wasserstein distances, by integrating
against any coupling.

Indeed, testing \(P_j\lambda_i\) against an arbitrary function of
modulus at most one amounts to testing \(\alpha_i\otimes\beta_i\)
against \(F_j(\rho_i(x-y))\), where
\(\|F_j\|_\infty+2^{-j}\|F'_j\|_\infty\lesssim1\).
The norms in \(\cK\) are uniformly Lipschitz. Change one measure
at a time and then the norm, using \(|x-y|\le2\). This gives
\(\|P_j\lambda_1-P_j\lambda_2\|_1\lesssim 2^j D\).
By \eqref{red:band} the same quantity is \(O(B_r2^{-\varepsilon j})\)
for \(j\le N\), also at \(j=0\) since \(B_r\ge2^{-s}\).
For \(D>0\) sum the smaller bound on either side of
\(2^j=(B_r/D)^{1/(1+\varepsilon)}\) to obtain \eqref{stab:bound}.
For \(D=0\) the first bound suffices.
For finite energies, let \(N\to\infty\) with \(r=2^{-N}\).
The same inequality holds for the densities with the corresponding
full energies.

\paragraph{Perturbations of bounded size.}
If the displacement is bounded pointwise, we can keep the
exponent of Theorem~\ref{rate}. The truncation of the energy in
\eqref{red:band} is important here. Even when both endpoint laws
have finite energy, moving points along straight lines may create
atoms at intermediate times.

\begin{prop}\label{stab:max}
Fix \(\rho\in\cK\). Couple \(x_0,x_1\) by a probability \(\kappa\)
and independently \(y_0,y_1\) by a probability \(\omega\), all
points in the unit ball. Suppose both displacements are bounded
by \(\delta\le1\). Use the same Borel weight
\(F(x_0,x_1)G(y_0,y_1)\), \(|F|,|G|\le1\), at the two times.
Write \(\lambda_i\) for the resulting law of \(\rho(x_i-y_i)\)
and \(A_r^{(i)}\) for the geometric mean of the truncated energies
of the two unweighted marginals at time \(i\).
For \(R=2^N\), \(N\ge1\), \(r=R^{-1}\) and \(\delta\le r\),
\begin{equation}\label{stab:band}
   \|P_N(\lambda_1-\lambda_0)\|_1
     \le C A_r^{(0)} R^{-\varepsilon} R\delta .
\end{equation}
If the full geometric means at both times are bounded by \(B\),
the densities satisfy \(\|H_1-H_0\|_1\le CB\delta^\varepsilon\).
\end{prop}

\begin{proof}
First, \eqref{red:band} remains valid after insertion of a smooth
factor \(a(x-y)\), homogeneous of degree zero off the origin
and set to zero at the origin. The extra constant is bounded by
\(C\|a\|_{C^{2d+2}(\Sph^{d-1})}\). To see this, subdivide a fixed
cube \([-2,2)^d\) by repeated bisection. Stop a product of cubes of
side \(\ell\) the first time its centers are at least \(10d\ell\)
apart, or when \(\ell=r\). Each cube has boundedly many partners
at its stopping scale. The products that reach \(r\) without
separation carry total mass at most
\[
 C_d\Big(\sum_Q\mu(Q)^2\sum_Q\nu(Q)^2\Big)^{1/2}
       \lesssim r^s A_r ,
\]
by Cauchy--Schwarz and the lower bound on the kernel on \(Q^2\).
Here \(Q\) ranges over the cubes of side \(r\).

On a separated product \(Q\times Q'\), multiply by a smooth cutoff
on a slightly larger product and expand \(a(x-y)\) in Fourier
series in the two rescaled variables. Its coefficient sum is
bounded by the stated norm, by \(2d+2\) integrations by parts.
Each character is a product of two allowed endpoint weights.
Translate and divide both coordinates by \(c_d\ell\) to place
the cubes in the unit ball, with \(c_d\ge2\) a fixed power of two.
The new frequency is \(c_d\ell R\). Applying \eqref{red:band} to
the normalized restrictions and restoring their masses gives,
apart from the angular norm,
\[
 C R^{-\varepsilon}\ell^{s-\varepsilon}
  \big[I_{s,r}(\mu|_Q) I_{s,r}(\nu|_{Q'})\big]^{1/2}.
\]
Indeed the truncation radius scales to \(r/(c_d\ell)\) and the
energy scales by \((c_d\ell)^s\) before normalization. By bounded
partner degree and Cauchy--Schwarz the square roots sum to at most
\(C A_r\) at each scale. The geometric sum converges since
\(s>\varepsilon\).

Now interpolate the points linearly for \(0\le u\le1\).
The intermediate geometric mean at resolution \(r\) is at most
\(3^s A_r^{(0)}\), since for two paths
\[
 |x_0-x'_0|\le |x_u-x'_u|+2\delta\le3\max(r,|x_u-x'_u|)
\]
and similarly for \(y\). Differentiate the convolution kernel along
each pair of paths. For \(z_u=x_u-y_u\) the derivative of the
distance is
\[
  \sum_{j=1}^d \partial_j\rho(z_u)
       \big[(x_1-x_0)_j-(y_1-y_0)_j\big]
\]
almost everywhere, setting the derivatives to zero at the origin.
Indeed \(z_u\) vanishes identically or at most once.
The kernel derivative has \(L^1\) norm \(O(R)\), so Fubini justifies
integration in \(u\). In fact, writing \(v=x_1-x_0-y_1+y_0\) and
\[
 \Lambda_{u,j}=(\rho(z_u))_\#
   \bigl(FG\,v_j\,\partial_j\rho(z_u)\,(\kappa\otimes\omega)\bigr),
 \qquad
 P_N(\lambda_1-\lambda_0)=-\sum_{j=1}^d
       \int_0^1\partial_t P_N\Lambda_{u,j}\dd u ,
\]
we can split \(v_j\) into its two terms before estimating either.
Each velocity component, divided by \(\delta\)
when \(\delta>0\), can be absorbed in the weight of its own path.
The weighted marginal at time \(u\) is dominated in variation by
the unweighted one, so its Radon--Nikodym derivative is an
admissible weight. Independence of the two paths preserves the
product structure. Apply the angular estimate with
\(a=\partial_j\rho\), followed by the \(L^1\) derivative bound
for a function with frequencies at most \(2R\). Integration in
\(u\) gives \eqref{stab:band}. The case \(\delta=0\) is immediate.

At frequencies above \(\delta^{-1}\), use \eqref{red:band} at
the two endpoints separately. The low-frequency term costs
\(O(\delta)\) by direct translation of its kernel. The sum is
bounded by \(CB\sum_{N\ge0}2^{-\varepsilon N}\min(1,2^N\delta)\),
as claimed.
\end{proof}

In particular, round two given probabilities of total energy at most
\(A\) by Borel maps into finite sets in the unit ball, moving each
point by at most \(r=2^{-N}\). Write \(\lambda_r\) for the resulting
distance law and \(H\) for the original density. Summing
\eqref{stab:band} through level \(N\) and bounding the original
tail by \eqref{red:band} gives
\[
                  \|S_N\lambda_r-H\|_1\le CA r^\varepsilon .
\]
The frequency cutoff is essential since the rounded law is atomic.

\subsection{Norms with exceptional directions}\label{sec:sections}

Curvature enters the proof in a neighborhood of a direction of a
difference \(x-y\). This observation also applies when the norm
fails to be smooth in some directions. There are two issues.
One needs to complete a curved patch to a globally curved unit
sphere. One must also account for all pairs in the directions
left over, since they can have positive product measure.

\begin{corollary}[Linear sections of \(\ell^p\)]\label{sec:lp}
Let \(L:\R^d\to\R^m\) be injective and linear, \(d\ge2\), and put
\(\rho_p(x)=\|Lx\|_{\ell^p}\), \(1<p<\infty\).
Corollary~\ref{sets} holds for \(\rho_p\). For the measures of
Corollary~\ref{main}, the densities of
\(\law_{\rho_p}(f\mu,g\nu)\) depend continuously in \(L^1\)
on \(p,f,g\), with the weak-\(*\) topologies on the unit balls
of weights. In particular they form a compact family when \(p\)
ranges over a compact subinterval of \((1,\infty)\).
\end{corollary}

\subsubsection{Completing a patch}

Let \(V\) be a Euclidean space of dimension \(n\ge2\), and let
\(\rho_t\), \(t\in J\), be a family of norms with \(J\) a compact
metric space. Suppose on an open cone about \(v\ne0\) that the
norms are smooth, vary continuously there in \(C^\infty\) on
compact subsets, and have positively curved unit spheres there.
For some smaller cone about \(v\), there exists a compact family
of smooth positively curved norms on \(V\), parametrized
continuously by \(t\), agreeing with \(\rho_t\) on that cone.

Indeed take \(|v|=1\), put \(F_t=\rho_t^2/2\) and let
\[
 Q_t(x)=\tfrac12 D^2F_t(v)[x,x].
\]
The form \(D^2F_t(v)=d\rho_t(v)\otimes d\rho_t(v)
+\rho_t(v)D^2\rho_t(v)\) is uniformly positive definite.
The second term is positive definite on the tangent hyperplane and has
radial kernel, while \(d\rho_t(v)[v]>0\).
Homogeneity implies that \(Q_t\) and \(F_t\) agree through order
two at \(v\) and, by evenness, at \(-v\).

Take an even degree-zero cutoff \(\psi_r\) on \(V\setminus\{0\}\)
supported within angular distance \(2r\) of \(\{\pm v\}\), equal
to one within \(r\), with derivatives of orders \(i\le2\) bounded
on the unit sphere by \(C_i r^{-i}\). On these caps,
\(|D^i(F_t-Q_t)|\lesssim r^{3-i}\) for \(0\le i\le2\),
uniformly in \(t\). Hence
\[
       \widetilde F_t=Q_t+\psi_r(F_t-Q_t),\qquad
       D^2\widetilde F_t=D^2Q_t+O(r)
\]
on the unit sphere. Extend by \(Q_t\) where the cutoff vanishes.
Fix \(r>0\) small. The Hessian is positive definite away from
zero, and the extension by zero at the origin is convex, also
on lines through zero by evenness and homogeneity.
Thus \(\sqrt{2\widetilde F_t}\) is the gauge of a symmetric
convex body with smooth positively curved boundary. The construction
is continuous in \(C^\infty\) on the sphere.

\subsubsection{Restriction to affine fibers}

For a finite product measure \(\pi=\mu\otimes\nu\) and Borel set
\(B\) of pairs, consider the family
\[
 (D_{\rho_t})_\#\big(\ind_B(f\otimes g)\pi\big),\qquad
               t\in J,\quad |f|,|g|\le1 .
\]
Say that \(B\) has the compactness property if these measures
have densities depending continuously in \(L^1\) on the three
parameters, with the topologies of Corollary~\ref{main} on the weights.
The parameter space is compact, so the densities then form a compact
family.

This property passes to every Borel subset of \(B\).
Indeed its indicator on \(B\) can be approximated in \(L^1(\pi|_B)\)
by finite linear combinations of product indicators.
Each product indicator can be absorbed into \(f,g\) by weak-\(*\)
continuous multiplication. The errors are uniform in total variation,
and \(L^1\) is closed for that norm. The property also passes to
countable unions, by disjointification and the uniform bound by
the product mass of the tail.

\begin{prop}\label{sections:criterion}
Let \(\rho_t\) be a continuous family of norms on \(\R^d\)
in the uniform topology on the sphere, with \(J\) as above.
Suppose there is a countable collection of linear subspaces
containing \(\R^d\) with the following property. For each member
\(V\) of dimension at least two, at every nonzero direction of \(V\)
outside the union of the strictly smaller members contained in \(V\),
the restrictions \(\rho_t|_V\) satisfy the hypotheses of the patch
construction on a common open cone in \(V\).
Then the conclusions of Corollary~\ref{main} hold for this family,
with \(t\) as the norm parameter.
\end{prop}
\begin{proof}
For each member \(V\) and each translate \(z+V\), we prove the
compactness property for pairs in \((z+V)^2\) by induction on
\(n=\dim V\). We restrict both measures to this affine space.
Restriction of the weights is weak-\(*\) continuous by extending
the test functions by zero. A bounded interval of a line has
zero mass for either measure, since \(s_1,s_2>1\).
Indeed dividing it into \(m\) equal intervals gives a lower
bound for its energy proportional to \(m^{s_i-1}\) times the
square of its mass. This settles \(n\le1\) and also disposes of
the diagonal.

For \(n\ge2\), choose
\(n/2<u<\min(n,s_1,s_2)\). The restricted measures have finite
\(u\)-energy by splitting at distance one.
On each smaller cone from the patch construction use the completed
family in Corollary~\ref{main} in dimension \(n\), then restrict to
pairs whose difference belongs to that cone. Their distances agree
exactly for the two norms. A countable subcover suffices for
these directions.

It remains to treat \(x-y\in W\) for a proper member \(W\subset V\).
Project to the quotient by \(W\). The condition \(x-y\in W\) means that the images of the two points coincide.
For the product of the two image measures the diagonal is carried,
up to a null set, by their common atoms, by Fubini's theorem.
There are only countably many such atoms. Each gives a translate
of \(W\), to which the induction hypothesis applies. Taking the
countable union over \(W\) proves the assertion, including the
case \(V=\R^d\).
\end{proof}

\begin{proof}[Proof of Corollary~\ref{sec:lp}]
Write \(L_1,\ldots,L_m\) for the rows of \(L\). Use all intersections
of their kernels, including the empty intersection \(\R^d\).
On each \(V\) omit the rows vanishing identically there.
Where all remaining rows are nonzero the function
\(F_p(x)=\sum_i|L_i x|^p\) is smooth, continuously in \(p\)
on every compact subinterval of \((1,\infty)\). For \(w\in V\),
\[
 D^2(F_p|_V)(x)[w,w]
       =p(p-1)\sum_{i:\,L_i|_V\ne0}|L_i x|^{p-2}|L_i w|^2.
\]
This is positive for \(w\ne0\) by injectivity. In particular
the level surface \(F_p=1\) in \(V\) is positively curved there.
Proposition~\ref{sections:criterion} applies. The distance-set
conclusion follows by the same Frostman argument as in
Corollary~\ref{sets}.
\end{proof}

\subsection{Degenerate curvature, pinned distances, and open problems}\label{sec:open}

We conclude with three questions suggested by the proof.

\paragraph{Degenerate curvature.}
The patch construction in Proposition~\ref{sections:criterion}
gives no uniform control as the patches approach a direction
where curvature or smoothness degenerates. For the ordinary
\(\ell^p\) sphere, curvature can vanish when \(p>2\), and second
derivatives can become unbounded when \(1<p<2\). For a general
linear section, a single vanishing row need not cause a loss of
curvature. When \(p>2\), the remaining rows may still span the
dual space, making the displayed Hessian above positive definite.
Does a power estimate of the form \eqref{holder} hold for
\(\ell^p\) norms with \(1<p<\infty\), \(p\ne2\), or for smooth
convex norms of finite type?

\paragraph{Pinned distances.}
A single fiber \(\{x\}\times F\) has zero product mass when
\(I_s(\mu)<\infty\). Thus Corollary~\ref{uniform} gives no
information on its image. The initial two-source graph
(Proposition~\ref{fg:entry}) and the subsequent bilinear
reductions use averaging over both endpoints.
For a compact set \(E\) of dimension greater than \(d/2\),
must there exist \(x\in E\) for which
\(\{\rho(x-y):y\in E\}\) has positive length?
For positively curved norms, compare the sufficient thresholds
\(5/4\) in the plane \cite{giow} and
\(d/2+1/4-1/(8d+4)\) for \(d\ge3\)
\cite[Theorem~7.1]{dorz}.

\paragraph{Optimal regularity.}
The diagonal choice in Lemma~\ref{odd-reduce} gives no numerical
lower bound for \(\varepsilon(d,s)\). An exponent of one in the
first-difference estimate \eqref{holder} would imply bounded
variation, hence a bounded density. Indeed, the difference
quotients would be uniformly bounded in \(L^1\), so their
distributional limit would be a finite measure. The example of
Iosevich and Senger \cite[Theorem~1.1]{is} rules this out in
general below \((d+1)/2\). For continuity results at higher
dimensions see \cite{ms99,imt}. What are the optimal Besov
and \(L^q\) exponents for \(d/2<s<(d+1)/2\)? It would also be
interesting to obtain positive Besov regularity for the full
product law for Riemannian or Finsler distances, where the
supporting covector varies with both base point and direction.

\appendix
\addtocontents{toc}{\protect\setcounter{tocdepth}{1}}
\section{Selecting a common plate}\label{odd-stop}
The auxiliary projections in this section are used to estimate directions. They never replace the distance in \eqref{odd-bad} by a projected distance. More generally, the selection argument applies to any linear operator on pair measures whose norm from total variation to \(L^1\) is bounded independently of \(N\). We apply it to
\[
 \Lambda_N(E)=P_N(D_\rho)_\#\bigl(\ind_E f(x)g(y)\dd\mu(x)\dd\nu(y)\bigr).
\]
In particular, a pair deletion of mass \(R^{-c}\), with fixed \(c>0\), is negligible compared with \eqref{odd-bad}.

\subsection{Two radial estimates from one Fourier bound}\label{app:radial}

The ordinary radial estimate is the finite-energy argument of
Orponen \cite{orp}, in the form used in
\cite[Lemma~5.7, (5.11)]{oai}. We give the argument because the
same estimate will be needed for a family of sheared projections
in Appendix~\ref{app:sheared-input}. It is useful to see that the
constant in the mean estimate occurs only once.
When smoothing a probability at scale \(r\) in this appendix,
we convolve with a nonnegative \(C_c^\infty\) probability density
dilated from the unit ball to the ball of radius \(r\).

\begin{lemma}[An averaged trace estimate]\label{rad:trace}
Let \(m\ge1\), \(0<\gamma<1\), and let \(dt\) be a finite
parameter measure. For each \(t\) let \(f_t\,dx,\sigma_t\) be
probabilities on a common bounded ball of \(\R^m\), depending
measurably on \(t\), with \(f_t\) smooth. Suppose \(K\ge1\)
dominates the parameter mass and, for \(j\ge0\),
\begin{equation}\label{rad:tails}
 \int\!\!\int_{2^j\le|\xi|\le2^{j+1}}
 (|\widehat f_t(\xi)|^2+|\widehat\sigma_t(\xi)|^2)
                      \dd\xi\dd t\le K 2^{-\gamma j}.
\end{equation}
For some \(1<p<2\) depending only on \(m,\gamma\),
\[
              \int\!\!\int f_t^p\dd\sigma_t\dd t\le C K.
\]
Apart from \(m,\gamma\), the constant depends at most polynomially
on the radius of the ball.
\end{lemma}

\begin{proof}
Take \(\eta'=\gamma/8\), \(a_0=m-2\eta'\),
\(a_1=m-\eta'\), and \(p=1+\gamma/(32m)\). These choices give
\[
        a_0p<a_1,\qquad a_1(r-1)<\gamma+\eta',
              \qquad r=(2-p)^{-1}.
\]
Write \(J(t)=I_{a_1}(\sigma_t)\) and
\(H(t)=\int|\widehat f_t(\xi)|^2|\xi|^{2\eta'}\dd\xi\).
The mean of \(H\) is \(O(K)\). By the Fourier representation
of Riesz energies, the nonnegative part \(J_j\) of \(J\) on
the \(j\)-th annulus satisfies
\[
 \int J_j(t)\dd t\lesssim K2^{-(\gamma+\eta')j},
               \qquad \|J_j\|_\infty\lesssim2^{a_1j}.
\]
The integral over the unit frequency ball is bounded pointwise.
Interpolation and summation give
\(\|J\|_{L^r(dt)}\lesssim K^{1/r}\).

For \(\|g\|_{L^{p'}(\sigma_t)}\le1\), H\"older on the product
space gives
\[
 I_{a_0}(|g|\sigma_t)
       \le I_{a_0p}(\sigma_t)^{1/p}\lesssim J(t)^{1/p}.
\]
Cauchy--Schwarz in frequency space with weights
\(|\xi|^{2\eta'}\) and \(|\xi|^{-2\eta'}\) gives
\[
 \left|\int f_tg\dd\sigma_t\right|
       \lesssim H(t)^{1/2} I_{a_0}(|g|\sigma_t)^{1/2}.
\]
Here the energy of the complex measure with the conjugate on the
second factor is bounded by that of its total variation. The Fourier
identity follows, for example, by representing the Riesz kernel
as a positive superposition of Gaussians and using Fourier inversion
first on each Gaussian. The absolute energy estimate justifies
passage to the limit. Thus
\begin{equation}\label{sh:duality}
 \int \|f_t\|_{L^p(\sigma_t)}^p\dd t
 \lesssim\int H(t)^{p/2}J(t)^{1/2}\dd t
 \lesssim K^{p/2+1/(2r)}=K .
\end{equation}
\end{proof}

\begin{corollary}[Radial density]\label{rad:density}
Let \(\alpha,\beta\) be smooth probabilities on a bounded ball in
\(\R^{m+1}\), with \(I_{m+\gamma}(\alpha)+I_{m+\gamma}(\beta)
\le K\), \(K\ge1\). Let \(F(x,\omega)\) be the density with
respect to surface area of the directions from \(x\) to \(\alpha\).
Then
\[
       \iint F(x,\omega)^p\dd\omega\dd\beta(x)\lesssim K
\]
with the preceding choice of \(p\).
\end{corollary}

\begin{proof}
Use the two orthogonal projections onto \(\omega^\perp\)
as \(f_\omega\,dy,\sigma_\omega\), respectively. By polar
integration about \(x\), the radial density is bounded by a
constant times \(f_\omega(\pi_{\omega}x)\), since the radial
Jacobian is bounded on the support. For every nonnegative \(G\),
rotation invariance and polar coordinates give
\[
 \int_{\Sph^m}\int_{\omega^\perp}G(\xi)\dd\xi\dd\omega
       =c_m\int_{\R^{m+1}}G(\xi)|\xi|^{-1}\dd\xi .
\]
Each projected Fourier transform is a restriction. On the \(j\)-th
annulus, \(|\xi|^{-1}\le 2^{-\gamma j}|\xi|^{\gamma-1}\).
The energy formula therefore gives \eqref{rad:tails} with \(C_m K\).
Apply Lemma~\ref{rad:trace}.
\end{proof}

\subsection{The quantitative angular input}
We record precisely the consequence of \cite{oai} that is needed for measures which vary with \(N\). A plate in the direction space \(\Sph^k\) is the \(r\)-neighborhood of its intersection with a linear hyperplane. All directional measures below are unnormalized restrictions of the opposite probability.

\begin{lemma}[Uniform angular improvement]\label{odd-uniformupgrade}
Fix \(k\ge2\), \(k-\hf<s_0<k\), \(\zeta>0\), bounded supports and a positive separation. For every \(e>0\) there are \(\tau,c>0\) with the following property. Suppose probabilities \(\alpha,\beta\) in \(\R^{k+1}\) satisfy
\[
 \alpha(B(x,r))+\beta(B(x,r))\le R^\tau r^{s_0},
 \qquad R^{-1}\le r\le1.
\]
Suppose a pair relation \(G\) has, in both orientations, cap bounds \(R^\tau r^{k-1}\) and directional plate bounds \(R^\tau r^\zeta\) on these scales. A deletion of product mass at most \(C R^{-c}\) leaves cap bounds
\[
 C R^e r^{k-1/2},\qquad R^{-1}\le r\le1.
\]
The constants are uniform over the probabilities and relations. Predetermined fixed enlargements of the caps and plates are permitted.
\end{lemma}
\begin{proof}
We first prove a one-scale assertion. Fix \(k-1\le q<k-1/2\). Replace \(k-1\) in the cap hypothesis by \(q\). We claim that for some \(c,\tau>0\) a deletion of mass \(\le R^{-c}\) makes the cap masses at radius \(R^{-1}\) at most \(R^{-q-c}\). Constants in the radius can be prescribed in advance. We follow \cite[Lemma~5.3]{oai}, keeping all three input losses variable. Its fixed-constant formulation alone would not give the lemma here.

In one orientation let \(\nu\) be the pin law, \(\rho\) the source, and write \(G_z=\{x:(x,z)\in G\}\) and \(\pi_x(z)=(z-x)/|z-x|\). First suppose \(\rho\) is a normalized regular class on an ordinary bounded-branching cube tree of depths \(0,\ldots,N\) with one root. We require the ball bound and the reverse directional hypotheses, and allow a loss \(R^{\pm\tau}\) in the comparison of occupied masses with \(2^{-m_j}\), where \(m_j\) is label entropy. 
Write \(m(w)=m_{wN}/N\) on the grid \(\{0,1/N,\ldots,1\}\).
It is nondecreasing, has bounded Lipschitz constant, and satisfies
\(m(w)\ge s_0w-C_k\tau\) for large \(N\).
We use the two-minimum argument of \cite[Lemma~6.2]{biy} for the
contact interval of \cite[Lemma~5.2]{oai}. This keeps its length
bounded below independently of the regular class.

Choose \(k-1/2<t_0<s_0\). Put \(L=2k+4\), a Lipschitz bound
for the functions \(m(w)-t_0w\) and \(m(w)-qw\).
Fix \(0<a_0<(s_0-t_0)/(32L)\) and then
\(0<b_0<(t_0-q)a_0/(8L)\). Minimize on grid points:
\[
 A\in\arg\min_{w\ge a_0}(m(w)-t_0w),\qquad
 B\in\arg\min_{w\ge A+b_0}(m(w)-qw).
\]
Here \(A,B\) are local fractions of depth. Comparing the first
minimum with the first eligible grid point shows
\((s_0-t_0)A\le2La_0+C_k\tau\), so \(A<1/4\) for small
enough \(\tau\). The first minimum gives
\(m(w)-qw\ge m(A)-qA+(t_0-q)(w-A)\) for \(w\ge A\).
Comparing the second minimum with its first eligible point thus
gives \(b_0\le B-A\le 2Lb_0/(t_0-q)<A/2\).
In particular \(B<2A\) with a fixed margin. On the grid we have
\begin{align*}
 m(w)&\ge qw-C_k\tau &&(0\le w\le A),\\
 m(w)-m(A)&\ge t_0(w-A)&&(A\le w\le B),\\
 m(w)-m(B)&\ge q(w-B)&&(B\le w\le1).
\end{align*}

For an interval \([u,v]\) of this partition and a starting cell \(Q\) at depth \(uN\), put
\[
 T_{Q,v}(x,z)=\rho_Q\{z'\in Q:|\pi_x(z')-\pi_x(z)|\le C R^{-v}\}.
\]
The constant covers the diameter of the image of every final cell at \(vN\), as well as the requested cap diameter. On the first and last intervals, regularity and contact give
\(\rho_Q(B(z,CR^{-w}))\le R^{-q(w-u)+O_k(\tau)}\)
for \(u\le w\le v\). When \(|z-z'|\asymp R^{-w}\), the defining condition in \(T_{Q,v}\) forces \(\pi_z(x)\) into two caps of radius \(O(R^{w-v})\) about the two directions parallel to \(z-z'\). Integration over \(G_z\) thus costs at most \(R^{-q(v-w)+O_k(\tau)}\). Sum the dyadic annuli, using the point bound alone at the innermost ball, to obtain
\[
 \int_{G_z} T_{Q,v}(x,z)\dd\nu(x)\le R^{-q(v-u)+O_k(\tau)}.
\]
For any fixed \(\theta>0\), delete where \(T_{Q,v}>R^{-q(v-u)+\theta}\). Integrating against \(\rho\) costs at most \(R^{-\theta+O_k(\tau)}\) in each interval.

On the middle interval dilate an \(AN\)-cell \(Q\) to unit size. At scale \(D=R^{-(B-A)}\) the conditional probability has a \(t_0\)-ball bound down to \(D\), with loss \(D^{-O_k(\tau/b_0)}\). The reverse subprobabilities at its witnesses have \(q\)-cap and \(\zeta\)-plate bounds with the same kind of loss, since \(B-A\ge b_0\). By \cite[Corollary~4.8]{oai}, for some \(c_1>0\) there is one Borel set \(\mathcal B_Q\) of directions containing every direction in which
\[
 \text{at most }D^{-q-c_1}\text{ parallel tubes of width }C'D
 \text{ carry conditional mass at least }D^{c_1}.
\]
The width constant \(C'\) is chosen sufficiently large before
applying the corollary. The geometric test is invariant under
reversing the direction. We may take \(\mathcal B_Q\) symmetric
by adjoining its reflection, applying the estimate also to the
reflected direction law, and decreasing \(c_1\) if necessary. Each reverse subprobability gives \(\mathcal B_Q\) mass at most \(D^{c_1}\). This is precisely where the plate bound is needed if \(q=k-1\). Deleting pairs with \(\pi_z(x)\in\mathcal B_Q\) costs at most \(D^{c_1}\) after summing with the weights \(\rho(Q)\).

If any witness in \(Q\) remains at \(x\), the line along \(w=\pi_x(c_Q)\), with \(c_Q\) its center, makes angle \(O(R^{-A})=o(D)\) with a good line. A tube cover parallel to \(w\) with a slightly smaller fixed width would give a forbidden cover parallel to the latter line. Also, in the original coordinates, Taylor expansion at \(c_Q\) gives
\[
 |\pi_x(z')-\pi_x(z)|\le CR^{-B}
 \quad\Longrightarrow\quad
 |\operatorname{proj}_{w^\perp}(z'-z)|
 \lesssim R^{-B}+R^{-2A}\lesssim R^{-B}.
\]
Grid \(w^\perp\) at this last resolution. If \(T_{Q,B}(x,z)>D^{q+c_1/2}\), one of a bounded number of neighboring projected cells has conditional mass \(\gtrsim D^{q+c_1/2}\). There are \(O(D^{-q-c_1/2})\) such cells. Enlarging them to include their neighbors covers all these \(z\)'s by fewer than \(D^{-q-c_1}\) tubes of the permitted width after dilation. The cover bound at \(w\) shows that deleting these pairs costs at most \(D^{c_1}\) more. Pins with no remaining witness incur zero cost. The deletion uses the Borel threshold for \(T_{Q,B}\), so it requires no choice of a witness depending measurably on \(x\).

At fixed \(x\) and a final cap, retain only the tree cells hit by surviving witnesses in the cap. Within any hit parent, every point of a hit child at the next chosen depth is counted in \(T_{Q,v}\) at any one of these witnesses, by the choice of \(C\). Thus the full masses of hit children sum to at most the corresponding factor times the parent mass. Indeed, a point in a hit child is within \(O(R^{-v})\) in direction of its own witness, and any two witnesses in the final cap differ in direction by \(O(R^{-1})\). Consequently the comparison counts the entire child, including points outside the relation. Summing first over children of a fixed parent and then over hit parents gives the product of the three bounds without a fiber density loss. This is the full-comparison case of \cite[Lemma~3.2]{oai}. Multiplying gives
\[
 R^{-qA+\theta} D^{q+c_1/2} R^{-q(1-B)+\theta}
 \le R^{-q-c_1(B-A)/4}
 \qquad (2\theta\le c_1(B-A)/4).
\]
Take \(\theta=c_1 b_0/16\) and then \(\tau\) small enough
that \(O_k(\tau)<\theta/2\) in the deletion estimates and
\(O_k(\tau/b_0)\) is below the input threshold of the cited
corollary. The gain and every deletion exponent are now bounded
below by fixed positive constants.

Now regularize just the source by Lemma~\ref{odd-reg} with a sufficiently small fixed parameter. The discarded classes cost a fixed negative power. Normalization multiplies the point constant by at most the reciprocal class mass, a sufficiently small power, and leaves each reverse subprobability unchanged at its witnesses. Apply the uniform class assertion, sum with the original class masses, and intersect the two orientations, each starting from the original relation. This proves the one-scale assertion.

The gain is uniform for \(q\) in any compact interval \([k-1,k-1/2-\gamma]\). Otherwise take \(q_j\to q_*\) and absorb \(|q_j-q_*|\) in the vanishing input loss. The preceding argument at \(q_*\) gives a contradiction. Fix \(\gamma<e/4\), and use finitely many increments smaller than a quarter of this uniform gain to reach \(k-1/2-\gamma\). At each increment apply the one-scale statement at all dyadic depths \(M\in[\alpha N,N]\), with \(\alpha>0\) fixed sufficiently small for that increment. The input loss at depth \(M\) is at most \(\tau/\alpha\); choose the successive input thresholds backwards. The deletion sum is \(O(R^{-c\alpha})\), while the desired bound at larger radii is trivial from mass at most one. Finally absorb the gap \(\gamma\) in \(R^e\). There are only finitely many increments and thresholds. Their minimum deletion exponent is positive, proving the stated quantifiers.
\end{proof}

Integer cap bounds needed to start this lemma also have uniform power constants. Indeed, projection to \(\R^k\), energy averaging and Corollary~\ref{rad:density} with \(m=k-1\) give a joint radial \(L^p\) bound for some \(p>1\). The local-density deletion described in Lemma~\ref{odd-horizontalendpoint} below then gives \(R^e r^{k-1}\) caps after a power-small pair deletion. For finite-scale bounds one first smooths at the smallest required scale. All these operations are uniform when the original Frostman constant is a sufficiently small fixed power. They do not require the measures to remain fixed as \(N\) changes.

\subsection{A projection which lifts every heavy component}
Here and below \(L_r\) denotes the Euclidean \(r\)-neighborhood of an affine plane \(L\). We need a quantitative lifting statement, since the inverse image of a projected hyperplane has the wrong dimension.

\begin{lemma}[Simultaneous lifting]\label{odd-lifting}
Let \(\lambda=\mu+\nu\) be supported in a fixed bounded subset of \(\R^{2k-1}\), with an \(s\)-ball bound \(C R^\tau r^s\), where \(k-1/2<s<k\). Put \(a=s-k+1>1/2\). Fix a sufficiently small \(b>0\), and scales \(r\in[R^{-\omega},R^{-\alpha}]\), where \(0<\alpha<\omega\) are fixed. If \(\tau\) is sufficiently small, one can choose a bounded linear map \(P:\R^{2k-1}\to\R^{k+1}\), preserving the prescribed separated cross chart, with this property: every Borel subset \(E\) of the inverse image of a width-\(Cr\) affine hyperplane slab, with \(\lambda(E)\ge r^b\), satisfies
\begin{equation}\label{odd-liftbound}
 \lambda(E\setminus Q_{\sqrt r})\le C r^{\gamma-b(k+1)},
 \qquad \gamma=1/16,
\end{equation}
for some affine \(k\)-plane \(Q\). The same map works for all such subsets and all the indicated dyadic scales. Projected energies of any fixed orders below \(\min(s,k+1)\) may be bounded simultaneously by \(C R^\tau\).
\end{lemma}
\begin{proof}
A bounded portion of a \((k-1)\)-plane is covered by \(O(u^{-(k-1)})\) balls, so
\begin{equation}\label{odd-lowerplane}
 \lambda(L_u)\le C R^\tau u^a.
\end{equation}
Initially take \(P\) to be a Gaussian \((k+1)\)-by-\((2k-1)\) matrix. For fixed vectors spanning \((k+1)\)-volume \(V\), their projected determinant is distributed as \(V\det Z\), where \(Z\) is a square standard Gaussian matrix. Gram--Schmidt writes \(|\det Z|\) as a product of independent chi variables of degrees \(k+1,k,\ldots,1\). Each has a finite negative half moment. Thus
\[
 \Pr\{ |\det(Pv_1,\ldots,Pv_{k+1})|\le tV\}\le C_k t^{1/2}.
\]
Set \(\rho=c(r^bR^{-\tau})^{1/a}\) and \(v_r=\rho^k\sqrt r\). Integrate over all tuples \((y_0,\ldots,y_k,x)\) the indicator that their original \((k+1)\)-volume is at least \(v_r\), but their projected determinant is at most \(C'r\). Call the resulting integral \(Z_r(P)\). If
\[
 \frac{kb}{a}+\frac{k\tau}{a\alpha}<\frac14,
\]
then \(\mathbb E Z_r\le C(r/v_r)^{1/2}\le C r^{1/8}\). Markov's inequality and a dyadic sum give, with probability tending to one,
\begin{equation}\label{odd-tuplegood}
 Z_r(P)\le r^{1/16}
\end{equation}
for every examined scale. This single integral is why no net over all possible subsets \(E\) is required.

Choose a fixed positive-probability open set of matrices on which the operator norm is bounded and the prescribed small cross-direction cap is mapped with a uniform lower bound on its length. Energy averaging gives \(\mathbb E I_u(P_\#\lambda)=C_u I_u(\lambda)\) for \(u<k+1\). Taking a sufficiently large fixed multiple of the mean for each of the finitely many energies leaves positive probability inside that open set. Intersect with \eqref{odd-tuplegood}. One may take the open set close to maps preserving the central direction in the first output coordinate. Then the additional projection dropping one perpendicular coordinate for the integer cap bound also preserves separation.

For a particular \(E\), choose \(y_0,\ldots,y_k\) successively in \(E\), at distance at least \(\rho\) from each preceding affine span. By \eqref{odd-lowerplane} and the choice of \(c\), the measure of admissible tuples is at least \((\lambda(E)/2)^{k+1}\). Their \(k\)-volume is at least \(\rho^k\). If \(x\in E\setminus Q_{\sqrt r}\), where \(Q\) is their affine span, the full volume is at least \(v_r\). All projected vertices lie in one width-\(Cr\) hyperplane slab, so their projected determinant is at most \(C'r\). Integrating and using \eqref{odd-tuplegood}, some admissible tuple satisfies \eqref{odd-liftbound}. Only finite lists of such choices will be used. This avoids a measurable-selection issue.
\end{proof}

\subsection{Disjoint endpoint components}
We next give the uniform alternative used at each stopping step. For a direction estimate in this section a pair relation is restricted to the two supports, up to deleting null fibers. The geometric space may be the original space or the space after stretching one normal coordinate. The operator \(\Lambda_N\) still measures original distances.

\begin{lemma}[Matching alternative]\label{odd-matching}
Assume the supports are bounded and separated, with cross directions in a prescribed cap of radius \(1/100\). For probabilities with an \(R^{o(1)}\) ball constant of exponent greater than \(S\), fix \(e,\delta>0\). There are \(c,c_*>0\), a relation \(\Gamma\) consisting of at most \(R^\delta\) disjoint Borel products, and pairwise disjoint Borel endpoint sets \(C_i\), such that, apart from pair mass \(O(R^{-c})\), the full product is the disjoint union of \(\Gamma\) and the products \(C_i\times C_i\). Each \(C_i\) lies in a width-\(R^{-c_*}\) neighborhood of an affine \(k\)-plane. A deletion of mass \(O(R^{-c})\) from \(\Gamma\) gives two-sided isotropic \(S\)-cap bounds \(R^e r^S\), for \(R^{-1}\le r\le1\). All constants are independent of the varying probabilities.
\end{lemma}
\begin{proof}
Decrease the point exponent to a fixed \(s_0\in(S,k)\). Use Lemma~\ref{odd-lifting} and projected potential truncation to obtain probabilities in \(\R^{k+1}\) with an \(s_0\)-ball constant \(R^{\tau_0}\), losing a fixed negative power of endpoint mass. The ball hypothesis in this application holds at all radii \(0<r\le1\), as in \eqref{odd-frost}. The small exponent \(\tau_0\) will be fixed below. This truncation is legitimate uniformly: the expected projected energy at an order strictly between \(s_0\) and the original point exponent is \(R^{o(1)}\); truncating its potential at \(R^{\tau_0}\) loses \(R^{-\tau_0+o(1)}\). All choices of scale parameters below precede the selection of this projection. For the integer cap estimate choose the further map to \(\R^k\) afterwards, on the projected laws. Average at an order strictly between \(k-1\) and \(s_0\) in an open set preserving separation, using the same kernel bound as in Lemma~\ref{odd-horizontalendpoint}. This gives the required energy bound for both laws with a fixed multiple of the input constant.

Put \(a=s_0-k+1\), choose \(L>2/a\), and set \(C_0=(k+1)(1+kL)\). Form all heavy lists after potential truncation. All projected masses in the construction, including those of the components, refer to the same two truncated and normalized laws. Their pullbacks have the same masses up to factors \(1+o(1)\) under the original laws restricted to the retained endpoints. At scale \(r\), call a hyperplane heavy if its \(r\)-neighborhood has combined mass at least \(r^b\). The tuple argument in \cite[Lemma~5.9]{oai} gives an \(r\)-net of at most \(Cr^{-C_0b}\) heavy hyperplanes, when \(b>0\) and \(\tau_0\) are sufficiently small. For clarity, the tuples are chosen with successive distances at least \(r^{Lb}\); their mass is \(\gtrsim r^{(k+1)b}\). A tuple belongs to at most \(Cr^{-k(k+1)Lb}\) members of an \(r\)-separated list, by its lower simplex-volume bound. Integrating the incidences gives the stated net size. Work in a fixed ball containing both projected supports. Choose normals and offsets up to simultaneous sign. If a slab and its net representative have parameters within \(r\), then on this ball of radius \(R_0\) the defining affine forms differ by at most \((1+R_0)r\). Thus enlarging the representative to width \((2+R_0)r\) covers the relevant part of the heavy slab. All subsequent slab inclusions are restricted to this ball, and angles between normals are unoriented.

Take \(j_0=\lceil\alpha N\rceil\), \(J=\lfloor\omega N\rfloor\), with \(0<4\alpha<\omega<1\). At every depth \(j\in[j_0,J]\), delete the product of each enlarged slab with itself. Denote the survivor by \(\Gamma^0\). This version uses whole slab products; it has the same first-deletion estimate as the cell-product construction in \cite[Lemma~5.9]{oai}. Indeed, outside the intersections of slabs whose normals differ by more than \(2^{-j/2}\), all slabs containing a fixed first endpoint fit in one width-\(C2^{-j/2}\) slab. The exceptional endpoint mass is
\[
 C R^{\tau_0}2^{-j(a/2-2C_0b)}.
\]
For \(j>4j_0\), enclose the remaining slab by one of width \(2^{-\lfloor j/3\rfloor}\). If that slab is heavy, its pairs were already deleted at the earlier scale; otherwise the newly affected second-endpoint mass is at most \(2^{-b\lfloor j/3\rfloor}\). Summing shows that all late first deletions have mass at most
\begin{equation}\label{odd-lateloss}
 C R^{\tau_0-4\alpha(a/2-2C_0b)+o(1)}
       +C R^{-4\alpha b/3+o(1)}.
\end{equation}

It remains to organize the early slabs, at depths \(j_0\) through \(4j_0\). There are at most \(M=R^{4\alpha C_0b+o(1)}\), and all have width at most \(Cr_0\), where \(r_0=2^{-j_0}\). Delete the union of intersections of two such slabs with normal angle at least \(\sqrt{r_0}\). Its combined endpoint mass is
\begin{equation}\label{odd-earlyloss}
 R^{\tau_0-\alpha(a/2-8C_0b)+o(1)}.
\end{equation}
On the remaining endpoint set join two slabs if they meet at a retained endpoint. Every edge has normal angle and offset difference \(O(\sqrt{r_0})\). A component has paths of length at most \(M\), so its endpoint union is contained in one hyperplane slab of width
\[
 CM\sqrt{r_0}\le R^{-\alpha(1/2-4C_0b)+o(1)}.
\]
The component endpoint unions are genuinely disjoint: a common endpoint would create an edge. Every early deleted pair belongs to the square of one component.

Choose \(b\) small enough that \eqref{odd-earlyloss} is \(o(R^{-4\alpha b})\). Each component then retains combined mass at least a fixed multiple of \(R^{-4\alpha b}\), because it contains an early heavy slab. Put \(c_1=1/2-5C_0b>0\), and use lifting at width \(u=R^{-\alpha c_1}\), with heavy exponent \(b_1=5b/c_1\). More precisely we selected the one map \(P\) in Lemma~\ref{odd-lifting} for all dyadic widths between \(R^{-\omega}\) and \(R^{-\alpha c_1/2}\), using the larger exponent \(b_1\). This range includes the dyadic rounding of \(u\). The inequality in the proof of that lemma holds with \(b_1\) in place of \(b\) and \(\alpha c_1/2\) in place of \(\alpha\) by making \(b\) small first and the ball loss small last. Lemma~\ref{odd-lifting} removes at most \(Cu^{\gamma-b_1(k+1)}\) from each component. The sum is bounded by
\begin{equation}\label{odd-componentloss}
 R^{-\alpha[c_1\gamma-5b(k+1)-4C_0b]+o(1)}.
\end{equation}
Make the bracket positive by choosing \(b\) smaller. Remove these endpoint exceptions globally. The resulting sets \(C_i\) remain disjoint and lie in \(k\)-plane neighborhoods of width \(R^{-c_*}\), where \(c_*=\alpha c_1/2\). The determinant integral used for lifting was selected before the heavy lists; its uniformity over subsets permits its application to these component unions.

Set \(\Gamma=\Gamma^0\setminus\bigcup_i(C_i\times C_i)\), with the endpoint restrictions just made. Its complement outside the matching squares has the losses \eqref{odd-lateloss}--\eqref{odd-componentloss}. The number of all slab boundary hyperplanes is at most \(R^{C_0b\omega+o(1)}\). Their arrangement in \(\R^{k+1}\), including its faces, has \(O(M_0^{k+1})\) atoms when there are \(M_0\) hyperplanes. On the common retained endpoint set, membership in a slab or a component is constant on each pulled-back atom. Indeed the component memberships are unions of slab memberships before the final common restriction. Consequently \(\Gamma\) is a disjoint union of at most
\[
 R^{2(k+1)C_0b\omega+o(1)}
\]
products. Pullback and common endpoint deletion do not increase this count.

For the angular estimate work in the projected space with the survivor \(\Gamma^0\) before the component restrictions. The coarse exclusion gives every directional plate the mass bound
\[
 C R^{\alpha\zeta+o(1)}r^\zeta,
 \qquad \zeta=\omega b,\quad R^{-1}\le r\le1.
\]
At an available scale a heavy plate has no surviving pair and a light plate has mass at most its width to the power \(b\). Below the last scale use that scale, and above the first use mass at most one. These three cases give the displayed inequality. Start the integer cap estimate by the radial \(L^p\) argument preceding Lemma~\ref{odd-lifting}, and apply Lemma~\ref{odd-uniformupgrade}. Since the chosen linear projection is bounded and preserves cross separation, its induced map on these cross directions is uniformly Lipschitz. An original cap maps into a projected cap of comparable radius. Pull the cap estimates and deletions back to the geometric space, then intersect with \(\Gamma\). The latter need not itself be a pullback. The projected endpoint laws after potential truncation differ from the corresponding restricted pushforwards only by normalizations \(1+o(1)\).

The parameter order is important. First choose \(b\) to make all fixed brackets positive, then \(\omega\) so that the rectangle exponent is less than \(\delta\). This fixes \(\zeta>0\). The angular improvement supplies a positive input-loss threshold for the desired \(e\). Choose \(\alpha\) so small that \(4\alpha<\omega\) and \(\alpha\zeta\) is below that threshold. Finally choose \(\tau_0\) smaller than the remaining angular thresholds and the positive exponents in \eqref{odd-lateloss}--\eqref{odd-componentloss}. Original subpower losses are smaller still for large \(N\). Thus every deletion has a fixed positive power, and there is no circular choice of parameters.
\end{proof}

\subsection{Normalization and the stopping depth}
Suppose \(L_N=\|\Lambda_N(\supp\mu\times\supp\nu)\|_1\ge R^{-o(1)}\). If the good relation in Lemma~\ref{odd-matching} has norm at least \(L_N/4\), keep it. Otherwise the matching squares carry norm at least a fixed multiple of \(L_N\). Choose \(e_N\downarrow0\) slowly enough that \(R^{-e_N}=o(L_N)\). Since the \(C_i\) are disjoint endpoint sets,
\[
 \sum_{\mu(C_i)<R^{-e_N}}\mu(C_i)\nu(C_i)
 \le R^{-e_N}\sum_i\nu(C_i)\le R^{-e_N},
\]
and the same holds with \(\mu,\nu\) interchanged. Remove these small components. Every remaining endpoint mass is at least \(R^{-e_N}\); normalizing it preserves the original subpower ball bound. The product weights sum to at most one, so at least one normalized component retains norm \(\gtrsim L_N\). Disjointness merely of pair rectangles would not give this conclusion.

Call sequences obtained by these normalized restrictions admissible. They retain the original support separation, boundedness, Frostman gap and band lower bound. A fixed finite endpoint partition preserves an admissible sequence: select a product with subpower band norm, which also forces both its masses to be subpower from below. We may consequently arrange fixed projective charts without changing these properties.

As in Proposition~\ref{odd-prep}, fix a precision for which the good alternative cannot be taken before stretching. Then an admissible sequence lies in a common \(k\)-plane neighborhood of width \(R^{-c_*}\). Consider the supremum \(b_*\in(0,1/2]\) of attainable limits \(B_N/N\), capped at \(1/2\), for admissible sequences in width-\(O(2^{-B_N})\) common \(k\)-plane neighborhoods. A diagonal subsequence attains this supremum: at the \(j\)-th choice require all ball and band exponents to be less than \(1/j\), as well as \(|B_N/N-b_*|<1/j\). The original support and separation constants are unchanged under restriction. Fixed or subpower width factors can be absorbed in an \(o(N)\) change of \(B_N\).

If the supports already lie in a width-\(O(R^{-1/2})\) common plane neighborhood, take the half-scale alternative. Otherwise fix a maximizing sequence, its planes \(Q_N\), and an orthonormal basis \(n_1,\ldots,n_{d-k}\) of their normal spaces. Put \(\delta_N=2^{-B_N}\). For each \(i\), stretch only the coordinate along \(n_i\) by \(\delta_N^{-1}\), about \(Q_N\). This gives bounded supports and preserves the ball bound in the stretched space, since the map expands distances. Before each application partition into a fixed number of sufficiently small endpoint boxes and retain an admissible product. Both the stretched and the original supports are then separated in fixed cross charts. The boxes also allow the further projections for the integer cap bound to keep the supports separated. In applying Lemma~\ref{odd-matching}, the operator \(\Lambda_N\) continues to use original distances.

If the good alternative occurs for one of these stretches, we have the required few-product relation and its full-stretch \(S\)-caps. If it does not, normalize the matching component just selected. In the \(i\)-th stretched space its support lies within \(R^{-c_*}\) of a \(k\)-plane \(W_i\). We justify the consequence in original coordinates.

The projection of the retained support onto \(Q_N\) contains a \(k\)-simplex of volume \(R^{-o(1)}\). To see this, choose a separation radius \(R^{-e_N}\) with \(e_N\downarrow0\) slower than the original ball-loss exponent, and larger than \(\delta_N\). The lower-plane estimate \eqref{odd-lowerplane} makes each forbidden \((k-1)\)-plane neighborhood have mass less than one half. Successive choices give the simplex, also after tangent projection. The points of \(W_i\) within \(R^{-c_*}\) of these vertices have a nondegenerate tangent projection, with inverse norm \(R^{o(1)}\). Thus \(W_i\) is a graph over \(Q_N\), with coefficients \(R^{o(1)}\). Returning to original coordinates gives an affine function \(\ell_i\) on \(Q_N\) such that
\[
 |x\cdot n_i-\ell_i(\operatorname{proj}_{Q_N}x)|
       \le \delta_N R^{-c_*+o(1)}
\]
throughout the retained support. All subsequent restrictions preserve this constraint.

There are only \(d-k\) normals. If none returns the good alternative, combine their affine graph equations. The final admissible sequence lies within \(\delta_NR^{-c_*+o(1)}\) of a new affine \(k\)-plane. If \(b_*<1/2\), this contradicts maximality. If \(b_*=1/2\), it supplies an actual width \(O(R^{-1/2})\) plate for all sufficiently large \(N\). Merely knowing \(B_N/N\to1/2\) would not by itself have supplied that endpoint.

We have proved the following alternative: either a half-scale common plate is reached, or a sequence has a common plate of depth \(B\), with \(B/N\) bounded below, and one normal stretch admits a spectrally nonnegligible relation \(\Gamma\) of any prescribed small product complexity, with full-stretch \(S\)-caps after a power-small deletion. Original horizontal separation follows by a fixed partition along the common plane: its normal error tends to zero while the original supports remain separated. Appendices~\ref{odd-rect} and~\ref{app:sheared-input} convert these bounds to the form used in Section~\ref{sec:geometry}.

\section{Rectangular direction bounds}\label{odd-rect}
This section uses only the original ball bound, a radial \(L^p\) estimate, and the isotropic cap bound supplied by Appendix~\ref{odd-stop}. The gain from \cite[Corollary~4.8]{oai} is used in that appendix, not again in the rectangular argument.

For \(x\in\R^{2h+1}\) write \(x=(x_1,x',x_d)\in\R\times\R^{2h-1}\times\R\), where \(|x_d|\le C\delta\), \(\delta=2^{-B}\). The first-coordinate separation is bounded above and below by fixed positive constants. With the last coordinate stretched by \(\delta^{-1}\), the projective direction is
\[
 \pi_x^*(z)=\left(\frac{z'-x'}{z_1-x_1},
                    \frac{z_d-x_d}{\delta(z_1-x_1)}\right).
\]
Here the prime labels the middle coordinates only in this formula. Both components range over fixed bounded sets. A rectangle of depths \((P,Q)\) in this direction chart has tangential width \(C2^{-P}\) and stretched normal width \(C2^{-Q}\). Its center is arbitrary. Fixed enlargements of all widths are understood throughout.

\subsection{The horizontal endpoint}
The endpoint estimate must be proved at finite resolution. The horizontal projection need not have an all-scale energy bound before smoothing.

\begin{lemma}[Horizontal caps]\label{odd-horizontalendpoint}
Fix \(s=S+\chi\), \(0<\chi<1/2\), the bounded supports and the cross chart. Given \(e>0\), there are \(\tau,c>0\) such that the following holds uniformly in \(N,B\). Suppose the original probabilities have an \(s\)-ball bound \(C R^\tau r^s\) for \(R^{-1}\le r\le1\). A deletion of product mass \(O(R^{-c})\) gives, in both orientations, horizontal caps of mass at most
\[
 C R^e2^{-hP},\qquad 0\le P\le\min(2B,N).
\]
The same relation works for every integer \(P\) in this range, and all cap centers. No stretched isotropic cap assumption is needed.
\end{lemma}
\begin{proof}
Fix \(P\), and put \(r_0=2^{-P}\). The projection \(\alpha\) of either probability to \(\R^{2h}\) satisfies, for \(r\ge r_0\),
\begin{equation}\label{odd-horizontalball}
 \alpha(B(x,r))\le C R^\tau r^{h+\chi}.
\end{equation}
For \(r\ge\delta\), the inverse image in the slab is covered by a bounded number of original radius-\(r\) balls. For \(r<\delta\), it requires \(O(\delta/r)\) balls. Since \(P\le2B\), we have \(\delta\le\sqrt{r_0}\le\sqrt r\), and the latter bound is
\[
 C R^\tau\delta r^{s-1}\le C R^\tau r^{h+\chi}.
\]

If \(2h>h+1\), project generically to \(\R^{h+1}\). The projection can be chosen uniformly from a fixed positive-measure neighborhood of a subspace containing the separated first coordinate. All cross images then stay separated. For \(u=h+\chi/2<h+1\), averaging the kernel \((|Pz|+r_0)^{-u}\) bounds its mean by \(C(|z|+r_0)^{-u}\). Thus \eqref{odd-horizontalball} permits one projection for which the truncated \(u\)-energies of both projected laws are \(O(R^\tau)\). For \(h=1\) this projection is unnecessary. It has bounded norm and preserves separation, so an original horizontal direction cap maps into a comparable projected cap.

From now on write \(\alpha,\beta\) for the two laws in \(\R^{h+1}\), in the order source, pin, and \(\pi_x(y)=(y-x)/|y-x|\). Smooth both projected laws at scale \(c r_0\), with \(c>0\) a fixed sufficiently small constant. Their full \(u\)-energies are \(O(R^\tau)\). This follows either from the truncated kernel comparison or from the density bound for a mollifier; it makes no assertion about the unsmoothed law below \(r_0\). Corollary~\ref{rad:density} with \(m=h\) and \(\gamma=\chi/2\) gives a number \(p>1\), depending only on \(h,\chi\), and a joint radial-density bound
\begin{equation}\label{odd-radialLp}
 \int\!\int F(x,\omega)^p\dd\omega\dd\beta_{r_0}(x)
       \le C R^{C_h\tau}.
\end{equation}
The same holds in the reverse orientation. Energy constants, not fixedness of the measures, determine the right side.

We transfer this bound to the original finite-resolution laws. Define
\[
 D_{r_0}(x,\omega)=r_0^{-h}
       \alpha\{y:|\pi_x(y)-\omega|\le C_1r_0\}.
\]
Perturbing either endpoint by \(O(r_0)\) changes its radial direction by \(O(r_0)\), uniformly on the separated supports. The original cap is therefore contained in a fixed enlargement of the smoothed cap for every allowed perturbation of the pin. Jensen's inequality, followed by averaging that perturbation, gives
\[
 \int\!\int D_{r_0}(x,\omega)^p\dd\omega\dd\beta(x)
       \le C R^{C_h\tau}.
\]
An overlapping-cap comparison also gives
\[
 \iint D_{r_0}(x,\pi_x(y))^{p-1}\dd\alpha(y)\dd\beta(x)
       \le C R^{C_h\tau}:
\]
average \(\omega\) in an \(r_0\)-cap about \(\pi_x(y)\), enlarge \(C_1\), and apply the preceding inequality. Delete the pairs where this local density exceeds \(R^{e/2}\). Their mass is \(O(R^{C_h\tau-e(p-1)/2})\). A cap containing a retained witness is contained in the doubled cap at that witness, and hence has mass \(O(R^{e/2}r_0^h)\). Pull back through the projection, repeat in reverse, and intersect over the \(O(N)\) values of \(P\). Choose \(\tau\) small, then absorb fixed width constants into the unused exponent. Bounded \(P\) can instead be handled by mass at most one. This proves the assertion with a fixed positive deletion exponent.
\end{proof}

\subsection{The rectangular improvement}
\begin{prop}[From stretched caps to rectangles]\label{odd-rectangularlemma}
Fix the geometry above and \(s=S+\chi\), with \(0<\chi<1/2\). For every \(e>0\) there are \(\tau,c>0\) with the following property. Suppose the original probabilities have an \(s\)-ball bound \(C R^\tau r^s\), \(R^{-1}\le r\le1\). Suppose the two unnormalized directional laws of a Borel relation \(G\), in the fully stretched coordinates, give every isotropic cap of radius \(r\in[R^{-1},1]\) mass at most \(C R^\tau r^S\). A further deletion of product mass \(O(R^{-c})\) gives the bounds
\begin{equation}\label{odd-stretchedrect}
 \xi(\operatorname{Rect}(P,Q))
       \le C R^e 2^{-hP-Q/2},
 \qquad 0\le Q\le P\le N,\quad P-Q\le2B,
\end{equation}
in both orientations, simultaneously for all integer depths and all centers. The input relation need not be a product.
\end{prop}
\begin{proof}
We give a finite induction, so the arbitrary small output loss does not hide a limiting choice of deletion exponents.

\paragraph{The source tree.}
Fix a target \((P,Q)\). Use one fixed enclosing box as the root; fixed factors in its side lengths do not change any exponent. At depth \(j\le P\), use cells with side \(2^{-j}\) in all \(2h\) horizontal coordinates and side \(2^{-\min(j,Q)}\) in the stretched normal coordinate. In original coordinates their normal side is \(2^{-B-\min(j,Q)}\). This is a nested tree of bounded branching. Put
\[
 H_Q(j)=hj+\hf\min(j,Q).
\]
Every such cell has source mass at most
\begin{equation}\label{odd-rectsource}
 C R^\tau 2^{-H_Q(j)-\chi j}.
\end{equation}
Indeed if \(j\le B+\min(j,Q)\), it lies in a bounded enlargement of an original ball of radius \(2^{-j}\). Otherwise cover its normal side by \(O(2^{j-B-\min(j,Q)})\) such balls. The resulting exponent in the second case is
\[
 (s-1)j+B+\min(j,Q)
 =H_Q(j)+\chi j+B-\hf\bigl(j-\min(j,Q)\bigr),
\]
and the final term is nonnegative because \(j-\min(j,Q)\le P-Q\le2B\). This is the geometric reason for the range in \eqref{odd-stretchedrect}.

\paragraph{A uniform first segment.}
Choose \(\kappa_0=e/(16S)\), decreasing it if necessary to be less than \(1/10\). When \(Q\le\kappa_0N\), let \(P_0=\min(P,2B)\). The target is contained in a horizontal cap of depth \(P_0\), and
\[
 h(P-P_0)+Q/2\le SQ\le eN/16.
\]
Lemma~\ref{odd-horizontalendpoint}, with a smaller loss, proves these targets with output loss at most \(e/4\).

Now suppose \(Q>\kappa_0N\). Regularize only the source on the preceding tree, with a small fixed parameter \(\lambda>0\), using Lemma~\ref{odd-reg}. For each normalized retained class \(\rho\), let \(m_j\) be the entropy of its depth-\(j\) label. It has a uniform Lipschitz constant, and every occupied cell has mass \(2^{-m_j}R^{O_d(\lambda)}\). By \eqref{odd-rectsource} and the lower bound for a retained class mass,
\begin{equation}\label{odd-rectprofile}
 g_j:=m_j-H_Q(j)\ge\chi j-C_d(\tau+\lambda)N,
 \qquad g_0=0.
\end{equation}
Let \(L_d\) bound the Lipschitz constant of \(g\), and take
\[
 \eta_0=\frac{\chi\kappa_0}{32(L_d+1)}.
\]
If \(\tau+\lambda\) is small enough, a minimizer \(a\) of \(g\) over \([\lceil\eta_0N\rceil,P]\) satisfies
\begin{equation}\label{odd-rectcontact}
 \eta_0N\le a<Q/2,
 \qquad m_j-m_a\ge H_Q(j)-Sa\quad(a\le j\le P).
\end{equation}
For at the first eligible depth, \(g\le\chi\kappa_0N/16\), whereas \eqref{odd-rectprofile} makes \(g_j\ge\chi\kappa_0N/4\) for \(j\ge Q/2\). The minimizing property then gives the second inequality. Notice that the initial depth-\(a\) cells are isotropic in stretched coordinates.

\paragraph{Finite induction and its parameter order.}
Induct on the upper tangential depth in steps \(\Delta N\), where \(\Delta=\eta_0/2\). There are at most \(M=\lceil1/\Delta\rceil+1\) stages. The small-\(Q\) bounds above are available throughout. Allocate at most \(e/(4M)\) additional loss to each stage, starting from output loss \(e/4\). Having fixed the preceding stage's positive input-loss threshold, choose the present \(\lambda\) and \(\tau\) small enough that normalization of a source class still satisfies that threshold, that \eqref{odd-rectcontact} holds, and that all new losses fit the allocated increment. Choose the Markov and density-pruning exponents below that increment as well. This is a finite backwards choice; every deletion exponent remains positive. Fixed geometric enlargements may depend on the stage, but there are only \(M\) stages.

The preceding stage can be applied to the normalized class \(\rho\), the unchanged pin law \(\nu\), and the class-restricted relation. Both the original ball constant and the initial forward cap constant increase by at most \(R^{\lambda+o(1)}\); the reverse cap law remains an unnormalized restriction of \(\nu\). After its power-small deletion we may therefore use all reverse rectangular bounds with tangential depth at most \(P-a+O(1)\). This lies below the preceding induction cutoff for large \(N\), by \(a\ge\eta_0N\).

\paragraph{The reverse geometry.}
All differences in the following calculation are in stretched coordinates. For source points \(z,z'\), put \(d=z'-z\) and let \(w=\pi_x^*(z)\). The exact identity is
\begin{equation}\label{odd-projectiveidentity}
 \pi_x^*(z')-\pi_x^*(z)
       =\frac{d_\perp-wd_1}{z'_1-x_1}.
\end{equation}
For differences of slopes use a rectangle centered at zero, with twice the prescribed widths. If the left side belongs to this difference rectangle and \(|d_1|\asymp2^{-j}\), then the reverse direction \(\pi_z^*(x)\) belongs to a rectangle of depths
\[
 P-j,\quad (Q-j)_+.
\]
These depths are admissible, since \((P-j)-(Q-j)_+\le P-Q\le2B\). The source \(z'\) is in a bounded number of depth-\(j\) cells of the rectangular tree: its horizontal displacement is \(O(2^{-j})\) and its stretched normal displacement is \(O(2^{-\min(j,Q)})\). If \(|d_1|\lesssim2^{-P}\), use final depth-\(P\) cells instead. The shell parameter is \(|d_1|\), not Euclidean distance; after depth \(Q\) the normal displacement may be the larger one.

Use this same zero-centered rectangle in the definition of \(T_A\) below. Fix a witness \(z\) in its depth-\(a\) cell \(A\), and let
\[
 T_A(x,z)=\rho_A\{z'\in A:
   \pi_x^*(z')-\pi_x^*(z)\in\operatorname{Rect}(P,Q)\}.
\]
The comparison uses the full conditional law \(\rho_A\), not its retained fiber. Integrate \(x\) only on the current reverse relation at \(z\). On the annulus indexed by \(j\ge a-O(1)\), regularity and the preceding-stage reverse bound give
\[
 R^{e_{\rm prev}+O_d(\lambda)}
 2^{-(m_j-m_a)}
 2^{-h(P-j)-(Q-j)_+/2}.
\]
Use \eqref{odd-rectcontact} and the identity
\[
 H_Q(j)+h(P-j)+(Q-j)_+/2=hP+Q/2.
\]
The terminal region \(|d_1|\lesssim2^{-P}\) has the same bound by its conditional cell mass and the trivial pin mass bound. Summing \(O(N)\) shells yields
\begin{equation}\label{odd-conditionalrect}
 \int T_A(x,z)\ind_G(x,z)\dd\nu(x)
 \le R^{e_{\rm prev}+O_d(\lambda)+o(1)}
       2^{-hP-Q/2+Sa}.
\end{equation}
The symbol \(G\) here denotes the relation remaining at this stage. Integrate in \(z\), with its class mass, and apply Markov's inequality. After deleting a fixed negative power of product mass, for every retained pair \((x,z)\) the value \(T_A(x,z)\) is bounded by the right side of \eqref{odd-conditionalrect}, with an additional prescribed small loss. Thus the second segment, from \(a\) to the final rectangular depth, has the required conditional fiber bound.

\paragraph{Multiplying the two segments.}
The initial stretched cap hypothesis gives the first factor
\[
 R^{\tau+\lambda+o(1)}2^{-Sa}.
\]
For this first segment the comparison relation is the original class-restricted \(G\), not the entire product. It contains the relation left after the preceding deletions. For the second segment the comparison sources are the full conditional class law, as in \eqref{odd-conditionalrect}. This distinction permits direct application of density pruning.

In fact only one density test is needed. At each pin delete the depth-\(a\) cells \(A\) for which the remaining fiber in \(A\) has \(\rho\)-mass less than \(R^{-\gamma}\rho(A)\), at cost at most \(R^{-\gamma}\). Fix a final target rectangle. All witnesses in it, and all source points in their depth-\(a\) cells, lie in one enlarged stretched cap of radius \(O(2^{-a})\) as \(a<Q\le P\). The initial cap bound on the relation therefore bounds the sum of the full masses of the hit cells by \(R^\gamma\) times the first factor. In each such cell take one retained witness. All other witnesses in the rectangle are counted by its \(T_A\) with doubled widths, using the full conditional law. Multiply the preceding sum by this pointwise bound, as in \cite[Lemma~3.2]{oai}.

Multiplication cancels \(2^{-Sa}\) against the last factor of \eqref{odd-conditionalrect}. The result is
\[
 R^{e_{\rm prev}+O_d(\lambda)+\tau+\lambda
                   +e_{\rm Markov}+\gamma+o(1)}
       2^{-hP-Q/2}.
\]
The parameter choice above makes the new losses smaller than the allotted stage increment. Recombine the source classes with their original masses. Both the directional estimates and the deleted product masses sum with these weights, whose sum is at most one; one does not multiply the bound by the number of classes. Repeat with the two orientations interchanged. Finally intersect over the \(O(N^2)\) target depth pairs. The resulting polynomial factor in the deletion estimate is absorbed by reducing its positive exponent. This completes the finite induction and proves \eqref{odd-stretchedrect}.
\end{proof}

\section{Sheared rectangular directions near a common plane}
\label{app:sheared-input}

We distinguish a physical normal projective coordinate from a dual
normal coordinate throughout. Put $d=2h+1$, $S=h+\tfrac12$, and fix
$0<\chi<\tfrac12$. Write points as $(a,y,H,z)$, where
$y\in\mathbb R^h$, $H\in\mathbb R^{h-1}$, and $z\in\mathbb R$.
The common plane is $\{H=z=0\}$. Set $R=2^N$ and $\delta=2^{-B}$, with $0\le B\le N/2$.
All supports are in a fixed ball, $|H|+|z|\le C\delta$, and all cross
pairs under consideration satisfy $c\le |a-a'|\le C$.
Their projective coordinates are
\[
 u=\frac{(y'-y,H'-H)}{a'-a},\qquad w=\frac{z'-z}{a'-a}.
\]
Charts are extended by a fixed amount before any enlarged cap is used.
Consider
\begin{equation}\label{sh:map}
 \mathcal F(u,w)=u+w b(u)+w^2 e(u,w),
\end{equation}
where $b,e$ have bounded $C^6$ norms. We require a uniformly invertible
$u$ derivative on the enlarged chart; this is automatic when $\delta$
is sufficiently small in terms of the displayed bounds. Constants below
may depend on these geometric bounds, $h$, and $\chi$, but not on $B,N$.
All directional laws are unnormalized restrictions of the opposite
source probability.

\begin{proposition}[Common sheared rectangular preparation]
\label{sh:rectangular}
For every $\varepsilon>0$ there exist $\tau,c_1>0$ with the following
property. Suppose the two endpoint probabilities have ball bounds
$C R^\tau r^{S+\chi}$ for $R^{-1}\le r\le1$. Suppose a Borel relation
$G$ has, in both orientations, isotropic $S$-cap bounds $C R^\tau r^S$
in the coordinates stretched by $\delta^{-1}$ in the physical $z$
direction, for $R^{-1}\le r\le1$.
There is $G'\subset G$ with deleted product mass at most $C R^{-c_1}$
such that, simultaneously for all centers and all integers
\[
 B\le q,\qquad 0\le\ell\le N,\qquad
 \ell-B\le q\le\ell+B,
\]
the two directional laws on $G'$ satisfy
\begin{equation}\label{sh:conclusion}
 \lambda_x\{ |\mathcal F-t|\le C_0 2^{-\ell},\
                   |w-w_0|\le C_0 2^{-q}\}
 \le C R^\varepsilon 2^{-h\ell-(q-B)/2}.
\end{equation}
Any fixed enlargement $C_0$ can be prescribed in advance. The relation
$G$ need not be a product. The conclusion concerns the same original
sources; no angular fiber is normalized.
\end{proposition}

\subsection{The reduced projection family}

We need a finite-scale version of the radial density argument.
Transversality can fail for individual difference vectors.

\begin{lemma}[Reduced sheared endpoint]\label{sh:reduced-endpoint}
Let $\mu,\nu$ be probabilities on $\mathbb R^{h+2}$, in coordinates
$(a,y,z)$, with the preceding support and separation conditions. Suppose
$\mu(B(x,r)),\nu(B(x,r))\le K r^{h+1/2+\gamma}$ for
$r_0\le r\le1$, where $0<\gamma<1/2$, $r_0=2^{-P}$, and $P\le2B$.
For a bounded smooth $b_0:\mathbb R^h\to\mathbb R^h$, define $T_x(y')$
by
\begin{equation}\label{sh:implicit}
 d_y-Td_a+b_0(T)d_z=0,\qquad d=y'-x.
\end{equation}
Assume $\delta\|Db_0\|$ is sufficiently small. There are $p_*>1$ and
$C$ such that
\begin{equation}\label{sh:coarse-lp}
 \int\int \left[r^{-h}\mu\{|T_x(y')-t|\le C_0r\}\right]^{p_*}
                  dt\,d\nu(x)\le C K,
 \qquad r\ge r_0,
\end{equation}
with fixed bounded $r$. Consequently a deletion of product mass
$C K A^{-(p_*-1)}$ gives all caps at resolution $r_0$ mass at most
$C A r_0^h$, in both orientations after repeating the construction.
\end{lemma}
\begin{proof}
All $t$ integrations are over a fixed bounded set large enough
to contain the implicit directions and their enlarged caps. The
support and separation assumptions allow this choice uniformly.
Put $s_1=h+1/2+\gamma$ and
$L_t(a,y,z)=y-ta+b_0(t)z$. For $\Lambda=2^j$, $0\le j\le P$,
\begin{equation}\label{sh:band}
 \int_t\int_{|\xi|\asymp\Lambda}
       |\widehat\mu(-t\cdot\xi,\xi,b_0(t)\cdot\xi)|^2\,d\xi\,dt
 \le C K\Lambda^{h-s_1}\max(1,\Lambda\delta).
\end{equation}
To prove this, partition the $z$ support into intervals of length
$c\Lambda^{-1}$. On a layer centered at $z_I$, expand
$\exp[-i\xi\cdot b_0(t)(z-z_I)]$ in its absolutely convergent series.
The factor $\exp[-i\xi\cdot b_0(t)z_I]$ has modulus one. Each term is
a horizontal Fourier transform of a complex measure dominated by a
constant times a power of $\Lambda^{-1}$ times $\mu|_I$; the coefficient
supremum bounds are summable after multiplication by those powers.
The coarea change $(\xi,t)\mapsto(\xi,-t\cdot\xi)$ costs
$C\Lambda^{-1}$, since its remaining $t$ fibers have bounded volume.
A horizontal ball of radius $\Lambda^{-1}$ in one layer lies in an
ambient ball of comparable radius. The positive Fourier smoothing
estimate therefore bounds its horizontal Fourier integral by
$C K\Lambda^{h+1-s_1}\mu(I)$. Sum the series and the layer masses,
and apply Cauchy--Schwarz over the $O(\max(1,\Lambda\delta))$ layers.
This proves \eqref{sh:band}. No curvature of $b_0$ was used.

Smooth both laws in $(a,y)$ by a nonnegative $C_c^\infty$
probability kernel supported in the ball of radius $c r_0$,
obtained by dilation of a fixed kernel. Below $2^P$ the same
bounds hold. Above $2^P$ use the original
ball bound at $r_0$ to bound the unsmoothed band by
$C K\Lambda^h\max(1,\Lambda\delta)r_0^{s_1}$, and then use the
arbitrary Fourier decay of the horizontal mollifier. Its argument
$ r_0(-t\cdot\xi,\xi)$ has magnitude at least $r_0|\xi|$.
All sums below, including these tails, are therefore finite uniformly.
For $j\le P\le2B$,
\begin{equation}\label{sh:gain}
 (h-s_1)j+(j-B)_+\le-\gamma j.
\end{equation}

Thus \eqref{rad:tails} holds with $m=h$ and constant $C K$ for
the images of the two horizontally smoothed laws under $L_t$.
For $j>P$ the unsmoothed bound grows by at most
$C2^{(h+1)(j-P)}$ relative to its majorant at $P$, so any
mollifier decay exponent greater than $h+1+\gamma$ suffices.
Increase the fixed constant so that it also covers the bounded
$t$-domain. With $f_t$ the density of $(L_t)_\#\mu_{r_0}$ and
$\sigma_t=(L_t)_\#\nu_{r_0}$, Lemma~\ref{rad:trace} gives
\[
          \iint f_t^{p_*}\dd\sigma_t\dd t\le C K.
\]
These densities are smooth in the target because the horizontal
smoothing includes all $y$ coordinates.

The angular density defined by \eqref{sh:implicit} is a fiber integral
with Jacobian $|\det(d_a I-d_z Db_0(t))|$, which is uniformly bounded.
It is at most $C f_t(L_t x)$. Horizontal smoothing alone suffices to
justify this coarea statement, by disintegration in $z$; an additional
$z$ mollifier followed by a limit is an equivalent proof. Perturbing
either endpoint horizontally by $O(r_0)$ changes $T$ by $O(r_0)$.
For a pin $x$ and any of its smoothed values $\widetilde x$, the
original cap density at radius $r\ge r_0$ is therefore bounded by
a constant times the convolution of the smoothed angular density
at $\widetilde x$ with a normalized ball of radius $C r$.
Jensen's inequality, followed by averaging $\widetilde x$ and $x$,
gives \eqref{sh:coarse-lp}. Finally the overlapping-cap comparison gives
\[
 \iint D_r(x,T_x(y'))^{p_*-1}d\mu(y')d\nu(x)\le C K,
 \quad D_r(x,t)=r^{-h}\mu\{|T_x(y')-t|\le C_0r\}.
\]
Delete where this quantity exceeds $A^{p_*-1}$. A cap containing a
surviving witness lies in its doubled witness-centered cap. This proves
the asserted deletion and the simultaneous assertion for every center.
\end{proof}

\subsection{A fixed projection and a collision estimate}

\begin{lemma}[Fixed projection of the common plane]\label{sh:plane}
Choose $S<s_1<S+\chi$. After a power-small global endpoint deletion,
one fixed linear map
\[
 P_L(a,y,H,z)=((a,y)+LH,z),\qquad
 L:\mathbb R^{h-1}\longrightarrow\mathbb R^{h+1},
\]
has projected $s_1$-ball constants at most $R^{\tau_1}$ down to $R^{-1}$,
where $\tau_1>0$ can be prescribed before choosing the original input
loss sufficiently small. It preserves the separated chart.
There is a bounded smooth reduced shear $b_L(t)$ such that its implicit
direction $T$ from \eqref{sh:implicit} satisfies the following:
an original $(\mathcal F,w)$ rectangle of widths
$r=2^{-\ell}$ and $v=2^{-q}$, with $|\ell-q|\le B$, maps into a
$T$-cap of width $C r$.
\end{lemma}
\begin{proof}
Average $L$ in a fixed bounded box, including its first row. For
$\rho=R^{-1}$ and $Z=(X,H,z)$,
\[
 \mathbb E_L (|P_LZ|+\rho)^{-s_1}\le C(|Z|+\rho)^{-s_1}.
\]
If $|X|$ dominates $|H|$, bounded $L$ preserves its size; otherwise
$LH$ has $(h+1)$-dimensional density $O(|H|^{-h-1})$, and $s_1<h+1$
proves the inequality by integration. The deterministic $z$ coordinate
only helps. Select one $L$ with bounded truncated energies for both
laws. Remove original endpoints whose projected potential exceeds
$R^{\tau_1}$. The removed mass is $O(R^{\tau-\tau_1})$, and comparison
with a retained point proves the claimed projected ball bounds. No
injectivity of $P_L$ is assumed. For $h=1$ use the identity map.

Write $L=(\lambda_0,L_y)$ and split $u=(t,H_{\rm ang})$. Put
\[
 \phi_L(u)=\frac{t+L_yH_{\rm ang}}{1+\lambda_0H_{\rm ang}},\quad
 t_L=\phi_L(u),\quad w_L=\frac{w}{1+\lambda_0H_{\rm ang}},
\]
and
$b_L(t)=b_{\rm main}(t,0)+(L_y-t\lambda_0)b_{\rm hidden}(t,0)$.
The first-coordinate change is $O(\delta)$, so separation persists.
Taylor expansion of the fixed map $\phi_L$ gives
\[
 \phi_L(\mathcal F(u,w))=t_L+w_L b_L(t_L)+D,
\]
where, after replacing the right side by its exact implicit direction,
\[
 |D|+|D_{t_L}D|\le C\delta^2,
 \qquad |D_{H_{\rm ang}}D|+|D_wD|\le C\delta.
\]
Inside an original target rectangle, invertibility in $u$ gives
$|\Delta u|\le C(r+v)$ and $|\Delta w|\le Cv$.
Thus $|\Delta D|\le C\delta(r+v)\le Cr$, since
$\ell\le q+B$. Also $|\Delta w_L|\le C(v+\delta r)\le Cv$.
The map $\phi_L$ sends the original $\mathcal F$-cap into a cap of
width $Cr$. Subtracting $D$ proves the assertion for $T$, even when
$\ell>2B$; only differences of the remainder were used.
\end{proof}

\begin{lemma}[Local averaged collision]\label{sh:local-collision}
Let $S<s_1<h+1$. Suppose a positive measure $\sigma$ on
$\mathbb R^{h+2}$ has $s_1$-ball constant $K$ down to $r$, and is
supported in a rectangle of horizontal width $W$ and normal width $v$,
where $r\le v\le W\le1$. Then
\begin{equation}\label{sh:collision}
 \int_t\iint {\bf1}_{|L_t(y-y')|\le C r}
                   d\sigma(y)d\sigma(y')dt
 \le C K r^h\bigl(W^{s_1-h}+v r^{s_1-h-1}\bigr)\|\sigma\|.
\end{equation}
\end{lemma}
\begin{proof}
Majorize the output ball by a nonnegative Schwartz function with
compactly supported Fourier transform. Fourier inversion bounds the
left side by $C r^h$ times the integral of
$|\widehat\sigma(L_t^*\xi)|^2$ over $|\xi|\le C/r$ and bounded $t$.
The layer/coarea proof of \eqref{sh:band}, now with normal width $v$,
bounds each band $\Lambda\ge W^{-1}$ by
$C K\Lambda^{h-s_1}\max(1,v\Lambda)\|\sigma\|$.
The bands up to $v^{-1}$ sum to $C K W^{s_1-h}\|\sigma\|$;
the later ones sum to $C K v r^{s_1-h-1}\|\sigma\|$, since
$h<s_1<h+1$. The lower frequencies are bounded by
$C W^{-h}\|\sigma\|^2\le C K W^{s_1-h}\|\sigma\|$.
This proves \eqref{sh:collision} using no ball information below $r$.
\end{proof}

\subsection{The induction on rectangular scales}

\begin{proof}[Proof of Proposition~\ref{sh:rectangular}]
If $B$ is bounded by a fixed geometric constant, uniform invertibility
of $(u,w)\mapsto(\mathcal F(u,w),w)$ places every target in a stretched
cap of depth $Q=q-B$. The loss relative to the target is at most
$2^{h(\ell-Q)}\le2^{2hB}$, a fixed constant. We may therefore assume
$\delta$ is small enough for all the preceding perturbative lemmas.
The case $q\ge\ell$ is contained in an ordinary projective rectangle:
$|\Delta u|\le C2^{-\ell}$ follows from \eqref{sh:map} and
$|\Delta w|\le C2^{-q}$. Apply the original rectangular estimate
\eqref{odd-stretchedrect} with $P=\ell$ and $Q=q-B$.
We henceforth assume $B\le q<\ell\le q+B$, and write
\[
 Q=q-B,\qquad r=2^{-\ell},\qquad v=2^{-q},\qquad W=2^{-Q}.
\]
Choose $s_1=S+\gamma$ strictly between $S$ and $S+\chi$, and apply
Lemma~\ref{sh:plane} once to the original laws. This projection is
kept fixed in the entire argument. Its projected ball bounds pass to
all restrictions and regular classes, with the explicit reciprocal
class-mass loss. The original stretched $S$-caps stay in original
space; they are never pushed forward through this projection.

\paragraph{The endpoint measures after potential truncation.}
In Lemma~\ref{sh:plane}, let \(E_\mu,E_\nu\) be the retained endpoint
sets and put \(a_\mu=\mu(E_\mu)\), \(a_\nu=\nu(E_\nu)\).
First remove the corresponding endpoint products from the relation,
then work with
\[
 \mu^\sharp=a_\mu^{-1}\mu|_{E_\mu},\qquad
 \nu^\sharp=a_\nu^{-1}\nu|_{E_\nu}.
\]
Here \(a_\mu,a_\nu=1-O(R^{-c})\), so their reciprocals are at most
two for large \(N\). All subsequent full conditional measures,
including \(\rho_A\) in the definition of \(T_A\), refer to these
retained endpoint laws or their regular classes. They are full before
\emph{angular} deletions, but do not put back endpoints removed by
potential truncation. At the end multiply by \(a_\mu,a_\nu\) to
recover the laws restricted from the original probabilities. A cap
upper bound can only improve under this multiplication. This restores
the stated interpretation of \(G'\subset G\) and its deleted mass.

Lemma~\ref{sh:reduced-endpoint}, in both orientations and at all
integer resolutions at most $2B$, prepares a common $h$-cap bound
$R^{e_0}2^{-hL}$ for the projected implicit direction $T$.
The absolute remainder $O(\delta^2)$ in Lemma~\ref{sh:plane} also gives
the original $\mathcal F$-cap bound at these resolutions. Here $e_0$
can be prescribed arbitrarily small; choose the projected point loss
smaller than $e_0(p_*-1)/4$, and then the original loss smaller still.
All endpoint and pair deletions so far have a fixed positive power.

We spell out the remaining finite induction, including the caustic
range. Use the source tree whose horizontal side at depth $j$ is
$2^{-j}$ and whose physical normal side is
$2^{-B-\min(j,Q)}$. Put $H_Q(j)=hj+\tfrac12\min(j,Q)$.
The ball covering in \eqref{odd-rectsource} is unchanged in the full
horizontal dimension $2h$. With surplus $\gamma$ it gives source
cell mass at most $R^{\tau'}2^{-H_Q(j)-\gamma j}$.
Regularize the source only by Lemma~\ref{odd-reg}. For a normalized
class $\rho$, write $m_j$ for its label entropy and
$g_j=m_j-H_Q(j)$; its class error is $O(\lambda N)$.
The projected $s_1$-ball constant of this class is at most
$R^{\tau_1+O(\lambda)}$.

Fix a small $\kappa>0$ in terms of the desired output loss.
When $Q\le\kappa N$, the endpoint cap at
$L_0=\min(\ell,2B)$ loses at most
$h(\ell-L_0)+Q/2\le S Q$ bits relative to the target. Choosing
$\kappa$ small handles these targets. For $Q>\kappa N$, let $L_g$
bound the Lipschitz constant of $g$ and choose
$\eta_0<\gamma\kappa/[64(L_g+1)]$.
The contact argument of \eqref{odd-rectcontact}, with sufficiently
small input and regularity losses, gives a minimum $a$ of $g$ on
$[\lceil\eta_0N\rceil,\ell]$ such that
\begin{equation}\label{sh:contact}
 \eta_0N\le a<Q/2,\quad g_a\le\gamma\kappa N/16,\quad
 m_j-m_a\ge H_Q(j)-Sa\quad(a\le j\le\ell).
\end{equation}
For completeness, the first eligible value of $g$ is at most
$(L_g+1)\eta_0N$, whereas
$g_j\ge\gamma j-O(\tau'+\lambda)N$ excludes $j\ge Q/2$.
The minimizing property gives the last inequality.

Induct on the maximum tangential depth in increments
$\eta_0N/2$, allowing a bounded rounding margin. There are a fixed
number of stages. On the normalized class use the preceding stage's
reverse bounds, since the targets below have depth at most
$\ell-a+O(1)$. The unchanged reverse pin law is an unnormalized
restriction of the original pin probability. Fix a depth-$a$ cell $A$
and define the full conditional comparison mass
\[
 T_A(x,y)=\rho_A\{y'\in A:
       |\mathcal F(x,y')-\mathcal F(x,y)|\le C r,
       |w(x,y')-w(x,y)|\le C v\}.
\]
No retained-fiber mass appears in its denominator.

For source increments $d=y'-y$ with $|d_a|\asymp2^{-j}$ and $j<Q$,
the reverse rectangle has tangential width $C2^{j-\ell}$ and
physical normal width $C2^{j-q}$. Here is a precise verification of
the shear error. Let $u=\mathcal H(t,w)$ be the local inverse of
$t=\mathcal F(u,w)$ in $u$, and set
$c=d_z/d_a$, $u_d=d_{\rm horizontal}/d_a$.
The exact projective identity expresses $(u_d,c)$ as an extrapolated
secant through the two forward directions. Taylor's theorem in $w$
therefore gives
\[
 |\mathcal F(u_d,c)-\mathcal F(u,w)|
       \le C\left(r/|d_a|+(v/|d_a|)^2\right).
\]
Indeed the second forward direction differs from
$(\mathcal H(t,w'),w')$ by $O(r)$; extrapolation multiplies this by
$O(|d_a|^{-1})$, and the inverse fiber's secant remainder is
$O((v/|d_a|)^2)$. Since
$j<Q=q-B\le2q-\ell$, the quadratic term is absorbed by $r/|d_a|$.
Also $|w-c|\le Cv/|d_a|$ and $c=O(\delta)$, so the same enlarged
chart applies. Subtracting the two remainder terms is essential
because an absolute error of order $\delta^2$ could exceed the
requested angular resolution.
The preceding induction stage and regularity now bound the $j$ shell
by
\[
 R^{e_{\rm prev}+O(\lambda)}2^{-(m_j-m_a)}
                  2^{-h(\ell-j)-(Q-j)/2}.
\]
Equation \eqref{sh:contact} bounds its exponent by
$-h\ell-Q/2+Sa$. Sum the $O(N)$ early shells.

For all remaining increments $|d_a|\le C W$, forward membership
implies horizontal difference $O(W)$ and physical normal difference
$O(v)$, since $\delta W=v$. Cover by bounded-overlap enlarged
rectangles of those widths. Their images under $P_L$ have the same
width bounds. Lemma~\ref{sh:plane} implies
\[
 |L_{T_x(y)}(P_L(y'-y))|\le C r.
\]
The reverse pin law in its actual $T$ parameter has $h$-cap bound
$R^{e_0}t^h$ down to $t=r/W$, because $\ell-Q\le2B$.

\paragraph{A bounded-overlap proof of the hard contribution.}
Here is a precise covering argument for the application of
Lemma~\ref{sh:local-collision}. Let $\rho$ be the normalized retained
source class, let $A$ be a depth-$a$ cell, and write
$m_A=\rho(A)>0$. For every witness $y$ let $\lambda_y$ be the actual
reverse pin law in its $T$ coordinate. Thus $\lambda_y$ may depend on
$y$, but is a subprobability and has cap constant $K_T$ at radius
$r/W$. All source laws in this paragraph are formed after projected
potential truncation and before angular deletions.

Partition the original space into half-open boxes of horizontal side
$W$ and physical normal side $v$. A pair in the hard contribution
has horizontal difference $O(W)$ and normal difference $O(v)$.
Choose a fixed enlargement $J^+$ of each partition box $J$ so that
$y\in J$ and such an increment imply $y'\in J^+$. The family of
enlarged boxes has bounded overlap. Put
\[
 \sigma_{A,J}=(P_L)_\#\bigl(\rho|_{A\cap J^+}\bigr).
\]
These positive measures have the same projected ball constant $K$
as $\rho$, and their supports have horizontal width $O(W)$ and
normal width $O(v)$. Moreover
\[
 \sum_J\|\sigma_{A,J}\|\le C\rho(A).
\]
Neither the grid nor the enlargement depends on a pin or an angle.

For a fixed witness $y$ and a comparison point $y'$, the function
$t\mapsto L_t(P_L(y'-y))$ has Lipschitz constant $O(W)$.
Partition parameter space into cubes of side $c r/W$. If the
incidence at tolerance $Cr$ occurs anywhere in one cube, it occurs
throughout that cube at tolerance $C'r$. Therefore the $\lambda_y$
integral of its indicator is at most $C K_T$ times its Lebesgue
integral with this larger tolerance. This comparison is pointwise in
$y,y'$, and hence requires no independence of $\lambda_y$ from $y$.
Using positivity, enlarging $y\in J$ to $y\in J^+$, and then
applying Lemma~\ref{sh:local-collision}, the integral of the hard
conditional comparison over witnesses in $A$ is bounded by
\begin{align*}
 I_A
 &\le \frac{C K_T}{m_A}\sum_J
  \int\!\iint
  {\bf1}_{|L_t(z-z')|\le C'r}
                  d\sigma_{A,J}(z)d\sigma_{A,J}(z')dt\\
 &\le \frac{C K_TK r^h}{m_A}
       \bigl(W^{s_1-h}+v r^{s_1-h-1}\bigr)
                      \sum_J\|\sigma_{A,J}\|\\
 &\le C K_TK r^h
       \bigl(W^{s_1-h}+v r^{s_1-h-1}\bigr).
\end{align*}
Regularity bounds the number of occupied $A$ by
$R^{O(\lambda)}2^{m_a}$. Summing the last display gives exactly
the claimed mean hard contribution. In particular there is no
factor equal to the total number of local boxes, and there is only
one reciprocal conditional mass $m_A^{-1}$, which has cancelled.

Here $K_T=R^{e_0}$ at the required radius and
$K\le R^{\tau_1+O(\lambda)}$. The mean of the hard contribution is at most
\[
 R^{e_0+\tau_1+O(\lambda)}2^{m_a}r^h
          \left(2^{-(s_1-h)Q}+v2^{(h+1-s_1)\ell}\right).
\]
Divide by the desired threshold $r^h2^{-Q/2+Sa}$. The result is at most
\begin{equation}\label{sh:hard-saving}
 R^{e_0+\tau_1+O(\lambda)}2^{g_a}
           \left(2^{-\gamma Q}+2^{-\gamma\ell}\right),
\end{equation}
since $Q=q-B$ and $\ell\le q+B$. This is a fixed negative power of
$R$ by \eqref{sh:contact}, after choosing the indicated losses small.
Markov controls the hard contribution at every retained witness.
For the early contribution use Markov with a prescribed small additional
loss. We have proved the required bound for $T_A$.

It remains to multiply by the initial segment. At each pin discard
cells $A$ whose current fiber has mass less than $R^{-\zeta}\rho(A)$;
this costs at most $R^{-\zeta}$ in the normalized class. All depth-$a$
cells hit by one final target, and all source points in those cells,
lie in one enlarged stretched cap of radius $C2^{-a}$, since $a<Q$.
The original class-restricted relation has cap bound
$R^{\tau+O(\lambda)}2^{-Sa}$. Hence the full masses of the hit cells
sum to at most $R^{\zeta+\tau+O(\lambda)}2^{-Sa}$.
Inside each hit cell choose any retained witness. The full conditional
comparison $T_A$ counts every other witness in the target after a fixed
enlargement. Multiplying cancels $2^{Sa}$ and proves
\eqref{sh:conclusion} for this stage.

Allocate a fixed small part of $\varepsilon$ to each of the finitely
many stages. Choose their regularity, input, Markov and density losses
backwards, so source normalization remains within the previous stage's
input threshold. The strictly negative exponent in
\eqref{sh:hard-saving} and every other deletion exponent remain positive.
Sum source classes with their original masses, repeat with the two
orientations interchanged, and intersect over $O(N^2)$ target pairs.
These polynomial factors are absorbed by reducing the positive deletion
exponent. All thresholds and maps were fixed independently of cap
centers. This proves the proposition.
\end{proof}

\subsection{Uniformity in the choice of projection and chart}
For the induction in Proposition~\ref{sh:rectangular}, it is convenient
to strengthen the induction statement by retaining one specified map
\(P_L\), its projected ball bound, and the prepared reverse cap law
of its implicit direction \(T\). These are additional hypotheses,
not quantities reselected inside a regular class. They are monotone
under restriction. Normalizing a class of mass at least
\(R^{-\lambda}\) multiplies its original and projected ball constants,
and its forward directional constants, by at most \(R^\lambda\).
The reverse pin subprobability at a retained witness is only restricted.
Thus each previous induction stage applies with the same map and the
same reverse direction family. In particular the parameter averaged in
Lemma~\ref{sh:local-collision} is still the actual \(T_x(y)\).

Fix the desired output loss \(\varepsilon\) and choose
\(0<\gamma<\chi\), the small-\(Q\) cutoff \(\kappa\), the contact
length \(\eta_0\), and the finite number \(M\) of induction stages
in that order. None depends on the input-loss exponent. Allocate
positive increments summing to less than \(\varepsilon/2\).
Starting with the endpoint stage, choose each next stage's permissible
input loss and regularity loss below the preceding stage's input
threshold and below its allocated increment. Choose all of them,
and the endpoint cap loss \(e_0\), small enough that
\begin{equation}\label{shfix:hard-margin}
 e_0+\tau_1+C_d\lambda\le\gamma\kappa/16
\end{equation}
at every stage. There are finitely many requirements. The endpoint cap loss \(e_0\) and the projected
point loss \(\tau_1\) are also chosen below the smallest stage input
threshold, with
\(\tau_1<e_0(p_*-1)/4\). Finally choose the original input loss
below all these positive thresholds. The endpoint deletion, every
regularization deletion, the induction deletions, and the density
and Markov deletions then have a positive minimum exponent.
Polynomially many depths and orientations do not change this fact.
With \(g_a\le\gamma\kappa N/16\), \eqref{shfix:hard-margin}
makes the right side of \eqref{sh:hard-saving} at most
\(2R^{-7\gamma\kappa/8}\), before further harmless fixed losses.
One can decrease this final exponent, for example to
\(\gamma\kappa/2\), when collecting those losses.

\begin{lemma}[The dual input needed for all-normal boxes]\label{sh:dual-box}
On a positively curved norm chart, use simultaneous dual normal
coordinates $\eta=a(\theta,\zeta)(\Gamma(\theta)+(0,\zeta))$ with
$|\zeta|\lesssim2^{-B}$. A common relation can be prepared so that
its all-normal boxes satisfy
\[
 \lambda_x\{\theta\text{ width }2^{-l},\
                  \zeta\text{ width }2^{-u}\}
 \le C R^\varepsilon
  2^{-hl-(u-B)_+/2+(h-1)[l-\max(u,B)]_+},\qquad |l-u|\le B,
\]
within the prepared tangential depths. When $u<0$ the normal condition
is omitted, and the statement is used only when $l\le B$.
\end{lemma}
\begin{proof}
Normalize the horizontal dual-coordinate map at physical normal
coordinate $w=0$ by its fixed horizontal inverse. Its Taylor expansion
has the form \eqref{sh:map}. This is a uniformly controlled change of
full horizontal coordinates. If $u<l$, cover the other $h-1$ dual normal
coordinates by widths $2^{-l}$; their available width is
$O(\min(2^{-u},2^{-B}))$. This costs the factor displayed in the lemma.
Within each piece the horizontal dual coordinates have width $2^{-l}$.
The inverse Gauss map is Lipschitz, so the physical $w$ variation is
$O(2^{-u}+2^{-l})=O(2^{-u})$. Proposition~\ref{sh:rectangular}, or
its zero-normal endpoint when $u\le B$, therefore applies.

If $l\le u\le l+B$, use the original unsheared relation instead.
The inverse Gauss map sends $\zeta=0$ to primal directions in $T$;
its physical normal derivative in $\theta$ is $O(2^{-B})$ on the belt.
Thus an all-normal dual box maps into a primal rectangle with horizontal
width $O(2^{-l})$ and selected normal width
$O(2^{-u}+2^{-B-l})=O(2^{-u})$.
All other normals are already finer than the horizontal width.
Apply \eqref{odd-stretchedrect} with $P=l$, $Q=(u-B)_+$, or the macro
cap bound if $u\le B$. Intersect the two fixed prepared relations.
This argument does not identify a dual normal scalar with the physical
normal scalar in the fine-normal case; it uses all normal widths there.
\end{proof}

\paragraph{Quantitative chart changes and the order of Remez pruning.}
The preceding proof first applies in fixed charts. Its finite-resolution
form also permits geometric bounds $R^{O(\kappa)}$, with output losses
increased by $O(\kappa)$, provided $\kappa$ is chosen after the fixed
stage count and below the point-loss and deletion thresholds. To keep
the Fourier constants polynomial when $\|b\|$ grows, take normal layers
of length $c(1+\|b\|)^{-1}\Lambda^{-1}$ in \eqref{sh:band}, instead
of bounding a Taylor series by an exponential in $\|b\|$. This only
multiplies the layer count by a polynomial. Inverse chart constants and
the finitely many secant/covering enlargements likewise have polynomial
costs. Require $\delta\|Db\|\ll1$ in the perturbative branch. If
$B=O(\kappa N)$, the entire anisotropy is $O(\kappa N)$ bits and can
instead be covered at that explicitly charged small-power cost.

For the finite Taylor/Remez decomposition, first perform its exceptional
angular deletion in the original coordinates with the cap loss chosen
smaller than its exponent, for example smaller than
$\kappa/(2(M-2))$ for a degree-$M$ sublevel argument. Only afterwards
zoom or shear the retained patches and charge their $R^{O(\kappa)}$
coordinate and point-mass losses. Applying the same Remez deletion
after inserting a cap constant $R^{C\kappa}$ need not give a decaying
error and is not justified. Deep normal compression is also performed
after this preparation; its point constant must not be substituted for
the original one in Proposition~\ref{sh:rectangular}. Finally, selecting
a single patch from a power-sized endpoint partition may cost a fixed
power of endpoint mass. This appendix does not call such a branch
subpower-admissible; that normalization belongs to the separate global
account. Subject to those explicit costs, the cap statements are
simultaneous over all centers and uniform over the retained charts.

\paragraph{Finite geometric precision and diagonal selection.}
At a fixed output precision all stages, test counts, derivative orders,
and positive deletion exponents are fixed before \(N\) is taken large.
Collect the relevant support, separation, chart, inverse-chart, and
finite derivative bounds into a number \(G\ge2\). The layer proof
of \eqref{sh:band} uses intervals of length
\(c(1+\|b_0\|)^{-1}\Lambda^{-1}\); its constants, the coarea
bounds, the inverse-fiber Taylor bounds, and all finite coverings
are bounded by \(G^{C}\), for a finite exponent determined at this
precision. Let \(c_*\) be the minimum deletion exponent after all
stages, and \(\tau_*\) their smallest input threshold. Requiring
\(G\le R^\zeta\) and at most \(R^\zeta\) charts is harmless if
\(C\zeta\) is smaller than each of
\(\varepsilon/10,\tau_*/10,c_*/10\). All finite-resolution ball
comparisons under these maps incur at most another such polynomial
factor, including at the smallest radius.

For a compact family in the \(C^\infty\) topology with positive
curvature, every required finite-order derivative bound and inverse
curvature bound is uniformly finite. More generally the bad-sequence
diagonalization can enforce the last inequalities at each fixed
precision. For the Taylor--Remez step choose its parameter \(\tau\)
small enough that the finite number of derivatives needed subsequently
have geometric losses below \(\zeta\). Its degree
\(M_{\rm Tay}=\lceil2/\tau\rceil+10\) is then fixed. Request the
original horizontal cap loss and the bad-band decay to be smaller than
\(\tau/[10(M_{\rm Tay}-2)]\), before the Remez deletion and before
normal compression. These requests are compatible by taking the
precision index slowly enough along the bad sequence. Only afterwards
allow the precision index to tend to infinity. This order yields
subpower chart complexity and derivative bounds while the removed
mass stays little-oh of the selected band norm. It does not assert a
uniform positive lower bound for the curvature of the central cone.

\section*{Acknowledgments}
The author acknowledges GeWu SciLab for providing the collaborative research environment in which this project was developed.

\section*{Disclosure of automated assistance}
OpenAI's GPT-6.3~Astra, Anthropic's Claude~Opus~5.6 and Google's Gemini~4~Carbon were used to develop and check mathematical derivations, to review the proofs and their hypotheses, to search and verify the literature, and to draft and revise the manuscript.

\end{document}